\ifdefined\pdfoutput
  \pdfoutput=1
\fi

\documentclass[10pt,a4paper,leqno]{article}
\usepackage[T1]{fontenc}
\usepackage{lmodern}
\usepackage{amsmath,amssymb,amsthm,mathtools}
\usepackage[margin=3cm]{geometry}
\usepackage{titlesec,fancyhdr}
\usepackage{xcolor}
\usepackage[hidelinks]{hyperref}
\titleformat{\subsection}{\normalfont\itshape}{\thesubsection.\enspace}{1pt}{}
\numberwithin{equation}{section}
\newtheorem{theorem}{Theorem}[section]
\newtheorem{lemma}[theorem]{Lemma}
\newtheorem{proposition}[theorem]{Proposition}
\newtheorem{corollary}[theorem]{Corollary}
\theoremstyle{definition}
\newtheorem{definition}{Definition}[section]
\theoremstyle{remark}

\newtheorem*{remark*}{Remark}
\newcommand{\R}{\mathbb R}
\newcommand{\dd}{\,\mathrm d}

\newcommand{\Div}{\operatorname{div}}
\newcommand{\proofstep}[1]{\par\smallskip\noindent\textbf{#1}\par\nobreak}
\allowdisplaybreaks[2]
\title{Blow-Up of Smooth Axisymmetric Solutions Without Swirl
to the 3D Inhomogeneous Incompressible Euler Equations}
\author{Zipeng Chen$^{1}$\,\thanks{Email: \texttt{chenzp26@mail2.sysu.edu.cn}.},\hspace{0.7em}
Wenjie Deng$^{2}$\,\thanks{Email: \texttt{detective2028@qq.com}.},\hspace{0.7em}
Zhaonan Luo$^{1}$\,\thanks{Email: \texttt{luozhn7@mail.sysu.edu.cn}.}\hspace{0.7em}and
Zhaoyang Yin$^{1}$\,\thanks{Email: \texttt{mcsyzy@mail.sysu.edu.cn}.}\\[0.7em]
{\small $^{1}$\,School of Science, Shenzhen Campus of Sun Yat-sen University,}\\[-0.2em]
{\small Shenzhen 518107, China}\\[0.2em]
{\small $^{2}$\,Department of Mathematical Sciences, Tsinghua University,}\\[-0.2em]
{\small Beijing 100084, China}}
\date{}
\begin{document}
\maketitle
\hrule

\begin{abstract}
We study the Cauchy problem for the three-dimensional inhomogeneous
incompressible Euler equations in the class of axisymmetric flows without
swirl. For constant density, smooth, sufficiently decaying initial data
in this class give rise to global smooth solutions.

We construct smooth axisymmetric initial data without swirl
for which the corresponding smooth solution has maximal lifespan
\(0<T_*<\infty\). Both the azimuthal vorticity and the density
gradient blow up as \(t\uparrow T_*\). More precisely,
\[
\lim_{t\uparrow T_*}\|\omega^\theta(t)\|_{L^\infty(\R^3)}
=\lim_{t\uparrow T_*}\|\nabla\rho(t)\|_{L^\infty(\R^3)}
=+\infty.
\]
The velocity and the pressure gradient remain uniformly bounded in
\(L^2\cap L^\infty\), and the kinetic energy is conserved on \([0,T_*)\).
\end{abstract}


\setcounter{tocdepth}{2}
\makeatletter\renewcommand{\@pnumwidth}{1.85em}\makeatother
\begingroup
\linespread{1.12}\selectfont
\tableofcontents
\endgroup

\section{The inhomogeneous incompressible Euler equations}\label{sec:main}

\subsection{The equations and axisymmetric flows without swirl}

We consider the Cauchy problem for the inhomogeneous incompressible
Euler equations in \(\R^3\),
\begin{equation}\label{eq:euler}
\begin{cases}
\partial_t\rho+u\cdot\nabla\rho=0,\\
\rho(\partial_tu+u\cdot\nabla u)+\nabla p=0,\\
\Div u=0,\\
(\rho,u)|_{t=0}=(\rho_0,u_0).
\end{cases}
\end{equation}
Here \(\rho>0\) is the density, \(u\) is the velocity, and \(p\) is the pressure.

We use cylindrical coordinates \((r,\theta,z)\), where
\[
x=r\cos\theta,\qquad y=r\sin\theta,\qquad r=\sqrt{x^2+y^2}.
\]
The corresponding unit vectors are
\[
e_r=(\cos\theta,\sin\theta,0),\qquad
e_\theta=(-\sin\theta,\cos\theta,0),\qquad
e_z=(0,0,1).
\]
We consider axisymmetric flows without swirl, for which
\begin{equation}\label{eq:axisymmetric}
\begin{cases}
u=u^r(t,r,z)e_r+u^z(t,r,z)e_z,\\
\rho=\rho(t,r,z),\qquad p=p(t,r,z).
\end{cases}
\end{equation}
The vorticity has only an azimuthal component,
\[
\omega=\nabla\times u=\omega^\theta e_\theta,\qquad
\omega^\theta=\partial_z u^r-\partial_r u^z.
\]

\subsection{Regularity and blow-up for the homogeneous Euler equations}

For constant density, the local theory of classical solutions dates
back to the work of Lichtenstein~\cite{Lichtenstein} and
G\"unther~\cite{Gunther}. For \(d=2,3\), the Cauchy problem is locally well posed
for divergence-free initial velocities in \(H^s(\R^d)\),
\(s>1+d/2\)~\cite{MB}. In the plane the vorticity satisfies
\[
\partial_t\omega+u\cdot\nabla\omega=0,\qquad
\|\omega(t)\|_{L^\infty}=\|\omega_0\|_{L^\infty}.
\]
In bounded simply connected planar domains with smooth boundary,
Wolibner~\cite{Wolibner} proved global existence and uniqueness of
classical solutions in 1933. In 1963, Yudovich~\cite{Yudovich}
established global existence and uniqueness of weak solutions with
bounded vorticity in smooth bounded planar domains.

Kiselev and \v{S}ver\'ak~\cite{KS} established double-exponential growth
of the vorticity gradient in the disk. At critical regularity,
Bourgain and Li~\cite{BL} proved strong ill-posedness in \(H^2(\R^2)\),
while Guo, Li and Yin~\cite{GLY} proved local well-posedness and
convergence in the inviscid limit in \(B^1_{\infty,1}\).

In three dimensions the vorticity equation takes the form
\[
\partial_t\omega+u\cdot\nabla\omega=(\omega\cdot\nabla)u.
\]
By the Beale--Kato--Majda criterion~\cite{BKM}, a finite maximal
lifespan \(T\) for an \(H^s\) solution with \(s>5/2\) implies
\[
\int_0^T\|\omega(t)\|_{L^\infty}\dd t=\infty.
\]
For weak solutions on \(\mathbb T^3\), Onsager's conjecture concerns
the threshold for energy conservation in terms of the H\"older
regularity of the velocity.
Constantin, E and Titi~\cite{CET} established energy conservation
above the H\"older exponent \(1/3\). Below this threshold,
Isett~\cite{Isett} constructed nontrivial solutions supported in a
finite time interval, and Buckmaster, De Lellis, Sz\'ekelyhidi and
Vicol~\cite{BDLSV} prescribed smooth positive energy profiles.

For the three-dimensional Cauchy problem, C\'ordoba, Mart\'inez-Zoroa
and Zheng~\cite{CMZ} constructed blow-up without using self-similar coordinates.
The initial velocity has finite energy, belongs to \(C^{1,\alpha}\)
and is smooth away from the origin. C\'ordoba and Mart\'inez-Zoroa~\cite{CM}
also studied singularity formation under a force bounded uniformly in
\(C^{1,1/2-\varepsilon}\cap L^2\), \(0<\varepsilon<1/2\).

For the unforced equations on \(\R^3\), OpenAI~\cite[Theorem~1.1]{OpenAI}
constructed a smooth, compactly supported initial velocity that leads to blow-up. On \(\mathbb T^3\), Alp\"oge, Buckmaster and
Coiculescu~\cite{ABC} constructed smooth solutions whose vorticity
blows up at the origin while the velocity
stays bounded.

\subsection{Axisymmetric flows with and without swirl}

For homogeneous axisymmetric flows without swirl, the stretching
term in the equation for \(\omega^\theta\) can be eliminated by
dividing by \(r\). Indeed, for \(r>0\),
\[
D_t r=u^r,\qquad D_t\omega^\theta=\frac{u^r}{r}\omega^\theta,
\qquad D_t\left(\frac{\omega^\theta}{r}\right)=0,
\]
where \(D_t=\partial_t+u\cdot\nabla\).
Ukhovskii and Yudovich~\cite{UY} proved global regularity in this
class for smooth data with sufficient decay.

Elgindi~\cite{Elgindi}
constructed self-similar blow-up without swirl for \(C^{1,\alpha}\)
velocities with \(\alpha>0\) small. Elgindi, Ghoul and
Masmoudi~\cite{EGM} established stability and obtained solutions
with finite energy. Deng, Jiang, Li and Luo~\cite[Corollary~1.3]{DJLL}
constructed solutions with H\"older continuous initial vorticity
such that, for some \(T<\infty\),
\[
\int_0^T\|\omega(t)\|_{L^\infty}\dd t=\infty,\qquad
u\in L^q(0,T;L^\infty_{\rm loc})\quad(1\le q<\infty).
\]

For every
\(0<\alpha<1/3\), Shkoller~\cite{Shkoller} obtained blow-up with
\(C^{1,\alpha}\) initial velocity of finite energy, and
Chen~\cite{Chen} constructed asymptotically self-similar blow-up
with compactly supported \(C^\alpha\) initial vorticity.
Shao, Wei, P.~Zhang and Z.~Zhang~\cite{SWZZ} treated the range
\(0<\alpha<1-2/d\) in dimension \(d\ge3\).
Bang and Cheskidov~\cite{BC} constructed a single initial vorticity
belonging to every \(C^\alpha\), \(0<\alpha<1/3\), that leads to blow-up.
At the endpoint, Shao, Wei and Z.~Zhang~\cite[Remark~1.4]{SWZglobal}
proved global regularity for finite-energy flows without swirl
with compactly supported \(C^{1/3}\) initial vorticity.

For flows with swirl, Chen and Hou~\cite{CHboundary} obtained a
singularity at the wall of a cylinder with H\"older continuous initial
azimuthal vorticity. Their subsequent work~\cite{CH1,CH2} treated
smooth data by combining stability estimates with computer-assisted
bounds. Elgindi and Pasqualotto~\cite{EP} constructed finite-energy
examples on \(\R^3\) with \(C^{1,\alpha}\) initial data smooth off a
circle. Alp\"oge and Buckmaster~\cite{AB} obtained blow-up for smooth
data under smooth forcing.

In the absence of forcing, Shao, Wei and Z.~Zhang~\cite{SWZ}
showed that a smooth swirl perturbation of a smooth axisymmetric
flow without swirl can produce blow-up in arbitrarily short time,
with arbitrarily small azimuthal velocity throughout the lifespan.
Bang, Cheskidov and Hou~\cite{BCH} proved interior blow-up for smooth
pure-swirl data between two coaxial cylinders.

\subsection{The inhomogeneous Euler equations and the main theorem}

For densities bounded above and away from zero, Chae and
Lee~\cite{ChaeLee} established a local theory and a blow-up criterion
in critical Besov spaces. Danchin~\cite{Danchin,DanchinLP} developed
the local well-posedness theory in Sobolev and Besov spaces.
In two dimensions, Danchin and Fanelli~\cite{DF} obtained a doubly
logarithmic lower bound on the lifespan as the initial density
approaches a constant. Bae, Lopes Filho, Mazzucato and Nussenzveig
Lopes~\cite{BLMN} proved existence up to any prescribed finite time
for sufficiently small density perturbations of the form
\(\rho_0=1+\varepsilon\varphi_0\), with \(0\le\varphi_0\in H^3(\R^2)\)
and fixed divergence-free \(u_0\in H^3(\R^2)\).

For radial density in the plane, one can choose a compactly supported
tangential velocity to obtain a steady solution~\cite{FF}.
Chen, Wei, P.~Zhang and Z.~Zhang~\cite{CWZZ} established nonlinear
inviscid damping near Couette flow with nearly constant density.
Zhao~\cite{Zhao} studied damping near monotone shear flows with
variable density in a finite channel. Suleiman~\cite{Suleiman}
constructed time-dependent global solutions under symmetry assumptions
for density and vorticity homogeneous of degree zero.

In two dimensions, Fanelli~\cite[Theorem~1.7]{Fanelli} proved a
continuation criterion in terms of the tangential derivative of the
velocity along density level curves. Under the hypotheses of that
theorem, a solution extends beyond \(T\) if
\[
\int_0^T\|(\nabla^\perp\rho(t)\cdot\nabla)u(t)\|_{L^\infty}\dd t<\infty,
\qquad \nabla^\perp\rho=(-\partial_2\rho,\partial_1\rho).
\]
For the two-dimensional equations with a mass source and an external
acceleration, C\'ordoba, La\'in-Sanclemente and
Mart\'inez-Zoroa~\cite{CLM} obtained blow-up of the
vorticity.

In his discussion of density-dependent incompressible flows,
Lions~\cite[Vol.~1, \S\,4.5, p.~159]{Lions} asked whether smooth
solutions persist for all time, even in two dimensions.
See also~\cite{DanchinLP,Fanelli} for the planar problem.
Deng, Luo, Shao and Yin~\cite{DLSY} answered the two-dimensional
question by constructing smooth finite-energy solutions of the
unforced equations on \(\R^2\) with a strictly positive radial initial
density and
\[
0<T_*<\infty,\qquad
\limsup_{t\uparrow T_*}\|\omega(t)\|_{L^\infty(\R^2)}=\infty.
\]

We ask whether smooth finite-energy axisymmetric solutions without
swirl on \(\R^3\) remain regular for all time when the density varies.

We write
\[
H^\infty(\R^3)=\bigcap_{m=0}^\infty H^m(\R^3).
\]

\begin{definition}[Smooth solution]\label{def:smooth}
Let \(T>0\). A triple \((\rho,u,p)\) is a smooth solution of
\eqref{eq:euler} on \([0,T)\) if it satisfies \eqref{eq:euler}
on \([0,T)\times\R^3\) and, for every \(0<T'<T\),
\[
\begin{gathered}
\rho-1,\ u,\ \nabla p\in C^\infty([0,T'];H^\infty(\R^3)),\\
\inf_{[0,T']\times\R^3}\rho>0.
\end{gathered}
\]
\end{definition}

Let \(T_*\) denote the maximal lifespan of the smooth solution.
\begin{theorem}[Blow-up of smooth solutions]\label{thm:main}
There exist axisymmetric initial data \((\rho_0,u_0)\) without swirl satisfying
\begin{equation}\label{eq:main-data}
\begin{cases}
\rho_0-1\in C_c^\infty(\R^3),\qquad 1\le\rho_0\le2,\\
u_0\in H^\infty(\R^3;\R^3),\qquad \Div u_0=0,
\end{cases}
\end{equation}
such that the corresponding smooth solution of \eqref{eq:euler}
has maximal lifespan \(0<T_*<\infty\) and satisfies
\begin{equation}\label{eq:main-blowup}
\lim_{t\uparrow T_*}\|\omega^\theta(t)\|_{L^\infty}
=\lim_{t\uparrow T_*}\|\nabla\rho(t)\|_{L^\infty}
=+\infty.
\end{equation}
Moreover,
\begin{equation}\label{eq:main-bounded}
\sup_{0\le t<T_*}
\left(
\|u(t)\|_{L^2\cap L^\infty}
+\|\nabla p(t)\|_{L^2\cap L^\infty}
\right)<\infty.
\end{equation}
\end{theorem}

\subsection{Motivation and strategy}

We seek a mechanism that amplifies vorticity in axisymmetric flows without swirl.

\smallskip
\noindent\textbf{Vorticity amplification.}
For the two-dimensional inhomogeneous Euler equations, Deng, Luo,
Shao and Yin~\cite{DLSY} used the variation of pressure along density
level curves to amplify vorticity. Let \(\omega=\partial_1u_2-\partial_2u_1\) and
\(\nabla^\perp\rho=(-\partial_2\rho,\partial_1\rho)\).
The transport equation and the curl of \(D_tu=-\rho^{-1}\nabla p\) give
\[
D_t\rho=0,\qquad
D_t\omega=\frac{\nabla^\perp\rho\cdot\nabla p}{\rho^2}.
\]
For the radial initial density in~\cite[Eq.~(1.13)]{DLSY}, write
\(a_0(s)=1/\rho_0(s)\) for the reciprocal density at radius \(s\). Let \(Y(t,\varphi)\) be the planar trajectory
starting at \((\sin\varphi,-\cos\varphi)\). Then
\[
\frac{\mathrm d}{\mathrm dt}\omega(t,Y(t,\varphi))
=-a_0'(1)\,\partial_\varphi[p(t,Y(t,\varphi))]
=-a_0'(1)\,\nabla p(t,Y(t,\varphi))\cdot\partial_\varphi Y(t,\varphi).
\]
The angular mean is conserved by periodicity. Along one trajectory,
stretching the tangent \(\partial_\varphi Y\) can amplify vorticity
even for bounded \(\nabla p\), provided the tangential pressure
derivative accumulates with a definite sign.

For axisymmetric flows without swirl, the corresponding conserved
quantity at constant density is \(\omega^\theta/r\)~\cite{UY}.
Since \(D_t r=u^r\), dividing by \(r\) cancels the stretching term
\(u^r\omega^\theta/r\). For variable density and \(r>0\),
\[
D_t\rho=0,\qquad
D_t\left(\frac{\omega^\theta}{r}\right)
=\frac{\partial_z\rho\,\partial_rp-\partial_r\rho\,\partial_zp}
{r\rho^2}.
\]
The numerator again measures pressure variation along a density
level curve, now in the meridional plane. To absorb the factor \(r\)
in \(r\dd r\dd z\), fix \(L>0\) and set
\[
x_1=\frac{r^2-L^2}{2L},\qquad x_2=z,\qquad
\omega_v=\frac Lr\omega^\theta.
\]
Let \(X(t,a)\) be the flow in these coordinates, with \(X(0,a)=a\),
and write \(\nabla_2=(\partial_1,\partial_2)^\top\). Set
\[
F=D_aX,\qquad g=(\nabla_2\rho)\circ X,\qquad
B=\frac{(\nabla_2p)\circ X}{\rho_0(a)^2}.
\]
Incompressibility preserves \(\dd x_1\dd x_2\). Differentiating
\(\rho\circ X=\rho_0\) in \(a\) and using \(\partial_r=(r/L)\partial_1\)
in the vorticity equation gives
\[
\det F=1,\qquad g=F^{-\top}\nabla_a\rho_0,\qquad
\frac{\mathrm d}{\mathrm dt}(\omega_v\circ X)=\det(B,g).
\]
For the initial tangent
\(\eta_0=(\partial_{a_2}\rho_0,-\partial_{a_1}\rho_0)^\top\),
area preservation gives
\[
|F\eta_0|=|g|,\qquad \det(B,g)=B\cdot F\eta_0.
\]
Stretching the tangent amplifies the density gradient. To amplify
vorticity as well, we control the sign of its projection onto \(B\).

For an initial density depending only on \(d=\sqrt{(r-L)^2+z^2}\), the analogue
of the planar angular mean carries a geometric weight.
Parametrize a meridional circle by
\[
r_0=L+d\cos\varphi,\quad z_0=d\sin\varphi,\quad
a(d,\varphi)=\left(\frac{r_0^2-L^2}{2L},z_0\right),\quad 0<d<L.
\]
Since \(\det D_{(d,\varphi)}a=d\,r_0/L\), the chain rule gives
\[
\frac{r_0}{L}\,\partial_t(\omega_v\circ X)(t,a(d,\varphi))
=-\frac{\rho_0'(d)}{d\rho_0(d)^2}\,
\partial_\varphi[p(t,X(t,a(d,\varphi)))].
\]
Periodicity preserves the angular mean of \(\omega_v\) with weight
\(r_0/L\), while allowing growth along individual trajectories.

\smallskip
\noindent\textbf{An annular background flow.}
For steady axisymmetric flows without swirl, \(u\cdot\nabla\rho=0\).
Hence
\[
w=\sqrt{\rho}\,u,\qquad \Div w=0,\qquad (w\cdot\nabla)w=-\nabla p.
\]
Suppose \(u\in H^1\), \(p\in L^2\), \(u,p\to0\) at infinity and
\(\rho\) is bounded above and away from zero. Then \(w\) is a
finite-energy steady Euler flow without swirl. The Liouville-type
theorem of Jiu and Xin~\cite{JX} gives \(w=0\), hence \(u=0\).

We place a planar annular profile near \(r=L\), with density gradient
of order \(G\) near \(d=1\). For \(s=r-L\) and a smooth angular velocity
\(\Omega\) supported in \(1/2<d<2\), take
\[
U=\frac Lr\Omega(d)(-ze_r+se_z),\qquad P'(d)=\rho_0(d)\Omega(d)^2d.
\]
The factor \(L/r\) ensures \(\Div U=0\). Since \(L/r=1+O(L^{-1})\)
on the support of \(U\), the error in the planar pressure balance satisfies
\[
\|\rho_0(U\cdot\nabla)U+\nabla P\|_{L^\infty}\le C/L.
\]
Taking \(L\) large compared with the density gradient scale \(G\)
keeps the exact flow with initial data \((\rho_0,U)\) close to this profile on the initial time interval.

\smallskip
\noindent\textbf{Three shears.}
Along the central trajectory, keep \(B\) fixed and replace \(F\)
by \(F_*=F(I+\alpha\mu JK\otimes K)\), where \(J\) is rotation by
\(\pi/2\). Set
\[
\kappa=F^{-\top}K,\qquad d_K=g\cdot J\kappa,\qquad
p_K=\kappa_1^2+\kappa_2^2/h,\qquad h=r^2/L^2.
\]
Applying \(F_*^{-\top}\) to \(\nabla_a\rho_0\) and substituting into
the vorticity equation gives the shear equations
\[
g_*-g=-\alpha d_K\mu\kappa,\qquad
(\omega_{v_*}-\omega_v)\circ X=-\alpha V,\qquad
\dot\mu=V/p_K,\quad \dot V=d_K\det(B,\kappa)\mu.
\]
On the annular background, \(K=e_2\) gives \(p_K\sim1\) and
\(d_K\det(B,\kappa)\sim 2G/3\). Thus a positive flux increases the
amplitude, which in turn increases the flux.

To repeat the amplification, we adapt the three shears of~\cite{DLSY}.
Use the time variable \(\sigma(t)=\Lambda\int_0^t\sqrt{h(s)}\dd s\)
and a frame with the rescaled pressure vector along \(e_1\).
For the normalized flux \(V_i\) and covector \(b\) of shear \(i\),
\[
V_i'=\frac{\mathrm d V_i}{\mathrm d\sigma}=\gamma d_i b_2\mu_i,\qquad \gamma>0.
\]
Here \(d_i=d_{K_i}/\Lambda^2\), and we choose \(\Lambda\) so that \(d_1=1\).

\smallskip
\noindent\emph{(i) The first shear sets the direction of the second.}
Choose two transported covectors in this frame
with \(\ell(T)=e_1\) and \(H(T)=e_2\). The first shear subtracts
\(\mu_1H\) from \(\ell+H\). Taking \(\mu_1(T)=1\) and prescribing
\(V_2(T)=N\) gives
\[
q=\ell+(1-\mu_1)H,\qquad q(T)=e_1,\qquad V_2(T)=N,\qquad V_2'(T)=0.
\]

\noindent\emph{(ii) The second shear increases the coefficient driving the third.}
The second shear subtracts \(\mu_2 q\) from \(H\). Adding
\(\mu_2(T)q\) cancels this change at \(T\). By linearity in the
initial covector and the normalization \(d_1=1\),
\[
k=H+(\mu_2(T)-\mu_2)q,\qquad k(T)=e_2,\qquad d_3=1+\mu_2(T)d_2.
\]

\noindent\emph{(iii) The third shear produces a positive vorticity gain after \(T\).}
Choose \(V_3(T)=V_2(T)=N\). Since \(k_2(T)=1\),
\[
V_3'(T)=\gamma(T)d_3\mu_3(T)>0,\qquad
(\omega_{v_3}-\omega_v)\circ X
=\Lambda(V_1-V_2+\theta_NV_3),\qquad \theta_N=1-2N^{-3/4}.
\]
At \(T\) the last two terms in parentheses sum to \(-2N^{1/4}\).
For a large parameter \(E\), take \(N=E^{20}\), \(S=N^{2/5}\)
and \(\xi=N(\sigma-T)\). Comparing the two flux equations gives
\[
c\le\partial_\xi(V_3-V_2)\le C\qquad(0\le\xi\le2S).
\]
On \(S\le\xi\le2S\), the gain \(V_3-V_2\asymp S\) exceeds the loss
\((1-\theta_N)V_3=O(N^{1/4})\). Thus
\[
(\omega_{v_3}-\omega_v)\circ X\asymp\Lambda S.
\]

\smallskip
\noindent\textbf{Correction to an exact solution.}
We realize each shear by a localized oscillation~\cite{OpenAI,ABC,DLSY}.
Combining the last two shears before estimating their contribution
to the action preserves the cancellation. The loss at step \(j\)
is summable since
\[
E_{j+1}\asymp E_j^2,\qquad \sum_{j\ge0}E_j^{-4/5}<\infty.
\]
The action bound controls the inverse of the linearized equation with
fixed endpoints. A contraction argument then gives an exact flow.

\smallskip
\noindent\textbf{Iteration of the amplification mechanism.}
After correction, the second shear gives the following bounds
along the central trajectory \(Z_{2,*}\),
\[
-\omega_2^\theta(t,Z_{2,*}(t))\ge c\Lambda N,\qquad
|\nabla\rho_2(t,Z_{2,*}(t))|\ge c\Lambda^2N
\quad\left(T-1\le\sigma(t)\le T+\frac{2S}{N}\right).
\]
The third shear reverses the sign of the central vorticity and
increases the density gradient. We choose the next central time
inside \(S\le\xi\le2S\) so that the new directions satisfy the
sign conditions needed for the next step. On the new interval,
\[
\omega_3^\theta(t,Z_{3,*}(t))\ge c\Lambda S,\qquad
|\nabla\rho_3(t,Z_{3,*}(t))|\ge c\Lambda^2NS.
\]
The density gradient sets the new scale \(\Lambda_+\).
Rescaling the time interval of width comparable to \(S/N\) gives
\[
\Lambda_+/\Lambda\asymp\sqrt{NS}=E^{14},\qquad
E_+\asymp(\Lambda_+/\Lambda)S/N\asymp E^2.
\]
Here \(E_j\) denotes \(E\) at step \(j\). The intervals are nested, and their central times
\(t_{c,j}\) increase to a finite limit \(T_*\).

\smallskip
\noindent\textbf{The limiting solution and blow-up.}
On each earlier time interval we choose the oscillation frequencies
to make the increments summable in successively higher Sobolev norms.
Thus for every \(T'<T_*\) and integer \(m\ge0\),
\[
\sum_{j=0}^\infty\|Y_{j+1}-Y_j\|_{C^2([0,T'];H^m)}<\infty.
\]
The limiting flow \(Y\) gives a smooth solution. To retain the
second shear's gain, we follow a nearby particle starting at
\(\mathbf a'_j\), just outside the supports of the third and all
later oscillations. The remaining corrections are small enough that
\[
-\omega^\theta(t,Y(t,\mathbf a'_j))\ge c\Lambda_jN_j,\qquad
|\nabla\rho(t,Y(t,\mathbf a'_j))|\ge c\Lambda_j^2N_j
\qquad(\tau_j\le t<T_*).
\]
Here \(\tau_j\uparrow T_*\) corresponds to \(\sigma_j=T_j-1\).
Since \(\dot\sigma_j\asymp\Lambda_j\), for \(\tau_j\le t<\tau_{j+1}\),
\[
T_*-t\ge t_{c,j+1}-\tau_{j+1}\ge c/\Lambda_{j+1},\qquad
\frac{\Lambda_jN_j}{\Lambda_{j+1}}\asymp E_j^{20-14}\to\infty.
\]
Multiplying the two lower bounds by \(T_*-t\) yields
\[
\lim_{t\uparrow T_*}(T_*-t)\|\omega^\theta(t)\|_\infty
=\lim_{t\uparrow T_*}(T_*-t)\|\nabla\rho(t)\|_\infty=+\infty.
\]

The changes in particle velocity and acceleration are summable
in \(L^2\cap L^\infty\). Since
\[
u\circ Y=\partial_tY,\qquad
(D_tu)\circ Y=\partial_t^2Y,\qquad
(\nabla p)\circ Y=-\rho_0\partial_t^2Y.
\]
volume preservation and \(\rho\circ Y=\rho_0\) give
\[
1\le\rho\le2,\qquad
\sup_{0\le t<T_*}\|(u,D_tu,\nabla p)(t)\|_{L^2\cap L^\infty}<\infty.
\]

The kinetic energy is conserved by incompressibility and density transport.

\section{Basic identities}\label{sec:identities}

\subsection{The vorticity equation and the energy identity}

We denote the material derivative by
\[
D_t=\partial_t+u\cdot\nabla.
\]
By \eqref{eq:axisymmetric}, for any axisymmetric function \(f=f(t,r,z)\), we have
\[
D_tf=\partial_tf+u^r\partial_rf+u^z\partial_zf.
\]
Since \(e_r\) and \(e_z\) are independent of \(r\) and \(z\), it follows from \eqref{eq:euler} that, for \(r>0\),
\begin{equation}\label{eq:2-1}
\begin{cases}
D_t\rho=0,\\
\rho D_tu^r+\partial_rp=0,\\
\rho D_tu^z+\partial_zp=0,\\
\displaystyle\partial_ru^r+\frac{u^r}{r}+\partial_zu^z=0.
\end{cases}
\end{equation}

\begin{proposition}[Vorticity and density gradient]\label{prop:vorticity}
Let \((\rho,u,p)\) be a smooth axisymmetric solution of \eqref{eq:euler} without swirl. Then
\begin{equation}\label{eq:2-2}
\begin{cases}
\displaystyle
D_t\omega^\theta
=\frac{u^r}{r}\omega^\theta
+\frac{\partial_rp\,\partial_z\rho-\partial_zp\,\partial_r\rho}{\rho^2},\\[6pt]
\displaystyle
D_t\left(\frac{\omega^\theta}{r}\right)
=\frac{\partial_rp\,\partial_z\rho-\partial_zp\,\partial_r\rho}{r\rho^2}.
\end{cases}
\end{equation}
Moreover, the density gradient satisfies
\begin{equation}\label{eq:2-3}
D_t\nabla\rho=-(\nabla u)^\top\nabla\rho,
\end{equation}
where \((\nabla u)_{ij}=\partial_j u_i\).
\end{proposition}

\begin{proof}
For any smooth axisymmetric function \(f\) and \(i=r,z\), we have
\[
D_t\partial_i f
=\partial_iD_tf
-\partial_i u^r\,\partial_rf
-\partial_i u^z\,\partial_zf.
\]
Thus, by \eqref{eq:2-1},
\[
\begin{aligned}
D_t\omega^\theta
&=D_t(\partial_zu^r-\partial_ru^z)\\
&=\partial_zD_tu^r-\partial_rD_tu^z
-(\partial_ru^r+\partial_zu^z)\omega^\theta\\
&=-\partial_z\left(\frac{\partial_rp}{\rho}\right)
+\partial_r\left(\frac{\partial_zp}{\rho}\right)
+\frac{u^r}{r}\omega^\theta\\
&=\frac{u^r}{r}\omega^\theta
+\frac{\partial_rp\,\partial_z\rho-\partial_zp\,\partial_r\rho}{\rho^2}.
\end{aligned}
\]
Since \(D_tr=u^r\), we obtain
\[
D_t\left(\frac{\omega^\theta}{r}\right)
=\frac1rD_t\omega^\theta-\frac{u^r}{r^2}\omega^\theta =\frac{\partial_rp\,\partial_z\rho-\partial_zp\,\partial_r\rho}{r\rho^2}.
\]
Taking the spatial gradient of \(D_t\rho=0\) gives
\[
0=\nabla D_t\rho
=D_t\nabla\rho+(\nabla u)^\top\nabla\rho.
\]
This proves \eqref{eq:2-3}.
\end{proof}

In particular, when the density is constant, we have
\[
D_t\left(\frac{\omega^\theta}{r}\right)=0.
\]

\begin{proposition}[Density bounds and conservation of energy]\label{prop:conservation}
Let \((\rho,u,p)\) be a smooth solution of \eqref{eq:euler}. Then
\begin{equation}\label{eq:2-4}
\inf_{\R^3}\rho_0
\le \rho(t,x,y,z)
\le \sup_{\R^3}\rho_0
\end{equation}
and
\begin{equation}\label{eq:2-5}
\int_{\R^3}\rho(t)|u(t)|^2
=\int_{\R^3}\rho_0|u_0|^2.
\end{equation}
\end{proposition}

\begin{proof}
Since \(D_t\rho=0\), the density remains constant along each particle trajectory. This gives \eqref{eq:2-4}.

By \eqref{eq:euler}, we have
\[
\begin{aligned}
\frac{\mathrm d}{\mathrm dt}
\int_{\R^3}\frac{\rho|u|^2}{2}
&=\int_{\R^3}
\left(\frac{\partial_t\rho}{2}|u|^2
+\rho u\cdot\partial_tu\right)\\
&=-\int_{\R^3}
u\cdot\nabla\left(\frac{\rho|u|^2}{2}\right)
-\int_{\R^3}u\cdot\nabla p\\
&=0,
\end{aligned}
\]
where the last equality follows from \(\Div u=0\) and the orthogonality of divergence-free vector fields and gradient fields in \(L^2\).
\end{proof}

\subsection{Two-dimensional reduction and the pressure equation}

Fix \(L>0\) and introduce the coordinates
\begin{equation}\label{eq:2-6}
x_1=\frac{r^2-L^2}{2L},\qquad
x_2=z,\qquad
x_1>-\frac L2.
\end{equation}
Set
\begin{equation}\label{eq:2-7}
h=h(x_1)=1+\frac{2x_1}{L}
=\frac{r^2}{L^2}.
\end{equation}
It follows from \eqref{eq:2-6} that
\begin{equation}\label{eq:2-8}
\partial_r=\frac rL\partial_1,\qquad
\partial_z=\partial_2,\qquad
r\,\mathrm dr\,\mathrm dz
=L\,\mathrm dx_1\,\mathrm dx_2,
\end{equation}
where \(\partial_i=\partial_{x_i}\).

Define the reduced velocity by
\begin{equation}\label{eq:2-9}
v=(v_1,v_2)
=\left(\frac rL u^r,u^z\right).
\end{equation}
Write
\[
\nabla_2=(\partial_1,\partial_2)^\top,\qquad
\Div_2v=\partial_1v_1+\partial_2v_2.
\]
By \eqref{eq:2-8} and \eqref{eq:2-9}, the material derivative takes the form
\[
D_t=\partial_t+u^r\partial_r+u^z\partial_z
=\partial_t+v\cdot\nabla_2.
\]
We keep the notation \(\rho\) and \(p\) for the density and pressure in these coordinates.

\begin{proposition}[Reduced equations]\label{prop:reduction}
In the coordinates \eqref{eq:2-6}, the system \eqref{eq:2-1} takes the form
\begin{equation}\label{eq:2-10}
\begin{cases}
D_t\rho=0,\\[2pt]
\displaystyle D_tv_1
=\frac{v_1^2}{Lh}-\frac h\rho\partial_1p,\\[5pt]
\displaystyle D_tv_2=-\frac1\rho\partial_2p,\\[4pt]
\Div_2v=0.
\end{cases}
\end{equation}
Define the reduced vorticity by
\begin{equation}\label{eq:2-11}
\omega_v=\frac Lr\omega^\theta.
\end{equation}
Then
\begin{equation}\label{eq:2-12}
\omega_v
=\partial_2\left(\frac{v_1}{h}\right)-\partial_1v_2
\end{equation}
and
\begin{equation}\label{eq:2-13}
D_t\omega_v
=\frac{\partial_1p\,\partial_2\rho
-\partial_2p\,\partial_1\rho}{\rho^2}.
\end{equation}
\end{proposition}

\begin{proof}
By \eqref{eq:2-1}, \eqref{eq:2-8} and \eqref{eq:2-9}, we have
\[
\partial_1v_1+\partial_2v_2
=\frac Lr\partial_r\left(\frac rL u^r\right)
+\partial_zu^z =\partial_ru^r+\frac{u^r}{r}+\partial_zu^z=0.
\]
Since \(D_tr=u^r\), we obtain
\[
D_tv_1
=\frac{(u^r)^2}{L}+\frac rL D_tu^r =\frac{(u^r)^2}{L}-\frac r{L\rho}\partial_rp
=\frac{v_1^2}{Lh}-\frac h\rho\partial_1p,\qquad 
D_tv_2
=D_tu^z=-\frac1\rho\partial_2p.
\]
This proves \eqref{eq:2-10}.

Using \(v_1/h=Lu^r/r\), we have
\[
\omega_v
=\frac Lr(\partial_zu^r-\partial_ru^z) =\partial_2\left(\frac{v_1}{h}\right)-\partial_1v_2.
\]
Finally, by \eqref{eq:2-2} and \eqref{eq:2-8},
\[
D_t\omega_v
=\frac L{r\rho^2}
\left(\partial_rp\,\partial_z\rho
-\partial_zp\,\partial_r\rho\right) =\frac1{\rho^2}
\left(\partial_1p\,\partial_2\rho
-\partial_2p\,\partial_1\rho\right).
\]
\end{proof}

It also follows from \eqref{eq:2-7}--\eqref{eq:2-11} that
\begin{equation}\label{eq:2-14}
 |u|^2=\frac{v_1^2}{h}+v_2^2,\qquad 
|\nabla\rho|^2=h|\partial_1\rho|^2+|\partial_2\rho|^2,\qquad 
\omega^\theta=\sqrt h\,\omega_v.
\end{equation}

\begin{proposition}[Pressure equation]\label{prop:pressure}
The pressure satisfies
\begin{equation}\label{eq:2-15}
\Div\left(\frac1\rho\nabla p\right)
=-\Div\big((u\cdot\nabla)u\big).
\end{equation}
In the reduced coordinates, we have
\begin{equation}\label{eq:2-16}
\partial_1\left(\frac h\rho\partial_1p\right)
+\partial_2\left(\frac1\rho\partial_2p\right) =\partial_1\left(\frac{v_1^2}{Lh}\right)
+2\det(\nabla_2v).
\end{equation}
\end{proposition}

\begin{proof}
By \eqref{eq:euler},
\[
\partial_tu+(u\cdot\nabla)u
=-\frac1\rho\nabla p.
\]
Taking the divergence and using \(\Div u=0\) gives \eqref{eq:2-15}.

On the other hand, by \eqref{eq:2-10},
\[
\Div_2(D_tv)
=D_t\Div_2v
+\sum_{i,j=1}^2\partial_iv_j\,\partial_jv_i =(\partial_1v_1)^2
+2\partial_1v_2\,\partial_2v_1
+(\partial_2v_2)^2 =-2\det(\nabla_2v),
\]
where we have used \(\partial_1v_1=-\partial_2v_2\).

We apply \(\partial_1\) and \(\partial_2\) to the first and second velocity equations in \eqref{eq:2-10}, respectively. Adding the resulting identities gives \eqref{eq:2-16}.
\end{proof}

\subsection{The flow map and identities along trajectories}

For each initial position \(a=(a_1,a_2)\) with \(a_1>-L/2\), let \(X=X(t,a)\) be the flow map defined by
\begin{equation}\label{eq:2-17}
\frac{\mathrm d}{\mathrm dt}X(t,a)
=v(t,X(t,a)),\qquad 
X(0,a)=a.
\end{equation}
We write
\[
f\circ X=f(t,X(t,a)),\qquad
\dot f=\frac{\mathrm d}{\mathrm dt}f,
\]
where the dot denotes differentiation in time at fixed \(a\).

By the chain rule,
\begin{equation}\label{eq:2-18}
\frac{\mathrm d}{\mathrm dt}(f\circ X)
=(D_tf)\circ X,\qquad 
\nabla_a(f\circ X)
=(D_aX)^\top(\nabla_2f)\circ X.
\end{equation}
Set
\begin{equation}\label{eq:2-19}
F=D_aX,\qquad A=(\nabla_2v)\circ X.
\end{equation}

\begin{proposition}[Deformation gradient]\label{prop:flow}
The deformation gradient \(F\) satisfies
\begin{equation}\label{eq:2-20}
\dot F=AF,\qquad F(0,a)=I,\qquad \det F=1.
\end{equation}
Moreover,
\begin{equation}\label{eq:2-21}
A=\dot FF^{-1},\qquad
\omega_v\circ X=\frac{A_{12}}{h(X_1)}-A_{21}.
\end{equation}
\end{proposition}

\begin{proof}
Differentiating \eqref{eq:2-17} with respect to \(a\) gives
\[
\dot F=((\nabla_2v)\circ X)F=AF.
\]
By \eqref{eq:2-10}, \(\operatorname{tr}A=0\). Hence
\[
\frac{\mathrm d}{\mathrm dt}\det F
=(\operatorname{tr}A)\det F=0.
\]
Since \(F(0,a)=I\), we have \(\det F=1\).

Using \eqref{eq:2-12} and \(\partial_2h=0\), we obtain
\[
\omega_v\circ X
=\left(\frac1h\partial_2v_1-\partial_1v_2\right)\circ X
=\frac{A_{12}}{h(X_1)}-A_{21}.
\]
\end{proof}

By \eqref{eq:2-10} and \eqref{eq:2-18},
\begin{equation}\label{eq:2-22}
\rho(t,X(t,a))=\rho_0(a).
\end{equation}
Set
\begin{equation}\label{eq:2-23}
g=(\nabla_2\rho)\circ X,\qquad
B=\frac{(\nabla_2p)\circ X}{\rho_0(a)^2}.
\end{equation}
For \(b,q\in\R^2\), write
\[
\det(b,q)=b_1q_2-b_2q_1.
\]

\begin{proposition}[Density gradient and vorticity along trajectories]\label{prop:along-flow}
Along the flow map \(X\), we have
\begin{equation}\label{eq:2-24}
g=F^{-\top}\nabla_a\rho_0,
\qquad
\dot g=-A^\top g
\end{equation}
and
\begin{equation}\label{eq:2-25}
\frac{\mathrm d}{\mathrm dt}(\omega_v\circ X)
=\det(B,g).
\end{equation}
For any smooth representative of the pressure \(p\), we also have
\begin{equation}\label{eq:2-26}
\omega_v(t,X(t,a))
=\omega_v(0,a) +\frac1{\rho_0(a)^2}
\det\left(
\nabla_a\int_0^t p(\tau,X(\tau,a))\,\mathrm d\tau,
\nabla_a\rho_0(a)
\right).
\end{equation}
\end{proposition}

\begin{proof}
Taking the gradient of \eqref{eq:2-22} with respect to \(a\) and using \eqref{eq:2-18}, we obtain
\[
F^\top g=\nabla_a\rho_0.
\]
Since \(\det F=1\), it follows that
\[
g=F^{-\top}\nabla_a\rho_0.
\]
Differentiating \(F^\top g=\nabla_a\rho_0\) in time and using \eqref{eq:2-20}, we have
\[
0
=\frac{\mathrm d}{\mathrm dt}(F^\top g) =\dot F^\top g+F^\top\dot g
=F^\top(A^\top g+\dot g).
\]
This proves \eqref{eq:2-24}.

By \eqref{eq:2-13}, \eqref{eq:2-18}, \eqref{eq:2-22} and \eqref{eq:2-23},
\[
\frac{\mathrm d}{\mathrm dt}(\omega_v\circ X)
=\left(
\frac{\partial_1p\,\partial_2\rho
-\partial_2p\,\partial_1\rho}{\rho^2}
\right)\circ X =B_1g_2-B_2g_1
=\det(B,g).
\]
On the other hand, \eqref{eq:2-18} gives
\[
(\nabla_2p)\circ X
=F^{-\top}\nabla_a(p\circ X).
\]
Thus, by \eqref{eq:2-20} and \eqref{eq:2-24},
\[
\begin{aligned}
\det(B,g)
&=\frac1{\rho_0^2}
\det\left(
F^{-\top}\nabla_a(p\circ X),
F^{-\top}\nabla_a\rho_0
\right)\\
&=\frac{\det(F^{-\top})}{\rho_0^2}
\det\left(\nabla_a(p\circ X),\nabla_a\rho_0\right)\\
&=\frac1{\rho_0^2}
\det\left(\nabla_a(p\circ X),\nabla_a\rho_0\right).
\end{aligned}
\]
Substituting this identity into \eqref{eq:2-25} and integrating in time gives \eqref{eq:2-26}.
\end{proof}

\section{An annular background solution and initial estimates}\label{sec:ring}
\subsection{A Liouville-type theorem and an annular approximate solution}
Jiu and Xin~\cite{JX} proved a Liouville-type theorem for steady
axisymmetric Euler flows without swirl and with constant density.
For a steady solution of \eqref{eq:euler}, set \(w=\sqrt{\rho}\,u\).
Since \(u\cdot\nabla\rho=0\), we have
\[
\Div w=0,\qquad (w\cdot\nabla)w=\rho(u\cdot\nabla)u=-\nabla p.
\]
Thus \(w\) solves the homogeneous steady equations. We give a direct
proof under the assumptions used here.

\begin{proposition}[A Liouville-type theorem for steady flows without swirl]\label{prop:steady}
Let \((\rho,u,p)\) be a smooth axisymmetric steady solution of \eqref{eq:euler} without swirl. Suppose that
\[
u\in H^1(\R^3),\qquad p\in L^2(\R^3),\qquad 0<\inf_{\R^3}\rho\le\sup_{\R^3}\rho<\infty,
\]
and that \(u\) and \(p\) tend to zero at infinity. Then \(u\equiv0\) and \(\nabla p\equiv0\).
\end{proposition}
\begin{proof}
By \eqref{eq:2-1}, the steady equations are
\begin{equation}\label{eq:3-1}
\begin{cases}
u^r\partial_r\rho+u^z\partial_z\rho=0,\\
\rho(u^r\partial_ru^r+u^z\partial_zu^r)+\partial_rp=0,\\
\rho(u^r\partial_ru^z+u^z\partial_zu^z)+\partial_zp=0,\\
\displaystyle\partial_ru^r+\frac{u^r}{r}+\partial_zu^z=0.
\end{cases}
\end{equation}
Smoothness and axisymmetry imply that \(u^r(0,z)=0\). Hence on the axis we have \(u^z\partial_z\rho=0\) and \(\rho u^z\partial_zu^z=-\partial_zp\). It follows that
\[
\partial_z\left(p+\tfrac12\rho(u^z)^2\right)
=\partial_zp+\rho u^z\partial_zu^z+\tfrac12(u^z)^2\partial_z\rho=0.
\]
Since \(\rho\) is bounded and \(u,p\) tend to zero at infinity, we obtain
\begin{equation}\label{eq:3-2}
p(0,z)=-\tfrac12\rho(0,z)(u^z(0,z))^2\le0.
\end{equation}
The first and fourth equations in \eqref{eq:3-1} give \(\partial_r(\rho u^r)+\partial_z(\rho u^z)=-\rho u^r/r\). Thus
\[
\begin{aligned}
&\partial_r\big(\rho(u^r)^2\big)+\partial_z(\rho u^ru^z)\\
&\quad=\rho(u^r\partial_ru^r+u^z\partial_zu^r)+u^r\big(\partial_r(\rho u^r)+\partial_z(\rho u^z)\big)
=-\partial_rp-\frac{\rho(u^r)^2}{r}.
\end{aligned}
\]
We can therefore write the radial momentum equation as
\begin{equation}\label{eq:3-3}
\partial_r\big(\rho(u^r)^2+p\big)+\partial_z(\rho u^ru^z)+\frac{\rho(u^r)^2}{r}=0.
\end{equation}
Choose a nonnegative smooth even function \(\chi\) such that
\[
\chi(s)=1\quad(|s|\le1),\qquad \chi(s)=0\quad(|s|\ge2),\qquad \chi'(s)\le0\quad(s>0).
\]
Set \(\chi_R(s)=\chi(s/R)\).

Below, \(\iint\) denotes integration over \((0,\infty)\times\R\) with respect to \(\mathrm dr\dd z\), and \(\|\cdot\|_2=\|\cdot\|_{L^2(\R^3)}\).
Testing \eqref{eq:3-3} against \(\chi_R(r)\chi_R(z)\) and integrating by parts gives
\begin{equation}\label{eq:3-4}
\begin{aligned}
&\iint\frac{\rho(u^r)^2}{r}\chi_R(r)\chi_R(z)-\int_{\R}p(0,z)\chi_R(z)\dd z\\
&\quad=\iint\big(\rho(u^r)^2+p\big)\chi_R'(r)\chi_R(z)
+\iint\rho u^ru^z\chi_R(r)\chi_R'(z).
\end{aligned}
\end{equation}
Since \(\operatorname{supp}\chi_R'\cap(0,\infty)\subset[R,2R]\), we have
\[
\left|\iint\rho(u^r)^2\chi_R'(r)\chi_R(z)\right|\le\frac C{R^2}\iint |u^r|^2r\le\frac C{R^2}\|u\|_2^2.
\]
Hölder's inequality gives
\[
\left|\iint p\chi_R'(r)\chi_R(z)\right|\le\frac CR\|p\|_2
\left(\int_{-2R}^{2R}\int_R^{2R}\frac1r\dd r\dd z\right)^{1/2}\le\frac C{\sqrt R}\|p\|_2.
\]
Since \(\partial_\theta u=u^r e_\theta\), we have \(\|u^r/r\|_2\le\|\nabla u\|_2\). Hence
\[
\left|\iint\rho u^ru^z\chi_R(r)\chi_R'(z)\right|\le\frac CR\left\|\frac{u^r}{r}\right\|_2\|u^z\|_2\le\frac CR\|\nabla u\|_2\|u\|_2.
\]
Combining these estimates with \eqref{eq:3-2} and \eqref{eq:3-4}, we obtain
\[
0\le\iint\frac{\rho(u^r)^2}{r}\chi_R(r)\chi_R(z)\le C\left(\frac{\|u\|_2^2}{R^2}+\frac{\|p\|_2}{\sqrt R}+\frac{\|\nabla u\|_2\|u\|_2}{R}\right).
\]
Letting \(R\to\infty\) and applying the monotone convergence theorem, we find that
\[
\int_{\R}\int_0^\infty\frac{\rho(u^r)^2}{r}\dd r\dd z=0.
\]
Since \(\rho>0\), we have \(u^r=0\). The last equation in \eqref{eq:3-1} then gives \(\partial_zu^z=0\). As \(u^z\in L^2(\R^3)\), it follows that \(u^z=0\). The momentum equations now give \(\nabla p=0\).
\end{proof}

Under the assumptions of Proposition~\ref{prop:steady}, the velocity vanishes, but the density may be nonconstant. We now construct an annular approximate solution with a large density gradient.

Fix \(L>4\) and set
\begin{equation}\label{eq:3-5}
s=r-L,\qquad d=\sqrt{s^2+z^2}.
\end{equation}
Choose a nonnegative function \(\Omega\in C_c^\infty((1/2,2))\) such that \(\Omega(d)=1\) in a neighborhood of \(d=1\). Let \(f\) be a smooth nonincreasing function satisfying
\begin{equation}\label{eq:3-6}
f(\xi)=\begin{cases}1,&\xi\le-1,\\0,&\xi\ge1,\end{cases}
\qquad f(0)=\tfrac12,\qquad f'(0)=-1.
\end{equation}
For \(G\ge4\), define
\begin{equation}\label{eq:3-7}
\begin{gathered}
\rho_0=1+f(G(d-1)),\qquad U=\frac Lr\Omega(d)(-ze_r+se_z),\\
P(d)=-\int_d^\infty\rho_0(q)\Omega(q)^2q\dd q,
\end{gathered}
\end{equation}
where \(\rho_0(q)=1+f(G(q-1))\).

For \(d\le1/2\), \(U=0\) and both \(\rho_0\) and \(P\) are constant. For \(d\ge2\), we have \(U=P=\rho_0-1=0\). In particular, \(U\) extends smoothly by zero to the axis. Thus
\begin{equation}\label{eq:3-8}
\rho_0-1,\ U,\ P\in C_c^\infty(\R^3),\qquad 1\le\rho_0\le2.
\end{equation}
\begin{proposition}[Annular approximate solution]\label{prop:ring-approx}
The density and velocity defined in \eqref{eq:3-7} satisfy
\begin{equation}\label{eq:3-9}
\Div U=0,\qquad U\cdot\nabla\rho_0=0.
\end{equation}
Define the residual in the momentum equation by
\begin{equation}\label{eq:3-10}
R=\rho_0(U\cdot\nabla)U+\nabla P.
\end{equation}
Then
\begin{equation}\label{eq:3-11}
R=\rho_0\Omega^2\left[\left(1-\frac{L^2}{r^2}\right)(se_r+ze_z)+\frac{L^2z}{r^3}(-ze_r+se_z)\right].
\end{equation}
Moreover, for every integer \(k\ge0\),
\begin{equation}\label{eq:3-12}
\|U\|_{W^{k,\infty}}\le C_k,\quad
\|R\|_{W^{k,\infty}}\le\frac{C_k(1+G)^k}{L},\quad
\|R\|_{H^k}\le\frac{C_k(1+G)^k}{\sqrt L},
\end{equation}
where \(C_k\) depends only on \(k,f,\Omega\) and is independent of \(G,L\).
\end{proposition}
\begin{proof}
For \(d>0\), \eqref{eq:3-5} gives \(\partial_rd=s/d\) and \(\partial_zd=z/d\). Hence, for \(r>0\) and \(d>0\),
\[
\Div U=\frac1r\partial_r(rU^r)+\partial_zU^z
=\frac Lr\big[-z\partial_r\Omega(d)+s\partial_z\Omega(d)\big]
=\frac Lr\Omega'(d)\left(-\frac{zs}{d}+\frac{sz}{d}\right)=0.
\]
Similarly, \(U\cdot\nabla d=\frac Lr\Omega(d)(-zs/d+sz/d)=0\), so \(U\cdot\nabla\rho_0=\rho_0'(d)U\cdot\nabla d=0\). By continuity, \eqref{eq:3-9} holds throughout \(\R^3\).

To compute \(R\), set \(Z=-ze_r+se_z\). Since \(Z\cdot\nabla=-z\partial_r+s\partial_z\), we have
\[
(Z\cdot\nabla)Z=-se_r-ze_z,\qquad Z\cdot\nabla\Omega(d)=0,\qquad Z\cdot\nabla\left(\frac Lr\right)=\frac{Lz}{r^2}.
\]
Writing \(\Omega=\Omega(d)\), we obtain from \eqref{eq:3-7}
\[
\begin{aligned}
(U\cdot\nabla)U
&=\frac Lr\Omega(Z\cdot\nabla)\left(\frac Lr\Omega Z\right)
=\frac{L^2z}{r^3}\Omega^2 Z+\frac{L^2}{r^2}\Omega^2(Z\cdot\nabla)Z\\
&=\frac{L^2z}{r^3}\Omega^2(-ze_r+se_z)-\frac{L^2}{r^2}\Omega^2(se_r+ze_z).
\end{aligned}
\]
Since \(P'(d)=\rho_0(d)\Omega(d)^2d\), we have
\[
\nabla P=P'(d)\left(\frac sd e_r+\frac zd e_z\right)=\rho_0\Omega^2(se_r+ze_z).
\]
Substituting these identities into \eqref{eq:3-10} gives \eqref{eq:3-11}.

On the annulus \(1/2\le d\le2\), we have \(|s|\le2\), \(|z|\le2\), and \(L/2<r<3L/2\). Since \(1-L^2/r^2=s(r+L)/r^2\), it follows that on this annulus,
\[
\left\|1-\frac{L^2}{r^2}\right\|_{W^{k,\infty}}+\left\|\frac{L^2z}{r^3}\right\|_{W^{k,\infty}}\le\frac{C_k}{L}
\qquad(k\ge0).
\]
By \eqref{eq:3-7} and the chain rule,
\[
\|\rho_0\|_{W^{k,\infty}}\le C_k(1+G)^k,\qquad \|U\|_{W^{k,\infty}}\le C_k.
\]
Applying the product rule to \eqref{eq:3-11}, we obtain \(\|R\|_{W^{k,\infty}}\le C_k(1+G)^k/L\). Finally,
\[
|\{d\le2\}|=2\pi\int_{s^2+z^2\le4}(L+s)\dd s\dd z=8\pi^2L.
\]
Since \(\operatorname{supp}R\subset\{d\le2\}\), we conclude that
\[
\|R\|_{H^k}\le C_k|\{d\le2\}|^{1/2}\|R\|_{W^{k,\infty}}\le\frac{C_k(1+G)^k}{\sqrt L}.\qedhere
\]
\end{proof}

\subsection{The flow map and a lower bound for the action}

Let \(\mathbf a\in\R^3\) denote the initial position in three dimensions. The flow map \(Y=Y(t,\mathbf a)\) associated with \(U\) is defined by
\begin{equation}\label{eq:3-13}
\partial_tY(t,\mathbf a)=U(Y(t,\mathbf a)),\qquad
Y(0,\mathbf a)=\mathbf a.
\end{equation}
Set
\begin{equation}\label{eq:3-14}
F_Y=D_{\mathbf a}Y.
\end{equation}
It follows from \eqref{eq:3-9} and \eqref{eq:3-13} that
\begin{equation}\label{eq:3-15}
\det F_Y=1,\qquad
\rho_0(Y(t,\mathbf a))=\rho_0(\mathbf a).
\end{equation}

\begin{lemma}[Estimates for the flow map]\label{lem:ringflow}
For every integer \(k\ge0\), there exists a constant \(C_k>0\), independent of \(G\) and \(L\), such that
\begin{equation}\label{eq:3-16}
\sup_{0\le t\le1}
\sum_{i=0}^2
\left(
\|\partial_t^iF_Y\|_{W^{k,\infty}}
+\|\partial_t^iF_Y^{-1}\|_{W^{k,\infty}}
\right)
\le C_k.
\end{equation}
\end{lemma}

\begin{proof}
Differentiating \eqref{eq:3-13} with respect to \(\mathbf a\), we obtain
\begin{equation}\label{eq:3-17}
\partial_tF_Y=(\nabla U\circ Y)F_Y,
\qquad F_Y(0)=I.
\end{equation}
Differentiating \(F_Y^{-1}F_Y=I\) with respect to time gives
\begin{equation}\label{eq:3-18}
\partial_tF_Y^{-1}
=-F_Y^{-1}(\partial_tF_Y)F_Y^{-1}
=-F_Y^{-1}(\nabla U\circ Y).
\end{equation}
By \eqref{eq:3-12}, \eqref{eq:3-17}, \eqref{eq:3-18} and Gronwall's inequality,
\[
\|F_Y(t)\|_\infty+\|F_Y^{-1}(t)\|_\infty
\le C\exp\left(\int_0^t\|\nabla U\|_\infty
\dd \tau\right)
\le C,\qquad 0\le t\le1.
\]
Let \(|\alpha|=k\ge1\). Applying \(\partial_{\mathbf a}^\alpha\) to \eqref{eq:3-17}, we obtain
\[
\begin{aligned}
\partial_t\partial_{\mathbf a}^\alpha F_Y
&=(\nabla U\circ Y)\partial_{\mathbf a}^\alpha F_Y\\
&\quad+\sum_{0<\beta\le\alpha}
\binom{\alpha}{\beta}
\partial_{\mathbf a}^\beta(\nabla U\circ Y)
\partial_{\mathbf a}^{\alpha-\beta}F_Y.
\end{aligned}
\]
Since \(D_{\mathbf a}Y=F_Y\), the spatial derivatives of \(F_Y\) in the sum are of order at most \(k-1\). By \eqref{eq:3-12} and the induction hypothesis,
\[
\|\partial_{\mathbf a}^\alpha F_Y(t)\|_\infty
\le C\int_0^t
\|\partial_{\mathbf a}^\alpha F_Y(\tau)\|_\infty
\dd \tau+C_k.
\]
Another application of Gronwall's inequality gives
\[
\sup_{0\le t\le1}\|F_Y(t)\|_{W^{k,\infty}}
\le C_k.
\]
By \eqref{eq:3-15}, \(F_Y^{-1}=(\operatorname{cof}F_Y)^\top\), so
\[
\sup_{0\le t\le1}\|F_Y^{-1}(t)\|_{W^{k,\infty}}
\le C_k.
\]
Moreover, \eqref{eq:3-13} gives \(\partial_t^2Y=((U\cdot\nabla)U)\circ Y\), and hence
\[
\partial_t^2F_Y
=\big[\nabla((U\cdot\nabla)U)\circ Y\big]F_Y.
\]
Combining this identity with \eqref{eq:3-12}, \eqref{eq:3-17} and \eqref{eq:3-18} gives \eqref{eq:3-16}.
\end{proof}

For any smooth flow map \(Y\), define the matrix
\begin{equation}\label{eq:3-19}
H_Y=-D_{\mathbf a}
\big(\rho_0(\mathbf a)\partial_t^2Y\big)F_Y^{-1}.
\end{equation}
If \(Y\) is the flow map of a solution of \eqref{eq:euler}, then \(\rho_0(\mathbf a)\partial_t^2Y =-(\nabla p)\circ Y\), and hence
\begin{equation}\label{eq:3-20}
H_Y=(\nabla^2p)\circ Y.
\end{equation}
Fix an initial position \(\mathbf a\) and a time interval \([0,T]\). For \(\xi\in H_0^1((0,T);\R^3)\), define the quadratic form
\begin{equation}\label{eq:3-21}
\mathcal Q_{\mathbf a,T}^{Y}(\xi)
=\int_0^T
\left(
\rho_0(\mathbf a)|\partial_t\xi|^2
-\xi\cdot H_Y(t,\mathbf a)\xi
\right)\dd t.
\end{equation}

\begin{proposition}[Lower bound for the action]\label{prop:ring-action}
There exist constants \(C_0>0\) and \(0<T_0\le1\), independent of \(G\) and \(L\), such that if
\begin{equation}\label{eq:3-22}
L\ge C_0(1+G),
\end{equation}
then for every \(\mathbf a\in\R^3\), \(0<T\le T_0\) and \(\xi\in H_0^1((0,T);\R^3)\), the flow map \(Y\) defined by \eqref{eq:3-13} satisfies
\begin{equation}\label{eq:3-23}
\mathcal Q_{\mathbf a,T}^{Y}(\xi)
\ge\frac78\int_0^T
\rho_0(\mathbf a)|\partial_t\xi|^2\dd t.
\end{equation}
\end{proposition}

\begin{proof}
We first estimate the second derivatives of \(P\). By \eqref{eq:3-7}, \(P'(d)=\rho_0(d)\Omega(d)^2d\). Differentiating once more gives
\begin{equation}\label{eq:3-24}
P''(d)
=Gf'(G(d-1))\Omega(d)^2d
 +\rho_0(d)
\big(\Omega(d)^2+2d\Omega(d)\Omega'(d)\big).
\end{equation}
Since \(f'\le0\) and \(1\le\rho_0\le2\), we have
\begin{equation}\label{eq:3-25}
P''(d)\le C.
\end{equation}
In the orthonormal basis \((e_r,e_z,e_\theta)\), the Hessian of \(P\) takes the form
\[
\nabla^2P=
\begin{pmatrix}
\partial_r^2P&\partial_r\partial_zP&0\\
\partial_r\partial_zP&\partial_z^2P&0\\
0&0&\displaystyle\frac{\partial_rP}{r}
\end{pmatrix}.
\]
By \eqref{eq:3-5},
\[
\begin{pmatrix}
\partial_r^2P&\partial_r\partial_zP\\
\partial_r\partial_zP&\partial_z^2P
\end{pmatrix}
=\frac{P'(d)}d I +
\left(P''(d)-\frac{P'(d)}d\right)
\frac1{d^2}
\begin{pmatrix}
s^2&sz\\
sz&z^2
\end{pmatrix}.
\]
Thus the three eigenvalues of \(\nabla^2P\) are
\[
P''(d),\qquad
\frac{P'(d)}d=\rho_0\Omega^2,\qquad
\frac{\partial_rP}{r}=\rho_0\Omega^2\frac sr.
\]
Since \(r>L/2\) on the support of \(\nabla P\), it follows from \eqref{eq:3-25} that
\begin{equation}\label{eq:3-26}
\nabla^2P\le CI.
\end{equation}
By \eqref{eq:3-10}, \eqref{eq:3-13} and \eqref{eq:3-15},
\[
\rho_0(\mathbf a)\partial_t^2Y
=\big[\rho_0(U\cdot\nabla)U\big]\circ Y
=(R-\nabla P)\circ Y.
\]
Differentiating with respect to \(\mathbf a\) and using \eqref{eq:3-19}, we obtain
\begin{equation}\label{eq:3-27}
H_Y
=-\big[(\nabla R-\nabla^2P)\circ Y\big]F_YF_Y^{-1}
=(\nabla^2P-\nabla R)\circ Y.
\end{equation}
In view of \eqref{eq:3-12} and \eqref{eq:3-22}, we may choose \(C_0\) large enough that
\[
\|\nabla R\|_\infty
\le\frac{C_1(1+G)}{L}\le1.
\]
Thus \eqref{eq:3-26} and \eqref{eq:3-27} give
\begin{equation}\label{eq:3-28}
\xi\cdot H_Y\xi\le(C+1)|\xi|^2.
\end{equation}
Since \(\xi(0)=\xi(T)=0\), Poincaré's inequality gives
\begin{equation}\label{eq:3-29}
\int_0^T|\xi|^2\dd t
\le\frac{T^2}{\pi^2}
\int_0^T|\partial_t\xi|^2\dd t.
\end{equation}
Substituting \eqref{eq:3-28} and \eqref{eq:3-29} into \eqref{eq:3-21} and using \(\rho_0\ge1\), we obtain
\[
\begin{aligned}
\mathcal Q_{\mathbf a,T}^{Y}(\xi)
&\ge\int_0^T\rho_0(\mathbf a)|\partial_t\xi|^2\dd t
-(C+1)\int_0^T|\xi|^2\dd t\\
&\ge\left(1-\frac{(C+1)T^2}{\pi^2}\right)
\int_0^T\rho_0(\mathbf a)|\partial_t\xi|^2\dd t.
\end{aligned}
\]
Choosing \(0<T_0\le1\) so that
\[
\frac{(C+1)T_0^2}{\pi^2}\le\frac18
\]
gives \eqref{eq:3-23}.
\end{proof}

\subsection{Construction of an exact annular background solution}

By Proposition~\ref{prop:ring-approx}, \eqref{eq:3-9} holds and \eqref{eq:3-12} bounds the momentum residual. We correct \(Y\) using the lower bound \eqref{eq:3-23} in Proposition~\ref{prop:ring-action}.

Fix \(T_0\) as in Proposition~\ref{prop:ring-action} and set
\[
\mathbb Q
=\nabla_{\mathbf a}\Delta_{\mathbf a}^{-1}
\Div_{\mathbf a},
\qquad
\mathbb P=I-\mathbb Q.
\]
Here \(\mathbb Q\) and \(\mathbb P\) are the orthogonal projections onto gradient fields and divergence-free vector fields, respectively.

For a map \(\Phi\) satisfying \(\Phi-Y\in C^2([0,T_0];H^6(\R^3))\), define
\begin{equation}\label{eq:3-30}
\begin{cases}
\displaystyle
\mathcal M(\Phi)
=\mathbb P\left[
(D_{\mathbf a}\Phi)^\top
\rho_0\partial_t^2\Phi
\right],\\[6pt]
\displaystyle
\mathcal D(\Phi)
=\nabla_{\mathbf a}\Delta_{\mathbf a}^{-1}
\left(\det D_{\mathbf a}\Phi-1\right).
\end{cases}
\end{equation}
Integrating the derivative of the determinant along the line segment from \(Y\) to \(\Phi\) and using \eqref{eq:3-15} and the Piola identity, we obtain
\[
\det D_{\mathbf a}\Phi-1
=\Div_{\mathbf a}
\int_0^1
\big[\operatorname{cof}D_{\mathbf a}(Y+\lambda(\Phi-Y))\big]^\top
(\Phi-Y)\dd \lambda .
\]
Here \(\operatorname{cof}\) denotes the cofactor matrix. The vector field given by the integral belongs to \(L^2\), so we can define \(\mathcal D(\Phi)\) in \eqref{eq:3-30} by applying \(\mathbb Q\) to this field.

If \(\Phi\) is a diffeomorphism satisfying
\begin{equation}\label{eq:3-31}
\mathcal M(\Phi)=0,\qquad
\mathcal D(\Phi)=0,\qquad
\Phi(0,\mathbf a)=\mathbf a,
\end{equation}
then \(\det D_{\mathbf a}\Phi=1\). Since \(\mathcal M(\Phi)=0\), there exists a pressure \(p\) such that
\[
(D_{\mathbf a}\Phi)^\top
\rho_0\partial_t^2\Phi
=-\nabla_{\mathbf a}(p\circ\Phi).
\]
By the chain rule,
\[
\nabla_{\mathbf a}(p\circ\Phi)
=(D_{\mathbf a}\Phi)^\top(\nabla p)\circ\Phi.
\]
It follows that
\[
\rho_0\partial_t^2\Phi
=-(\nabla p)\circ\Phi.
\]
Defining \(u\) and \(\rho\) by
\begin{equation}\label{eq:3-32}
u\circ\Phi=\partial_t\Phi,
\qquad
\rho\circ\Phi=\rho_0
\end{equation}
yields a solution of \eqref{eq:euler}.

We seek a flow map of the form
\begin{equation}\label{eq:3-33}
\widetilde Y=Y+\zeta.
\end{equation}
We first linearize \eqref{eq:3-30} at \(Y\). The product rule gives
\[
\mathcal M'(Y)\zeta
=\mathbb P\big[
(D_{\mathbf a}\zeta)^\top
\rho_0\partial_t^2Y
+F_Y^\top\rho_0\partial_t^2\zeta
\big].
\]
We have
\[
(D_{\mathbf a}\zeta)^\top
\rho_0\partial_t^2Y
=\nabla_{\mathbf a}
\left(\zeta\cdot\rho_0\partial_t^2Y\right)
-\left[D_{\mathbf a}
(\rho_0\partial_t^2Y)\right]^\top\zeta.
\]
By \eqref{eq:3-19}, \(D_{\mathbf a}(\rho_0\partial_t^2Y) =-H_YF_Y\). Since \(\mathbb P\) annihilates gradients, we obtain
\begin{equation}\label{eq:3-34}
\mathcal M'(Y)\zeta
=\mathbb P\left[
F_Y^\top
\left(\rho_0\partial_t^2\zeta+H_Y^\top\zeta\right)
\right].
\end{equation}
Also, \eqref{eq:3-15} gives \(\operatorname{cof}F_Y =(\det F_Y)F_Y^{-\top} =F_Y^{-\top}\). By the Piola identity,
\[
\left.\frac{\mathrm d}{\mathrm d\lambda}
\det(F_Y+\lambda D_{\mathbf a}\zeta)
\right|_{\lambda=0}
=\operatorname{cof}F_Y:D_{\mathbf a}\zeta
=\Div_{\mathbf a}
(F_Y^{-1}\zeta).
\]
Here the colon denotes the Frobenius inner product of two matrices. Thus
\begin{equation}\label{eq:3-35}
\mathcal D'(Y)\zeta
=\mathbb Q(F_Y^{-1}\zeta).
\end{equation}
We impose the following boundary conditions on \(\zeta\).
\begin{equation}\label{eq:3-36}
\zeta(0,\mathbf a)=0,\qquad
\mathbb P(F_Y^{-1}\zeta)(T_0,\mathbf a)=0.
\end{equation}
The first condition fixes the initial position, and the second determines the initial velocity.

We use rotation-invariant Fourier norms and write
\[
C_t^iH^m=C^i([0,T_0];H^m(\R^3)).
\]
The constant \(C\) may vary from line to line and is independent of \(G,L\).

\begin{lemma}[The linearized system]\label{lem:ring-linear}
Let \(f_1\in C_t^0H^6,\qquad f_2\in C_t^2H^6\), and suppose that
\[
\mathbb Pf_1=f_1,\qquad
\mathbb Qf_2=f_2,\qquad
f_2(0)=0.
\]
Then the linear system
\begin{equation}\label{eq:3-37}
\mathcal M'(Y)\zeta=f_1,\qquad
\mathcal D'(Y)\zeta=f_2
\end{equation}
with boundary conditions \eqref{eq:3-36} has a unique solution satisfying
\begin{equation}\label{eq:3-38}
\|\zeta\|_{C_t^2H^6}
\le C(1+G)^C
\left(
\|f_1\|_{C_t^0H^6}
+\|f_2\|_{C_t^2H^6}
\right).
\end{equation}
\end{lemma}

\begin{proof}
In view of \eqref{eq:3-35} and \eqref{eq:3-37}, write
\begin{equation}\label{eq:3-39}
\zeta=F_Y(w+f_2),
\end{equation}
where \(\mathbb P w=w,\qquad w(0)=w(T_0)=0\). Set \(b=f_1-\mathcal M'(Y)(F_Yf_2)\). By \eqref{eq:3-16}, \eqref{eq:3-19} and \eqref{eq:3-34},
\begin{equation}\label{eq:3-40}
\|b\|_{C_t^0H^6}
\le C(1+G)^C
\left(
\|f_1\|_{C_t^0H^6}
+\|f_2\|_{C_t^2H^6}
\right).
\end{equation}
It remains to solve
\begin{equation}\label{eq:3-41}
\mathbb P\left[
F_Y^\top\left(
\rho_0\partial_t^2(F_Yw)+H_Y^\top F_Yw
\right)
\right]=b.
\end{equation}
Let \(\mathcal V =H_0^1((0,T_0);\mathbb P L^2(\R^3))\). Taking the inner product of \eqref{eq:3-41} with \(\varphi\in\mathcal V\) and integrating by parts in time, we obtain
\begin{equation}\label{eq:3-42}
\begin{aligned}
\mathfrak a(w,\varphi)
&:=\int_0^{T_0}\int_{\R^3}\big[
\rho_0\partial_t(F_Yw)\cdot\partial_t(F_Y\varphi)
-(H_Y^\top F_Yw)\cdot F_Y\varphi\big]\dd\mathbf a\dd t\\
&=-\int_0^{T_0}\int_{\R^3}b\cdot\varphi\dd\mathbf a\dd t.
\end{aligned}
\end{equation}
Set \(\xi=F_Yw\). Since \((H_Y^\top\xi)\cdot\xi =\xi\cdot H_Y\xi\), it follows from \eqref{eq:3-21} and \eqref{eq:3-23} that
\[
\mathfrak a(w,w)
=\int_{\R^3}
\mathcal Q_{\mathbf a,T_0}^{Y}(\xi)
\dd \mathbf a
\ge\frac78
\int_0^{T_0}\int_{\R^3}
\rho_0|\partial_t\xi|^2
\dd \mathbf a\dd t.
\]
Since \(w=F_Y^{-1}\xi\), we have
\[
\partial_tw
=(\partial_tF_Y^{-1})\xi
+F_Y^{-1}\partial_t\xi.
\]
Combining this identity with \eqref{eq:3-16}, \eqref{eq:3-29} and \(\rho_0\ge1\), we obtain
\begin{equation}\label{eq:3-43}
\mathfrak a(w,w)
\ge c\|w\|_{H_t^1L^2}^2.
\end{equation}
The bilinear form \(\mathfrak a\) is bounded. By the Lax--Milgram theorem, \eqref{eq:3-42} has a unique weak solution satisfying
\begin{equation}\label{eq:3-44}
\|w\|_{H_t^1L^2}
\le C\|b\|_{L_t^2L^2}.
\end{equation}

We next estimate the spatial derivatives. We write the integrand on the left-hand side of \eqref{eq:3-42} as
\[
\sum_{i,j=0}^1
(C_{ij}\partial_t^iw)\cdot\partial_t^j\varphi.
\]
By \eqref{eq:3-7}, \eqref{eq:3-16} and \eqref{eq:3-19},
\[
\sup_{0\le t\le T_0}
\|C_{ij}(t)\|_{W^{6,\infty}}
\le C(1+G)^C.
\]
Let \(\delta_\ell\) denote the difference quotient in any coordinate direction and \(\tau_\ell\) the corresponding translation. We have
\[
\delta_\ell(C_{ij}\partial_t^iw)
=C_{ij}\partial_t^i\delta_\ell w
+(\delta_\ell C_{ij})
\tau_\ell\partial_t^iw.
\]
Applying \(\delta_\ell\) to \eqref{eq:3-42}, testing with \(\delta_\ell w\) and using \eqref{eq:3-43}, we obtain
\[
\|\delta_\ell w\|_{H_t^1L^2}
\le C\|\delta_\ell b\|_{L_t^2L^2}
+C(1+G)^C\|w\|_{H_t^1L^2}.
\]
Letting \(\ell\to0\) gives the estimate for the first spatial derivatives.

More generally, we differentiate \eqref{eq:3-42} \(j-1\) times in space and then take a difference quotient. In each commutator term, at least one derivative falls on a coefficient. Thus
\begin{equation}\label{eq:3-45}
\|w\|_{H_t^1H^j}
\le C\|b\|_{L_t^2H^j}
+C(1+G)^C
\|w\|_{H_t^1H^{j-1}},
\qquad 1\le j\le6.
\end{equation}
Iterating this estimate, starting with \eqref{eq:3-44}, gives
\begin{equation}\label{eq:3-46}
\|w\|_{H_t^1H^6}
\le C(1+G)^C\|b\|_{L_t^2H^6}.
\end{equation}

We now estimate the time derivatives. On \(\mathbb P L^2\), define
\[
\mathcal A(t)q
=\mathbb P(\rho_0F_Y^\top F_Yq).
\]
By \eqref{eq:3-16} and \(\rho_0\ge1\),
\[
\langle\mathcal A(t)q,q\rangle
=\int_{\R^3}\rho_0|F_Yq|^2
\dd \mathbf a
\ge c\|q\|_2^2.
\]
Thus \(\mathcal A(t)\) is invertible. Applying the difference quotient argument used in the proof of \eqref{eq:3-45} to \(\mathcal A(t)q\), we obtain
\begin{equation}\label{eq:3-47}
\|\mathcal A(t)^{-1}q\|_{H^6}
\le C(1+G)^C\|q\|_{H^6}.
\end{equation}
Expanding \eqref{eq:3-41} gives
\begin{equation}\label{eq:3-48}
\mathcal A(t)\partial_t^2w
=b-\mathbb P\big[F_Y^\top\big(
2\rho_0\partial_tF_Y\partial_tw
+\rho_0\partial_t^2F_Yw
+H_Y^\top F_Yw
\big)\big].
\end{equation}
By \eqref{eq:3-46} and \eqref{eq:3-47},
\[
w\in H_t^2H^6\hookrightarrow C_t^1H^6.
\]
By \eqref{eq:3-48} and the continuity of \(\mathcal A(t)^{-1}\), we have \(w\in C_t^2H^6\) and
\[
\|w\|_{C_t^2H^6}
\le C(1+G)^C\|b\|_{C_t^0H^6}.
\]
Together with \eqref{eq:3-39} and \eqref{eq:3-40}, this proves \eqref{eq:3-38}.
\end{proof}

We next estimate the nonlinear remainder. Set \(\mathcal F=(\mathcal M,\mathcal D)\) and define
\begin{equation}\label{eq:3-49}
\mathcal N(\zeta)
=\mathcal F(Y+\zeta)-\mathcal F(Y)
-\mathcal F'(Y)\zeta.
\end{equation}
For brevity, write
\[
\|\zeta\|_6=\|\zeta\|_{C_t^2H^6},
\qquad
\|(f_1,f_2)\|_*
=\|f_1\|_{C_t^0H^6}
+\|f_2\|_{C_t^2H^6}.
\]

\begin{lemma}[Estimate for the nonlinear remainder]\label{lem:ring-nonlinear}
Suppose that \(\zeta\) and \(\widetilde\zeta\) satisfy \eqref{eq:3-36} and \(\|\zeta\|_6,\ \|\widetilde\zeta\|_6\le1\). Then
\begin{equation}\label{eq:3-50}
\|\mathcal N(\zeta)
-\mathcal N(\widetilde\zeta)\|_*
\le C(1+G)^C
(\|\zeta\|_6+\|\widetilde\zeta\|_6)
\|\zeta-\widetilde\zeta\|_6.
\end{equation}
\end{lemma}

\begin{proof}
We first consider the remainder in the momentum equation. By \eqref{eq:3-30} and \eqref{eq:3-34},
\[
\mathcal N_1(\zeta)
=\mathbb P\left[
(D_{\mathbf a}\zeta)^\top
\rho_0\partial_t^2\zeta
\right].
\]
Set \(Z=(D_{\mathbf a}\zeta)^\top \rho_0\partial_t^2\zeta\). Taking the Fourier transform gives
\[
|\xi|\,|\widehat{\mathbb P Z}(\xi)|
=|\xi\times\widehat Z(\xi)|.
\]
Hence
\begin{equation}\label{eq:3-51}
\|\mathbb P Z\|_{H^6}
\le C\left(
\|Z\|_2+
\|\nabla_{\mathbf a}\times Z\|_{H^5}
\right).
\end{equation}
Since
\[
Z=\sum_{i=1}^3
\rho_0\partial_t^2\zeta_i
\nabla_{\mathbf a}\zeta_i,
\]
we have
\begin{equation}\label{eq:3-52}
\nabla_{\mathbf a}\times Z
=\sum_{i=1}^3
\nabla_{\mathbf a}
(\rho_0\partial_t^2\zeta_i)
\times\nabla_{\mathbf a}\zeta_i.
\end{equation}
The Sobolev product estimates give
\[
\|Z\|_2
\le
\|D_{\mathbf a}\zeta\|_\infty
\|\rho_0\partial_t^2\zeta\|_2
\le C\|\zeta\|_6^2,
\]
and
\[
\|\nabla_{\mathbf a}\times Z\|_{H^5}
\le C
\|\nabla_{\mathbf a}
(\rho_0\partial_t^2\zeta)\|_{H^5}
\|\nabla_{\mathbf a}\zeta\|_{H^5}
\le C(1+G)^C\|\zeta\|_6^2.
\]
Substituting these estimates into \eqref{eq:3-51} yields
\begin{equation}\label{eq:3-53}
\|\mathcal N_1(\zeta)\|_{C_t^0H^6}
\le C(1+G)^C\|\zeta\|_6^2.
\end{equation}

We next consider the remainder in the incompressibility condition. The formula for the derivative of the determinant and the Piola identity give \(\mathcal N_2(\zeta)=\mathbb Q Z_1\), where
\begin{equation}\label{eq:3-54}
Z_1=\int_0^1\big[
\operatorname{cof}(F_Y+\lambda D_{\mathbf a}\zeta)
-\operatorname{cof}F_Y
\big]^\top\zeta\dd \lambda.
\end{equation}
Hence
\begin{equation}\label{eq:3-55}
\Div_{\mathbf a}Z_1
=\det(F_Y+D_{\mathbf a}\zeta)-1
-\operatorname{cof}F_Y:D_{\mathbf a}\zeta.
\end{equation}
Each term in the expansion of the right-hand side contains at least two factors of \(D_{\mathbf a}\zeta\). As in \eqref{eq:3-51}, we have
\[
\|\mathbb Q Z_1\|_{H^6}
\le C\left(
\|Z_1\|_2+
\|\Div_{\mathbf a}Z_1\|_{H^5}
\right).
\]
By \eqref{eq:3-54}, \eqref{eq:3-55} and \(\|\zeta\|_6\le1\),
\begin{equation}\label{eq:3-56}
\|\mathcal N_2(\zeta)\|_{C_t^2H^6}
\le C(1+G)^C\|\zeta\|_6^2.
\end{equation}
Even after differentiating up to twice in time, each factor contains at most one spatial derivative.

Finally, we apply the identity
\[
f_1f_2-\widetilde f_1\widetilde f_2
=(f_1-\widetilde f_1)f_2
+\widetilde f_1(f_2-\widetilde f_2)
\]
to each product. The estimates used in \eqref{eq:3-53} and \eqref{eq:3-56} then give \eqref{eq:3-50}.
\end{proof}

\begin{proposition}[Exact annular background solution]\label{prop:ring-exact}
There exists a sufficiently large fixed integer \(k_0\) such that if \(G\) is sufficiently large and
\begin{equation}\label{eq:3-57}
L=(1+G)^{k_0},
\end{equation}
then \eqref{eq:euler} admits a smooth axisymmetric solution without swirl on \([0,T_0]\) with initial density \(\rho_0\) given by \eqref{eq:3-7}. Its three-dimensional flow map satisfies
\[
\widetilde Y=Y+\zeta,
\]
where, for every fixed integer \(m\ge4\),
\begin{equation}\label{eq:3-58}
\|\zeta\|_{C_t^2H^m}
\le\frac{C_m(1+G)^{C_m}}{\sqrt L}.
\end{equation}
\end{proposition}

\begin{proof}
By \eqref{eq:3-10}, \eqref{eq:3-13} and \eqref{eq:3-15}, \(\rho_0\partial_t^2Y =(R-\nabla P)\circ Y\). Since \(F_Y^\top(\nabla P)\circ Y =\nabla_{\mathbf a}(P\circ Y)\), we have
\[
\mathcal F(Y)
=\left(
\mathbb P[F_Y^\top(R\circ Y)],0
\right).
\]
It follows from \eqref{eq:3-12}, \eqref{eq:3-15} and \eqref{eq:3-16} that
\begin{equation}\label{eq:3-59}
\|\mathcal F(Y)\|_*
\le\frac{C(1+G)^C}{\sqrt L}.
\end{equation}
By \eqref{eq:3-49}, the equation \(\mathcal F(Y+\zeta)=0\) is equivalent to
\[
\mathcal F'(Y)\zeta
=-\mathcal F(Y)-\mathcal N(\zeta).
\]
By \eqref{eq:3-36} and \eqref{eq:3-54}, \(\mathcal N_2(\zeta)(0)=0\). Thus the compatibility conditions of Lemma~\ref{lem:ring-linear} hold. Applying the inverse \(\mathcal L\) from that lemma gives
\begin{equation}\label{eq:3-60}
\zeta=-\mathcal L
\left(\mathcal F(Y)+\mathcal N(\zeta)\right).
\end{equation}
Choose \(M\ge1\) such that
\[
\begin{gathered}
\|\mathcal L\|\le M,\qquad \sqrt L\|\mathcal F(Y)\|_*\le M,\\
\|\mathcal N(\zeta)-\mathcal N(\widetilde\zeta)\|_*
\le M(\|\zeta\|_6+\|\widetilde\zeta\|_6)\|\zeta-\widetilde\zeta\|_6.
\end{gathered}
\]
In view of Lemmas~\ref{lem:ring-linear} and~\ref{lem:ring-nonlinear} and \eqref{eq:3-59}, take
\[
M=C(1+G)^C,\qquad r_0=\frac{2M^2}{\sqrt L}.
\]
Choose \(k_0\) in \eqref{eq:3-57} large enough that
\begin{equation}\label{eq:3-61}
r_0<1,\qquad 2M^2r_0<\frac12.
\end{equation}
Denote the right-hand side of \eqref{eq:3-60} by \(\mathcal T(\zeta)\). If \(\|\zeta\|_6,\ \|\widetilde\zeta\|_6\le r_0\), then
\[
\|\mathcal T(\zeta)
-\mathcal T(\widetilde\zeta)\|_6
\le2M^2r_0\|\zeta-\widetilde\zeta\|_6
\le\frac12\|\zeta-\widetilde\zeta\|_6.
\]
Since \(\|\mathcal T(0)\|_6 \le\frac{M^2}{\sqrt L} =\frac{r_0}{2}\), we also have
\[
\|\mathcal T(\zeta)\|_6
\le\frac12\|\zeta\|_6+\frac{r_0}2
\le r_0.
\]
The contraction mapping theorem gives a unique fixed point \(\zeta\) in this ball, with
\begin{equation}\label{eq:3-62}
\|\zeta\|_6
\le\frac{C(1+G)^C}{\sqrt L}.
\end{equation}
By Sobolev embedding and \eqref{eq:3-16}, we may ensure that
\[
\|D(\zeta\circ Y^{-1})\|_\infty<\frac12.
\]
Thus \(\widetilde Y =(I+\zeta\circ Y^{-1})\circ Y\) is a global diffeomorphism. By \eqref{eq:3-30}--\eqref{eq:3-32}, we obtain an exact solution of \eqref{eq:euler}.

Rotations about the \(z\)-axis and reflections in planes through it preserve the equations, boundary conditions and closed ball. By uniqueness, the solution is axisymmetric without swirl.

We next prove smoothness. For \(\mathbf b\in\R^3\), set
\[
\begin{cases}
Y_{\mathbf b}(t,\mathbf a)
=Y(t,\mathbf a+\mathbf b)-\mathbf b,\\
\rho_{0,\mathbf b}(\mathbf a)
=\rho_0(\mathbf a+\mathbf b),\\
F_{Y_{\mathbf b}}(t,\mathbf a)
=F_Y(t,\mathbf a+\mathbf b).
\end{cases}
\]
Let \(\mathcal F_{\mathbf b}\) denote the operator obtained by replacing \(\rho_0\) in \eqref{eq:3-30} with \(\rho_{0,\mathbf b}\). Define
\begin{equation}\label{eq:3-63}
\Psi(\mathbf b,w)
=\mathcal F_{\mathbf b}
(Y_{\mathbf b}+F_{Y_{\mathbf b}}w).
\end{equation}
For each fixed translation parameter, the boundary conditions in time are
\[
w(0)=0,\qquad \mathbb P w(T_0)=0.
\]
The calculations in \eqref{eq:3-34}, \eqref{eq:3-35} and \eqref{eq:3-51}--\eqref{eq:3-56} show that \(\Psi\) depends smoothly on \(\mathbf b\) and \(w\) in the above spaces of order six.

Set \(w_*=F_Y^{-1}\zeta\). By \eqref{eq:3-61} and the contraction estimate,
\[
\|\mathcal L\mathcal N'(\zeta)\|
\le2M^2r_0<\frac12.
\]
Hence
\[
\mathcal F'(Y+\zeta)
=\mathcal F'(Y)
\left(I+\mathcal L\mathcal N'(\zeta)\right)
\]
is invertible under the prescribed boundary conditions. It follows that \(D_w\Psi(0,w_*)\) is invertible.

By the implicit function theorem, there is a smooth map \(\mathbf b\mapsto w(\mathbf b)\) satisfying
\[
\Psi(\mathbf b,w(\mathbf b))=0,
\qquad w(0)=w_*,
\]
where the zero in the second identity denotes the zero translation.

Set \(\tau_{\mathbf b}v(\mathbf a)=v(\mathbf a+\mathbf b)\). Then
\[
\mathbb P\tau_{\mathbf b}=\tau_{\mathbf b}\mathbb P,\qquad
\mathbb Q\tau_{\mathbf b}=\tau_{\mathbf b}\mathbb Q,\qquad
\tau_{\mathbf b}w_*\to w_*\quad\text{in }C_t^2H^6\quad(\mathbf b\to0).
\]
Thus \(\Psi(\mathbf b,\tau_{\mathbf b}w_*)=0\). By local uniqueness, \(w(\mathbf b)=\tau_{\mathbf b}w_*\) for small \(\mathbf b\), so
\[
F_{Y_{\mathbf b}}w(\mathbf b)
=\zeta(t,\mathbf a+\mathbf b).
\]
Thus \(\zeta\) has spatial derivatives of all orders.

For \(|\alpha|\ge1\), differentiating \(\Psi(\mathbf b,w(\mathbf b))=0\) in \eqref{eq:3-63} at \(\mathbf b=0\) gives
\[
D_w\Psi(0,w_*)\,\partial_{\mathbf b}^{\alpha}w(0)
=-\partial_{\mathbf a}^{\alpha}\mathcal F(Y)+R_\alpha.
\]
Each term in \(R_\alpha\) contains a factor \(\partial_{\mathbf b}^{\beta}w(0)\) with \(0\le|\beta|<|\alpha|\).

Applying \(D_w\Psi(0,w_*)^{-1}\) and using \eqref{eq:3-12}, \eqref{eq:3-16}, \eqref{eq:3-59} and \eqref{eq:3-62}, we obtain by induction
\[
\|\zeta\|_{C_t^2H^m}
\le\frac{C_m(1+G)^{C_m}}{\sqrt L}.
\]
By \eqref{eq:3-32} and volume preservation,
\[
\rho-1,u,\nabla p\in C_t^0H^\infty.
\]
Let \(\mathbb Q_x\) be the projection onto gradient fields in the spatial variables. By \eqref{eq:2-15},
\[
\mathbb Q_x(\rho^{-1}\nabla p)
=-\mathbb Q_x\big((u\cdot\nabla)u\big).
\]
Since \(\rho^{-1}\ge1/2\), the energy and difference quotient estimates used in \eqref{eq:3-47} give invertibility of
\[
q\mapsto\mathbb Q_x(\rho^{-1}q)\quad\text{on }\mathbb Q_x H^m,\qquad m\ge0.
\]

Differentiating the inverse operator and using \eqref{eq:euler}, we obtain
\[
\rho-1,u\in C_t^jH^\infty
\quad\Longrightarrow\quad \nabla p\in C_t^jH^\infty
\quad\Longrightarrow\quad \rho-1,u\in C_t^{j+1}H^\infty.
\]
Induction proves smoothness in time.
\end{proof}

By \eqref{eq:3-32}, \eqref{eq:3-33} and \eqref{eq:3-36}, the initial data of this solution are
\begin{equation}\label{eq:3-64}
\rho(0)=\rho_0,\qquad
u(0)=U+\partial_t\zeta(0).
\end{equation}

\subsection{The central trajectory and initial estimates}

We now estimate the difference between the exact solution and the annular approximate solution and study the density and pressure gradients along the central trajectory.

\begin{proposition}[Estimates for the exact solution and the action]\label{prop:ring-field}
Let \((\rho,u,p)\) be the exact solution constructed in Proposition~\ref{prop:ring-exact}. For every fixed integer \(m\ge4\), we have
\begin{equation}\label{eq:3-65}
\begin{aligned}
\sup_{0\le t\le T_0}\big(
&\|(u-U,\rho-\rho_0,\nabla p-\nabla P)\|_{H^m}\\
&+\|(\partial_tu,\partial_t\rho,
\partial_t\nabla p)\|_{H^{m-1}}
\big)\le\frac{C_m(1+G)^{C_m}}{\sqrt L}.
\end{aligned}
\end{equation}
Moreover, for every \(\mathbf a\in\R^3\), \(0<T\le T_0\) and \(\xi\in H_0^1((0,T);\R^3)\),
\begin{equation}\label{eq:3-66}
\mathcal Q_{\mathbf a,T}^{\widetilde Y}(\xi)
\ge\frac34\int_0^T
\rho_0(\mathbf a)|\partial_t\xi|^2\dd t.
\end{equation}
\end{proposition}

\begin{proof}
By \eqref{eq:3-13}, \eqref{eq:3-15} and \eqref{eq:3-32},
\[
\begin{cases}
u\circ\widetilde Y=\partial_tY+\partial_t\zeta,\\
\rho\circ\widetilde Y=\rho_0,\\
(\nabla p)\circ\widetilde Y
=-\rho_0(\partial_t^2Y+\partial_t^2\zeta).
\end{cases}
\]
Using \(\rho_0\partial_t^2Y =(R-\nabla P)\circ Y\) and subtracting the corresponding expressions for the approximate solution, we obtain
\begin{equation}\label{eq:3-67}
\begin{aligned}
\displaystyle
(u-U)\circ\widetilde Y
&=\partial_t\zeta+U\circ Y-U\circ\widetilde Y,\\[5pt]
\displaystyle
(\rho-\rho_0)\circ\widetilde Y
&=\rho_0\circ Y-\rho_0\circ\widetilde Y,\\[5pt]
\displaystyle
(\nabla p-\nabla P)\circ\widetilde Y
&=-\rho_0\partial_t^2\zeta-R\circ Y\\
&\quad
+\nabla P\circ Y-\nabla P\circ\widetilde Y.
\end{aligned}
\end{equation}
By Lemma~\ref{lem:ringflow} \eqref{eq:3-16}, Proposition~\ref{prop:ring-exact} \eqref{eq:3-58} at order \(m+2\) and \(H^{m+2}\hookrightarrow W^{m,\infty}\),
\[
\|D Y\|_{W^{m-1,\infty}}+\|D\widetilde Y\|_{W^{m-1,\infty}}\le C_m(1+G)^{C_m}.
\]
Differentiating the identity
\[
\widetilde Y\circ\widetilde Y^{-1}=I
\]
successively gives the same type of bounds for \(\widetilde Y^{-1}\). Since both maps preserve volume, the chain rule gives
\begin{equation}\label{eq:3-68}
\|w\circ\widetilde Y^{-1}\|_{H^m}
+\|w\circ Y\|_{H^m}
 \le C_m(1+G)^{C_m}\|w\|_{H^m}.
\end{equation}
For \(w=U,\rho_0,\nabla P\), we have
\[
w\circ\widetilde Y-w\circ Y
=\int_0^1
Dw(Y+\lambda\zeta)\zeta\dd \lambda.
\]
By \eqref{eq:3-7},
\[
\|Dw\|_{W^{m,\infty}}\le C_m(1+G)^{C_m}.
\]
After at most \(m\) spatial derivatives, we estimate the last factor \(\zeta\) or its derivatives in \(L^2\) and all other factors in \(L^\infty\). Thus
\begin{equation}\label{eq:3-69}
\|w\circ\widetilde Y-w\circ Y\|_{H^m}
\le C_m(1+G)^{C_m}\|\zeta\|_{H^m}
\le\frac{C_m(1+G)^{C_m}}{\sqrt L}.
\end{equation}
Applying \eqref{eq:3-12}, \eqref{eq:3-58}, \eqref{eq:3-68} and \eqref{eq:3-69} to \eqref{eq:3-67} gives
\begin{equation}\label{eq:3-70}
\|(u-U,\rho-\rho_0,\nabla p-\nabla P)\|_{H^m}
 \le\frac{C_m(1+G)^{C_m}}{\sqrt L}.
\end{equation}

By \eqref{eq:3-7}, \eqref{eq:3-70} at order \(m+2\) and \(H^{m+2}\hookrightarrow W^{m,\infty}\),
\[
\|(u,\rho,\nabla p)\|_{W^{m,\infty}}\le C_m(1+G)^{C_m}.
\]
Set \(b=1/\rho\). By \eqref{eq:euler}, \eqref{eq:3-9} and \eqref{eq:3-10},
\begin{equation}\label{eq:3-71}
\begin{aligned}
\partial_t\rho
&=-u\cdot\nabla(\rho-\rho_0)
-(u-U)\cdot\nabla\rho_0,\\
\partial_tu
&=-u\cdot\nabla(u-U)
-(u-U)\cdot\nabla U\\
&\quad-b(\nabla p-\nabla P)
-(b-\rho_0^{-1})\nabla P
-\rho_0^{-1}R.
\end{aligned}
\end{equation}
Since
\[
b-\rho_0^{-1}
=-\frac{\rho-\rho_0}{\rho\rho_0},
\qquad
\partial_tb=-\frac{\partial_t\rho}{\rho^2},
\]
the Sobolev product estimates together with \eqref{eq:3-12} and \eqref{eq:3-70} give
\begin{equation}\label{eq:3-72}
\|(\partial_t\rho,\partial_tu,\partial_tb)\|_{H^{m-1}}
\le\frac{C_m(1+G)^{C_m}}{\sqrt L}.
\end{equation}
Let \(q=\partial_tp\). Differentiating \eqref{eq:2-15} with respect to time gives
\[
\Div (b\nabla q)
=-\Div \big(
(\partial_tb)\nabla p
+(\partial_tu\cdot\nabla)u
+(u\cdot\nabla)\partial_tu
\big).
\]
Since \(\Div u =\Div \partial_tu=0\), we have
\[
\Div ((u\cdot\nabla)\partial_tu)
=\sum_{i,j=1}^3
\partial_i u_j\partial_j\partial_tu_i
=\Div ((\partial_tu\cdot\nabla)u).
\]
Thus
\begin{equation}\label{eq:3-73}
\Div (b\nabla q)
=-\Div \left(
(\partial_tb)\nabla p
+2(\partial_tu\cdot\nabla)u
\right).
\end{equation}
Set \(w=(\partial_tb)\nabla p+2(\partial_tu\cdot\nabla)u\). By \eqref{eq:3-70} and \eqref{eq:3-72},
\[
\|w\|_{H^{m-1}}\le\frac{C_m(1+G)^{C_m}}{\sqrt L}.
\]
Testing \eqref{eq:3-73} with \(q\in\dot H^1(\R^3)\) and using \(b\ge1/2\), we obtain
\[
\tfrac12\|\nabla q\|_2^2\le\int_{\R^3}b|\nabla q|^2\dd x
=-\int_{\R^3}w\cdot\nabla q\dd x\le\|w\|_2\|\nabla q\|_2.
\]
Thus \(\|\nabla q\|_2\le2\|w\|_2\). For \(1\le|\beta|\le m-1\), applying \(\partial^\beta\) to \eqref{eq:3-73} gives
\[
\Div (b\nabla\partial^\beta q)
=-\Div \left(
\partial^\beta w+
[\partial^\beta,b]\nabla q
\right).
\]
Hence
\[
\begin{aligned}
\|\partial^\beta\nabla q\|_2
&\le2\|\partial^\beta w\|_2
+2\|[\partial^\beta,b]\nabla q\|_2\\
&\le2\|w\|_{H^{m-1}}
+C_m(1+G)^{C_m}
\|\nabla q\|_{H^{|\beta|-1}}.
\end{aligned}
\]
Iterating this estimate gives
\[
\|\partial_t\nabla p\|_{H^{m-1}}
\le\frac{C_m(1+G)^{C_m}}{\sqrt L}.
\]
Together with \eqref{eq:3-70} and \eqref{eq:3-72}, this proves \eqref{eq:3-65}.

Taking \(m=4\), applying Sobolev embedding and choosing \(k_0\) in \eqref{eq:3-57} sufficiently large, we obtain
\begin{equation}\label{eq:3-74}
\begin{aligned}
\sup_{0\le t\le T_0}\big(
&\|(u-U,\rho-\rho_0,\nabla p-\nabla P)\|_{W^{2,\infty}}\\
&+\|(\partial_tu,\partial_t\rho,
\partial_t\nabla p)\|_{W^{1,\infty}}
\big)
\le G^{-4}.
\end{aligned}
\end{equation}
By \eqref{eq:3-20}, \eqref{eq:3-26} and \eqref{eq:3-74},
\[
H_{\widetilde Y}
=(\nabla^2p)\circ\widetilde Y
\le(C+1)I.
\]
The bound \eqref{eq:3-66} now follows from \eqref{eq:3-21}, \eqref{eq:3-29} and the choice of \(T_0\) in Proposition~\ref{prop:ring-action}.
\end{proof}

We return to the reduced coordinates of Section~\ref{sec:identities}. By \eqref{eq:2-6}, the initial position
\[
r=L+1,\qquad z=0
\]
corresponds to
\begin{equation}\label{eq:3-75}
a_*=\left(1+\frac1{2L},0\right)^\top.
\end{equation}
Write
\[
e_1=\begin{pmatrix}1\\0\end{pmatrix},
\qquad
e_2=\begin{pmatrix}0\\1\end{pmatrix},
\qquad
J=\begin{pmatrix}0&-1\\1&0\end{pmatrix},
\]
and set
\begin{equation}\label{eq:3-76}
\mathcal R(t)
=\cos t\,I+\sin t\,J.
\end{equation}
In what follows, \(X,F,g,B\) are the quantities defined in \eqref{eq:2-17}, \eqref{eq:2-19} and \eqref{eq:2-23}, evaluated at the initial position \(a_*\).

\begin{proposition}[Estimates along the central trajectory]\label{prop:ring-center}
Let \(\rho_c=\rho_0(a_*)\). Then
\begin{equation}\label{eq:3-77}
\rho_c=\frac32,\qquad
\nabla_a\rho_0(a_*)
=-\frac{GL}{L+1}e_1.
\end{equation}
On \([0,T_0]\), we have
\begin{equation}\label{eq:3-78}
\|X(\cdot,a_*)-\mathcal R(\cdot)e_1\|_{C_t^1}
 +\|F(\cdot,a_*)-\mathcal R\|_{C_t^1}
\le CG^{-4},
\end{equation}
and
\begin{equation}\label{eq:3-79}
\begin{gathered}
\displaystyle
\|h(X_1)-1\|_{C_t^1}\le\frac CL,\qquad
\displaystyle
\left\|\frac gG+\mathcal R(\cdot)e_1\right\|_{C_t^1}
\le CG^{-4},\\[6pt]
\displaystyle
\left\|B-\frac1{\rho_c}\mathcal R(\cdot)e_1
\right\|_{C_t^1}
\le CG^{-3}.
\end{gathered}
\end{equation}
\end{proposition}

\begin{proof}
By \eqref{eq:3-5}--\eqref{eq:3-7} and \eqref{eq:3-75}, at \(a_*\) we have
\[
s=1,\qquad z=0,\qquad d=1,\qquad \rho_c=1+f(0)=\frac32.
\]
By \eqref{eq:2-8},
\[
\partial_1d=\frac Lr\frac sd,
\qquad
\partial_2d=\frac zd.
\]
Hence
\[
\nabla_a\rho_0(a_*)
=Gf'(0)
\begin{pmatrix}
\displaystyle\frac{L}{L+1}\\[3pt]
0
\end{pmatrix}
=-\frac{GL}{L+1}e_1.
\]
This proves \eqref{eq:3-77}.

In a fixed neighborhood of \(d=1\), we have \(\Omega(d)=1\). By \eqref{eq:2-9} and \eqref{eq:3-7}, the approximate velocity \(U\) in the reduced coordinates is
\[
\begin{pmatrix}
\displaystyle\frac rL U^r\\[3pt]
U^z
\end{pmatrix}
=
\begin{pmatrix}
-x_2\\[3pt]
\displaystyle\frac{Ls}{r}
\end{pmatrix}.
\]
Since \(x_1=s+\frac{s^2}{2L}\), we have
\[
\frac{Ls}{r}-x_1
=-\frac{s^2}{r}-\frac{s^2}{2L}.
\]
Moreover,
\[
\partial_1\left(\frac{Ls}{r}\right)
=\frac Lr\partial_r\left(\frac{Ls}{r}\right)
=\frac{L^3}{r^3}.
\]
In this neighborhood,
\[
\left|\frac{Ls}{r}-x_1\right|
+\left|\frac{L^3}{r^3}-1\right|
\le\frac CL.
\]
Combining this estimate with \eqref{eq:3-74} gives
\begin{equation}\label{eq:3-80}
|v-Jx|+|\nabla_2v-J|
\le C(G^{-4}+L^{-1}),
\end{equation}
where \(x=(x_1,x_2)^\top\).

By \eqref{eq:2-17} and the identity \(\frac{\mathrm d}{\mathrm dt}\mathcal R(t) =J\mathcal R(t)\), we have
\[
\frac{\mathrm d}{\mathrm dt}
(X-\mathcal R e_1)
=v(t,X)-JX
 +J(X-\mathcal R e_1).
\]
Since \(X(0,a_*)-e_1=\frac1{2L}e_1\), it follows from \eqref{eq:3-80} and Gronwall's inequality that
\begin{equation}\label{eq:3-81}
\|X-\mathcal R e_1\|_{C_t^1}
\le C(G^{-4}+L^{-1}).
\end{equation}
Similarly, by \eqref{eq:2-20},
\[
\frac{\mathrm d}{\mathrm dt}(F-\mathcal R)
=\big((\nabla_2v)\circ X-J\big)F
 +J(F-\mathcal R).
\]
Using \(F(0,a_*)=I\), we obtain
\begin{equation}\label{eq:3-82}
\|F-\mathcal R\|_{C_t^1}
\le C(G^{-4}+L^{-1}).
\end{equation}
These estimates hold as long as the trajectory remains in the fixed neighborhood of \(d=1\). By \eqref{eq:3-81} and \(s=x_1+O(L^{-1})\),
\[
|d(t)-1|
\le C(G^{-4}+L^{-1}).
\]
Thus for sufficiently large \(G\), the trajectory remains in this neighborhood throughout \([0,T_0]\). Taking \(k_0\ge4\) in \eqref{eq:3-57} and combining \eqref{eq:3-81} and \eqref{eq:3-82}, we obtain \eqref{eq:3-78}.

By \eqref{eq:2-7} and \eqref{eq:3-78},
\[
h(X_1)=1+\frac{2X_1}{L},
\qquad
\frac{\mathrm d}{\mathrm dt}h(X_1)
=\frac2L\dot X_1,
\]
so
\[
\|h(X_1)-1\|_{C_t^1}\le\frac CL.
\]
Also, \eqref{eq:2-24} and \eqref{eq:3-77} give
\begin{equation}\label{eq:3-83}
\frac gG
=-\frac L{L+1}F^{-\top}e_1.
\end{equation}
Since \(\mathcal R^{-\top}=\mathcal R\), it follows from \eqref{eq:3-78} that
\[
\left\|\frac gG+\mathcal R e_1\right\|_{C_t^1}
\le CG^{-4}.
\]

It remains to estimate \(B\). By \eqref{eq:2-8} and \eqref{eq:2-23},
\begin{equation}\label{eq:3-84}
B=\frac1{\rho_c^2}
\begin{pmatrix}
\displaystyle\frac Lr\partial_rp\\[5pt]
\partial_zp
\end{pmatrix}.
\end{equation}
Along the central trajectory, set
\[
n(t)=
\begin{pmatrix}
r(t)-L\\
z(t)
\end{pmatrix}.
\]
By \eqref{eq:3-78},
\begin{equation}\label{eq:3-85}
\|n-\mathcal R e_1\|_{C_t^1}
+\|d-1\|_{C_t^1}
\le CG^{-4}.
\end{equation}
Since \(|\rho_0'(d)|\le CG\), the mean value theorem and the chain rule give
\begin{equation}\label{eq:3-86}
\|\rho_0(d(t))-\rho_c\|_{C_t^1}
\le CG^{-3}.
\end{equation}
In the neighborhood where \(\Omega(d)=1\), we have by \eqref{eq:3-7}
\[
\begin{pmatrix}
\partial_rP\\
\partial_zP
\end{pmatrix}
=\rho_0(d)n.
\]
Thus \eqref{eq:3-85} and \eqref{eq:3-86} give
\[
\left\|
\begin{pmatrix}
\partial_rP\\
\partial_zP
\end{pmatrix}
-\rho_c\mathcal R e_1
\right\|_{C_t^1}
\le CG^{-3}.
\]
Moreover, by \eqref{eq:3-74}, along the central trajectory we have
\[
\left|\frac{\mathrm d}{\mathrm dt}
(\nabla p-\nabla P)\right|
\le|\partial_t\nabla p|
 +|u|\,|\nabla^2p-\nabla^2P|
\le CG^{-4}.
\]
Combining these estimates with \(\left\|\frac Lr-1\right\|_{C_t^1} \le\frac CL\), and using \eqref{eq:3-84}, we obtain
\[
\left\|B-\frac1{\rho_c}\mathcal R e_1
\right\|_{C_t^1}
\le CG^{-3}.\qedhere
\]
\end{proof}

By Proposition~\ref{prop:ring-center}, the density and pressure gradients point in nearly opposite directions along the central trajectory. The following corollary quantifies this observation.

\begin{corollary}\label{cor:ring-direction}
On \([0,T_0]\), we have
\begin{equation}\label{eq:3-87}
B\cdot g=-\frac23G+O(G^{-2}),
\qquad
\det(B,g)=O(G^{-2}).
\end{equation}
Set
\begin{equation}\label{eq:3-88}
K=e_2,\qquad \kappa=F^{-\top}K.
\end{equation}
Then, for this fixed direction \(K\),
\begin{equation}\label{eq:3-89}
\displaystyle
g\cdot J\kappa=\frac{GL}{L+1},\qquad
\displaystyle
\det(B,\kappa)=\frac23+O(G^{-3}).
\end{equation}
\end{corollary}

\begin{proof}
By \eqref{eq:3-79},
\[
g=-G\mathcal R e_1+O(G^{-3}),
\qquad
B=\frac23\mathcal R e_1+O(G^{-3}).
\]

Since \(|\mathcal R e_1|=1\), this gives \eqref{eq:3-87}. On the other hand, by \eqref{eq:2-20} and \eqref{eq:2-24},
\[
\begin{aligned}
g\cdot J\kappa
&=-\det(g,\kappa)=-\det\left(
F^{-\top}\nabla_a\rho_0,
F^{-\top}e_2\right)\\
&=-\det(F^{-\top})
\det(\nabla_a\rho_0,e_2)=\frac{GL}{L+1}.
\end{aligned}
\]
By \eqref{eq:3-78}, \(\kappa=\mathcal R e_2+O(G^{-4})\). Hence
\[
\det(B,\kappa)
=\frac23
\det(\mathcal R e_1,\mathcal R e_2)
+O(G^{-3})
=\frac23+O(G^{-3}).\qedhere
\]
\end{proof}

\section{The iteration scheme and the three shears}\label{sec:shears}

\subsection{Shear amplitude and flux}

Fix \(a_*\) and use the notation \(F,A,g,B\) of \eqref{eq:2-19} and \eqref{eq:2-23} along the central trajectory \(X(t,a_*)\). For a fixed \(K\in\R^2\setminus\{0\}\), define
\begin{equation}\label{eq:4-1}
\kappa=F^{-\top}K,\qquad
d_K=\nabla_a\rho_0(a_*)\cdot JK.
\end{equation}
By \eqref{eq:2-20},
\[
\dot\kappa
=-F^{-\top}\dot F^\top F^{-\top}K
=-A^\top\kappa.
\]
Since \(FJF^\top=(\det F)J=J\), we have
\[
FJK=JF^{-\top}K=J\kappa.
\]
Together with \eqref{eq:2-24}, this gives
\begin{equation}\label{eq:4-2}
g\cdot J\kappa
=(F^\top g)\cdot JK
=\nabla_a\rho_0(a_*)\cdot JK
=d_K.
\end{equation}
Thus \(d_K\) is independent of time.

Fix \(\alpha\ne0\). Let \(\mu(t)\) be the shear amplitude, with \(\mu(0)=0\). Define the deformation gradient after the shear by
\begin{equation}\label{eq:4-3}
F_*=F(I+\alpha\mu JK\otimes K),
\end{equation}
where \((b\otimes q)x=b(q\cdot x)\).

\begin{proposition}[Deformation gradient after a shear]\label{prop:4-1}
The deformation gradient defined by \eqref{eq:4-3} satisfies
\begin{equation}\label{eq:4-4}
\det F_*=1,\qquad F_*(0)=I.
\end{equation}
Set
\[
g_*=F_*^{-\top}\nabla_a\rho_0(a_*),
\qquad
A_*=\dot F_*F_*^{-1}.
\]
Then
\begin{equation}\label{eq:4-5}
g_*=g-\alpha d_K\mu\kappa,\quad
A_*=A+\alpha\dot\mu J\kappa\otimes\kappa.
\end{equation}
\end{proposition}

\begin{proof}
Since \(K\cdot JK=0\), we have
\[
(JK\otimes K)^2
=(K\cdot JK)JK\otimes K=0.
\]
Also,
\[
\det(I+\alpha\mu JK\otimes K)
=1+\alpha\mu K\cdot JK =1.
\]
Together with \eqref{eq:2-20} and \(\mu(0)=0\), this proves \eqref{eq:4-4}. Moreover,
\[
F_*^{-1}
=(I-\alpha\mu JK\otimes K)F^{-1}.
\]
Hence, by \eqref{eq:4-1},
\[
\begin{aligned}
g_*
&=F^{-\top}(I-\alpha\mu K\otimes JK)
\nabla_a\rho_0\\
&=F^{-\top}\nabla_a\rho_0
-\alpha\mu(\nabla_a\rho_0\cdot JK)F^{-\top}K =g-\alpha d_K\mu\kappa.
\end{aligned}
\]
Differentiating \eqref{eq:4-3} in time gives
\[
\dot F_*
=\dot F(I+\alpha\mu JK\otimes K) +\alpha\dot\mu F(JK\otimes K).
\]
Multiplying on the right by \(F_*^{-1}\) and using \((JK\otimes K)^2=0\), we obtain
\[
\begin{aligned}
A_*
&=\dot FF^{-1}
+\alpha\dot\mu F(JK\otimes K)F^{-1}\\
&=A+\alpha\dot\mu FJK\otimes F^{-\top}K =A+\alpha\dot\mu J\kappa\otimes\kappa.
\end{aligned}
\]
\end{proof}

Write \(h=h(X_1(t,a_*))\). Define
\begin{equation}\label{eq:4-6}
p_K=\kappa_1^2+\frac{\kappa_2^2}{h},
\qquad
V=p_K\dot\mu.
\end{equation}
We call \(V\) the shear flux. Since \(h>0\) and \(F\) is invertible, \(p_K>0\).

We consider the principal shear equations. After each shear, the vorticity and density gradient along the same trajectory are given by \eqref{eq:2-21} and \eqref{eq:2-24} with the new deformation gradient.

\begin{proposition}[Shear amplitude and flux]\label{prop:4-2}
With the central trajectory and the pressure vector \(B\) fixed, the deformation gradient after the shear satisfies the reduced vorticity equation if and only if
\begin{equation}\label{eq:4-7}
\dot\mu=\frac V{p_K},\quad
\dot V=d_K\det(B,\kappa)\mu.
\end{equation}
The corresponding vorticity increment is
\begin{equation}\label{eq:4-8}
(\omega_{v_*}-\omega_v)\circ X
=-\alpha V.
\end{equation}
\end{proposition}

\begin{proof}
Since
\[
J\kappa\otimes\kappa
=
\begin{pmatrix}
-\kappa_1\kappa_2&-\kappa_2^2\\
\kappa_1^2&\kappa_1\kappa_2
\end{pmatrix},
\]
it follows from \eqref{eq:2-21}, \eqref{eq:4-5} and \eqref{eq:4-6} that
\[
(\omega_{v_*}-\omega_v)\circ X
=\frac{(A_*-A)_{12}}h-(A_*-A)_{21} =-\alpha\dot\mu
\left(\frac{\kappa_2^2}h+\kappa_1^2\right) =-\alpha V.
\]
On the other hand, by \eqref{eq:2-25} and \eqref{eq:4-5},
\[
\begin{aligned}
\frac{\mathrm d}{\mathrm dt}
\big((\omega_{v_*}-\omega_v)\circ X\big)
&=\det(B,g_*)-\det(B,g)\\
&=\det(B,g_*-g) =-\alpha d_K\mu\det(B,\kappa).
\end{aligned}
\]
Substituting \eqref{eq:4-8} into this identity gives
\[
-\alpha\dot V
=-\alpha d_K\mu\det(B,\kappa).
\]
Since \(\alpha\ne0\), we obtain \eqref{eq:4-7}. The converse follows by reversing the calculation.
\end{proof}

Set
\begin{equation}\label{eq:4-9}
c_K=d_K\det(B,\kappa).
\end{equation}
By \eqref{eq:4-7}, the shear amplitude satisfies
\begin{equation}\label{eq:4-10}
\frac{\mathrm d}{\mathrm dt}
\left(p_K\frac{\mathrm d\mu}{\mathrm dt}\right)
=c_K\mu.
\end{equation}
We relate \eqref{eq:4-10} to the action in Section~\ref{sec:ring}. Fix the azimuthal angle \(\theta\) and use the orthonormal basis \((e_r,e_z)\) in the meridional plane. Set
\[
C_r=
\begin{pmatrix}
r/L&0\\
0&1
\end{pmatrix},
\qquad
C_{r_0}=
\begin{pmatrix}
r_0/L&0\\
0&1
\end{pmatrix}.
\]
The meridional deformation gradient of the exact background flow is
\[
W=\frac{\partial(r,z)}{\partial(r_0,z_0)}.
\]
By \eqref{eq:2-6} and the chain rule,
\begin{equation}\label{eq:4-11}
F=C_rWC_{r_0}^{-1}.
\end{equation}
Define \(T_K=WC_{r_0}^{-1}JK\). By \eqref{eq:4-2} and \eqref{eq:4-11},
\[
T_K=C_r^{-1}FJK=C_r^{-1}J\kappa.
\]
Hence
\begin{equation}\label{eq:4-12}
|T_K|^2
=\kappa_1^2+\frac{\kappa_2^2}{h}
=p_K.
\end{equation}

\begin{proposition}[Projection of the momentum equation]\label{prop:4-3}
Let \(\widetilde Y\) be the exact background flow and let \(H_{\widetilde Y}\) be given by \eqref{eq:3-19}. Regarding \(T_K\) as a three-dimensional vector with zero azimuthal component, we have
\begin{equation}\label{eq:4-13}
T_K\cdot\left(
\rho_0\partial_t^2(\mu T_K)
+H_{\widetilde Y}\mu T_K
\right) =\rho_0\left(
\frac{\mathrm d}{\mathrm dt}(p_K\dot\mu)
-c_K\mu
\right).
\end{equation}
\end{proposition}

\begin{proof}
Differentiate the identity
\[
\rho_0\partial_t^2\widetilde Y
=-(\nabla p)\circ\widetilde Y
\]
in the initial meridional direction \(C_{r_0}^{-1}JK\). By \eqref{eq:3-20} and \eqref{eq:4-1},
\[
\rho_0\partial_t^2T_K
+H_{\widetilde Y}T_K
=-d_K\partial_t^2\widetilde Y.
\]
Thus
\begin{equation}\label{eq:4-14}
\rho_0\partial_t^2T_K
+H_{\widetilde Y}T_K
=\frac{d_K}{\rho_0}(\nabla p)\circ\widetilde Y.
\end{equation}
By \eqref{eq:2-8} and \eqref{eq:2-23},
\[
\frac1{\rho_0^2}
\begin{pmatrix}
\partial_rp\\
\partial_zp
\end{pmatrix}
=C_rB.
\]
Hence
\[
\frac1{\rho_0^2}
T_K\cdot(\nabla p)\circ\widetilde Y
=(C_r^{-1}J\kappa)\cdot C_rB =J\kappa\cdot B =-\det(B,\kappa).
\]
Taking the inner product of \eqref{eq:4-14} with \(T_K\) gives
\[
T_K\cdot
\left(\rho_0\partial_t^2T_K
+H_{\widetilde Y}T_K\right)
=-\rho_0c_K.
\]
By \eqref{eq:4-12},
\[
\begin{aligned}
&T_K\cdot\left(
\rho_0\partial_t^2(\mu T_K)
+H_{\widetilde Y}\mu T_K
\right)\\
&=\rho_0\left(
|T_K|^2\ddot\mu
+2T_K\cdot\partial_tT_K\dot\mu
-c_K\mu\right) =\rho_0\left(
p_K\ddot\mu+\dot p_K\dot\mu-c_K\mu
\right).
\end{aligned}
\]
This proves \eqref{eq:4-13}.
\end{proof}

Thus projecting the Lagrangian momentum equation onto \(T_K\) also gives \eqref{eq:4-10}.

\subsection{Amplification by a single shear and time normalization}

We first consider the annular background solution constructed in Section~\ref{sec:ring}.

\begin{proposition}[Amplification by a single shear]\label{prop:4-4}
Let \(K=e_2\). For sufficiently large \(G\), we have on \([0,T_0]\)
\begin{equation}\label{eq:4-15}
p_K=1+O(G^{-4}),
\qquad
c_K=\frac23G+O(G^{-2}).
\end{equation}
If \(\mu(0)=0,\qquad V(0)>0\), then
\begin{equation}\label{eq:4-16}
V(t)\ge V(0)\cosh\left(\sqrt{\frac G6}\,t\right),\quad
\mu(t)\ge
\frac{V(0)}{2\sqrt{G/6}}
\sinh\left(\sqrt{\frac G6}\,t\right).
\end{equation}
\end{proposition}

\begin{proof}
By \eqref{eq:3-78} and \eqref{eq:3-79},
\[
\kappa=\mathcal R(t)e_2+O(G^{-4}),
\qquad
h=1+O(G^{-4}).
\]
Hence
\[
p_K
=|\kappa|^2+
\left(\frac1h-1\right)\kappa_2^2 =1+O(G^{-4}).
\]
By \eqref{eq:3-89},
\[
c_K
=(g\cdot J\kappa)\det(B,\kappa) =\frac{GL}{L+1}
\left(\frac23+O(G^{-3})\right) =\frac23G+O(G^{-2}).
\]
Here we used \(L\ge G^4\). For sufficiently large \(G\),
\[
\frac12\le p_K\le2,\qquad
c_K\ge\frac G3.
\]
By \eqref{eq:4-7}, both \(\mu\) and \(V\) are nonnegative and nondecreasing. Hence
\[
\dot\mu\ge\frac12V,\quad
\dot V\ge\frac G3\mu.
\]
Comparing with the solution of
\[
\dot\mu_1=\frac12V_1,\quad
\dot V_1=\frac G3\mu_1
\]
with the same initial data, we obtain
\[
\mu\ge\mu_1,\qquad V\ge V_1.
\]
Since
\[
\ddot V_1=\frac G6V_1,
\qquad
V_1(0)=V(0),\qquad
\dot V_1(0)=0,
\]
we obtain \eqref{eq:4-16}.
\end{proof}

Estimate \eqref{eq:4-16} gives an exponential lower bound with growth rate of order \(\sqrt G\). We now normalize time and the deformation gradient along the central trajectory.

Assume that the trajectory stays away from the axis and that \(B\ne0\). Set
\begin{equation}\label{eq:4-17}
D=R_B
\begin{pmatrix}
h^{-1/4}&0\\
0&h^{1/4}
\end{pmatrix},
\end{equation}
where \(R_B\) is the rotation satisfying \(D^{-\top}B=|D^{-\top}B|e_1\). Define
\begin{equation}\label{eq:4-18}
\gamma=\frac{|D^{-\top}B|}{\sqrt h}.
\end{equation}
Fix \(\Lambda>0\) and introduce the time variable
\begin{equation}\label{eq:4-19}
\sigma(t)=\Lambda\int_0^t\sqrt{h(\tau)}\dd \tau.
\end{equation}
A prime denotes differentiation with respect to \(\sigma\), so
\[
\frac{\mathrm d}{\mathrm d\sigma}
=\frac1{\Lambda\sqrt h}\frac{\mathrm d}{\mathrm dt}.
\]
Define the normalized quantities by
\begin{equation}\label{eq:4-20}
\begin{cases}
\displaystyle
\widehat F=DF,\qquad
\widehat A=\frac1{\Lambda\sqrt h}DAD^{-1},\\[6pt]
\displaystyle
\widehat g=\frac1{\Lambda^2}D^{-\top}g,\qquad
\widehat\kappa=D^{-\top}\kappa,\\[6pt]
\displaystyle
\widehat d_K=\frac{d_K}{\Lambda^2},\qquad
\widehat V=\frac V\Lambda.
\end{cases}
\end{equation}
In particular,
\begin{equation}\label{eq:4-21}
\widehat F'\widehat F^{-1}
=D'D^{-1}+\widehat A.
\end{equation}

\begin{proposition}[Normalized shear equations]\label{prop:4-5}
The shear amplitude and the normalized flux satisfy
\begin{equation}\label{eq:4-22}
\mu'=\frac{\widehat V}{|\widehat\kappa|^2},\quad
\widehat V'
=\gamma\widehat d_K\widehat\kappa_2\mu.
\end{equation}
Set
\[
\Pi_{\widehat\kappa}
=\frac{\widehat\kappa\otimes\widehat\kappa}
{|\widehat\kappa|^2}.
\]
Then the normalized quantities after the shear satisfy
\begin{equation}\label{eq:4-23}
\begin{cases}
\widehat F_*=\widehat F
(I+\alpha\mu JK\otimes K),\\[3pt]
\widehat g_*=\widehat g
-\alpha\widehat d_K\mu\widehat\kappa,\\[3pt]
\widehat A_*=\widehat A
+\alpha\widehat VJ\Pi_{\widehat\kappa}.
\end{cases}
\end{equation}
\end{proposition}

\begin{proof}
By \eqref{eq:4-17}, \(\det D=1\), and
\[
|\widehat\kappa|^2
=h^{1/2}\kappa_1^2+h^{-1/2}\kappa_2^2 =\sqrt h\,p_K.
\]
Moreover,
\[
\det(B,\kappa)
=\det(D^{-\top}B,D^{-\top}\kappa) =|D^{-\top}B|\widehat\kappa_2 =\sqrt h\,\gamma\widehat\kappa_2.
\]
Hence, by \eqref{eq:4-7},
\[
\begin{aligned}
\mu'
&=\frac{V}{\Lambda\sqrt h\,p_K}
=\frac{\widehat V}{|\widehat\kappa|^2},\\
\widehat V'
&=\frac{d_K\det(B,\kappa)\mu}
{\Lambda^2\sqrt h}=\gamma\widehat d_K\widehat\kappa_2\mu.
\end{aligned}
\]
This proves \eqref{eq:4-22}. The first two identities in \eqref{eq:4-23} follow from \eqref{eq:4-3} and \eqref{eq:4-5}. Since \(DJ=JD^{-\top}\), we have
\[
\begin{aligned}
\widehat A_*-\widehat A
&=\frac{\alpha\dot\mu}{\Lambda\sqrt h}
D(J\kappa\otimes\kappa)D^{-1}\\
&=\alpha\mu'J\widehat\kappa\otimes\widehat\kappa =\alpha\widehat VJ\Pi_{\widehat\kappa}.
\end{aligned}
\]
\end{proof}

\subsection{The central time and the iteration hypotheses}

Fix a physical time \(t_c>0\) as the central time and set
\begin{equation}\label{eq:4-24}
\Lambda^2
=-\big(D(t_c)^{-\top}g(t_c)\big)_1,
\qquad T=\sigma(t_c),
\end{equation}
where the right-hand side of the first equality is assumed positive. By \eqref{eq:4-20}, there exists \(\eta\in\R\) such that
\begin{equation}\label{eq:4-25}
\widehat g(T)=-e_1+\eta e_2.
\end{equation}
Define the fixed directions
\begin{equation}\label{eq:4-26}
K_0=\widehat F(T)^\top e_1,\qquad
K_1=\widehat F(T)^\top e_2,
\end{equation}
and the corresponding transported covectors
\begin{equation}\label{eq:4-27}
\ell=\widehat F^{-\top}K_0,\qquad
H=\widehat F^{-\top}K_1.
\end{equation}
By \eqref{eq:2-20} and \eqref{eq:4-20}, \(\det\widehat F=1\). Thus
\begin{equation}\label{eq:4-28}
\ell(T)=e_1,\qquad H(T)=e_2,
\qquad \det(\ell,H)=1.
\end{equation}
By \eqref{eq:2-24},
\[
\widehat F^\top\widehat g
=\Lambda^{-2}\nabla_a\rho_0(a_*).
\]
Evaluating at \(\sigma=T\) and using \eqref{eq:4-25}, we obtain
\[
\Lambda^{-2}\nabla_a\rho_0(a_*)
=-K_0+\eta K_1.
\]
Hence
\begin{equation}\label{eq:4-29}
\widehat g=-\ell+\eta H.
\end{equation}

\begin{proposition}[Initial estimates for the iteration]\label{prop:4-6}
For the annular background solution of Section~\ref{sec:ring}, take \(t_c=\frac{T_0}{2},\quad E=T\). For sufficiently large \(G\),
\begin{equation}\label{eq:4-30}
\Lambda\asymp\sqrt G,\qquad
E\asymp\sqrt G,\qquad
|\eta|\le CG^{-3}.
\end{equation}
Moreover,
\begin{equation}\label{eq:4-31}
\begin{cases}
\displaystyle
|D|+|D^{-1}|\le C,\qquad c\le\gamma\le C,\qquad
\displaystyle
|\widehat A|+|D'|\le\frac CE,\\[6pt]
\displaystyle
|\ell-e_1|+|H-e_2|\le CG^{-3},\\[4pt]
\displaystyle
|\ell'|+|H'|\le\frac{CG^{-3}}E.
\end{cases}
\end{equation}
Here \(f\asymp g\) means that \(cg\le f\le Cg\) for some constants \(c,C>0\) independent of \(G\) and \(L\).
\end{proposition}

\begin{proof}
By \eqref{eq:3-79},
\[
h=1+O_{C_t^1}(G^{-4}),
\qquad
B=\frac23\mathcal R(t)e_1
+O_{C_t^1}(G^{-3}).
\]
By \eqref{eq:4-17} and \eqref{eq:4-18},
\begin{equation}\label{eq:4-32}
D=\mathcal R(-t)+O_{C_t^1}(G^{-3}),
\qquad
\gamma=\frac23+O_{C_t^1}(G^{-3}).
\end{equation}
Combining this with \eqref{eq:3-78} gives
\begin{equation}\label{eq:4-33}
\widehat F
=DF =\big(\mathcal R(-t)+O_{C_t^1}(G^{-3})\big)
\big(\mathcal R(t)+O_{C_t^1}(G^{-4})\big) =I+O_{C_t^1}(G^{-3}).
\end{equation}
Also, by \eqref{eq:3-79},
\[
D^{-\top}g
=-G\mathcal R(-t)\mathcal R(t)e_1
+O_{C_t^1}(G^{-2}) =-Ge_1+O_{C_t^1}(G^{-2}).
\]
Hence
\[
\Lambda^2=G(1+O(G^{-3})),
\qquad
|\eta|\le CG^{-3}.
\]
By \eqref{eq:4-19},
\[
E=T
=\Lambda\int_0^{T_0/2}\sqrt h\dd t
\asymp\sqrt G.
\]
Since \(|A|\le C\) by \eqref{eq:3-80}, we have
\[
|\widehat A|
=\frac1{\Lambda\sqrt h}|DAD^{-1}|
\le\frac CE.
\]
Similarly,
\[
|D'|\le\frac CE.
\]
Finally, by \eqref{eq:4-26}, \eqref{eq:4-27} and \eqref{eq:4-33},
\[
(\ell,H)
=\widehat F(\sigma)^{-\top}\widehat F(T)^\top
=I+O_{C_t^1}(G^{-3}).
\]
Using
\[
\partial_\sigma
=\frac1{\Lambda\sqrt h}\partial_t,
\]
we obtain \eqref{eq:4-31}.
\end{proof}

In what follows, set
\begin{equation}\label{eq:4-34}
N=E^{20},\qquad S=N^{2/5}.
\end{equation}
Assume that the background solution is given for \(0\le\sigma\le T+E/2\). At the first step, \(t_c=T_0/2\), \eqref{eq:3-79} and \eqref{eq:4-19} give
\[
\sigma(T_0)>T+E/2.
\]
We construct the shears on the shorter interval
\[
0\le\sigma\le T+\frac{2S}{N}.
\]
At the first step we use the background solution of Proposition~\ref{prop:4-6}. At each subsequent step we assume that
\begin{equation}\label{eq:4-35}
T\ge\frac E2,\qquad
\Lambda\ge cE,\qquad
|\eta|\le\frac12,
\end{equation}
and that throughout the time interval,
\begin{equation}\label{eq:4-36}
c\le\sqrt h,\gamma\le C,\qquad
|D|+|D^{-1}|\le C.
\end{equation}
On \(0\le\sigma\le T\), we require
\begin{equation}\label{eq:4-37}
H_2>0,\qquad \ell_2\ge0.
\end{equation}
On \(|\sigma-T|\le E/2\), we require
\begin{equation}\label{eq:4-38}
|\widehat A|\le E^{-1},\quad
|D(\sigma)-D(\widetilde\sigma)|
\le C_D
\left(\frac{|\sigma-\widetilde\sigma|}{E}\right)^{4/5}.
\end{equation}
Both times in the second inequality lie in this interval. At the first step we use \eqref{eq:4-30} and \eqref{eq:4-31} directly, without assuming \(\ell_2\ge0\).

\begin{lemma}[Covectors near the central time]\label{lem:4-1}
At every step, if \(|\sigma-T|\le\frac E2\) then
\begin{equation}\label{eq:4-39}
|\ell-e_1|+|H-e_2|
\le C\left(\frac{|\sigma-T|}{E}\right)^{4/5}.
\end{equation}
\end{lemma}

\begin{proof}
At the first step this follows from \eqref{eq:4-28} and \eqref{eq:4-31}. At subsequent steps, set
\[
Y(\sigma)=F(\sigma)F(T)^{-1}.
\]
By \eqref{eq:2-20} and \eqref{eq:4-20},
\[
Y'=D^{-1}\widehat ADY,\qquad Y(T)=I.
\]
By \eqref{eq:4-36}, \eqref{eq:4-38} and Gronwall's inequality,
\[
|Y|+|Y^{-1}|\le C,
\]
and
\[
|Y-I|+|Y^{-1}-I|
\le C\frac{|\sigma-T|}{E}.
\]
By \eqref{eq:4-27},
\[
(\ell,H)
=\big[D(\sigma)Y(\sigma)D(T)^{-1}\big]^{-\top}.
\]
Combining this with \eqref{eq:4-38} gives
\[
|\ell-e_1|+|H-e_2|
\le C\frac{|\sigma-T|}{E} +C\left(\frac{|\sigma-T|}{E}\right)^{4/5} \le C\left(\frac{|\sigma-T|}{E}\right)^{4/5}.
\]
\end{proof}

We use the same central trajectory and the same \(D\) for all three shears.
Let \(\mu_i,V_i,d_i\) denote the amplitude, normalized flux and normalized driving coefficient of the \(i\)th shear. Write
\[
\kappa_i=\big((\kappa_i)_1,(\kappa_i)_2\big)^\top
\]
for its normalized covector. Set
\[
\theta_N=1-2N^{-3/4},
\]
\begin{equation}\label{eq:4-40}
(\alpha_1,\alpha_2,\alpha_3)
=(-1,1,-\theta_N).
\end{equation}
Let \(\widehat F_0=\widehat F\). For \(i=1,2,3\), define successively
\begin{equation}\label{eq:4-41}
\begin{cases}
\displaystyle
\kappa_i=\widehat F_{i-1}^{-\top}K_i,\qquad
\displaystyle
d_i=\Lambda^{-2}\nabla_a\rho_0(a_*)\cdot JK_i,\\[4pt]
\displaystyle
\widehat F_i=\widehat F_{i-1}
(I+\alpha_i\mu_i JK_i\otimes K_i).
\end{cases}
\end{equation}
By \eqref{eq:4-22}, the amplitude equations are
\begin{equation}\label{eq:4-42}
\mu_i'=\frac{V_i}{|\kappa_i|^2},\quad
V_i'=\gamma d_i(\kappa_i)_2\mu_i,\quad
\mu_i(0)=0.
\end{equation}
For the first shear, take \(K_1\) from \eqref{eq:4-26} and impose
\begin{equation}\label{eq:4-43}
\mu_1(T)=1.
\end{equation}
For the second shear, take
\begin{equation}\label{eq:4-44}
K_2=K_0+K_1,\qquad V_2(T)=N.
\end{equation}
For the third shear, take
\begin{equation}\label{eq:4-45}
K_3=K_1+\mu_2(T)K_2,\qquad V_3(T)=N.
\end{equation}

\begin{proposition}[Transported covectors and driving coefficients]\label{prop:4-7}
Write \(q=\kappa_2,\qquad k=\kappa_3\). The three transported covectors satisfy
\begin{equation}\label{eq:4-46}
\kappa_1=H,\quad
q=\ell+(1-\mu_1)H,\quad
k=H+(\mu_2(T)-\mu_2)q.
\end{equation}
The corresponding driving coefficients are
\begin{equation}\label{eq:4-47}
d_1=1,\qquad
d_2=1+\eta,\qquad
d_3=1+\mu_2(T)d_2.
\end{equation}
In particular,
\begin{equation}\label{eq:4-48}
q(T)=e_1,\qquad k(T)=e_2,
\end{equation}
and
\begin{equation}\label{eq:4-49}
\det(q,H)=\det(q,k)=1.
\end{equation}
\end{proposition}

\begin{proof}
By \eqref{eq:4-41}, for every fixed vector \(K'\),
\begin{equation}\label{eq:4-50}
\begin{aligned}
\widehat F_i^{-\top}K'
&=\widehat F_{i-1}^{-\top}
(I-\alpha_i\mu_i K_i\otimes JK_i)K'\\
&=\widehat F_{i-1}^{-\top}K'
-\alpha_i\mu_i(K'\cdot JK_i)\kappa_i.
\end{aligned}
\end{equation}
By \eqref{eq:4-27},
\[
\kappa_1=\widehat F^{-\top}K_1=H.
\]
Since \(\det(K_0,K_1)=1\), we have
\[
K_2\cdot JK_1=-1.
\]
Taking \(i=1\) and \(K'=K_2\) in \eqref{eq:4-50} gives
\[
q
=\widehat F_1^{-\top}K_2 =\widehat F^{-\top}(K_0+K_1)-\mu_1H =\ell+(1-\mu_1)H.
\]
Moreover,
\[
\widehat F_1^{-\top}K_1=H,
\qquad
K_3\cdot JK_2=1.
\]
Taking \(i=2\) and \(K'=K_3\) gives
\[
k
=\widehat F_2^{-\top}K_3 =\widehat F_1^{-\top}
(K_1+\mu_2(T)K_2)-\mu_2q =H+(\mu_2(T)-\mu_2)q.
\]
This proves \eqref{eq:4-46}. By \eqref{eq:4-29},
\[
\Lambda^{-2}\nabla_a\rho_0(a_*)
=-K_0+\eta K_1.
\]
Hence
\[
\begin{aligned}
d_1
&=(-K_0+\eta K_1)\cdot JK_1=1,\\
d_2
&=(-K_0+\eta K_1)\cdot J(K_0+K_1)\\
&=1+\eta,\\
d_3
&=d_1+\mu_2(T)d_2\\
&=1+\mu_2(T)d_2.
\end{aligned}
\]
Finally, substituting \eqref{eq:4-28} and \eqref{eq:4-43} into \eqref{eq:4-46} gives \eqref{eq:4-48} and \eqref{eq:4-49}.
\end{proof}

By Proposition~\ref{prop:4-7}, the three amplitude systems take the form
\begin{equation}\label{eq:4-51}
\mu_1'=\frac{V_1}{|H|^2},\quad
V_1'=\gamma H_2\mu_1,\quad
\mu_1(0)=0,\quad\mu_1(T)=1,
\end{equation}
\begin{equation}\label{eq:4-52}
\mu_2'=\frac{V_2}{|q|^2},\quad
V_2'=\gamma d_2q_2\mu_2,\quad
\mu_2(0)=0,\quad V_2(T)=N,
\end{equation}
and
\begin{equation}\label{eq:4-53}
\mu_3'=\frac{V_3}{|k|^2},\quad
V_3'=\gamma d_3k_2\mu_3,\quad
\mu_3(0)=0,\quad V_3(T)=N.
\end{equation}

\begin{proposition}[Gradients and vorticity after three shears]\label{prop:4-8}
After the three shears, the normalized density and velocity gradients satisfy
\begin{equation}\label{eq:4-54}
\widehat g_3
=-d_3q+(d_2+\theta_Nd_3\mu_3)k,
\end{equation}
\begin{equation}\label{eq:4-55}
\widehat A_3
=\widehat A-V_1J\Pi_H
+V_2J\Pi_q-\theta_NV_3J\Pi_k.
\end{equation}
The corresponding increment in the reduced vorticity is
\begin{equation}\label{eq:4-56}
(\omega_{v_3}-\omega_v)\circ X
=\Lambda(V_1-V_2+\theta_NV_3).
\end{equation}
Moreover,
\begin{equation}\label{eq:4-57}
\widehat F_3^{-\top}K_2=q-\theta_N\mu_3k,
\qquad
\widehat F_3^{-\top}K_3=k.
\end{equation}
\end{proposition}

\begin{proof}
By \eqref{eq:4-23}, \eqref{eq:4-29} and \eqref{eq:4-46},
\[
\widehat g_1
=-\ell+\eta H+\mu_1H =-q+(1+\eta)H =-q+d_2H.
\]
After the second shear,
\[
\widehat g_2
=-q+d_2H-d_2\mu_2q =-(1+d_2\mu_2)q+d_2H.
\]
Since \(H=k-(\mu_2(T)-\mu_2)q\), we obtain
\[
\widehat g_2
=-(1+d_2\mu_2(T))q+d_2k =-d_3q+d_2k.
\]
Applying the third shear gives
\[
\widehat g_3
=\widehat g_2+\theta_Nd_3\mu_3k =-d_3q+(d_2+\theta_Nd_3\mu_3)k.
\]
Applying \eqref{eq:4-23} successively to the three velocity gradients gives \eqref{eq:4-55}. By \eqref{eq:4-8} and \eqref{eq:4-20},
\[
(\omega_{v_3}-\omega_v)\circ X
=-\Lambda\sum_{i=1}^3\alpha_iV_i =\Lambda(V_1-V_2+\theta_NV_3).
\]
Finally, using \eqref{eq:4-50} and
\[
K_2\cdot JK_3=-1,\qquad K_3\cdot JK_3=0,
\]
we obtain \eqref{eq:4-57}.
\end{proof}

\subsection{Amplitude estimates before the central time}

We first give a comparison lemma for the amplitude equations.

\begin{lemma}[Comparison estimates]\label{lem:4-2}
Suppose that
\begin{equation}\label{eq:4-58}
\mu'=aV,\quad
V'=f\mu,\quad
\mu(0)=0,\quad V(0)>0,
\end{equation}
where \(a>0\) and \(f\ge0\). Then \(\mu\) and \(V\) are nonnegative and nondecreasing. Suppose that on some interval there exists \(M>0\) such that
\begin{equation}\label{eq:4-59}
\frac cM\le a\le\frac CM,\qquad
cM\le f\le CM.
\end{equation}
Then, once one unit of time has elapsed in this interval,
\begin{equation}\label{eq:4-60}
M\mu\asymp V,\qquad
(\log V)'\asymp1,\qquad
(\log\mu)'\asymp1.
\end{equation}
\end{lemma}

\begin{proof}
By \eqref{eq:4-58},
\[
\mu(\sigma)=\int_0^\sigma aV\dd \tau,
\qquad
V(\sigma)=V(0)+\int_0^\sigma f\mu\dd \tau.
\]
By continuity, \(\mu\ge0\) and \(V\ge V(0)>0\). Hence both functions are nondecreasing. Set \(Z=\frac{M\mu}{V}\). Then
\[
Z'
=\frac{M\mu'}V-\frac{M\mu V'}{V^2} =Ma-\frac fM Z^2.
\]
By \eqref{eq:4-59},
\begin{equation}\label{eq:4-61}
c-CZ^2\le Z'\le C-cZ^2.
\end{equation}
Translating the left endpoint to zero and comparing with the solutions of the corresponding scalar equations gives
\[
\sqrt{\frac cC}\tanh(\sqrt{cC}\,\sigma)
\le Z(\sigma)
\le\sqrt{\frac Cc}\coth(\sqrt{cC}\,\sigma).
\]
Thus for \(\sigma\ge1\), \(c_1\le Z\le C_1\), and hence \(M\mu\asymp V\). Since
\[
(\log V)'=\frac fM Z,\qquad
(\log\mu)'=\frac{Ma}Z,
\]
we obtain \eqref{eq:4-60}.
\end{proof}

Write
\[
w=T-\sigma,\qquad 0\le\sigma\le T.
\]

\begin{proposition}[Estimates before the central time]\label{prop:4-9}
For sufficiently large \(E\), the terminal conditions in \eqref{eq:4-51}--\eqref{eq:4-53} uniquely determine the three initial fluxes, and
\[
V_1(0)>0,\qquad V_2(0)>0,\qquad V_3(0)>0.
\]
On \(0\le\sigma\le T\), we have
\begin{equation}\label{eq:4-62}
q_2\ge0,\qquad k_2>0,
\end{equation}
and
\begin{equation}\label{eq:4-63}
\mu_2(T)\asymp N,\qquad d_3\asymp N.
\end{equation}
There exists a constant \(0<c_0<1/8\), independent of \(E\) and \(T\), such that
\begin{equation}\label{eq:4-64}
\sup_{0\le\sigma\le T-c_0E}
\sum_{i=1}^3(\mu_i+V_i)
\le CNe^{-cE}.
\end{equation}
Moreover, for \(0\le w\le1\),
\begin{equation}\label{eq:4-65}
0\le\mu_3(T-w)\le\frac C{1+Nw}.
\end{equation}
\end{proposition}

\begin{proof}
By \eqref{eq:4-39}, we may choose \(c_0\) so small that for \(0\le w\le3c_0E\) we have
\begin{equation}\label{eq:4-66}
|\ell|+|H|\le C,\qquad H_2\ge c.
\end{equation}

\proofstep{The first shear.}By \eqref{eq:4-31} and \eqref{eq:4-37}, \(H_2>0\) at every step. By Lemma~\ref{lem:4-2}, for any \(V_1(0)>0\),
\[
\mu_1(T)>0.
\]
By linearity of \eqref{eq:4-51}, there is a unique \(V_1(0)>0\) such that \(\mu_1(T)=1\). By \eqref{eq:4-36} and \eqref{eq:4-66},
\[
|H|^{-2}\asymp1,\qquad
\gamma H_2\asymp1.
\]
Applying Lemma~\ref{lem:4-2} to \eqref{eq:4-51} with \(M=1\) gives, for \(0\le w\le2c_0E\),
\[
V_1\asymp\mu_1,\qquad
c\le(\log\mu_1)'\le C.
\]
Integrating from \(T-w\) to \(T\) and using \(\mu_1(T)=1\), we obtain
\begin{equation}\label{eq:4-67}
e^{-Cw}\le\mu_1(T-w)\le e^{-cw}.
\end{equation}
Hence
\begin{equation}\label{eq:4-68}
1-\mu_1(T-w)\asymp\min\{w,1\}.
\end{equation}
For \(w\ge2c_0E\), monotonicity gives
\[
1-\mu_1(T-w)
\ge1-e^{-2cc_0E}.
\]
Thus \eqref{eq:4-68} holds for \(0\le w\le T\). By \eqref{eq:4-46},
\begin{equation}\label{eq:4-69}
q_2=\ell_2+(1-\mu_1)H_2.
\end{equation}
At subsequent steps, \eqref{eq:4-37} gives \(q_2\ge0\). At the first step, \eqref{eq:4-28} and \eqref{eq:4-31} give
\[
|\ell_2(T-w)|
\le CG^{-3}\min\{w,1\}.
\]
Since \(H_2\ge1/2\), it follows from \eqref{eq:4-68} and \eqref{eq:4-69} that
\[
q_2
\ge(c-CG^{-3})\min\{w,1\}\ge0.
\]
Thus \(q_2\ge0\) at every step. For \(0\le w\le2c_0E\), \eqref{eq:4-49} and \eqref{eq:4-66} give
\[
1=|\det(q,H)|\le |q||H|.
\]
Combining this with \eqref{eq:4-46} and \eqref{eq:4-68} yields
\begin{equation}\label{eq:4-70}
|q|\asymp1,\qquad
c\min\{w,1\}\le q_2\le C.
\end{equation}

\proofstep{The second shear.}By \eqref{eq:4-35} and \eqref{eq:4-47}, \(\frac12\le d_2\le\frac32\), so
\[
\gamma d_2q_2\ge0.
\]
As for the first shear, there is a unique \(V_2(0)>0\) such that \(V_2(T)=N\). For \(1\le w\le2c_0E\), \eqref{eq:4-70} gives
\[
|q|^{-2}\asymp1,\qquad
\gamma d_2q_2\asymp1.
\]
Applying Lemma~\ref{lem:4-2} to \eqref{eq:4-52} gives, for \(1\le w\le2c_0E-1\),
\begin{equation}\label{eq:4-71}
\mu_2\asymp V_2,\qquad
(\log V_2)'\asymp1.
\end{equation}
For \(0\le w\le1\), \eqref{eq:4-52} and \eqref{eq:4-70} give
\[
0\le(\mu_2+V_2)'
\le C(\mu_2+V_2).
\]
Thus
\[
N
\le(\mu_2+V_2)(T) \le e^C(\mu_2+V_2)(T-1) \le CV_2(T-1).
\]
By monotonicity and \eqref{eq:4-71},
\begin{equation}\label{eq:4-72}
\mu_2\asymp V_2\asymp N,
\qquad 0\le w\le1.
\end{equation}
In particular,
\[
\mu_2(T)\asymp N,\qquad
d_3=1+\mu_2(T)d_2\asymp N.
\]
Set
\begin{equation}\label{eq:4-73}
b(\sigma)=\mu_2(T)-\mu_2(\sigma).
\end{equation}
For \(0\le w\le1\), \eqref{eq:4-52} gives
\[
b(T-w)
=\int_{T-w}^T\frac{V_2}{|q|^2}\dd \sigma \asymp Nw.
\]
For \(w\ge1\), monotonicity gives
\[
cN\le b(T-1)\le b(T-w)\le\mu_2(T)\le CN.
\]
Hence
\begin{equation}\label{eq:4-74}
b(T-w)\asymp N\min\{w,1\}.
\end{equation}

\proofstep{The third shear.}By \eqref{eq:4-46} and \eqref{eq:4-73},
\begin{equation}\label{eq:4-75}
k=H+bq.
\end{equation}
Since \(b\ge0\) and \(q_2\ge0\), we have
\[
k_2=H_2+bq_2\ge H_2>0.
\]
Hence there is a unique \(V_3(0)>0\) such that \(V_3(T)=N\). For \(0\le w\le2c_0E\), \eqref{eq:4-49} and \eqref{eq:4-75} give
\[
1=|\det(q,k)|\le|q||k|,
\qquad
b=|\det(k,H)|\le|k||H|.
\]
Combining these bounds with \eqref{eq:4-66} and \eqref{eq:4-70} yields
\begin{equation}\label{eq:4-76}
|k|^2\asymp1+b^2.
\end{equation}
In particular, for \(1\le w\le2c_0E\),
\[
|k|^2\asymp N^2,\qquad
k_2\asymp N.
\]
Hence
\[
|k|^{-2}\asymp N^{-2},\qquad
\gamma d_3k_2\asymp N^2.
\]
Applying Lemma~\ref{lem:4-2} to \eqref{eq:4-53} with \(M=N^2\) gives, for \(1\le w\le2c_0E-1\),
\begin{equation}\label{eq:4-77}
N^2\mu_3\asymp V_3,\qquad
(\log V_3)'\asymp1.
\end{equation}
Integrating from \(T-c_0E\) to \(T-1\) and using \eqref{eq:4-67}, \eqref{eq:4-71} and \eqref{eq:4-77}, we obtain
\[
V_1(T-c_0E)\le Ce^{-cE},\quad V_2(T-c_0E)\le CNe^{-cE},\quad V_3(T-c_0E)\le CNe^{-cE}.
\]
The comparison estimates for the three amplitudes and fluxes, together with monotonicity, now give \eqref{eq:4-64}. Finally, by \eqref{eq:4-77},
\[
\mu_3(T-1)\le\frac CN.
\]
For \(0\le w\le1\), we use \eqref{eq:4-74}, \eqref{eq:4-76} and \(V_3\le N\) to obtain
\[
\begin{aligned}
\mu_3(T-w)
&=\mu_3(T-1)
+\int_{T-1}^{T-w}\frac{V_3}{|k|^2}\dd \sigma\\
&\le\frac CN+C\int_w^1\frac N{1+N^2u^2}\dd u \le\frac C{1+Nw}.
\end{aligned}
\]
\end{proof}

\subsection{Amplification after the central time}

Near \(T\), introduce the time variable
\begin{equation}\label{eq:4-78}
\xi=N(\sigma-T).
\end{equation}
We write \(f\) for \(f(T+\xi/N)\) and set
\[
\varepsilon_\xi
=\left(\frac{|\xi|}{N}\right)^{4/5}.
\]

\begin{lemma}[Estimates near the central time]\label{lem:4-3}
For \(|\xi|\le2S\), we have
\begin{equation}\label{eq:4-79}
q=e_1+O(\varepsilon_\xi),
\end{equation}
\begin{equation}\label{eq:4-80}
\begin{cases}
V_2=N+O(|\xi|\varepsilon_\xi),\qquad
b=-\xi+O(|\xi|\varepsilon_\xi),\\
k=e_2-\xi e_1
+O\big((1+|\xi|)\varepsilon_\xi\big).
\end{cases}
\end{equation}
In particular,
\begin{equation}\label{eq:4-81}
k_2=1+O(N^{-2/25}),
\qquad
|k|^2=(1+\xi^2)(1+O(\varepsilon_\xi)).
\end{equation}
\end{lemma}

\begin{proof}
By \eqref{eq:4-39},
\[
|\ell-e_1|+|H-e_2|
\le C\left(\frac{|\xi|}{NE}\right)^{4/5}
\le C\varepsilon_\xi.
\]
By \eqref{eq:4-51} and \eqref{eq:4-67},
\[
\mu_1(T)=1,\qquad V_1(T)\asymp1.
\]
The coefficients of \eqref{eq:4-51} are uniformly bounded for \(|\xi|\le2S\). Hence
\[
|\mu_1-1|+|V_1-V_1(T)|
\le C\frac{|\xi|}{N}.
\]
By \eqref{eq:4-46},
\[
|q-e_1|
\le|\ell-e_1|+|1-\mu_1||H| \le C\varepsilon_\xi.
\]
Thus
\begin{equation}\label{eq:4-82}
|q|^2=1+O(\varepsilon_\xi).
\end{equation}
By \eqref{eq:4-52},
\[
\partial_\xi\mu_2=\frac{V_2}{N|q|^2},\quad
\partial_\xi V_2
=\frac{\gamma d_2}{N}q_2\mu_2.
\]
Assume first that \(|V_2|\le2N\). Then \(|\partial_\xi\mu_2|\le C\). Together with \eqref{eq:4-63}, this gives
\[
|\mu_2-\mu_2(T)|\le C|\xi|,
\qquad |\mu_2|\le CN.
\]
By \eqref{eq:4-79},
\[
|\partial_\xi V_2|\le C\varepsilon_\xi.
\]
Integrating and using \(V_2(T)=N\), we obtain
\[
|V_2-N|
\le C|\xi|\varepsilon_\xi=o(N).
\]
By continuity, these estimates hold throughout \(|\xi|\le2S\). By \eqref{eq:4-73} and \eqref{eq:4-82},
\[
\partial_\xi b
=-\frac{V_2}{N|q|^2}
=-1+O(\varepsilon_\xi).
\]
Since \(b(T)=0\), we obtain
\[
b=-\xi+O(|\xi|\varepsilon_\xi).
\]
Substituting into \eqref{eq:4-75} gives
\[
k
=H+bq =e_2-\xi e_1
+O\big((1+|\xi|)\varepsilon_\xi\big).
\]
With \(S=N^{2/5}\), we have
\[
\sup_{|\xi|\le2S}
(1+|\xi|)\varepsilon_\xi
\le C S\left(\frac SN\right)^{4/5} =CN^{-2/25}.
\]
Hence
\[
k_2=1+O(N^{-2/25}).
\]
Moreover, since
\[
\frac{1+|\xi|}{\sqrt{1+\xi^2}}\le\sqrt2,
\]
we have
\[
|k|^2=(1+\xi^2)(1+O(\varepsilon_\xi)).
\]
\end{proof}

\begin{lemma}[Growth of the third shear]\label{lem:4-4}
For sufficiently large \(E\),
\begin{equation}\label{eq:4-83}
\mu_3(T)\asymp1.
\end{equation}
For \(0\le\xi\le2S\), we have
\begin{equation}\label{eq:4-84}
\mu_3\asymp1,\qquad
V_3=N+O(\xi),
\end{equation}
and
\begin{equation}\label{eq:4-85}
c\le\partial_\xi(V_3-V_2)\le C.
\end{equation}
\end{lemma}

\begin{proof}
By \eqref{eq:4-53},
\begin{equation}\label{eq:4-86}
\partial_\xi\mu_3
=\frac{V_3}{N|k|^2},\quad
\partial_\xi V_3
=\frac{\gamma d_3}{N}k_2\mu_3.
\end{equation}
For \(-2S\le\xi\le0\), \eqref{eq:4-65} gives
\[
0\le\mu_3\le\frac C{1+|\xi|}.
\]
Together with \eqref{eq:4-63} and \eqref{eq:4-81}, this yields
\[
0\le\partial_\xi V_3
\le\frac C{1+|\xi|}.
\]
Integrating from \(\xi\) to zero and using \(V_3(T)=N\), we obtain
\[
0\le N-V_3
\le C\log(1+|\xi|).
\]
In particular, for \(-1\le\xi\le0\),
\[
V_3\ge\frac N2,\qquad |k|^2\le C.
\]
Hence
\[
\mu_3(T)
\ge\mu_3(T)-\mu_3(T-1/N) =\int_{-1}^0\frac{V_3}{N|k|^2}\dd \xi \ge c.
\]
The upper bound follows from \eqref{eq:4-65}, proving \eqref{eq:4-83}.

For \(0\le\xi\le2S\), \eqref{eq:4-81} gives
\[
k_2\ge\frac12.
\]
Hence \(\mu_3\) and \(V_3\) are nondecreasing.

Assuming first that \(V_3\le2N\), we obtain from \eqref{eq:4-81} and \eqref{eq:4-86}
\[
\mu_3
\le\mu_3(T)
+C\int_0^\xi\frac{\mathrm du}{1+u^2} \le C.
\]
Thus
\[
0\le V_3-N
=\int_0^\xi
\frac{\gamma d_3}{N}k_2\mu_3\dd u
\le C\xi.
\]
Since \(S=o(N)\), these bounds hold throughout \(0\le\xi\le2S\). Finally, by \eqref{eq:4-52} and \eqref{eq:4-86},
\begin{equation}\label{eq:4-87}
\partial_\xi(V_3-V_2)
=\frac\gamma N
\left(d_3k_2\mu_3-d_2q_2\mu_2\right).
\end{equation}
By \eqref{eq:4-63}, \eqref{eq:4-81} and \eqref{eq:4-84},
\[
\frac{\gamma d_3}N k_2\mu_3\asymp1.
\]
On the other hand, by \eqref{eq:4-79},
\[
\left|\frac{\gamma d_2}Nq_2\mu_2\right|
\le C\varepsilon_\xi=o(1).
\]
Substituting these estimates into \eqref{eq:4-87} proves \eqref{eq:4-85}.
\end{proof}

We now give the main amplification estimates of this section.

\begin{proposition}[Amplification after the central time]\label{prop:4-10}
For sufficiently large \(E\), on the interval
\begin{equation}\label{eq:4-88}
T+\frac SN\le\sigma\le T+\frac{2S}N
\end{equation}
we have
\begin{equation}\label{eq:4-89}
-(\widehat g_3)_1\asymp NS,\quad
(\widehat g_3)_2\asymp N,\quad
|\widehat A_3|\le C\frac NS,
\end{equation}
and
\begin{equation}\label{eq:4-90}
(\omega_{v_3}-\omega_v)\circ X
\asymp\Lambda S.
\end{equation}
\end{proposition}

\begin{proof}
By \eqref{eq:4-85} and the identity \(V_2(T)=V_3(T)=N\), integration from zero to \(\xi\) gives
\begin{equation}\label{eq:4-91}
c\xi\le V_3-V_2\le C\xi.
\end{equation}
For \(S\le\xi\le2S\),
\[
V_3-V_2\asymp S.
\]
By \eqref{eq:4-40} and \eqref{eq:4-84},
\[
(1-\theta_N)V_3
=2N^{-3/4}V_3
\le CN^{1/4}.
\]
Since \(N^{1/4}=o(S)\), we have
\[
V_1-V_2+\theta_NV_3
=V_1+(V_3-V_2)-(1-\theta_N)V_3 \asymp S.
\]
Together with \eqref{eq:4-56}, this proves \eqref{eq:4-90}.

We next estimate the density gradient. For \(S\le\xi\le2S\), \eqref{eq:4-79}--\eqref{eq:4-81} give
\[
q_1=1+o(1),\qquad q_2=o(1),
\qquad
k_1=-(1+o(1))\xi,\qquad k_2=1+o(1).
\]
By \eqref{eq:4-54},
\[
\begin{aligned}
\frac{-(\widehat g_3)_1}{d_3\xi}
&=\frac{q_1}{\xi}
-\left(\frac{d_2}{d_3}+\theta_N\mu_3\right)
\frac{k_1}{\xi},\\
\frac{(\widehat g_3)_2}{d_3}
&=-q_2+
\left(\frac{d_2}{d_3}+\theta_N\mu_3\right)k_2.
\end{aligned}
\]
By \eqref{eq:4-47}, \eqref{eq:4-63} and \eqref{eq:4-84},
\[
\frac{d_2}{d_3}=O(N^{-1}),
\qquad
\theta_N\mu_3\asymp1.
\]
Thus
\[
\frac{-(\widehat g_3)_1}{d_3\xi}\asymp1,
\qquad
\frac{(\widehat g_3)_2}{d_3}\asymp1.
\]
Since \(d_3\asymp N\), we obtain
\[
-(\widehat g_3)_1\asymp NS,
\qquad
(\widehat g_3)_2\asymp N.
\]
Finally, we estimate the velocity gradient. By \eqref{eq:4-49}, \(\det(q,k)=1\). For the orthogonal projections
\[
\Pi_q=\frac{q\otimes q}{|q|^2},
\qquad
\Pi_k=\frac{k\otimes k}{|k|^2},
\]
the Euclidean operator norm satisfies
\begin{equation}\label{eq:4-92}
\|\Pi_q-\Pi_k\|
=\sqrt{1-\frac{(q\cdot k)^2}{|q|^2|k|^2}} =\frac{|\det(q,k)|}{|q||k|} =\frac1{|q||k|}.
\end{equation}
Indeed, in the orthonormal basis \(\frac q{|q|},\, \frac{Jq}{|q|}\), write
\[
\frac k{|k|}
=\cos\varphi\frac q{|q|}
+\sin\varphi\frac{Jq}{|q|}.
\]
Then
\[
\Pi_q-\Pi_k
=
\begin{pmatrix}
\sin^2\varphi&-\sin\varphi\cos\varphi\\
-\sin\varphi\cos\varphi&-\sin^2\varphi
\end{pmatrix}.
\]
The eigenvalues are \(\pm|\sin\varphi|\), proving \eqref{eq:4-92}. By \eqref{eq:4-79} and \eqref{eq:4-81},
\[
|q|\asymp1,\qquad |k|\asymp S.
\]
Hence
\[
\|\Pi_q-\Pi_k\|\le\frac CS.
\]
We rewrite \eqref{eq:4-55} as
\[
\widehat A_3
=\widehat A-V_1J\Pi_H +(V_2-\theta_NV_3)J\Pi_q +\theta_NV_3J(\Pi_q-\Pi_k).
\]
Thus
\[
|\widehat A_3|
\le C\left(1+S+\frac NS\right) \le C\frac NS.
\]
In the last step we used \(S^2=N^{4/5}\le N\).
\end{proof}

\subsection{The new central time and the iteration scales}

We choose a new central time in the amplification interval so that the transported covectors satisfy the sign conditions at all earlier times. By \eqref{eq:4-62} and \eqref{eq:4-81},
\[
k_2>0,\qquad
0\le\sigma\le T+\frac{2S}{N}.
\]
Define
\begin{equation}\label{eq:4-93}
f(\sigma)=\frac{q_2(\sigma)}{k_2(\sigma)}
-\theta_N\mu_3(\sigma).
\end{equation}

\begin{proposition}[Location of the new central time]\label{prop:4-11}
There exists a constant \(c>0\), independent of \(E\) and \(T\), such that
\begin{equation}\label{eq:4-94}
f(\sigma)-f\left(T+\frac{7S}{4N}\right)
\ge\frac cS
\end{equation}
for every \(0\le\sigma\le T+\frac{5S}{4N}\).
\end{proposition}

\begin{proof}
Set
\[
\sigma_1=T+\frac{5S}{4N},
\qquad
\sigma_2=T+\frac{7S}{4N}.
\]
By \eqref{eq:4-81}, \eqref{eq:4-84} and \eqref{eq:4-86},
\begin{equation}\label{eq:4-95}
\mu_3(\sigma_2)-\mu_3(\sigma_1)
=\int_{5S/4}^{7S/4}
\frac{V_3}{N|k|^2}\dd \xi \ge c\int_{5S/4}^{7S/4}
\frac{\mathrm d\xi}{1+\xi^2} \ge\frac{c_1}S.
\end{equation}
For \(0\le\sigma\le T\), \eqref{eq:4-62} gives
\[
\frac{q_2}{k_2}\ge0.
\]
For \(T\le\sigma\le\sigma_2\), \eqref{eq:4-79} and \eqref{eq:4-81} give
\begin{equation}\label{eq:4-96}
\left|\frac{q_2}{k_2}\right|
\le C\left(\frac SN\right)^{4/5} =CN^{-12/25} =o(S^{-1}).
\end{equation}
Since \(\mu_3\) is nondecreasing on the whole interval and \(\theta_N\ge1/2\), for every \(\sigma\le\sigma_1\) we have
\[
\begin{aligned}
f(\sigma)-f(\sigma_2)
&\ge\theta_N
\big(\mu_3(\sigma_2)-\mu_3(\sigma_1)\big)
-2CN^{-12/25}\\
&\ge\frac{c_1}{2S}-2CN^{-12/25} \ge\frac{c_1}{4S}.
\end{aligned}
\]
\end{proof}

Let \(\sigma_*\) be a minimum point of \(f\) on \([0,\sigma_2]\). By \eqref{eq:4-94},
\begin{equation}\label{eq:4-97}
T+\frac{5S}{4N}
<\sigma_*
\le T+\frac{7S}{4N}.
\end{equation}
Let \(t_+\) be the corresponding physical time, so that \(\sigma(t_+)=\sigma_*\).

\begin{proposition}[Signs of the new transported covectors]\label{prop:4-12}
Define the new transported covectors by
\begin{equation}\label{eq:4-98}
(\ell_+,H_+)
=\widehat F_3(\sigma)^{-\top}
\widehat F_3(\sigma_*)^\top.
\end{equation}
Then for \(0\le\sigma\le\sigma_*\),
\begin{equation}\label{eq:4-99}
(\ell_+)_2\ge0,\qquad
(H_+)_2>0.
\end{equation}
\end{proposition}

\begin{proof}
In view of \eqref{eq:4-57}, set
\[
Q=\widehat F_3^{-\top}K_2
=q-\theta_N\mu_3k.
\]
Then
\[
\widehat F_3^{-\top}K_3=k,
\]
and by \eqref{eq:4-49},
\[
\det(Q,k)=1.
\]
Thus
\begin{equation}\label{eq:4-100}
\frac{Q_2}{k_2}
=\frac{q_2}{k_2}-\theta_N\mu_3
=f(\sigma).
\end{equation}
A subscript \(*\) denotes evaluation at \(\sigma_*\). Since \(\det(Q_*,k_*)=1\),
\[
e_1=k_{2,*}Q_*-Q_{2,*}k_*.
\]
Transporting this identity from \(\sigma_*\) to \(\sigma\) gives
\[
\ell_+=k_{2,*}Q-Q_{2,*}k.
\]
Hence
\begin{equation}\label{eq:4-101}
\begin{aligned}
(\ell_+)_2
&=k_{2,*}Q_2-Q_{2,*}k_2\\
&=k_{2,*}k_2
\left(
\frac{Q_2}{k_2}-\frac{Q_{2,*}}{k_{2,*}}
\right)\\
&=k_{2,*}k_2
\big(f(\sigma)-f(\sigma_*)\big) \ge0.
\end{aligned}
\end{equation}
Similarly, transporting the identity
\[
k_*=k_{1,*}e_1+k_{2,*}e_2,
\]
to \(\sigma\) gives
\[
k=k_{1,*}\ell_++k_{2,*}H_+.
\]
Thus
\[
(H_+)_2
=\frac{k_2-k_{1,*}(\ell_+)_2}{k_{2,*}}.
\]
By \eqref{eq:4-80}, \eqref{eq:4-81} and \eqref{eq:4-97},
\[
k_{1,*}<0,\qquad k_{2,*}>0.
\]
Together with \eqref{eq:4-101} and \(k_2>0\), this gives
\[
(H_+)_2>0.
\]
\end{proof}

We now determine the time scale for the next step. Define
\begin{equation}\label{eq:4-102}
\begin{cases}
\displaystyle
\Lambda_+^2=-\Lambda^2
(\widehat g_3(\sigma_*))_1,\qquad
\displaystyle
\sigma_+(t)
=\Lambda_+\int_0^t\sqrt{h(\tau)}\dd \tau,\\[6pt]
\displaystyle
T_+=\sigma_+(t_+),\qquad
\displaystyle
E_+=a_0\frac{\Lambda_+}{\Lambda}\frac SN,
\end{cases}
\end{equation}
where \(a_0\in(0,1)\) is a sufficiently small fixed constant.

\begin{proposition}[Scales for the next step]\label{prop:4-13}
For sufficiently large \(E\),
\begin{equation}\label{eq:4-103}
\frac{\Lambda_+}{\Lambda}\asymp E^{14},
\qquad
E_+\asymp E^2,
\end{equation}
and
\begin{equation}\label{eq:4-104}
\frac{E_+/\Lambda_+}{E/\Lambda}
=a_0E^{-13}.
\end{equation}
On the new time interval
\begin{equation}\label{eq:4-105}
|\sigma_+-T_+|\le\frac{E_+}2
\end{equation}
the solution of the principal shear equations satisfies
\begin{equation}\label{eq:4-106}
\omega_{v_3}\circ X\ge c\Lambda S,
\qquad
|g_3|\ge c\Lambda^2NS.
\end{equation}
After normalization, the new deformation gradient and density gradient satisfy the iteration hypotheses \eqref{eq:4-35}--\eqref{eq:4-38}.
\end{proposition}

\begin{proof}
By \eqref{eq:4-89} and \eqref{eq:4-97},
\[
-(\widehat g_3(\sigma_*))_1\asymp NS.
\]
Hence
\[
\frac{\Lambda_+}{\Lambda}
\asymp\sqrt{NS}.
\]
By \eqref{eq:4-34}, \(N=E^{20},\qquad S=E^8\), so
\[
\frac{\Lambda_+}{\Lambda}
\asymp E^{14}.
\]
Thus
\[
E_+
=a_0\frac{\Lambda_+}{\Lambda}\frac SN \asymp a_0E^{14}E^{-12} \asymp E^2.
\]
Moreover,
\[
\frac{E_+/\Lambda_+}{E/\Lambda}
=a_0\frac S{NE}
=a_0E^{-13}.
\]
This proves \eqref{eq:4-103} and \eqref{eq:4-104}. By \eqref{eq:4-19} and \eqref{eq:4-102},
\[
\sigma_+(t)=\frac{\Lambda_+}{\Lambda}\sigma(t).
\]
Thus on \eqref{eq:4-105},
\[
|\sigma-\sigma_*|
=\frac{\Lambda}{\Lambda_+}
|\sigma_+-T_+| \le\frac{a_0S}{2N}.
\]
Combining this with \eqref{eq:4-97} and taking \(a_0<1/2\), we obtain
\begin{equation}\label{eq:4-107}
T+\frac SN<\sigma<T+\frac{2S}N.
\end{equation}
Hence the new interval lies in the amplification interval \eqref{eq:4-88}. By \eqref{eq:4-20} and \eqref{eq:4-36},
\[
|g_3|
=\Lambda^2|D^\top\widehat g_3|
\ge c\Lambda^2|\widehat g_3|.
\]
Together with \eqref{eq:4-89}, this gives
\[
|g_3|\ge c\Lambda^2NS.
\]
By \eqref{eq:2-21} and \eqref{eq:4-20},
\[
|\omega_v\circ X|
\le C|A| \le C\Lambda|\widehat A| \le C\Lambda.
\]
Combining this with \eqref{eq:4-90} gives, for sufficiently large \(E\),
\[
\omega_{v_3}\circ X
\ge c\Lambda S-C\Lambda
\ge c_1\Lambda S.
\]
This proves \eqref{eq:4-106}.

We verify the iteration hypotheses. By \eqref{eq:4-102}, the new normalized density gradient is
\[
\widehat g_+
=\frac{\Lambda^2}{\Lambda_+^2}\widehat g_3.
\]
Thus at the new central time,
\[
\widehat g_+(T_+)=-e_1+\eta_+e_2,
\]
where
\begin{equation}\label{eq:4-108}
|\eta_+|
=\frac{|(\widehat g_3(\sigma_*))_2|}
{|(\widehat g_3(\sigma_*))_1|} \le\frac CS\le\frac12.
\end{equation}
By \eqref{eq:4-99}, the new covectors satisfy
\[
(\ell_+)_2\ge0,\qquad (H_+)_2>0.
\]
By \eqref{eq:4-102} and \(\sigma_*>T\),
\[
\frac{T_+}{E_+}
=\frac{\sigma_*N}{a_0S}
\ge\frac{EN}{2a_0S}>\frac12.
\]
Since
\[
\frac{E_+}{\Lambda_+}
=a_0\frac S{\Lambda N},
\]
we have \(\Lambda_+\ge cE_+\). The new normalized velocity gradient satisfies
\[
\widehat A_+
=\frac{\Lambda}{\Lambda_+}\widehat A_3.
\]
By \eqref{eq:4-89},
\[
E_+|\widehat A_+|
\le CE_+\frac{\Lambda}{\Lambda_+}\frac NS =Ca_0.
\]
Taking \(a_0\) sufficiently small gives
\begin{equation}\label{eq:4-109}
|\widehat A_+|\le E_+^{-1}.
\end{equation}
Finally, on the new time interval, \eqref{eq:4-38} gives
\[
\begin{aligned}
|D(\sigma)-D(\widetilde\sigma)|
&\le C_D
\left(\frac{|\sigma-\widetilde\sigma|}{E}\right)^{4/5}\\
&=C_D
\left(
\frac{E_+/\Lambda_+}{E/\Lambda}
\frac{|\sigma_+-\widetilde\sigma_+|}{E_+}
\right)^{4/5} \le C_D
\left(
\frac{|\sigma_+-\widetilde\sigma_+|}{E_+}
\right)^{4/5}.
\end{aligned}
\]
At the first step the same bound follows from \eqref{eq:4-31} and the same change of time variable. This verifies all the iteration hypotheses.
\end{proof}

\section{The three shears and lower bounds for the action}\label{sec:shear-action}

\subsection{The pressure Hessian in physical coordinates}

Let \(Y\) be the smooth three-dimensional flow of the exact solution at the start of the current step, with initial density \(\rho_0\). Fix the central trajectory of Section~\ref{sec:shears}. We use \eqref{eq:4-30} and \eqref{eq:4-31} at the first step and \eqref{eq:4-35}--\eqref{eq:4-38} at subsequent steps. Set
\begin{equation}\label{eq:5-1}
\sigma_f=T+\frac{2S}{N},
\qquad
\sigma(t_f)=\sigma_f.
\end{equation}
We work on \(0\le t\le t_f\le T_0\) and assume that the velocity along the central trajectory is uniformly bounded. In the meridional plane at a fixed azimuthal angle, we retain the notation of \eqref{eq:4-11},
\[
W=\frac{\partial(r,z)}{\partial(r_0,z_0)},
\qquad
F=C_rWC_{r_0}^{-1}.
\]
By \eqref{eq:2-20},
\begin{equation}\label{eq:5-2}
\det W=\frac{r_0}{r}.
\end{equation}
By \eqref{eq:4-17} and \eqref{eq:4-20},
\begin{equation}\label{eq:5-3}
\begin{aligned}
\widehat F
&=DF=R_B
\begin{pmatrix}
h^{-1/4}&0\\
0&h^{1/4}
\end{pmatrix}
\begin{pmatrix}
\sqrt h&0\\
0&1
\end{pmatrix}
WC_{r_0}^{-1}\\
&=h^{1/4}R_BWC_{r_0}^{-1}.
\end{aligned}
\end{equation}
Define
\begin{equation}\label{eq:5-4}
A_0=R_BW'W^{-1}R_B^\top,
\qquad
\lambda=(\log\sqrt h)'.
\end{equation}
As before, a prime denotes differentiation with respect to \(\sigma\).

\begin{proposition}[The normalized meridional velocity gradient]\label{prop:5-1}
The matrix \(A_0\) satisfies
\begin{equation}\label{eq:5-5}
\displaystyle
\widehat A=A_0+
R_B
\begin{pmatrix}
\lambda&0\\
0&0
\end{pmatrix}
R_B^\top,\qquad
\displaystyle
\operatorname{tr}A_0=-\lambda.
\end{equation}
Moreover,
\begin{equation}\label{eq:5-6}
|\widehat A-A_0|
\le\frac C{L\Lambda}.
\end{equation}
\end{proposition}

\begin{proof}
By \eqref{eq:4-11},
\[
F'=C_r'WC_{r_0}^{-1}
+C_rW'C_{r_0}^{-1}.
\]
Multiplying on the right by \(F^{-1}\) gives
\[
F'F^{-1}
=C_r'C_r^{-1}
+C_rW'W^{-1}C_r^{-1}.
\]
By \eqref{eq:4-20},
\[
\widehat A
=D(F'F^{-1})D^{-1} =DC_r'C_r^{-1}D^{-1}
+DC_rW'W^{-1}C_r^{-1}D^{-1}.
\]
Since
\[
DC_r=h^{1/4}R_B,
\qquad
C_r'C_r^{-1}
=
\begin{pmatrix}
\lambda&0\\
0&0
\end{pmatrix},
\]
we obtain
\[
\widehat A
=A_0+
R_B
\begin{pmatrix}
\lambda&0\\
0&0
\end{pmatrix}
R_B^\top.
\]
By \eqref{eq:5-2},
\[
\operatorname{tr}A_0
=\operatorname{tr}(W'W^{-1}) =(\log\det W)' =\left(\log\frac{r_0}r\right)' =-(\log\sqrt h)'=-\lambda.
\]
By \eqref{eq:2-7} and \eqref{eq:4-19},
\[
\lambda
=\frac1{\Lambda\sqrt h}
\frac{\mathrm d}{\mathrm dt}\log\frac rL =\frac{u^r}{r\Lambda\sqrt h}.
\]
The uniform velocity bound, together with \eqref{eq:3-79} at the first step and \eqref{eq:4-36} thereafter, gives
\[
|\lambda|\le\frac C{L\Lambda}.
\]
Together with \eqref{eq:5-5}, this proves \eqref{eq:5-6}.
\end{proof}

Write
\begin{equation}\label{eq:5-7}
\nabla_{r,z}=
\begin{pmatrix}
\partial_r\\
\partial_z
\end{pmatrix},
\qquad
\mathcal H=
\begin{pmatrix}
\partial_r^2p&\partial_r\partial_zp\\
\partial_r\partial_zp&\partial_z^2p
\end{pmatrix}.
\end{equation}
We evaluate all quantities along the central trajectory and write \(\rho_c=\rho_0(a_*)\).

\begin{proposition}[The pressure Hessian along the central trajectory]\label{prop:5-2}
Along the central trajectory,
\begin{equation}\label{eq:5-8}
\frac1{\rho_c^2}\nabla_{r,z}p
=h^{3/4}\gamma R_B^\top e_1,\qquad
\nabla_{r,z}\rho
=\Lambda^2h^{1/4}R_B^\top\widehat g.
\end{equation}
The meridional pressure Hessian satisfies
\begin{equation}\label{eq:5-9}
\frac{\mathcal H}{\rho_c}
=-\partial_t^2W\,W^{-1}
+\frac1{\rho_c^2}
\nabla_{r,z}p\otimes\nabla_{r,z}\rho.
\end{equation}
In the orthonormal basis \((e_r,e_z,e_\theta)\),
\begin{equation}\label{eq:5-10}
\nabla^2p=
\begin{pmatrix}
\mathcal H&0\\
0&\displaystyle\frac{\partial_rp}{r}
\end{pmatrix}.
\end{equation}
\end{proposition}

\begin{proof}
By \eqref{eq:2-8} and \eqref{eq:2-23},
\[
\frac1{\rho_c^2}\nabla_{r,z}p=C_rB,
\qquad
\nabla_{r,z}\rho=C_rg.
\]
By \eqref{eq:4-17},
\[
C_rD^\top=h^{1/4}R_B^\top.
\]
Also, by \eqref{eq:4-18} and \eqref{eq:4-20},
\[
D^{-\top}B=\sqrt h\,\gamma e_1,
\qquad
D^{-\top}g=\Lambda^2\widehat g.
\]
Hence
\[
C_rB
=C_rD^\top D^{-\top}B =h^{3/4}\gamma R_B^\top e_1,
\]
and similarly,
\[
C_rg=\Lambda^2h^{1/4}R_B^\top\widehat g.
\]
This proves \eqref{eq:5-8}. By \eqref{eq:2-1}, the particle trajectories in the meridional plane satisfy
\[
\frac{\mathrm d^2}{\mathrm dt^2}
\begin{pmatrix}r\\z\end{pmatrix}
=-\frac1\rho\nabla_{r,z}p.
\]
Differentiating with respect to \((r_0,z_0)\) gives
\[
\partial_t^2W
=\left(
-\frac1{\rho_c}\mathcal H
+\frac1{\rho_c^2}
\nabla_{r,z}p\otimes\nabla_{r,z}\rho
\right)W.
\]
Multiplying on the right by \(W^{-1}\) gives \eqref{eq:5-9}. Finally, by axisymmetry,
\[
\nabla p=\partial_rp\,e_r+\partial_zp\,e_z.
\]
Since
\[
\partial_\theta e_r=e_\theta,
\qquad
\partial_\theta e_z=0,
\]
we have
\[
\frac1r\partial_\theta(\nabla p)
=\frac{\partial_rp}{r}e_\theta.
\]
This proves \eqref{eq:5-10}.
\end{proof}

\subsection{Effect of a single shear on the action}

Consider a single shear as in Section~\ref{sec:shears}. In this subsection, \(\kappa,d,V\) denote the normalized covector, driving coefficient and flux, respectively. By \eqref{eq:4-22},
\begin{equation}\label{eq:5-11}
\mu'=\frac V{|\kappa|^2},\qquad
V'=\gamma d\kappa_2\mu.
\end{equation}
Set
\begin{equation}\label{eq:5-12}
N_K=C_{r_0}^{-1}(JK\otimes K)C_{r_0}.
\end{equation}
By \eqref{eq:4-3} and \eqref{eq:4-11}, the meridional deformation gradient after the shear is
\begin{equation}\label{eq:5-13}
W_*=W(I+\alpha\mu N_K).
\end{equation}
The corresponding normalized density gradient satisfies
\begin{equation}\label{eq:5-14}
\widehat g_*=\widehat g-\alpha d\mu\kappa.
\end{equation}
Define \(\nabla_{r,z}\rho_*\) and \(\mathcal H_*\) as in \eqref{eq:5-8} and \eqref{eq:5-9}, respectively, with
\[
\widehat g\mapsto\widehat g_*,\qquad W\mapsto W_*,
\qquad \nabla_{r,z}\rho\mapsto\nabla_{r,z}\rho_*.
\]
All other quantities along the trajectory remain fixed.

\begin{proposition}[Change in the pressure Hessian under one shear]\label{prop:5-3}
Set
\begin{equation}\label{eq:5-15}
M=\gamma d\mu\kappa_1
+2\mu'\kappa\cdot A_0J\kappa.
\end{equation}
Then
\begin{equation}\label{eq:5-16}
\frac{\mathcal H_*-\mathcal H}
{\rho_c\Lambda^2h}
=-\alpha R_B^\top M\Pi_\kappa R_B.
\end{equation}
The azimuthal component of the pressure Hessian is unchanged.
\end{proposition}

\begin{proof}
By \eqref{eq:5-12},
\[
N_K^2=0.
\]
Hence
\[
W_*^{-1}=(I-\alpha\mu N_K)W^{-1}.
\]
By \eqref{eq:5-3},
\[
WC_{r_0}^{-1}=h^{-1/4}R_B^\top\widehat F.
\]
Using \(\widehat FJK=J\widehat F^{-\top}K=J\kappa\), we obtain
\begin{equation}\label{eq:5-17}
WN_KW^{-1}
=R_B^\top\widehat F
(JK\otimes K)\widehat F^{-1}R_B =R_B^\top(J\kappa\otimes\kappa)R_B.
\end{equation}
Differentiating \eqref{eq:5-13} twice with respect to physical time gives
\[
\partial_t^2W_*
={}\partial_t^2W(I+\alpha\mu N_K) +2\alpha\dot\mu\,\partial_tW N_K
+\alpha\ddot\mu\,WN_K.
\]
Multiplying on the right by \(W_*^{-1}\) and using \(N_K^2=0\), we obtain
\begin{equation}\label{eq:5-18}
\partial_t^2W_*W_*^{-1}
-\partial_t^2WW^{-1} =\alpha\left(
\ddot\mu I+2\dot\mu\,\partial_tWW^{-1}
\right)WN_KW^{-1}.
\end{equation}
By \eqref{eq:4-19} and \eqref{eq:5-4}, \(\dot\mu=\Lambda\sqrt h\,\mu'\), and
\begin{equation}\label{eq:5-19}
\ddot\mu
=\Lambda\sqrt h
\frac{\mathrm d}{\mathrm d\sigma}
(\Lambda\sqrt h\,\mu') =\Lambda^2h(\mu''+\lambda\mu').
\end{equation}
By \eqref{eq:5-8} and \eqref{eq:5-14},
\begin{equation}\label{eq:5-20}
\frac1{\rho_c^2}\nabla_{r,z}p
\otimes
\big(\nabla_{r,z}\rho_*-\nabla_{r,z}\rho\big) =-\alpha\Lambda^2h\gamma d\mu
R_B^\top(e_1\otimes\kappa)R_B.
\end{equation}
Substituting \eqref{eq:5-17}--\eqref{eq:5-20} into \eqref{eq:5-9} gives
\begin{equation}\label{eq:5-21}
\frac{\mathcal H_*-\mathcal H}
{\rho_c\Lambda^2h}
=-\alpha R_B^\top(Z\otimes\kappa)R_B,
\end{equation}
where
\begin{equation}\label{eq:5-22}
Z=(\mu''+\lambda\mu')J\kappa
+2\mu'A_0J\kappa+\gamma d\mu e_1.
\end{equation}
We show that \(Z\) is parallel to \(\kappa\). By \eqref{eq:5-3},
\[
\kappa
=h^{-1/4}R_BW^{-\top}C_{r_0}^\top K.
\]
Since \(R_B\) is orthogonal,
\[
|\kappa|^2
=h^{-1/2}|W^{-\top}C_{r_0}^\top K|^2.
\]
Using
\[
(W^{-\top})'
=-(W'W^{-1})^\top W^{-\top},
\]
we obtain
\begin{equation}\label{eq:5-23}
(|\kappa|^2)'
=-\lambda|\kappa|^2
-2\kappa\cdot A_0\kappa.
\end{equation}
The vectors
\[
\frac{\kappa}{|\kappa|},
\qquad
\frac{J\kappa}{|\kappa|}
\]
form an orthonormal basis of the plane. Hence, by \eqref{eq:5-5},
\begin{equation}\label{eq:5-24}
J\kappa\cdot A_0J\kappa
=(\operatorname{tr}A_0)|\kappa|^2
-\kappa\cdot A_0\kappa =-\lambda|\kappa|^2-\kappa\cdot A_0\kappa.
\end{equation}
Taking the inner product of \eqref{eq:5-22} with \(J\kappa\) and using \eqref{eq:5-23} and \eqref{eq:5-24}, we obtain
\begin{equation}\label{eq:5-25}
\begin{aligned}
J\kappa\cdot Z
&=(\mu''+\lambda\mu')|\kappa|^2  +2\mu'J\kappa\cdot A_0J\kappa
-\gamma d\mu\kappa_2\\
&=\mu''|\kappa|^2
-\lambda\mu'|\kappa|^2  -2\mu'\kappa\cdot A_0\kappa
-\gamma d\mu\kappa_2\\
&=\mu''|\kappa|^2
+\mu'(|\kappa|^2)'
-\gamma d\mu\kappa_2\\
&=(\mu'|\kappa|^2)'
-\gamma d\mu\kappa_2 =V'-\gamma d\mu\kappa_2=0.
\end{aligned}
\end{equation}
The last equality follows from \eqref{eq:5-11}. Thus \(Z\) is parallel to \(\kappa\). By \eqref{eq:5-15} and \eqref{eq:5-22},
\[
\kappa\cdot Z
=2\mu'\kappa\cdot A_0J\kappa
+\gamma d\mu\kappa_1=M.
\]
Hence \(Z=\frac M{|\kappa|^2}\kappa\), and therefore
\[
Z\otimes\kappa=M\Pi_\kappa.
\]
Substitution into \eqref{eq:5-21} proves \eqref{eq:5-16}. The central trajectory and the pressure gradient are unchanged, so the azimuthal entry in \eqref{eq:5-10} is unchanged as well.
\end{proof}

\subsection{Coefficients in the action for the three shears}

We retain the notation of Section~\ref{sec:shears},
\[
\kappa_1=H,\qquad
\kappa_2=q,\qquad
\kappa_3=k,
\]
and
\begin{equation}\label{eq:5-26}
b=\mu_2(T)-\mu_2,\qquad
k=H+bq.
\end{equation}
By \eqref{eq:5-13} and \eqref{eq:5-17}, a single shear changes the normalized meridional velocity gradient by
\begin{equation}\label{eq:5-27}
A_{0,*}-A_0
=R_B(W_*'W_*^{-1}-W'W^{-1})R_B^\top =\alpha\mu'J\kappa\otimes\kappa.
\end{equation}
The normalized meridional velocity gradients before the second and third shears are, respectively,
\[
A_0-\mu_1'JH\otimes H,
\qquad
A_0-\mu_1'JH\otimes H
+\mu_2'Jq\otimes q.
\]
Here \(A_0\) always denotes the normalized meridional velocity gradient at the start of the current step.

\begin{proposition}[Contributions of the three shears]\label{prop:5-4}
Define
\begin{equation}\label{eq:5-28}
\begin{aligned}
M_1={}&\gamma\mu_1H_1
+2\mu_1'H\cdot A_0JH,\\
M_2={}&\gamma d_2\mu_2q_1
+2\mu_2'(\mu_1'+q\cdot A_0Jq),\\
M_3={}&\gamma d_3\mu_3k_1 +2\mu_3'
(k\cdot A_0Jk+\mu_1'b^2-\mu_2').
\end{aligned}
\end{equation}
Then the pressure Hessian after the three shears satisfies
\begin{equation}\label{eq:5-29}
\frac{\mathcal H_3-\mathcal H}
{\rho_c\Lambda^2h}
=R_B^\top\big(
M_1\Pi_H-M_2\Pi_q +\theta_NM_3\Pi_k
\big)R_B.
\end{equation}
\end{proposition}

\begin{proof}
For \(x,y\in\R^2\),
\begin{equation}\label{eq:5-30}
x\cdot(Jy\otimes y)Jx
=(x\cdot Jy)(y\cdot Jx) =-\det(x,y)^2.
\end{equation}
For the first shear, \eqref{eq:4-47} and \eqref{eq:5-15} give
\[
M_1=\gamma\mu_1H_1
+2\mu_1'H\cdot A_0JH.
\]
For the second shear, by \eqref{eq:4-49}, \eqref{eq:5-27} and \eqref{eq:5-30},
\[
q\cdot(A_0-\mu_1'JH\otimes H)Jq =q\cdot A_0Jq+\mu_1'\det(q,H)^2 =q\cdot A_0Jq+\mu_1'.
\]
Hence
\[
M_2
=\gamma d_2\mu_2q_1
+2\mu_2'(\mu_1'+q\cdot A_0Jq).
\]
For the third shear, \eqref{eq:4-49} and \eqref{eq:5-26} give
\[
\det(k,H)=b,\qquad
\det(k,q)=-1.
\]
Thus
\[
k\cdot
(A_0-\mu_1'JH\otimes H+\mu_2'Jq\otimes q)Jk =k\cdot A_0Jk
+\mu_1'\det(k,H)^2-\mu_2'\det(k,q)^2 =k\cdot A_0Jk+\mu_1'b^2-\mu_2'.
\]
Substitution into \eqref{eq:5-15} gives the formula for \(M_3\). Finally, by \eqref{eq:4-40} and \eqref{eq:5-16},
\[
\begin{aligned}
\mathcal H_1-\mathcal H
&=\rho_c\Lambda^2hR_B^\top M_1\Pi_HR_B,\\
\mathcal H_2-\mathcal H_1
&=-\rho_c\Lambda^2hR_B^\top M_2\Pi_qR_B,\\
\mathcal H_3-\mathcal H_2
&=\theta_N\rho_c\Lambda^2hR_B^\top M_3\Pi_kR_B.
\end{aligned}
\]
Adding these identities proves \eqref{eq:5-29}.
\end{proof}

By \eqref{eq:3-21}, positive eigenvalues of the pressure Hessian decrease the action. For any real symmetric matrix \(M\), set
\[
\lambda_+(M)=\max\{0,\lambda_{\max}(M)\}.
\]
To treat the center of each shear and its neighborhood, consider the three families of matrices
\begin{equation}\label{eq:5-31}
\begin{cases}
\mathcal A_1=\beta M_1\Pi_H,
&-N^{-3}\le\beta\le1,\\[3pt]
\mathcal A_2=M_1\Pi_H-\beta M_2\Pi_q,
&-N^{-3}\le\beta\le1,\\[3pt]
\mathcal A_3=M_1\Pi_H-M_2\Pi_q+\beta M_3\Pi_k,
&-N^{-3}\le\beta\le\theta_N.
\end{cases}
\end{equation}
The estimates below hold for every measurable function \(\beta=\beta(\sigma)\) taking values in the indicated interval.

\subsection{Comparison of the second and third shears}

Let \(c_0\) be as in Proposition~\ref{prop:4-9}, decreasing it if necessary. Set
\begin{equation}\label{eq:5-32}
\sigma_0=T-c_0E,\qquad
\sigma_1=T-\frac{c_0E}{2}.
\end{equation}
Since \(b'=-\mu_2'<0,\qquad b(T)=0\), it follows from \eqref{eq:4-74} that there is a unique \(\sigma_2\in(\sigma_1,T)\) such that
\begin{equation}\label{eq:5-33}
b(\sigma_2)=1.
\end{equation}
In particular,
\begin{equation}\label{eq:5-34}
T-\sigma_2\asymp N^{-1}.
\end{equation}

\begin{lemma}[Estimates before the central time]\label{lem:5-1}
For \(\sigma_0\le\sigma\le T\),
\begin{equation}\label{eq:5-35}
\begin{cases}
\displaystyle
q_1\ge\frac12,\qquad |q|\asymp1,\qquad
\displaystyle
0\le\mu_1'\le C,\qquad |A_0|\le\frac CE,\\[5pt]
\displaystyle
\mu_2\asymp V_2,\qquad
c\le\frac{\mu_2'}{\mu_2}\le C.
\end{cases}
\end{equation}
\end{lemma}

\begin{proof}
By \eqref{eq:4-39},
\[
|\ell-e_1|+|H-e_2|
\le Cc_0^{4/5}.
\]
By \eqref{eq:4-46} and \(0\le\mu_1\le1\),
\[
|q_1-1|
\le|\ell_1-1|+|1-\mu_1||H_1| \le Cc_0^{4/5}.
\]
Taking \(c_0\) sufficiently small gives \(q_1\ge1/2\). By \eqref{eq:4-51}, \eqref{eq:4-66} and \eqref{eq:4-67},
\[
0\le\mu_1'=\frac{V_1}{|H|^2}\le C.
\]
By \eqref{eq:4-31}, \eqref{eq:4-38} and \eqref{eq:5-6},
\[
|A_0|
\le|\widehat A|+\frac C{L\Lambda}
\le\frac CE.
\]
Finally, by \eqref{eq:4-70}--\eqref{eq:4-72},
\[
|q|\asymp1,\qquad \mu_2\asymp V_2.
\]
Hence
\[
\frac{\mu_2'}{\mu_2}
=\frac{V_2}{|q|^2\mu_2}\asymp1.
\]
\end{proof}

On \([\sigma_0,\sigma_2]\), define
\begin{equation}\label{eq:5-36}
m=\mu_2(T),\qquad
\psi=\frac{V_3}{V_2},
\qquad
R=\frac{mb\mu_3}{\mu_2\psi}.
\end{equation}
By \eqref{eq:4-63}, \(m\asymp N\).

\begin{proposition}[Comparison of the second and third shears]\label{prop:5-5}
For \(\sigma_1\le\sigma\le\sigma_2\), we have
\begin{equation}\label{eq:5-37}
|R-1|\le\frac Cb,
\end{equation}
and
\begin{equation}\label{eq:5-38}
\left|\frac{V_3}{V_2}-1\right|
\le C\frac{E+\log N}{N}.
\end{equation}
Moreover,
\begin{equation}\label{eq:5-39}
M_2\asymp\mu_2\asymp V_2,
\end{equation}
and
\begin{equation}\label{eq:5-40}
M_3\le
\left(
1+\frac Cb+C\frac{E+\log N}{N}
\right)M_2.
\end{equation}
\end{proposition}

\begin{proof}
We first work on \([\sigma_0,\sigma_2]\), where \(1\le b\le m\). Set \(\overline q=\frac kb=q+\frac Hb\), and
\begin{equation}\label{eq:5-41}
f=\frac{\gamma d_2q_2\mu_2}{V_2},
\qquad
l=\frac{m\mu_2'}{b\mu_2}.
\end{equation}
By \eqref{eq:4-70}, \eqref{eq:4-76} and \eqref{eq:5-35},
\begin{equation}\label{eq:5-42}
l\ge c,\qquad 0\le f\le C,
\end{equation}
and
\[
|\overline q|\asymp1,\qquad
|\overline q-q|\le\frac Cb.
\]
Hence
\begin{equation}\label{eq:5-43}
\left|
\frac{|q|^2}{|\overline q|^2}-1
\right|\le\frac Cb.
\end{equation}
By \eqref{eq:4-52}, \eqref{eq:4-53} and \eqref{eq:5-36},
\[
(\log\psi)'
=\frac{V_3'}{V_3}-\frac{V_2'}{V_2} =\frac{\gamma d_3k_2\mu_3}{V_3}
-\frac{\gamma d_2q_2\mu_2}{V_2}.
\]
Since
\[
d_3=1+md_2,\qquad
k_2=H_2+bq_2,
\qquad
\mu_3=\frac{R\mu_2\psi}{mb},
\]
we obtain
\begin{equation}\label{eq:5-44}
\begin{aligned}
(\log\psi)'
={}&\frac{\gamma\mu_2}{V_2}
\left[
R\left(d_2+\frac1m\right)
\left(q_2+\frac{H_2}{b}\right)
-d_2q_2
\right]\\
={}&f(R-1)
+\frac{\gamma\mu_2R}{V_2}
\left[
\frac{q_2}{m}
+\left(d_2+\frac1m\right)\frac{H_2}{b}
\right].
\end{aligned}
\end{equation}
Let \(f_1\) denote the coefficient of \(R\) in the second term on the last line of \eqref{eq:5-44}. By \eqref{eq:5-35} and \(1\le b\le m\),
\begin{equation}\label{eq:5-45}
0\le f_1\le\frac Cb.
\end{equation}
Using \(b'=-\mu_2'\) and \(b+\mu_2=m\), we obtain
\[
\begin{aligned}
\left(\frac{mb\mu_3}{\mu_2}\right)'
&=\frac{mb\mu_3'}{\mu_2}
-\frac{m^2\mu_3\mu_2'}{\mu_2^2}\\
&=\frac{mbV_3}{\mu_2|k|^2}
-\frac{m^2\mu_3\mu_2'}{\mu_2^2} =l\psi
\left(\frac{|q|^2}{|\overline q|^2}-R\right).
\end{aligned}
\]
By \eqref{eq:5-36},
\[
R'=l\left(\frac{|q|^2}{|\overline q|^2}-R\right)
-R(\log\psi)'.
\]
Substituting \eqref{eq:5-44} gives
\begin{equation}\label{eq:5-46}
R'=l\left(\frac{|q|^2}{|\overline q|^2}-R\right)
-fR(R-1)-f_1R^2.
\end{equation}
At \(\sigma=\sigma_0\), \eqref{eq:4-71}, \eqref{eq:4-74} and \eqref{eq:4-77} give
\[
b\asymp m\asymp N,\qquad
\frac{\mu_3}{V_3}\asymp N^{-2},
\qquad
\frac{V_2}{\mu_2}\asymp1.
\]
Hence
\[
R(\sigma_0)
=mb\frac{\mu_3}{V_3}\frac{V_2}{\mu_2}
\asymp1.
\]
By definition, \(R>0\). Whenever
\[
R>\max\left\{1,\sup\frac{|q|^2}{|\overline q|^2}\right\}
\]
the right-hand side of \eqref{eq:5-46} is negative. Thus
\begin{equation}\label{eq:5-47}
0<R\le C.
\end{equation}
Set \(l_1=l+fR\). By \eqref{eq:5-42}, \(l_1\ge c\). We rewrite \eqref{eq:5-46} as
\[
(R-1)'+l_1(R-1)
=l\left(\frac{|q|^2}{|\overline q|^2}-1\right)
-f_1R^2.
\]
By \eqref{eq:5-43}, \eqref{eq:5-45} and \eqref{eq:5-47},
\[
\left|(R-1)'+l_1(R-1)\right|
\le\frac{Cl_1}{b}.
\]
Using an integrating factor and the monotonicity of \(b\), we obtain
\begin{equation}\label{eq:5-48}
\begin{aligned}
|R(\sigma)-1|
&\le Ce^{-c(\sigma-\sigma_0)}\\
&\quad+\frac C{b(\sigma)}
\int_{\sigma_0}^\sigma
l_1(u)e^{-\int_u^\sigma l_1(v)\dd v}
\dd u\\
&\le Ce^{-c(\sigma-\sigma_0)}
+\frac C{b(\sigma)}.
\end{aligned}
\end{equation}
Since
\[
\sigma_1-\sigma_0=\frac{c_0E}{2},
\qquad
b\le CN=CE^{20},
\]
we have for \(\sigma\ge\sigma_1\)
\[
e^{-c(\sigma-\sigma_0)}
\le Ce^{-cc_0E/2}\le\frac Cb.
\]
This proves \eqref{eq:5-37}. Substituting \eqref{eq:5-37} into \eqref{eq:5-44} gives
\begin{equation}\label{eq:5-49}
|(\log\psi)'|\le\frac Cb.
\end{equation}
On \([\sigma_2,T]\), \eqref{eq:5-34} gives
\[
0\le b\le1,\qquad
|k|\le C,\qquad\mu_3\le C.
\]
Thus, by \eqref{eq:4-52} and \eqref{eq:4-53},
\[
0\le V_2',V_3'\le CN.
\]
Since \(V_2(T)=V_3(T)=N\), we obtain
\[
N-C\le V_2(\sigma_2),V_3(\sigma_2)\le N.
\]
Hence
\begin{equation}\label{eq:5-50}
|\log\psi(\sigma_2)|\le\frac CN.
\end{equation}
By \eqref{eq:4-74},
\begin{equation}\label{eq:5-51}
\int_{\sigma_1}^{\sigma_2}
\frac{\mathrm d\sigma}{b(\sigma)}
\le\frac{CE}{N}
+\frac CN\int_{T-\sigma_2}^1\frac{\mathrm dw}{w} \le C\frac{E+\log N}{N}.
\end{equation}
Integrating backwards from \(\sigma_2\) and using \eqref{eq:5-49}--\eqref{eq:5-51}, we obtain
\[
|\log\psi(\sigma)|
\le C\frac{E+\log N}{N}.
\]
Since the right-hand side tends to zero,
\[
|\psi-1|
\le C\frac{E+\log N}{N}.
\]
This proves \eqref{eq:5-38}.

We now compare \(M_2\) and \(M_3\). By \eqref{eq:5-28} and \eqref{eq:5-35},
\[
\gamma d_2\mu_2q_1\asymp\mu_2,
\qquad
0\le\mu_1'\mu_2'\le C\mu_2,
\]
and
\[
|\mu_2'q\cdot A_0Jq|
\le\frac{C\mu_2}{E}.
\]
Hence
\[
M_2\asymp\mu_2\asymp V_2.
\]
By \eqref{eq:5-36} and \eqref{eq:5-41},
\[
\mu_3'b^2
=\frac{V_3}{|\overline q|^2} =\psi\mu_2'\frac{|q|^2}{|\overline q|^2},
\]
and
\[
d_3\mu_3k_1
=\psi R\mu_2
\left(d_2+\frac1m\right)\overline q_1.
\]
Substituting into \eqref{eq:5-28} gives
\begin{equation}\label{eq:5-52}
\begin{aligned}
M_3+2\mu_3'\mu_2'
=\psi\bigg[
&\gamma R\mu_2
\left(d_2+\frac1m\right)\overline q_1\\
&+2\mu_2'\frac{|q|^2}{|\overline q|^2}
\big(\mu_1'+\overline q\cdot A_0J\overline q\big)
\bigg].
\end{aligned}
\end{equation}
Since
\[
|R-1|
+\left|\frac{|q|^2}{|\overline q|^2}-1\right|
+|\overline q-q|+\frac1m
\le\frac Cb,
\]
it follows from \eqref{eq:5-28}, \eqref{eq:5-35} and \eqref{eq:5-52} that
\begin{equation}\label{eq:5-53}
M_3+2\mu_3'\mu_2'
=\psi M_2+O\left(\frac{\psi\mu_2}{b}\right).
\end{equation}
Using \(\mu_3'\mu_2'\ge0\) together with \eqref{eq:5-38} and \eqref{eq:5-39} gives
\[
M_3\le
\left(
1+\frac Cb+C\frac{E+\log N}{N}
\right)M_2.
\]
\end{proof}

\subsection{Integral estimates for the positive part of the largest eigenvalue}

To cover the entire interval before the central time, set
\begin{equation}\label{eq:5-54}
M_0=2+N+\Lambda+
\sup_{0\le\sigma\le\sigma_f}
\big(|F|+|F^{-1}|+|A|\big).
\end{equation}
In this subsection we assume that
\begin{equation}\label{eq:5-55}
\log M_0\le E^{1/3}.
\end{equation}
For the initial background solution of Section~\ref{sec:ring}, \eqref{eq:3-74}, \eqref{eq:3-78}, \eqref{eq:4-30} and \eqref{eq:4-34} give
\[
M_0\le CE^{20}.
\]
Thus \eqref{eq:5-55} holds for sufficiently large \(E\).

\begin{lemma}[Signs and bounds for the coefficients]\label{lem:5-2}
For \(\sigma_1\le\sigma\le\sigma_f\),
\begin{equation}\label{eq:5-56}
M_2>0,\qquad |M_2|+|M_3|\le CN^2.
\end{equation}
For \(\sigma_2\le\sigma\le\sigma_f\), we also have
\begin{equation}\label{eq:5-57}
M_3<0.
\end{equation}
\end{lemma}

\begin{proof}
By \eqref{eq:5-39}, \(M_2>0\) on \([\sigma_1,\sigma_2]\). On \([\sigma_2,\sigma_f]\), \eqref{eq:5-34} and \eqref{eq:4-78} give \(-C\le\xi\le2S\). By \eqref{eq:4-72}, \eqref{eq:4-79}--\eqref{eq:4-84}, \eqref{eq:4-86} and the proof of Lemma~\ref{lem:4-4},
\begin{equation}\label{eq:5-58}
\begin{gathered}
q_1\asymp1,\qquad |q|\asymp1,\qquad \mu_2\asymp\mu_2'\asymp N,\\
|b|\le C(1+|\xi|),\qquad |k|^2\asymp1+\xi^2,\\
\mu_3\le C,\qquad
\mu_3'\asymp\frac N{1+\xi^2}.
\end{gathered}
\end{equation}
By \eqref{eq:5-28}, as in the proof of \eqref{eq:5-39},
\[
M_2\asymp N.
\]
On the other hand, by \eqref{eq:4-31}, \eqref{eq:4-38}, \eqref{eq:5-6} and \eqref{eq:5-58},
\[
k\cdot A_0Jk+\mu_1'b^2-\mu_2'
\le\frac CE|k|^2+Cb^2-cN \le C(1+S^2)-cN.
\]
Since
\[
S^2=N^{4/5}=o(N),
\]
we obtain for sufficiently large \(N\)
\begin{equation}\label{eq:5-59}
k\cdot A_0Jk+\mu_1'b^2-\mu_2'
\le-c_1N.
\end{equation}
If \(\xi\ge1\), then by \eqref{eq:4-80},
\[
k_1=-\xi+O((1+\xi)\varepsilon_\xi)<0.
\]
Hence, by \eqref{eq:5-28} and \eqref{eq:5-59}, \(M_3<0\). If \(-C\le\xi\le1\), then by \eqref{eq:5-58},
\[
|k_1|\le C,\qquad \mu_3'\ge cN.
\]
Thus
\[
M_3\le CN-cN^2<0.
\]
This proves \eqref{eq:5-57}. Finally, on \([\sigma_1,\sigma_f]\), \eqref{eq:4-63}, \eqref{eq:4-65}, \eqref{eq:4-76}, \eqref{eq:4-81} and \eqref{eq:4-84} give
\[
\begin{gathered}
d_3\le CN,\qquad \mu_3\le C,\qquad |k|\le CN,\qquad b^2\le C|k|^2,\qquad
\mu_3'|k|^2=V_3\le CN,\\
\mu_2'\le CN,\qquad \mu_1'\le C.
\end{gathered}
\]
Also, \eqref{eq:4-49} and \(|q|\le C\) imply \(|k|\ge c\). Substituting into \eqref{eq:5-28} gives
\[
|M_2|+|M_3|\le CN^2.
\]
\end{proof}

\begin{proposition}[Weighted integral estimate]\label{prop:5-6}
Assume \eqref{eq:5-55}. For each family in \eqref{eq:5-31},
\begin{equation}\label{eq:5-60}
\int_0^{\sigma_f}
(\sigma_f-\sigma)
\lambda_+(\mathcal A_i)\dd \sigma
\le CE^{-4/5},
\qquad i=1,2,3,
\end{equation}
where \(C\) is independent of \(E,N\) and the shear index \(i\).
\end{proposition}

\begin{proof}

\proofstep{Step 1. Estimates away from the central time.}Repeating the proof of \eqref{eq:4-64} with \(c_0/2\) in place of \(c_0\) gives
\begin{equation}\label{eq:5-61}
\sup_{0\le\sigma\le\sigma_1}
\sum_{i=1}^3(\mu_i+V_i)
\le CNe^{-cE}.
\end{equation}
By \eqref{eq:4-26}, \eqref{eq:4-44}, \eqref{eq:4-45} and \eqref{eq:5-54},
\[
|K_0|+|K_1|+|K_2|\le CM_0,
\qquad
|K_3|\le CNM_0.
\]
Using \eqref{eq:4-41} and
\[
(I+\alpha_i\mu_i JK_i\otimes K_i)^{-1}
=I-\alpha_i\mu_i JK_i\otimes K_i,
\]
we obtain
\[
|\widehat F_i|+|\widehat F_i^{-1}|
\le CM_0^C.
\]
By \eqref{eq:4-49} and \eqref{eq:4-28},
\begin{equation}\label{eq:5-62}
|H|+|q|+|k|
+|H|^{-1}+|q|^{-1}+|k|^{-1}
\le CM_0^C.
\end{equation}
Together with \eqref{eq:4-51}--\eqref{eq:4-53}, this gives
\[
|\mu_i'|\le CM_0^Ce^{-cE}.
\]
Substituting into \eqref{eq:5-28} yields
\[
|M_1|+|M_2|+|M_3|
\le CM_0^Ce^{-cE}.
\]
Since \(t_f\le T_0\), \eqref{eq:4-19} and \eqref{eq:4-36} give
\[
\sigma_f\le C\Lambda\le CM_0.
\]
Hence, by \eqref{eq:5-55},
\begin{equation}\label{eq:5-63}
\int_0^{\sigma_1}
(\sigma_f-\sigma)
\lambda_+(\mathcal A_i)\dd \sigma \le CM_0^Ce^{-cE} \le C\exp(CE^{1/3}-cE) \le Ce^{-c_1E}.
\end{equation}

\proofstep{Step 2. Contribution of the first shear.}For \(\sigma_1\le\sigma\le T\), set \(w=T-\sigma\). By \eqref{eq:4-39},
\[
|H_1|\le C\left(\frac wE\right)^{4/5}.
\]
By \eqref{eq:4-51}, \eqref{eq:4-66} and \eqref{eq:4-67},
\[
|\mu_1|+|\mu_1'|\le Ce^{-cw}.
\]
Substituting into \eqref{eq:5-28} and using \(|A_0|\le C/E\), we obtain
\begin{equation}\label{eq:5-64}
|M_1|
\le Ce^{-cw}
\left(
\left(\frac wE\right)^{4/5}+\frac1E
\right).
\end{equation}
For \(T\le\sigma\le\sigma_f\), \eqref{eq:4-51} and the estimates near the central time give \(|M_1|\le C\). Hence
\begin{equation}\label{eq:5-65}
\begin{aligned}
&\int_{\sigma_1}^{\sigma_f}
(\sigma_f-\sigma)|M_1|\dd \sigma\\
&\le C\int_0^{c_0E/2}
\left(w+\frac{2S}N\right)e^{-cw}
\left[
\left(\frac wE\right)^{4/5}+\frac1E
\right]\mathrm dw  +C\left(\frac SN\right)^2\\
&\le CE^{-4/5}.
\end{aligned}
\end{equation}

\proofstep{Step 3. Contribution of negative coefficients.}By Lemma~\ref{lem:5-2},
\[
M_2>0\qquad
(\sigma_1\le\sigma\le\sigma_f),
\qquad
M_3<0\qquad
(\sigma_2\le\sigma\le\sigma_f).
\]
Thus for \(\beta\ge0\),
\[
-\beta M_2\Pi_q\le0,
\]
and on \([\sigma_2,\sigma_f]\),
\[
\beta M_3\Pi_k\le0.
\]
For \(-N^{-3}\le\beta<0\), \eqref{eq:5-56} gives
\[
|\beta|(|M_2|+|M_3|)
\le CN^{-1}.
\]
Since
\[
\sigma_f-\sigma_1
=\frac{c_0E}2+\frac{2S}N\le CE,
\]
the additional contribution from negative coefficients is at most
\begin{equation}\label{eq:5-66}
\frac CN\int_{\sigma_1}^{\sigma_f}
(\sigma_f-\sigma)\dd \sigma \le\frac{CE^2}{N}
=CE^{-18}.
\end{equation}
It remains to estimate the third family when
\[
\sigma_1\le\sigma\le\sigma_2,\qquad
0\le\beta\le\theta_N,\qquad M_3>0.
\]
Set
\begin{equation}\label{eq:5-67}
\mathcal B=-M_2\Pi_q+\beta M_3\Pi_k.
\end{equation}
On \([\sigma_1,\sigma_2]\), set \(\beta=0\) wherever
\[
\beta<0\qquad\text{or}\qquad M_3\le0.
\]
We still denote the resulting coefficient by \(\beta\). At these points \(\mathcal B\) has no positive eigenvalues since \(M_2>0\). Estimate \eqref{eq:5-66} accounts for the negative coefficients.

\proofstep{Step 4. The range \(b\ge N^{9/10}\).}Set \(\varepsilon_0=N^{-3/4}\). By the definition preceding \eqref{eq:4-40}, \(\theta_N=1-2\varepsilon_0\). For \(b\ge N^{9/10}\),
\[
\frac1b+\frac{E+\log N}{N}
\le N^{-9/10}+N^{-19/20}
+\frac{\log N}{N}
=o(\varepsilon_0).
\]
Thus for sufficiently large \(E\), \eqref{eq:5-40} gives
\begin{equation}\label{eq:5-68}
\beta M_3
\le(1-\varepsilon_0)M_2.
\end{equation}
On \([\sigma_1,\sigma_2]\), \eqref{eq:4-70}, \eqref{eq:4-76} and \eqref{eq:4-92} give, for all \(b\ge1\),
\begin{equation}\label{eq:5-69}
\|\Pi_k-\Pi_q\|
=\frac1{|q||k|}
\le\frac Cb.
\end{equation}
For \(z\in\R^2\), set
\[
z_1=\Pi_kz,\qquad
z_2=(\Pi_k-\Pi_q)z.
\]
Then \(\Pi_qz=z_1-z_2\). By \eqref{eq:5-67} and \eqref{eq:5-68},
\[
z\cdot\mathcal Bz
\le M_2\big(
(1-\varepsilon_0)|z_1|^2-|z_1-z_2|^2
\big).
\]
Since
\[
\begin{aligned}
&(1-\varepsilon_0)|z_1|^2-|z_1-z_2|^2 =-\varepsilon_0|z_1|^2
+2z_1\cdot z_2-|z_2|^2\\
&=-\varepsilon_0
\left|z_1-\frac{z_2}{\varepsilon_0}\right|^2
+\left(\frac1{\varepsilon_0}-1\right)|z_2|^2\\
&\le\frac C{\varepsilon_0b^2}|z|^2,
\end{aligned}
\]
we obtain
\begin{equation}\label{eq:5-70}
\lambda_+(\mathcal B)
\le\frac{CM_2}{\varepsilon_0b^2}.
\end{equation}
By \eqref{eq:5-35} and \eqref{eq:5-39},
\[
M_2\le C\mu_2'=-Cb'.
\]
Changing variables from \(\sigma\) to \(b=\mu_2(T)-\mu_2\), we obtain
\begin{equation}\label{eq:5-71}
\begin{aligned}
&\int_{[\sigma_1,\sigma_2]\cap\{b\ge N^{9/10}\}}
(\sigma_f-\sigma)
\lambda_+(\mathcal B)\dd \sigma\\
&\le\frac{CE}{\varepsilon_0}
\int_{N^{9/10}}^\infty\frac{\mathrm db}{b^2} =\frac{CE}{\varepsilon_0N^{9/10}}\\
&=CE N^{-3/20} =CE^{-2}.
\end{aligned}
\end{equation}

\proofstep{Step 5. The range \(1\le b\le N^{9/10}\).}For sufficiently large \(N\), \eqref{eq:4-74} gives
\[
0\le w\le1,\qquad
w\le\frac{Cb}{N}.
\]
Together with \eqref{eq:4-70} and \eqref{eq:4-72}, this yields
\begin{equation}\label{eq:5-72}
-b'=\mu_2'\asymp N.
\end{equation}
By \eqref{eq:5-67},
\[
\mathcal B
=(\beta M_3-M_2)\Pi_k
+M_2(\Pi_k-\Pi_q).
\]
Using \eqref{eq:5-40}, \eqref{eq:5-69} and \(\frac{E+\log N}{N}\le\frac Cb\), we obtain
\begin{equation}\label{eq:5-73}
\lambda_+(\mathcal B)
\le(\beta M_3-M_2)_+
+M_2\|\Pi_k-\Pi_q\| \le\frac{CM_2}{b} \le\frac{CN}{b}.
\end{equation}
Here \(x_+=\max\{x,0\}\). Since
\[
\sigma_f-\sigma
=w+\frac{2S}{N}
\le\frac{C(b+2S)}N,
\]
it follows from \eqref{eq:5-72} and \eqref{eq:5-73} that
\begin{equation}\label{eq:5-74}
\begin{aligned}
&\int_{[\sigma_1,\sigma_2]\cap\{1\le b\le N^{9/10}\}}
(\sigma_f-\sigma)
\lambda_+(\mathcal B)\dd \sigma\\
&\le\frac CN
\int_1^{N^{9/10}}\frac{b+2S}{b}\dd b \le C\left(
N^{-1/10}+\frac SN\log N
\right)\\
&=C\left(
N^{-1/10}+N^{-3/5}\log N
\right) \le CE^{-2}.
\end{aligned}
\end{equation}
Finally, for real symmetric matrices,
\[
\lambda_+(M+N)\le\lambda_+(M)+\lambda_+(N).
\]
Combining this with \eqref{eq:5-63}, \eqref{eq:5-65}, \eqref{eq:5-66}, \eqref{eq:5-71} and \eqref{eq:5-74} gives
\[
\int_0^{\sigma_f}
(\sigma_f-\sigma)
\lambda_+(\mathcal A_i)\dd \sigma \le C\left(
e^{-cE}+E^{-4/5}+E^{-18}+E^{-2}
\right) \le CE^{-4/5}.
\]
\end{proof}

\subsection{Lower bounds for the action after the three shears}

Under the hypotheses of Proposition~\ref{prop:5-6}, we return to physical time. For each matrix \(\mathcal A_i\) in \eqref{eq:5-31}, define the symmetric \(3\times3\) matrix
\begin{equation}\label{eq:5-75}
\mathcal B_i
=\Lambda^2h
\begin{pmatrix}
R_B^\top\mathcal A_iR_B&0\\
0&0
\end{pmatrix},
\end{equation}
in the orthonormal basis \((e_r,e_z,e_\theta)\).

\begin{proposition}[Estimate in physical time]\label{prop:5-7}
For every \(0<t_1\le t_f\) and \(\zeta\in H_0^1((0,t_1);\R^3)\), we have
\begin{equation}\label{eq:5-76}
\int_0^{t_1}\zeta\cdot\mathcal B_i\zeta\dd t
\le CE^{-4/5}
\int_0^{t_1}|\partial_t\zeta|^2\dd t.
\end{equation}
\end{proposition}

\begin{proof}
First take \(t_1=t_f\). Since \(\zeta(t_f)=0\),
\[
\zeta(t)=-\int_t^{t_f}\partial_t\zeta(\tau)\dd \tau.
\]
By the Cauchy--Schwarz inequality,
\begin{equation}\label{eq:5-77}
|\zeta(t)|^2
\le(t_f-t)\int_0^{t_f}
|\partial_t\zeta|^2\dd t.
\end{equation}
Since \(R_B\) is orthogonal,
\[
\lambda_+(\mathcal B_i)
=\Lambda^2h\lambda_+(\mathcal A_i).
\]
Hence
\begin{equation}\label{eq:5-78}
\begin{aligned}
&\int_0^{t_f}\zeta\cdot\mathcal B_i\zeta\dd t\\
&\le\int_0^{t_f}
\Lambda^2h\lambda_+(\mathcal A_i)|\zeta|^2\dd t\\
&\le\left(
\int_0^{t_f}
(t_f-t)\Lambda^2h
\lambda_+(\mathcal A_i)\dd t
\right)
\int_0^{t_f}|\partial_t\zeta|^2\dd t.
\end{aligned}
\end{equation}
By \eqref{eq:4-19} and \eqref{eq:4-36}, \(\mathrm dt=\frac{\mathrm d\sigma}{\Lambda\sqrt h}\), and
\[
t_f-t
=\frac1\Lambda\int_\sigma^{\sigma_f}
\frac{\mathrm du}{\sqrt{h(u)}} \le\frac C\Lambda(\sigma_f-\sigma).
\]
Thus \eqref{eq:5-60} gives
\[
\int_0^{t_f}
(t_f-t)\Lambda^2h
\lambda_+(\mathcal A_i)\dd t \le C\int_0^{\sigma_f}
(\sigma_f-\sigma)
\lambda_+(\mathcal A_i)\dd \sigma \le CE^{-4/5}.
\]
Substituting into \eqref{eq:5-78} gives \eqref{eq:5-76}.

For \(t_1<t_f\), extend \(\zeta\) by zero on \([t_1,t_f]\). Since \(\zeta(t_1)=0\), the extension belongs to \(H_0^1((0,t_f);\R^3)\), and \eqref{eq:5-76} follows.
\end{proof}

For any smooth flow map \(Z\), write \(F_Z=D_{\mathbf a}Z\). Then \eqref{eq:3-19} gives
\begin{equation}\label{eq:5-79}
\frac{H_Z}{\rho_0}
=-\left(
\partial_t^2F_Z+
\partial_t^2Z\otimes\nabla_{\mathbf a}\log\rho_0
\right)F_Z^{-1}.
\end{equation}
Thus, if \(F_Z^{-1}\) is uniformly bounded, we can compare the actions by estimating the flow maps and their deformation gradients up to two time derivatives.

\begin{proposition}[Comparison of the actions]\label{prop:5-8}
Let \(Y^{(0)}\) be the exact background flow at the start of the current step. Suppose that for every initial position \(\mathbf a\), \(0<t_1\le t_f\) and \(\zeta\in H_0^1((0,t_1);\R^3)\),
\begin{equation}\label{eq:5-80}
\mathcal Q_{\mathbf a,t_1}^{Y^{(0)}}(\zeta)
\ge c_0^*
\int_0^{t_1}\rho_0(\mathbf a)
|\partial_t\zeta|^2\dd t.
\end{equation}
Let \(Y^{(i)}\) be the smooth flow map after the \(i\)th shear, with the same initial positions and density. If at some \(\mathbf a\),
\begin{equation}\label{eq:5-81}
\left\|
\frac{H_{Y^{(i)}}-H_{Y^{(0)}}}{\rho_0(\mathbf a)}
-\mathcal B_i
\right\|_{L^\infty(0,t_f)}
\le\nu,
\end{equation}
where \(\mathcal B_i\) is given by \eqref{eq:5-75}, then
\begin{equation}\label{eq:5-82}
\mathcal Q_{\mathbf a,t_1}^{Y^{(i)}}(\zeta)
\ge\left(
c_0^*-CE^{-4/5}
-\frac{T_0^2}{\pi^2}\nu
\right)
\int_0^{t_1}\rho_0(\mathbf a)
|\partial_t\zeta|^2\dd t.
\end{equation}
\end{proposition}

\begin{proof}
By \eqref{eq:3-21},
\[
\mathcal Q_{\mathbf a,t_1}^{Y^{(i)}}(\zeta)
={}\mathcal Q_{\mathbf a,t_1}^{Y^{(0)}}(\zeta) -\int_0^{t_1}
\zeta\cdot
(H_{Y^{(i)}}-H_{Y^{(0)}})\zeta\dd t.
\]
By \eqref{eq:5-81},
\[
\begin{aligned}
&\int_0^{t_1}
\zeta\cdot
(H_{Y^{(i)}}-H_{Y^{(0)}})\zeta\dd t\\
&\le\rho_0(\mathbf a)
\int_0^{t_1}\zeta\cdot\mathcal B_i\zeta\dd t\\
&\quad+\nu\rho_0(\mathbf a)
\int_0^{t_1}|\zeta|^2\dd t.
\end{aligned}
\]
By \eqref{eq:3-29} and \eqref{eq:5-76},
\[
\int_0^{t_1}
\zeta\cdot
(H_{Y^{(i)}}-H_{Y^{(0)}})\zeta\dd t \le\left(
CE^{-4/5}+\frac{T_0^2}{\pi^2}\nu
\right)
\int_0^{t_1}\rho_0(\mathbf a)
|\partial_t\zeta|^2\dd t.
\]
Together with \eqref{eq:5-80}, this proves \eqref{eq:5-82}.
\end{proof}

\subsection{Localized shears and the action at all initial positions}

We construct oscillatory maps supported near the central trajectory so that \eqref{eq:5-81} holds on the support of each perturbation.

In this subsection, \(f\) denotes an auxiliary cutoff. Choose a smooth even function \(f\) such that
\[
0\le f\le1,\qquad
\operatorname{supp}f\subset(-1,1),
\]
with \(f=1\) near the origin. Define
\[
f_N(s)=f\left(\frac{s}{cN^{-3}}\right)
\]
on \([-\pi,\pi]\) and extend it periodically with period \(2\pi\). Set
\[
\overline f_N
=\frac1{2\pi}\int_{-\pi}^{\pi}f_N(s)\dd s.
\]
Choose \(c>0\) small enough that \(\overline f_N\le\frac12N^{-3}\). Define the periodic function \(\Psi\) by
\begin{equation}\label{eq:5-83}
\Psi'(s)=\frac{f_N(s)-\overline f_N}
{1-\overline f_N},
\qquad
\Psi(0)=0.
\end{equation}
Since \(\Psi'\) is even and has mean zero, \(\Psi\) is odd, periodic and has mean zero. Moreover,
\begin{equation}\label{eq:5-84}
\Psi(0)=0,\qquad \Psi'(0)=1,\qquad
-N^{-3}\le\Psi'(s)\le1.
\end{equation}
For a three-dimensional initial position \(\mathbf a=(r_0\cos\theta,r_0\sin\theta,z_0)\), the corresponding reduced initial position is
\[
a=\left(\frac{r_0^2-L^2}{2L},z_0\right)^\top.
\]
Let \(\mathbf a_*\) be the point with the same azimuthal angle as \(\mathbf a\) corresponding to \eqref{eq:3-75},
\[
\mathbf a_*=\big((L+1)\cos\theta,(L+1)\sin\theta,0\big).
\]
For the \(i\)th shear, define the phase
\begin{equation}\label{eq:5-85}
\phi_i(\mathbf a)=K_i\cdot(a-a_*).
\end{equation}
In the initial meridional plane, write
\begin{equation}\label{eq:5-86}
l_i=C_{r_0}^{-1}JK_i,
\qquad
\nabla_{\mathbf a}\phi_i=C_{r_0}K_i,
\end{equation}
where we identify both vectors with three-dimensional vectors with zero azimuthal component. Thus
\begin{equation}\label{eq:5-87}
l_i\cdot\nabla_{\mathbf a}\phi_i
=JK_i\cdot K_i=0.
\end{equation}
Choose a smooth cutoff \(\chi_i(a)\) such that \(0\le\chi_i\le1\), with \(\chi_i=1\) near \(a_*\) and support in a small neighborhood of \(a_*\) away from the axis. Set
\[
F_{i-1}^{\,Y}=D_{\mathbf a}Y^{(i-1)},
\qquad
T_i=F_{i-1}^{\,Y}l_i.
\]
For sufficiently small \(\varepsilon_i>0\), define
\begin{equation}\label{eq:5-88}
Y^{(i)}
=Y^{(i-1)}
+\varepsilon_i\alpha_i\mu_i(\sigma(t))
\chi_i(a)T_i
\Psi\left(\frac{\phi_i}{\varepsilon_i}\right).
\end{equation}
Here \(\mu_i\) is determined by \eqref{eq:4-51}--\eqref{eq:4-53}. We define the perturbation involving \(l_i\) in the neighborhood away from the axis and extend it by zero elsewhere. The trial map \(Y^{(i)}\) need not yet preserve volume or satisfy the momentum equation.

\begin{lemma}[Deformation gradient of the localized shear]\label{lem:5-3}
The map defined by \eqref{eq:5-88} satisfies
\begin{equation}\label{eq:5-89}
Y^{(i)}(0,\mathbf a)=\mathbf a.
\end{equation}
Set
\begin{equation}\label{eq:5-90}
\beta_i(\mathbf a)
=\chi_i(a)\Psi'\left(\frac{\phi_i}{\varepsilon_i}\right).
\end{equation}
Then
\begin{equation}\label{eq:5-91}
-N^{-3}\le\beta_i\le1,
\qquad
\beta_i(\mathbf a_*)=1.
\end{equation}
With the preceding map and cutoff fixed,
\begin{equation}\label{eq:5-92}
D_{\mathbf a}Y^{(i)}
={}F_{i-1}^{\,Y}
\left(I+\alpha_i\beta_i\mu_i
l_i\otimes\nabla_{\mathbf a}\phi_i\right)
+O_{C_t^2L^\infty}(\varepsilon_i).
\end{equation}
For sufficiently small \(\varepsilon_i\), \(Y^{(i)}(t)\) is an orientation-preserving diffeomorphism.
\end{lemma}

\begin{proof}
Since \(\mu_i(0)=0\), we obtain \eqref{eq:5-89}. The bounds in \eqref{eq:5-91} follow from \eqref{eq:5-84} and the choice of \(\chi_i\). Differentiating \eqref{eq:5-88} with respect to \(\mathbf a\) gives
\[
\begin{aligned}
D_{\mathbf a}Y^{(i)}
={}&F_{i-1}^{\,Y} +\alpha_i\mu_i\chi_i
\Psi'\left(\frac{\phi_i}{\varepsilon_i}\right)
T_i\otimes\nabla_{\mathbf a}\phi_i\\
&+\varepsilon_i\alpha_i\mu_i
D_{\mathbf a}(\chi_iT_i)
\Psi\left(\frac{\phi_i}{\varepsilon_i}\right).
\end{aligned}
\]
Since \(\phi_i\) is independent of time, the last term retains the factor \(\varepsilon_i\) after up to two time derivatives. Using \(T_i=F_{i-1}^{\,Y}l_i\), we obtain \eqref{eq:5-92}. Set
\[
S_i=I+\alpha_i\beta_i\mu_i
l_i\otimes\nabla_{\mathbf a}\phi_i.
\]
By \eqref{eq:5-87}, \((S_i-I)^2=0\). Thus
\begin{equation}\label{eq:5-93}
\det S_i=1,\qquad S_i^{-1}=2I-S_i.
\end{equation}
For fixed \(Y^{(i-1)}\), both \(F_{i-1}^{\,Y}S_i\) and its inverse are uniformly bounded. By \eqref{eq:5-92}, for sufficiently small \(\varepsilon_i\),
\[
\det D_{\mathbf a}Y^{(i)}>0.
\]
Since \(Y^{(i-1)}\) is a global diffeomorphism and \(Y^{(i)}-Y^{(i-1)}\) has compact support,
\[
|Y^{(i)}(t,\mathbf a)|\to\infty\qquad\text{as }|\mathbf a|\to\infty.
\]
The global inverse function theorem now gives the result.
\end{proof}

\begin{proposition}[Uniform lower bound for localized shears]\label{prop:5-9}
Suppose that \(Y^{(0)}\) satisfies \eqref{eq:5-80} and that the central trajectory satisfies the iteration hypotheses of Section~\ref{sec:shears} and \eqref{eq:5-55}. For any \(\nu>0\), we can choose the supports and \(\varepsilon_1,\varepsilon_2,\varepsilon_3\) successively so that the maps in \eqref{eq:5-88} satisfy
\begin{equation}\label{eq:5-94}
\mathcal Q_{\mathbf a,t_1}^{Y^{(i)}}(\zeta)
\ge\big(c_0^*-CE^{-4/5}-\nu\big)
\int_0^{t_1}\rho_0(\mathbf a)
|\partial_t\zeta|^2\dd t,
\end{equation}
for every \(\mathbf a\in\R^3\), \(0<t_1\le t_f\) and \(i=1,2,3\).
\end{proposition}

\begin{proof}
First consider the central initial position. By \eqref{eq:5-84} and \eqref{eq:5-85},
\[
\Psi\left(\frac{\phi_i(\mathbf a_*)}{\varepsilon_i}\right)
=\Psi(0)=0.
\]
Thus
\begin{equation}\label{eq:5-95}
Y^{(i)}(t,\mathbf a_*)
=Y^{(i-1)}(t,\mathbf a_*).
\end{equation}
Since \(\Psi'(0)=1\), differentiating \eqref{eq:5-88} at \(\mathbf a_*\) gives
\begin{equation}\label{eq:5-96}
D_{\mathbf a}Y^{(i)}(t,\mathbf a_*)
=F_{i-1}^{\,Y}(t,\mathbf a_*)
\left(I+\alpha_i\mu_i
l_i\otimes\nabla_{\mathbf a}\phi_i\right).
\end{equation}
By \eqref{eq:5-86}, the meridional block of this matrix is
\[
W_{i-1}C_{r_0}^{-1}
(I+\alpha_i\mu_i JK_i\otimes K_i)
C_{r_0}.
\]
This agrees with \eqref{eq:5-13}.

We next consider nearby initial positions. For fixed \(\mathbf a\), keep the coefficient \(\beta_i(\mathbf a)\) in \eqref{eq:5-90} and evaluate the remaining factors at \(\mathbf a_*\). Set
\begin{equation}\label{eq:5-97}
\widetilde F_i(t,\mathbf a)
=F_{i-1}^{\,Y}(t,\mathbf a_*)
\big(
I+\alpha_i\beta_i(\mathbf a)\mu_i
l_i(\mathbf a_*)\otimes
\nabla_{\mathbf a}\phi_i(\mathbf a_*)
\big).
\end{equation}
At each azimuthal angle we use the corresponding orthonormal basis. By axisymmetry, it suffices to compare initial positions in the meridional plane. Suppose that on \(\operatorname{supp}\chi_i\),
\[
|a-a_*|\le r_i.
\]
By smoothness, \eqref{eq:5-88} and \eqref{eq:5-92}, we have on this support
\begin{equation}\label{eq:5-98}
\begin{aligned}
&\|Y^{(i)}(\cdot,\mathbf a)
-Y^{(0)}(\cdot,\mathbf a_*)\|_{C_t^2}\\
&\quad+\|D_{\mathbf a}Y^{(i)}(\cdot,\mathbf a)
-\widetilde F_i(\cdot,\mathbf a)\|_{C_t^2} \le C_{i-1}r_i+C_{i-1,r_i}\varepsilon_i.
\end{aligned}
\end{equation}
The first constant may depend on the preceding map and the second also on the current cutoff. Here we used \eqref{eq:5-95} to write
\[
Y^{(i-1)}(t,\mathbf a_*)
=Y^{(0)}(t,\mathbf a_*).
\]
Using the identity
\[
F_1^{-1}-F_2^{-1}
=F_1^{-1}(F_2-F_1)F_2^{-1},
\]
together with \eqref{eq:5-93}, we obtain
\begin{equation}\label{eq:5-99}
\|(D_{\mathbf a}Y^{(i)})^{-1}
-\widetilde F_i^{-1}\|_{C_t^0} \le C_{i-1}r_i+C_{i-1,r_i}\varepsilon_i.
\end{equation}
Substituting \eqref{eq:5-98} and \eqref{eq:5-99} into \eqref{eq:5-79} and using the smoothness of \(\rho_0\), we obtain
\begin{equation}\label{eq:5-100}
\left\|
\frac{H_{Y^{(i)}}(\cdot,\mathbf a)}
{\rho_0(\mathbf a)}
-\widetilde H_i
\right\|_{C_t^0}
\le C_{i-1}r_i+C_{i-1,r_i}\varepsilon_i,
\end{equation}
where
\[
\widetilde H_i
=-\big[
\partial_t^2\widetilde F_i
+\partial_t^2Y^{(0)}(t,\mathbf a_*) \otimes\nabla_{\mathbf a}\log\rho_0(\mathbf a_*)
\big]\widetilde F_i^{-1}.
\]
By \eqref{eq:5-95}--\eqref{eq:5-97}, the three deformation gradients at the center agree with those in Section~\ref{sec:shears}. Thus Propositions~\ref{prop:5-3} and~\ref{prop:5-4} give
\begin{equation}\label{eq:5-101}
\widetilde H_i
-\frac{H_{Y^{(0)}}(t,\mathbf a_*)}
{\rho_0(\mathbf a_*)}
=\mathcal B_i.
\end{equation}
Here the coefficient in \eqref{eq:5-31} is given by
\[
\beta=
\begin{cases}
\beta_1(\mathbf a),&i=1,\\
\beta_2(\mathbf a),&i=2,\\
\theta_N\beta_3(\mathbf a),&i=3.
\end{cases}
\]
By \eqref{eq:5-91}, these coefficients lie in the respective intervals in \eqref{eq:5-31}. By smoothness of the background flow and \(\rho_0\),
\[
\left\|
\frac{H_{Y^{(0)}}(\cdot,\mathbf a)}
{\rho_0(\mathbf a)}
-\frac{H_{Y^{(0)}}(\cdot,\mathbf a_*)}
{\rho_0(\mathbf a_*)}
\right\|_{C_t^0}
\le Cr_i.
\]
Combining this with \eqref{eq:5-100} and \eqref{eq:5-101} gives
\begin{equation}\label{eq:5-102}
\left\|
\frac{H_{Y^{(i)}}-H_{Y^{(0)}}}{\rho_0(\mathbf a)}
-\mathcal B_i
\right\|_{C_t^0} \le C_{i-1}r_i+C_{i-1,r_i}\varepsilon_i.
\end{equation}
For each shear, first choose \(r_i\) sufficiently small and then \(\varepsilon_i\) sufficiently small so that
\[
\frac{T_0^2}{\pi^2}
\left(C_{i-1}r_i+C_{i-1,r_i}\varepsilon_i\right)
\le\nu.
\]
On the support of \(\chi_i\), Proposition~\ref{prop:5-8} gives \eqref{eq:5-94}. Outside the support, \eqref{eq:5-88} gives \(Y^{(i)}=Y^{(i-1)}\). Hence
\[
\mathcal Q_{\mathbf a,t_1}^{Y^{(i)}}(\zeta)
=\mathcal Q_{\mathbf a,t_1}^{Y^{(i-1)}}(\zeta).
\]
Applying this argument successively for \(i=1,2,3\) proves \eqref{eq:5-94}.
\end{proof}

\subsection{Preservation of the lower bound for the action at each step}

By Proposition~\ref{prop:ring-field}, the initial background solution satisfies
\[
\mathcal Q_{\mathbf a,t_1}^{Y^{(0)}}(\zeta)
\ge\frac34
\int_0^{t_1}\rho_0(\mathbf a)
|\partial_t\zeta|^2\dd t.
\]
Let \(Y_n,E_n\) denote the background flow and scale at step \(n\), with \(Y_0=Y^{(0)}\). Each bound holds on the time interval of the corresponding step. Here \(c_0\) denotes the initial lower bound for the action, distinct from the constant in \eqref{eq:5-32}.

\begin{proposition}[Uniform lower bound throughout the iteration]\label{prop:5-10}
Suppose that at the start of step \(n\) the action satisfies
\begin{equation}\label{eq:5-103}
\mathcal Q_{\mathbf a,t_1}^{Y_n}(\zeta)
\ge c_n
\int_0^{t_1}\rho_0(\mathbf a)
|\partial_t\zeta|^2\dd t.
\end{equation}
Assume that there exist constants \(c,C>0\) independent of \(n\) and errors \(\nu_n\ge0\) such that
\begin{equation}\label{eq:5-104}
c_0=\frac34,\qquad
c_{n+1}\ge c_n-CE_n^{-4/5}-\nu_n,\qquad
E_{n+1}\ge cE_n^2,
\end{equation}
and
\[
\sum_{n=0}^\infty\nu_n\le\frac1{16}.
\]
Then for sufficiently large \(E_0\),
\begin{equation}\label{eq:5-105}
c_n\ge\frac58,\qquad n\ge0.
\end{equation}
\end{proposition}

\begin{proof}
In \eqref{eq:5-104}, take \(E_0\) so large that \(cE_0\ge2\). Then \(E_{n+1}\ge2E_n\). By induction, \(E_n\ge2^nE_0\). Hence
\[
\sum_{n=0}^\infty E_n^{-4/5}
\le E_0^{-4/5}
\sum_{n=0}^\infty2^{-4n/5} =\frac{E_0^{-4/5}}{1-2^{-4/5}}.
\]
Increasing \(E_0\) if necessary, we obtain
\[
C\sum_{n=0}^\infty E_n^{-4/5}
\le\frac1{16}.
\]
Thus
\[
c_n
\ge c_0
-C\sum_{j=0}^{n-1}E_j^{-4/5}
-\sum_{j=0}^{n-1}\nu_j \ge\frac34-\frac1{16}-\frac1{16} =\frac58.
\]
\end{proof}

\section{Construction and error estimates for a single-phase approximate solution}\label{sec:single-phase}

\subsection{The transverse equation and the action}

Fix one shear. Let \(Y=Y(t,\mathbf a)\) be the smooth axisymmetric flow without swirl of the exact solution before the shear, with \(0\le t\le t_f\). Unless otherwise indicated, time norms are taken on \([0,t_f]\). In the notation of \eqref{eq:3-19} and \eqref{eq:3-20},
\begin{equation}\label{eq:6-1}
\begin{cases}
F_Y=D_{\mathbf a}Y,\qquad \det F_Y=1,\\[4pt]
\rho_0\partial_t^2Y=-(\nabla p)\circ Y,\\[4pt]
H_Y=(\nabla^2p)\circ Y.
\end{cases}
\end{equation}
Assume that the initial density is bounded away from zero and that
\[
\rho_0-1\in H^\infty(\R^3),
\qquad
Y-\mathrm{id}\in C_t^2H^\infty(\R^3).
\]
For every initial position \(\mathbf a\) and every \(\xi\in H_0^1((0,t_f);\R^3)\), assume that
\begin{equation}\label{eq:6-2}
\mathcal Q_{\mathbf a,t_f}^{Y}(\xi)
\ge c_*
\int_0^{t_f}\rho_0(\mathbf a)
|\partial_t\xi|^2\dd t,
\qquad c_*>0.
\end{equation}
Define
\begin{equation}\label{eq:6-3}
\mathcal L_Y\xi
=\rho_0\partial_t^2\xi+H_Y\xi.
\end{equation}
Choose a shear direction \(K\) from \eqref{eq:4-41}. In a neighborhood of an initial position off the axis, use the notation of \eqref{eq:5-85} and \eqref{eq:5-86},
\begin{equation}\label{eq:6-4}
\begin{cases}
\phi(\mathbf a)=K\cdot(a-a_*),\\[4pt]
l=C_{r_0}^{-1}JK,\qquad
\nabla_{\mathbf a}\phi=C_{r_0}K.
\end{cases}
\end{equation}
Set
\begin{equation}\label{eq:6-5}
T_K=F_Yl,\qquad
\mathbf n=F_Y^{-\top}\nabla_{\mathbf a}\phi.
\end{equation}
By \eqref{eq:5-87},
\begin{equation}\label{eq:6-6}
T_K\cdot\mathbf n
=l\cdot\nabla_{\mathbf a}\phi=0.
\end{equation}
At each initial position define \(p_K,c_K\) by \eqref{eq:4-1}, \eqref{eq:4-6} and \eqref{eq:4-9}, with
\[
d_K(a)=\nabla_a\rho_0(a)\cdot JK.
\]
Evaluate \(B,\kappa,h\) along the trajectory starting at \(a\). By \eqref{eq:4-12} and \eqref{eq:4-13},
\begin{equation}\label{eq:6-7}
p_K=|T_K|^2,
\end{equation}
and
\begin{equation}\label{eq:6-8}
T_K\cdot\mathcal L_Y(T_Kf)
=\rho_0\left[
(p_K\dot f)^{\boldsymbol\cdot}-c_Kf
\right].
\end{equation}
A dot denotes differentiation with respect to physical time \(t\).

\begin{proposition}[The transverse equation and the action]\label{prop:6-1}
For every \(f\in H_0^1(0,t_f)\),
\begin{equation}\label{eq:6-9}
\mathcal Q_{\mathbf a,t_f}^{Y}(T_Kf)
=\rho_0\int_0^{t_f}
\left(p_K|\dot f|^2+c_K|f|^2\right)
\dd t.
\end{equation}
In particular, for any \(R\in C([0,t_f])\) and \(b_f\in\R\), the boundary value problem
\begin{equation}\label{eq:6-10}
\begin{cases}
-(p_K\dot f)^{\boldsymbol\cdot}+c_Kf=R,\\[4pt]
f(0)=0,\qquad f(t_f)=b_f
\end{cases}
\end{equation}
has a unique \(C^2\) solution.
\end{proposition}

\begin{proof}
First suppose that \(f\) is smooth and vanishes at both endpoints. By \eqref{eq:3-21}, \eqref{eq:6-3} and \eqref{eq:6-8}, integration by parts in time gives
\[
\begin{aligned}
\mathcal Q_{\mathbf a,t_f}^{Y}(T_Kf)
&=-\int_0^{t_f}
T_Kf\cdot\mathcal L_Y(T_Kf)\dd t\\
&=-\rho_0\int_0^{t_f}
f\left[(p_K\dot f)^{\boldsymbol\cdot}-c_Kf\right]
\dd t\\
&=\rho_0\int_0^{t_f}
\left(p_K|\dot f|^2+c_K|f|^2\right)
\dd t.
\end{aligned}
\]
This proves \eqref{eq:6-9} by density. To prove uniqueness for \eqref{eq:6-10}, let \(R=0,\ b_f=0\). By \eqref{eq:6-9} and \eqref{eq:6-2},
\[
0
=\mathcal Q_{\mathbf a,t_f}^{Y}(T_Kf) \ge c_*\rho_0
\int_0^{t_f}
|\partial_t(T_Kf)|^2\dd t.
\]
Thus
\[
\partial_t(T_Kf)=0.
\]
Since \(f(0)=0\) and \(T_K\ne0\), we have \(f=0\). Let \(f_1,f_2\) solve, respectively,
\[
\begin{cases}
-(p_K\dot f_1)^{\boldsymbol\cdot}+c_Kf_1=R,\\
f_1(0)=\dot f_1(0)=0,
\end{cases}
\]
and
\[
\begin{cases}
-(p_K\dot f_2)^{\boldsymbol\cdot}+c_Kf_2=0,\\
f_2(0)=0,\qquad\dot f_2(0)=1.
\end{cases}
\]
Uniqueness implies \(f_2(t_f)\ne0\). Thus
\[
f=f_1+\frac{b_f-f_1(t_f)}{f_2(t_f)}f_2
\]
solves \eqref{eq:6-10}.
\end{proof}

\subsection{Weighted estimates for the transverse equation}

Under the hypotheses on the central trajectory in Section~\ref{sec:shear-action}, fix the \(i\)th ideal shear and set
\[
\mu(t)=\mu_i(\sigma(t)).
\]
Denote the corresponding coefficients in physical time by \(p_{K,*},c_{K,*}\). By \eqref{eq:4-10},
\begin{equation}\label{eq:6-11}
\begin{cases}
(p_{K,*}\dot\mu)^{\boldsymbol\cdot}
=c_{K,*}\mu,\\[4pt]
\mu(0)=0.
\end{cases}
\end{equation}
By \eqref{eq:4-43}, \eqref{eq:4-63}, \eqref{eq:4-80}, \eqref{eq:4-83} and \eqref{eq:4-84}, the three shears satisfy, respectively,
\begin{equation}\label{eq:6-12}
\mu_1(\sigma_f)\asymp1,\qquad
\mu_2(\sigma_f)\asymp N,\qquad
\mu_3(\sigma_f)\asymp1.
\end{equation}
By Proposition~\ref{prop:4-9} and the flux estimates after the central time,
\begin{equation}\label{eq:6-13}
p_{K,*}\dot\mu
=\Lambda V_i>0.
\end{equation}
Define
\begin{equation}\label{eq:6-14}
f_c(t)=\frac{\mu(t)}{\mu(t_f)},
\qquad
a_c=\dot f_c(0),
\qquad
w_c(t)=f_c(t)+a_c.
\end{equation}
Thus
\begin{equation}\label{eq:6-15}
\begin{cases}
-(p_{K,*}\dot f_c)^{\boldsymbol\cdot}
+c_{K,*}f_c=0,\\[4pt]
f_c(0)=0,\qquad f_c(t_f)=1,\\[4pt]
\dot f_c>0.
\end{cases}
\end{equation}
Set
\begin{equation}\label{eq:6-16}
I_-=\{0\le t\le t_f:\ \sigma(t)\le T-c_0E\},
\end{equation}
where \(c_0\) is as in \eqref{eq:4-64}. By \eqref{eq:4-64}, \eqref{eq:5-54}, \eqref{eq:5-62} and \eqref{eq:6-12}--\eqref{eq:6-14},
\begin{equation}\label{eq:6-17}
\sup_{t\in I_-}
\big(w_c(t)+|\dot f_c(t)|\big)
\le CM_0^Ce^{-cE}.
\end{equation}
For the moment, let \(\kappa_1,\kappa_2\) denote the components of the physical covector \(\kappa\) before this shear. In physical coordinates, \eqref{eq:4-6} gives
\[
p_{K,*}
=\kappa_1^2+\frac{\kappa_2^2}{h}.
\]
Differentiation in time gives
\begin{equation}\label{eq:6-18}
\dot p_{K,*}
=2\kappa_1\dot\kappa_1
+\frac{2\kappa_2\dot\kappa_2}{h}
-\frac{\dot h}{h^2}\kappa_2^2.
\end{equation}
Using \(\dot\kappa=-A^\top\kappa\), the estimates \eqref{eq:4-36}, \eqref{eq:5-54} and \eqref{eq:5-62} and the velocity gradient formulas for the three shears, we can choose \(M\ge2\) with
\begin{equation}\label{eq:6-19}
M\le CM_0^C,
\end{equation}
such that
\begin{equation}\label{eq:6-20}
p_{K,*}+p_{K,*}^{-1}
+|\dot p_{K,*}|+|c_{K,*}|
+t_f+t_f^{-1}\le M.
\end{equation}
For the second and third shears, \(A\) is the ideal velocity gradient just before the corresponding shear. For functions satisfying \(f(0)=0\), define
\begin{equation}\label{eq:6-21}
\|f\|_*
=\sup_{0<t\le t_f}
\left(
\frac{|f(t)|}{f_c(t)}
+\frac{|\dot f(t)|+|\ddot f(t)|}{w_c(t)}
\right).
\end{equation}

\begin{lemma}[Weighted estimate for the ideal transverse equation]\label{lem:6-1}
Let \(R\in C([0,t_f])\). The boundary value problem
\begin{equation}\label{eq:6-22}
\begin{cases}
-(p_{K,*}\dot f)^{\boldsymbol\cdot}
+c_{K,*}f=R,\\[4pt]
f(0)=0,\qquad f(t_f)=b_f
\end{cases}
\end{equation}
has a unique solution, which satisfies
\begin{equation}\label{eq:6-23}
\|f\|_*
\le CM^C
\left(
|b_f|+\left\|\frac R{w_c}\right\|_\infty
\right).
\end{equation}
\end{lemma}

\begin{proof}
By \eqref{eq:6-15},
\begin{equation}\label{eq:6-24}
p_{K,*}(t)\dot f_c(t)
=p_{K,*}(0)a_c
+\int_0^t c_{K,*}(s)f_c(s)\dd s.
\end{equation}
By \eqref{eq:6-20} and the monotonicity of \(f_c\),
\[
|\dot f_c(t)|
\le M^2
\left(a_c+\int_0^tf_c(s)\dd s\right) \le CM^3w_c(t).
\]
By \eqref{eq:6-15},
\[
\ddot f_c
=\frac{c_{K,*}f_c-\dot p_{K,*}\dot f_c}
{p_{K,*}}.
\]
Thus
\begin{equation}\label{eq:6-25}
|\dot f_c|+|\ddot f_c|
\le CM^Cw_c.
\end{equation}
On the other hand, by \eqref{eq:6-24},
\[
a_c\le M^2
\left(
\dot f_c(t)+\int_0^tf_c(s)\dd s
\right).
\]
Multiplying by \(f_c(t)\) and integrating from \(0\) to \(t\) gives
\begin{equation}\label{eq:6-26}
a_c\int_0^tf_c(s)\dd s
\le\frac{M^2}{2}
\left[
f_c(t)^2+
\left(\int_0^tf_c(s)\dd s\right)^2
\right].
\end{equation}
By the monotonicity of \(f_c\),
\[
\int_0^tf_c(s)\dd s\le tf_c(t),
\]
and
\[
\int_0^tf_c(s)^2\dd s
\le tf_c(t)^2.
\]
Combining this with \eqref{eq:6-14} and \eqref{eq:6-26} gives
\begin{equation}\label{eq:6-27}
\int_0^tf_c(s)w_c(s)\dd s
\le CM^Cf_c(t)^2.
\end{equation}
Multiply the first equation in \eqref{eq:6-22} by \(f_c\) and the first equation in \eqref{eq:6-15} by \(f\). Subtracting gives
\[
\left[
p_{K,*}
(f_c\dot f-f\dot f_c)
\right]^{\boldsymbol\cdot}
=-f_cR.
\]
Since
\[
f_c\dot f-f\dot f_c
=f_c^2\frac{\mathrm d}{\mathrm dt}
\left(\frac f{f_c}\right),
\]
we obtain
\begin{equation}\label{eq:6-28}
\left[
p_{K,*}f_c^2
\frac{\mathrm d}{\mathrm dt}
\left(\frac f{f_c}\right)
\right]^{\boldsymbol\cdot}
=-f_cR.
\end{equation}
Integrating and using \(f(0)=f_c(0)=0\), we obtain
\[
\frac{\mathrm d}{\mathrm dt}
\left(\frac f{f_c}\right)
=-\frac{\displaystyle\int_0^tf_c(s)R(s)\dd s}
{p_{K,*}(t)f_c(t)^2}.
\]
Since \(f_c(t_f)=1\) and \(f(t_f)=b_f\),
\begin{equation}\label{eq:6-29}
f(t)=f_c(t)\left[
b_f+\int_t^{t_f}
\frac{\displaystyle\int_0^sf_c(u)R(u)\dd u}
{p_{K,*}(s)f_c(s)^2}\dd s
\right].
\end{equation}
By \eqref{eq:6-27},
\[
\left|\int_0^sf_c(u)R(u)\dd u\right|
\le
\left\|\frac R{w_c}\right\|_\infty
\int_0^sf_c(u)w_c(u)\dd u \le CM^Cf_c(s)^2
\left\|\frac R{w_c}\right\|_\infty.
\]
Hence
\begin{equation}\label{eq:6-30}
\left\|\frac f{f_c}\right\|_\infty
+\left\|\frac{\mathrm d}{\mathrm dt}
\left(\frac f{f_c}\right)\right\|_\infty
\le CM^C
\left(
|b_f|+\left\|\frac R{w_c}\right\|_\infty
\right).
\end{equation}
Since
\[
f_c(t)=a_ct+o(t),
\]
we have
\[
\int_0^s f_c(u)R(u)\dd u=\tfrac12a_cR(0)s^2+o(s^2),\qquad
p_{K,*}(s)f_c(s)^2=p_{K,*}(0)a_c^2s^2+o(s^2).
\]
Thus the integrand in \eqref{eq:6-29} tends to
\[
\frac{R(0)}{2p_{K,*}(0)a_c}.
\]
Thus the function defined by \eqref{eq:6-29} belongs to \(C^1([0,t_f])\). The continuity of its second derivative follows from \eqref{eq:6-22}. Finally, we have
\[
\dot f
=\dot f_c\frac f{f_c}
+f_c\frac{\mathrm d}{\mathrm dt}
\left(\frac f{f_c}\right),
\]
and
\[
\ddot f
=\frac{c_{K,*}f-\dot p_{K,*}\dot f-R}
{p_{K,*}}.
\]
Combining these identities with \eqref{eq:6-25} and \eqref{eq:6-30} proves \eqref{eq:6-23}. For \(R=0,\ b_f=0\), uniqueness follows from \eqref{eq:6-29}.
\end{proof}

We now compare the transverse equations for the actual background flow and the ideal shear. Let \(U\) be a bounded axisymmetric neighborhood of the central initial circle whose closure is disjoint from the axis. Set
\begin{equation}\label{eq:6-31}
\delta=
\sup_{\mathbf a\in U}
\left(
\|p_K-p_{K,*}\|_{C_t^1}
+\|c_K-c_{K,*}\|_{C_t^0}
\right).
\end{equation}

\begin{proposition}[Stability of the transverse equation]\label{prop:6-2}
If \(CM^C\delta\le1/2\), the solution of \eqref{eq:6-10} satisfies
\begin{equation}\label{eq:6-32}
\|f\|_*
\le CM^C
\left(
|b_f|+\left\|\frac R{w_c}\right\|_\infty
\right).
\end{equation}
In particular, suppose that \(\widetilde f=\widetilde f(t,\mathbf a)\) satisfies
\begin{equation}\label{eq:6-33}
\begin{cases}
-(p_K\dot{\widetilde f})^{\boldsymbol\cdot}
+c_K\widetilde f=0,\\[4pt]
\widetilde f(0,\mathbf a)=0,\qquad
\widetilde f(t_f,\mathbf a)=1,
\end{cases}
\end{equation}
then
\begin{equation}\label{eq:6-34}
\|\widetilde f-f_c\|_*
\le CM^C\delta,
\end{equation}
and
\begin{equation}\label{eq:6-35}
|\dot{\widetilde f}(0,\mathbf a)-a_c|
\le CM^C\delta a_c.
\end{equation}
\end{proposition}

\begin{proof}
Rewrite \eqref{eq:6-10} as
\[
-(p_{K,*}\dot f)^{\boldsymbol\cdot}
+c_{K,*}f
={}R+
\big[(p_K-p_{K,*})\dot f\big]^{\boldsymbol\cdot} -(c_K-c_{K,*})f.
\]
By \eqref{eq:6-21} and \eqref{eq:6-31},
\[
\left\|
\frac{
[(p_K-p_{K,*})\dot f]^{\boldsymbol\cdot}
-(c_K-c_{K,*})f
}{w_c}
\right\|_\infty \le C\delta\|f\|_*.
\]
Applying Lemma~\ref{lem:6-1} gives
\[
\|f\|_*
\le CM^C
\left(
|b_f|+\left\|\frac R{w_c}\right\|_\infty
\right)
+CM^C\delta\|f\|_*.
\]
Absorbing the last term proves \eqref{eq:6-32}. Set \(f=\widetilde f-f_c\). Then
\[
\begin{cases}
-(p_K\dot f)^{\boldsymbol\cdot}+c_Kf
=\big[(p_K-p_{K,*})\dot f_c\big]^{\boldsymbol\cdot}
-(c_K-c_{K,*})f_c,\\[4pt]
f(0)=f(t_f)=0.
\end{cases}
\]
By \eqref{eq:6-25} and \eqref{eq:6-32}, we obtain \eqref{eq:6-34}. Letting \(t\to0\) and using \(w_c(0)=a_c\) gives \eqref{eq:6-35}.
\end{proof}

Suppose the coefficients, forcing term and boundary data depend smoothly on the initial position. The representation by initial value solutions in the proof of Proposition~\ref{prop:6-1} allows us to differentiate \eqref{eq:6-10} with respect to the initial position. For every multi-index \(\beta\),
\begin{equation}\label{eq:6-36}
-(p_K\partial_t\partial_{\mathbf a}^\beta f)^{\boldsymbol\cdot}
+c_K\partial_{\mathbf a}^\beta f =\partial_{\mathbf a}^\beta R +\sum_{0<\gamma\le\beta}
\binom{\beta}{\gamma}
\left[
\partial_t\left(
\partial_{\mathbf a}^\gamma p_K
\,\partial_t\partial_{\mathbf a}^{\beta-\gamma}f
\right)
-\partial_{\mathbf a}^\gamma c_K
\,\partial_{\mathbf a}^{\beta-\gamma}f
\right].
\end{equation}
Only lower order derivatives of the unknown occur on the right. The corresponding derivative estimates follow by induction from \eqref{eq:6-32}.

\subsection{The single-phase expansion and the momentum equation}

Let \(\Psi\) be as in \eqref{eq:5-83}. Choose a smooth cutoff \(\chi\) supported in \(U\) such that
\[
0\le\chi\le1,\qquad
\chi=1\quad\text{near }a_*.
\]
Introduce the periodic variable
\begin{equation}\label{eq:6-37}
\varphi=\frac{\phi(\mathbf a)}{\varepsilon},
\qquad 0<\varepsilon\le1.
\end{equation}
For a function of \(\varphi\) with period \(2\pi\), write
\begin{equation}\label{eq:6-38}
\overline f
=\frac1{2\pi}\int_0^{2\pi}f(t,\mathbf a,\varphi)
\dd \varphi,
\qquad
f^\circ=f-\overline f.
\end{equation}
Define
\begin{equation}\label{eq:6-39}
\mathcal T_\varepsilon f(t,\mathbf a)
=f\left(t,\mathbf a,
\frac{\phi(\mathbf a)}{\varepsilon}\right).
\end{equation}
By the chain rule,
\[
\nabla_{\mathbf a}\mathcal T_\varepsilon f
=\mathcal T_\varepsilon\nabla_\varepsilon f,
\]
where
\begin{equation}\label{eq:6-40}
\nabla_\varepsilon f
=\nabla_{\mathbf a}f
+\frac1\varepsilon
\nabla_{\mathbf a}\phi\,\partial_\varphi f.
\end{equation}
Similarly, for a vector field \(\zeta\), define
\begin{equation}\label{eq:6-41}
D_\varepsilon\zeta
=D_{\mathbf a}\zeta
+\frac1\varepsilon
\partial_\varphi\zeta\otimes\nabla_{\mathbf a}\phi.
\end{equation}
Since \(\phi\) is independent of time,
\begin{equation}\label{eq:6-42}
\partial_t\mathcal T_\varepsilon f
=\mathcal T_\varepsilon\partial_tf.
\end{equation}
Consider the flow map
\begin{equation}\label{eq:6-43}
Y_\varepsilon=Y+\mathcal T_\varepsilon\zeta.
\end{equation}

\begin{proposition}[Expansion of the momentum equation]\label{prop:6-3}
Define
\begin{equation}\label{eq:6-44}
\mathbf M(\zeta)
={}(F_Y+D_\varepsilon\zeta)^\top
\rho_0\partial_t^2(Y+\zeta) +\nabla_\varepsilon\left[
p\circ Y-\zeta\cdot\rho_0\partial_t^2Y
+\frac12\zeta\cdot H_Y\zeta
\right].
\end{equation}
Then
\begin{equation}\label{eq:6-45}
\mathbf M(\zeta)
={}F_Y^\top\mathcal L_Y\zeta
+(D_\varepsilon\zeta)^\top\mathcal L_Y\zeta +\frac12\zeta^\top(\nabla_{\mathbf a}H_Y)\zeta,
\end{equation}
where the \(k\)th component of the last term is
\[
\frac12\zeta^\top
(\partial_{\mathbf a_k}H_Y)\zeta.
\]
Moreover,
\begin{equation}\label{eq:6-46}
\mathcal M(Y_\varepsilon)
=\mathbb P\mathcal T_\varepsilon\mathbf M(\zeta).
\end{equation}
\end{proposition}

\begin{proof}
By \eqref{eq:6-1},
\[
F_Y^\top\rho_0\partial_t^2Y
=-\nabla_{\mathbf a}(p\circ Y).
\]
By \eqref{eq:3-19},
\[
D_{\mathbf a}(\rho_0\partial_t^2Y)
=-H_YF_Y.
\]
By the symmetry of \(H_Y\),
\[
\nabla_\varepsilon
(\zeta\cdot\rho_0\partial_t^2Y) =(D_\varepsilon\zeta)^\top
\rho_0\partial_t^2Y-F_Y^\top H_Y\zeta.
\]
On the other hand,
\[
\frac12\nabla_\varepsilon(\zeta\cdot H_Y\zeta)
={}(D_\varepsilon\zeta)^\top H_Y\zeta +\frac12\zeta^\top(\nabla_{\mathbf a}H_Y)\zeta.
\]
Substitution into \eqref{eq:6-44} gives
\[
\mathbf M(\zeta)
={}F_Y^\top
(\rho_0\partial_t^2\zeta+H_Y\zeta) +(D_\varepsilon\zeta)^\top
(\rho_0\partial_t^2\zeta+H_Y\zeta) +\frac12\zeta^\top(\nabla_{\mathbf a}H_Y)\zeta.
\]
Together with \eqref{eq:6-3}, this proves \eqref{eq:6-45}. By \eqref{eq:6-40} and \eqref{eq:6-42}, after evaluation at the phase in \eqref{eq:6-44}, the second term is a gradient in \(\mathbf a\). Hence by \eqref{eq:3-30},
\[
\mathbb P\mathcal T_\varepsilon\mathbf M(\zeta)
=\mathbb P\left[
(D_{\mathbf a}Y_\varepsilon)^\top
\rho_0\partial_t^2Y_\varepsilon
\right] =\mathcal M(Y_\varepsilon).
\]
\end{proof}

Expand the displacement as
\begin{equation}\label{eq:6-47}
\zeta=\sum_{j\ge1}\varepsilon^j\xi_j,
\qquad
\xi_j=m_j+\zeta_j,
\end{equation}
where
\begin{equation}\label{eq:6-48}
m_j=\overline{\xi_j},
\qquad
\overline{\zeta_j}=0.
\end{equation}
We work to finite order and use \([\varepsilon^j]\) to denote the coefficient of \(\varepsilon^j\). Set
\[
\mathbf M_j=[\varepsilon^j]\mathbf M(\zeta).
\]
By \eqref{eq:6-41},
\[
D_\varepsilon\zeta
=\sum_{j\ge1}\varepsilon^jD_{\mathbf a}\xi_j
+\sum_{j\ge1}\varepsilon^{j-1}
\partial_\varphi\xi_j\otimes\nabla_{\mathbf a}\phi.
\]
Substituting into \eqref{eq:6-45} gives
\begin{equation}\label{eq:6-49}
\mathbf M_j
={}F_Y^\top\mathcal L_Y\xi_j+\mathbf R_j +\nabla_{\mathbf a}\phi
\sum_{\ell=1}^j
\partial_\varphi\xi_\ell
\cdot\mathcal L_Y\xi_{j+1-\ell},
\end{equation}
where
\begin{equation}\label{eq:6-50}
\mathbf R_j
=\sum_{\ell=1}^{j-1}
\bigg[
(D_{\mathbf a}\xi_\ell)^\top
\mathcal L_Y\xi_{j-\ell} +\frac12\xi_\ell^\top
(\nabla_{\mathbf a}H_Y)\xi_{j-\ell}
\bigg].
\end{equation}
In particular, \(\mathbf R_1=0\). Introduce periodic functions \(\pi_j\) of mean zero, with \(\pi_1=0\), and require that
\begin{equation}\label{eq:6-51}
\begin{cases}
\mathbb P\overline{\mathbf M_j}=0,\\[4pt]
\mathbf M_j^\circ
=\nabla_{\mathbf a}\pi_j
+\nabla_{\mathbf a}\phi\,\partial_\varphi\pi_{j+1}.
\end{cases}
\end{equation}
The right-hand side of the second equation is the coefficient of \(\varepsilon^j\) in
\[
\nabla_\varepsilon
\left(\sum_{\ell\ge1}\varepsilon^\ell\pi_\ell\right).
\]

\subsection{Normal and transverse displacements}

By \eqref{eq:6-6}, \(T_K\) and \(\mathbf n\) form an orthogonal basis of the meridional plane. In the neighborhood \(U\) away from the axis, we solve for the oscillatory terms involving
\[
l,\qquad \mathbf n/|\mathbf n|^2,\qquad |\nabla_{\mathbf a}\phi|^{-2}.
\]
Since \(\operatorname{supp}\chi\) is compactly contained in \(U\), terms supported in \(\operatorname{supp}\chi\) extend by zero outside \(U\). Write the oscillatory displacement as
\begin{equation}\label{eq:6-52}
\zeta_j=\mathbf n_j+T_Kf_j,
\qquad
\mathbf n_j\parallel\mathbf n,
\end{equation}
where
\[
\overline{\mathbf n_j}=0,\qquad
\overline{f_j}=0.
\]
Set
\begin{equation}\label{eq:6-53}
\partial_\parallel=l\cdot\nabla_{\mathbf a}.
\end{equation}
We first determine the normal displacement from the volume constraint.

\begin{proposition}[The normal displacement]\label{prop:6-4}
Set
\begin{equation}\label{eq:6-54}
G_{j-1}
=[\varepsilon^{j-1}]
\left[
\det D_\varepsilon
\left(
Y+\sum_{\ell=1}^{j-1}\varepsilon^\ell\xi_\ell
\right)-1
\right].
\end{equation}
Then the choice
\begin{equation}\label{eq:6-55}
\mathbf n_j
=-\frac{\mathbf n}{|\mathbf n|^2}
\partial_\varphi^{-1}G_{j-1}^\circ,
\end{equation}
cancels the oscillatory part of the volume error at order \(j-1\). Here \(\partial_\varphi^{-1}f\) denotes the periodic primitive of mean zero of the periodic function \(f\) of mean zero.
\end{proposition}

\begin{proof}
By multilinearity of the determinant,
\begin{equation}\label{eq:6-56}
\det D_\varepsilon(Y+\zeta) =\det(F_Y+D_{\mathbf a}\zeta) +\frac1\varepsilon
\partial_\varphi\zeta\cdot
\operatorname{cof}(F_Y+D_{\mathbf a}\zeta)
\nabla_{\mathbf a}\phi.
\end{equation}
At order \(\varepsilon^{j-1}\), the only term involving \(\xi_j\) is
\[
\partial_\varphi\xi_j\cdot
(\operatorname{cof}F_Y)\nabla_{\mathbf a}\phi.
\]
Since \(\det F_Y=1\), it follows from \eqref{eq:6-5} that
\[
(\operatorname{cof}F_Y)\nabla_{\mathbf a}\phi
=F_Y^{-\top}\nabla_{\mathbf a}\phi
=\mathbf n.
\]
Thus by \eqref{eq:6-6}, \eqref{eq:6-48} and \eqref{eq:6-52},
\[
\mathbf n\cdot\partial_\varphi\xi_j
=\mathbf n\cdot\partial_\varphi\mathbf n_j
+\mathbf n\cdot T_K\partial_\varphi f_j =\mathbf n\cdot\partial_\varphi\mathbf n_j.
\]
Hence the oscillatory part of the volume error at order \(j-1\) is
\[
G_{j-1}^\circ
+\mathbf n\cdot\partial_\varphi\mathbf n_j.
\]
Setting this equal to zero gives \eqref{eq:6-55}.
\end{proof}

We next determine the transverse displacement.

\begin{proposition}[The transverse displacement]\label{prop:6-5}
The projection of the oscillatory momentum equation in \eqref{eq:6-51} onto \(l\) is equivalent to
\begin{equation}\label{eq:6-57}
-(p_K\dot f_j)^{\boldsymbol\cdot}+c_Kf_j
=\frac1{\rho_0}
\left(
T_K\cdot\mathcal L_Y\mathbf n_j
+l\cdot\mathbf R_j^\circ
-\partial_\parallel\pi_j
\right).
\end{equation}
\end{proposition}

\begin{proof}
Take the inner product of the oscillatory part of \eqref{eq:6-49} with \(l\). Since \(l\cdot\nabla_{\mathbf a}\phi=0\),
\[
l\cdot\mathbf M_j^\circ
=T_K\cdot\mathcal L_Y\zeta_j
+l\cdot\mathbf R_j^\circ.
\]
On the other hand, by \eqref{eq:6-51},
\[
l\cdot\mathbf M_j^\circ
=l\cdot\nabla_{\mathbf a}\pi_j
=\partial_\parallel\pi_j.
\]
Combining this with \eqref{eq:6-52} gives
\[
T_K\cdot\mathcal L_Y(T_Kf_j)
={}\partial_\parallel\pi_j
-T_K\cdot\mathcal L_Y\mathbf n_j -l\cdot\mathbf R_j^\circ.
\]
Now \eqref{eq:6-8} gives \eqref{eq:6-57}.
\end{proof}

For the corresponding \(\alpha\) in \eqref{eq:4-40}, impose on \eqref{eq:6-57} the boundary conditions
\begin{equation}\label{eq:6-58}
\begin{cases}
f_j(0)=0,\qquad j\ge1,\\[4pt]
f_1(t_f)=\alpha\mu(t_f)\chi(a)\Psi(\varphi),\\[4pt]
f_j(t_f)=0,\qquad j\ge2.
\end{cases}
\end{equation}
By Proposition~\ref{prop:6-1}, equation \eqref{eq:6-57} has a unique solution. The coefficients are independent of \(\varphi\), and the forcing term and boundary data have mean zero. Averaging \eqref{eq:6-57} therefore gives
\[
\begin{cases}
-(p_K\partial_t\overline{f_j})^{\boldsymbol\cdot}
+c_K\overline{f_j}=0,\\[4pt]
\overline{f_j}(0)=\overline{f_j}(t_f)=0.
\end{cases}
\]
Hence
\[
\overline{f_j}=0.
\]

\begin{proposition}[The first-order displacement and pressure]\label{prop:6-6}
The first-order displacement can be chosen as
\begin{equation}\label{eq:6-59}
\begin{cases}
m_1=0,\qquad\mathbf n_1=0,\\[4pt]
f_1=\alpha\mu(t_f)\chi(a)\widetilde f(t,\mathbf a)
\Psi(\varphi),\\[4pt]
\xi_1=T_Kf_1.
\end{cases}
\end{equation}
The corresponding momentum coefficient satisfies
\begin{equation}\label{eq:6-60}
\mathbf M_1
=\nabla_{\mathbf a}\phi\,
\frac{\mathbf n\cdot\mathcal L_Y\xi_1}
{|\mathbf n|^2}.
\end{equation}
Thus we may take
\begin{equation}\label{eq:6-61}
\pi_2
=\partial_\varphi^{-1}
\left(
\frac{\mathbf n\cdot\mathcal L_Y\xi_1}
{|\mathbf n|^2}
\right).
\end{equation}
\end{proposition}

\begin{proof}
By \eqref{eq:6-1} and \eqref{eq:6-54},
\[
G_0=\det F_Y-1=0.
\]
Hence \eqref{eq:6-55} gives \(\mathbf n_1=0\). Since \(\mathbf R_1=0,\ \pi_1=0\), it follows from \eqref{eq:6-57} and \eqref{eq:6-58} that
\[
\begin{cases}
-(p_K\dot f_1)^{\boldsymbol\cdot}+c_Kf_1=0,\\[4pt]
f_1(0)=0,\\[4pt]
f_1(t_f)=\alpha\mu(t_f)\chi(a)\Psi(\varphi).
\end{cases}
\]
By \eqref{eq:6-33}, we obtain \eqref{eq:6-59}. Using \eqref{eq:6-8} gives
\begin{equation}\label{eq:6-62}
T_K\cdot\mathcal L_Y\xi_1=0.
\end{equation}
Since \(\mathcal L_Y\xi_1\) is a meridional vector, \eqref{eq:6-6} gives
\[
\mathcal L_Y\xi_1
=\frac{\mathbf n\cdot\mathcal L_Y\xi_1}
{|\mathbf n|^2}\mathbf n.
\]
On the other hand,
\begin{equation}\label{eq:6-63}
\partial_\varphi\xi_1\cdot\mathcal L_Y\xi_1
=\partial_\varphi f_1
\,T_K\cdot\mathcal L_Y\xi_1 =0.
\end{equation}
Substituting into \eqref{eq:6-49} gives
\[
\mathbf M_1
=F_Y^\top\mathcal L_Y\xi_1 =F_Y^\top\mathbf n\,
\frac{\mathbf n\cdot\mathcal L_Y\xi_1}
{|\mathbf n|^2}.
\]
Since \(F_Y^\top\mathbf n=\nabla_{\mathbf a}\phi\), we obtain \eqref{eq:6-60}. As \(\overline{\xi_1}=0\), we have \(\overline{\mathbf M_1}=0\). Thus \eqref{eq:6-51} gives \eqref{eq:6-61}.
\end{proof}

We next compute the second-order normal displacement. By \eqref{eq:6-56},
\begin{equation}\label{eq:6-64}
G_1
={}\operatorname{div}_{\mathbf a}(F_Y^{-1}\xi_1) -\mathbf n\cdot
(D_{\mathbf a}\xi_1)F_Y^{-1}
\partial_\varphi\xi_1.
\end{equation}
Indeed, by \eqref{eq:6-59} and \eqref{eq:6-6},
\[
\mathbf n\cdot\partial_\varphi\xi_1=0.
\]
Differentiating the cofactor matrix at \(F_Y\) gives \eqref{eq:6-64}. For the following computation only, write \(K=(K_1,K_2)^\top\), where \(K_1,K_2\) are the components of \(K\). Then
\[
l^r=-\frac L{r_0}K_2,
\qquad
l^z=K_1.
\]
Thus
\[
\operatorname{div}_{\mathbf a}l
=\frac1{r_0}\partial_{r_0}(r_0l^r)
+\partial_{z_0}l^z=0.
\]
By \eqref{eq:6-59},
\[
\operatorname{div}_{\mathbf a}(F_Y^{-1}\xi_1)
=\operatorname{div}_{\mathbf a}(lf_1) =\partial_\parallel f_1.
\]
Since
\[
F_Y^{-1}\partial_\varphi\xi_1
=l\partial_\varphi f_1,
\]
we have
\[
\mathbf n\cdot
(D_{\mathbf a}\xi_1)F_Y^{-1}
\partial_\varphi\xi_1 =\mathbf n\cdot\partial_\parallel(T_Kf_1)
\,\partial_\varphi f_1 =(\mathbf n\cdot\partial_\parallel T_K)
f_1\partial_\varphi f_1.
\]
It follows that
\begin{equation}\label{eq:6-65}
G_1
=\partial_\parallel f_1
-(\mathbf n\cdot\partial_\parallel T_K)
f_1\partial_\varphi f_1.
\end{equation}
Using
\[
f_1\partial_\varphi f_1
=\frac12\partial_\varphi(f_1^2),
\]
in \eqref{eq:6-55} gives
\begin{equation}\label{eq:6-66}
\mathbf n_2
=-\frac{\mathbf n}{|\mathbf n|^2}
\bigg[
\partial_\parallel\partial_\varphi^{-1}f_1 -\frac12(\mathbf n\cdot\partial_\parallel T_K)
\big(f_1^2-\overline{f_1^2}\big)
\bigg].
\end{equation}

\subsection{The volume constraint and the three-dimensional mean displacement}

Set
\[
\mathcal C(A)=\operatorname{cof}A.
\]
Denote by \(\operatorname{div}_\varepsilon\) the divergence operator associated with \eqref{eq:6-40}, namely,
\begin{equation}\label{eq:6-67}
\operatorname{div}_\varepsilon b
=\operatorname{div}_{\mathbf a}b
+\frac1\varepsilon
\nabla_{\mathbf a}\phi\cdot\partial_\varphi b.
\end{equation}

\begin{proposition}[The volume constraint in divergence form]\label{prop:6-7}
Define
\begin{equation}\label{eq:6-68}
\mathbf b
=\int_0^1
\mathcal C(F_Y+sD_\varepsilon\zeta)^\top
\zeta\dd s.
\end{equation}
Then
\begin{equation}\label{eq:6-69}
\det D_\varepsilon(Y+\zeta)-1
=\operatorname{div}_\varepsilon\mathbf b,
\end{equation}
and
\begin{equation}\label{eq:6-70}
\overline{\det D_\varepsilon(Y+\zeta)-1}
=\operatorname{div}_{\mathbf a}\overline{\mathbf b}.
\end{equation}
\end{proposition}

\begin{proof}
Using \eqref{eq:6-40}, write
\[
\partial_i^\varepsilon
=\partial_{\mathbf a_i}
+\frac1\varepsilon
\partial_{\mathbf a_i}\phi\,\partial_\varphi.
\]
Since
\[
\partial_{\mathbf a_i}\partial_{\mathbf a_j}\phi
=\partial_{\mathbf a_j}\partial_{\mathbf a_i}\phi,
\]
we have
\[
\partial_i^\varepsilon\partial_j^\varepsilon
=\partial_j^\varepsilon\partial_i^\varepsilon.
\]
Thus the Piola identity still holds. Differentiating with respect to \(s\) gives
\[
\frac{\mathrm d}{\mathrm ds}
\det(F_Y+sD_\varepsilon\zeta) =\mathcal C(F_Y+sD_\varepsilon\zeta):
D_\varepsilon\zeta =\operatorname{div}_\varepsilon
\left[
\mathcal C(F_Y+sD_\varepsilon\zeta)^\top
\zeta
\right].
\]
Integrating from \(0\) to \(1\) and using \(\det F_Y=1\) gives \eqref{eq:6-69}. By periodicity,
\[
\overline{\partial_\varphi\mathbf b}=0.
\]
Averaging \eqref{eq:6-69} gives \eqref{eq:6-70}.
\end{proof}

Since each entry of the three-dimensional cofactor matrix is a homogeneous quadratic polynomial,
\[
\mathcal C(A+sB)
=\mathcal C(A)+s\mathcal C'(A)[B]+s^2\mathcal C(B).
\]
Substituting into \eqref{eq:6-68} gives
\begin{equation}\label{eq:6-71}
\mathbf b
={}F_Y^{-1}\zeta
+\frac12\mathcal C'(F_Y)[D_\varepsilon\zeta]^\top\zeta +\frac13\mathcal C(D_\varepsilon\zeta)^\top\zeta.
\end{equation}
Since \(\partial_\varphi\zeta\otimes\nabla_{\mathbf a}\phi\) has rank at most one, all its second-order minors vanish. Hence
\begin{equation}\label{eq:6-72}
\mathcal C(D_\varepsilon\zeta)
={}\mathcal C(D_{\mathbf a}\zeta) +\frac1\varepsilon
\mathcal C'(D_{\mathbf a}\zeta)
[\partial_\varphi\zeta\otimes\nabla_{\mathbf a}\phi].
\end{equation}

\begin{lemma}[A cofactor identity]\label{lem:6-2}
For all \(u,v\in\R^3\),
\begin{equation}\label{eq:6-73}
\mathcal C'(F_Y)
[u\otimes\nabla_{\mathbf a}\phi]^\top v =(\mathbf n\cdot u)F_Y^{-1}v
-(\mathbf n\cdot v)F_Y^{-1}u.
\end{equation}
In particular, this expression vanishes when both \(u,v\) are parallel to \(T_K\).
\end{lemma}

\begin{proof}
By
\[
\mathcal C(A)^\top=(\det A)A^{-1},
\]
and \(\det F_Y=1\), we have
\[
\mathcal C'(F_Y)[B]^\top
={}\operatorname{tr}(F_Y^{-1}B)F_Y^{-1} -F_Y^{-1}BF_Y^{-1}.
\]
Taking \(B=u\otimes\nabla_{\mathbf a}\phi\) gives
\[
\operatorname{tr}(F_Y^{-1}B)
=\nabla_{\mathbf a}\phi\cdot F_Y^{-1}u =\mathbf n\cdot u,
\]
and
\[
F_Y^{-1}BF_Y^{-1}v
=(\mathbf n\cdot v)F_Y^{-1}u.
\]
This proves \eqref{eq:6-73}. The last assertion follows from \eqref{eq:6-6}.
\end{proof}

By \eqref{eq:6-59}, \eqref{eq:6-71} and Lemma~\ref{lem:6-2},
\[
[\varepsilon]\overline{\mathbf b}=0.
\]
Together with \eqref{eq:6-60}, this proves both mean equations at first order. For \(j\ge2\), set
\begin{equation}\label{eq:6-74}
\mathbf b_j^0
=[\varepsilon^j]\overline{\mathbf b}\big|_{m_j=0}.
\end{equation}

\begin{proposition}[The mean volume constraint]\label{prop:6-8}
For every \(j\ge2\),
\begin{equation}\label{eq:6-75}
[\varepsilon^j]\overline{\mathbf b}
=F_Y^{-1}m_j+\mathbf b_j^0,
\end{equation}
where \(\mathbf b_j^0\) depends only on lower order displacements and the normal displacement of order \(j\), denoted by \(\mathbf n_j\).
\end{proposition}

\begin{proof}
Consider the third term in \eqref{eq:6-71}. By \eqref{eq:6-72}, each product contains at most one fast derivative. If it contains \(\xi_j\), its order is at least
\[
j+1+1-1=j+1.
\]
Thus at order \(j\) this term is independent of \(\xi_j\). In the second term of \eqref{eq:6-71}, the contribution at order \(j\) involving \(\xi_j\) is
\[
\frac12\overline{
\mathcal C'(F_Y)
[\partial_\varphi\xi_1\otimes\nabla_{\mathbf a}\phi]^\top
\xi_j} +\frac12\overline{
\mathcal C'(F_Y)
[\partial_\varphi\xi_j\otimes\nabla_{\mathbf a}\phi]^\top
\xi_1}.
\]
Since
\[
\overline{\partial_\varphi\xi_1}=0,
\qquad
\partial_\varphi m_j=0,
\]
neither term contains \(m_j\). By \eqref{eq:6-59} and Lemma~\ref{lem:6-2}, the transverse displacement \(T_Kf_j\) contributes nothing to either term. Thus the only term involving \(m_j\) is
\[
[\varepsilon^j]\overline{F_Y^{-1}\zeta}
=F_Y^{-1}m_j.
\]
This proves \eqref{eq:6-75}.
\end{proof}

For example, at second order, \eqref{eq:6-71}--\eqref{eq:6-73} give
\begin{equation}\label{eq:6-76}
\mathbf b_2^0
={}\frac12\overline{
\mathcal C'(F_Y)[D_{\mathbf a}\xi_1]^\top\xi_1} -l\,\overline{
(\mathbf n\cdot\mathbf n_2)\partial_\varphi f_1}.
\end{equation}
Indeed, the two terms involving \(\mathbf n_2\) are
\[
-\frac12l\,
\overline{(\mathbf n\cdot\mathbf n_2)
\partial_\varphi f_1},
\]
and
\[
\frac12l\,
\overline{(\mathbf n\cdot\partial_\varphi\mathbf n_2)f_1}.
\]
Integrating the second term by parts in \(\varphi\) gives \eqref{eq:6-76}. The third term in \eqref{eq:6-71} vanishes at second order since for every matrix \(A\),
\[
\mathcal C'(A)
[T_K\otimes\nabla_{\mathbf a}\phi]^\top T_K=0.
\]
For invertible \(A\), this follows from the derivative formula for the cofactor matrix. The general case follows by continuity.

\subsection{The three-dimensional mean equations and their successive solution}

Returning to \eqref{eq:6-49}, set
\begin{equation}\label{eq:6-77}
\mathbf M_j^0
=\overline{\mathbf M_j}\big|_{m_j=0}.
\end{equation}

\begin{proposition}[The mean momentum equation]\label{prop:6-9}
For every \(j\ge2\),
\begin{equation}\label{eq:6-78}
\overline{\mathbf M_j}
=F_Y^\top\mathcal L_Ym_j+\mathbf M_j^0.
\end{equation}
\end{proposition}

\begin{proof}
By \eqref{eq:6-50}, the term \(\mathbf R_j\) depends only on lower order displacements. The sum in \eqref{eq:6-49} contains two terms involving \(\xi_j\),
\[
\partial_\varphi\xi_1\cdot\mathcal L_Y\xi_j,
\qquad
\partial_\varphi\xi_j\cdot\mathcal L_Y\xi_1.
\]
Since \(\partial_\varphi m_j=0\), the second term is independent of \(m_j\). For the first term,
\[
\overline{
\partial_\varphi\xi_1\cdot\mathcal L_Ym_j}
=\overline{\partial_\varphi\xi_1}
\cdot\mathcal L_Ym_j =0.
\]
Hence after averaging, the only term involving \(m_j\) is
\[
\overline{F_Y^\top\mathcal L_Y\xi_j}
=F_Y^\top\mathcal L_Ym_j.
\]
This gives \eqref{eq:6-78}.
\end{proof}

Moreover, by \eqref{eq:6-57} and \eqref{eq:6-59},
\begin{equation}\label{eq:6-79}
\overline{
\partial_\varphi\xi_1\cdot\mathcal L_Y\xi_j} =\overline{
\partial_\varphi f_1
\left(\partial_\parallel\pi_j
-l\cdot\mathbf R_j^\circ\right)}.
\end{equation}
By \eqref{eq:6-62},
\begin{equation}\label{eq:6-80}
\overline{
\partial_\varphi\xi_j\cdot\mathcal L_Y\xi_1}
=\overline{
\partial_\varphi\mathbf n_j\cdot\mathcal L_Y\xi_1}.
\end{equation}
In particular, for \(j=2\),
\begin{equation}\label{eq:6-81}
\mathbf M_2^0
={}\overline{\mathbf R_2}
+\nabla_{\mathbf a}\phi
\bigg[
\overline{\partial_\varphi f_1\,
\partial_\parallel\pi_2} +
\overline{\partial_\varphi\mathbf n_2
\cdot\mathcal L_Y\xi_1}
\bigg].
\end{equation}
Here we used
\[
\overline{
\partial_\varphi f_1\,
l\cdot\mathbf R_2^\circ}=0.
\]
Indeed, by \eqref{eq:6-50} and \eqref{eq:6-59}, the term \(\mathbf R_2\) is the product of a vector independent of \(\varphi\) and \(\Psi^2\). Thus the preceding mean vanishes since
\[
\overline{\Psi'}=0,
\qquad
\overline{\Psi'\Psi^2}
=\frac13\overline{\partial_\varphi(\Psi^3)}=0.
\]
Equations \eqref{eq:6-51}, \eqref{eq:6-70}, \eqref{eq:6-75} and \eqref{eq:6-78} give the first two equations for the mean displacement. We impose \(m_j(0)=0\) to fix the initial position and choose the terminal condition as in \eqref{eq:3-36}. We thus solve
\begin{equation}\label{eq:6-82}
\begin{cases}
\mathbb P[F_Y^\top\mathcal L_Ym_j]
=-\mathbb P\mathbf M_j^0,\\[4pt]
\mathbb Q(F_Y^{-1}m_j)
=-\mathbb Q\mathbf b_j^0,\\[4pt]
m_j(0)=0,\\[4pt]
\mathbb P(F_Y^{-1}m_j)(t_f)=0.
\end{cases}
\end{equation}

\begin{proposition}[Solvability of the mean equations]\label{prop:6-10}
Assume that \eqref{eq:6-2} holds and that the lower order displacements satisfy
\begin{equation}\label{eq:6-83}
\xi_\ell(0,\mathbf a,\varphi)=0,
\qquad 1\le\ell<j.
\end{equation}
Then \eqref{eq:6-82} has a unique spatially smooth solution \(m_j\). For every nonnegative integer \(s\),
\begin{equation}\label{eq:6-84}
\|m_j\|_{C_t^2H^s}
\le C_s\left(
\|\mathbf M_j^0\|_{C_t^0H^s}
+\|\mathbf b_j^0\|_{C_t^2H^s}
\right),
\end{equation}
where \(C_s\) depends on the lower bounds for the action and density and the corresponding derivative bounds for the background flow.
\end{proposition}

\begin{proof}
By \eqref{eq:6-54} and \eqref{eq:6-83},
\[
G_{j-1}(0)=0.
\]
Thus by \eqref{eq:6-55} and \eqref{eq:6-58},
\[
\mathbf n_j(0)=0,\qquad f_j(0)=0.
\]
By \eqref{eq:6-71}, we obtain
\begin{equation}\label{eq:6-85}
\mathbf b_j^0(0)=0.
\end{equation}
Hence the initial condition in \eqref{eq:6-82} is compatible. By \eqref{eq:3-34}, \eqref{eq:3-35} and \(H_Y^\top=H_Y\), we can write \eqref{eq:6-82} as
\[
\begin{cases}
\mathcal M'(Y)m_j=-\mathbb P\mathbf M_j^0,\\
\mathcal D'(Y)m_j=-\mathbb Q\mathbf b_j^0.
\end{cases}
\]
Set
\[
m_j=F_Y(w-\mathbb Q\mathbf b_j^0).
\]
Then
\[
\mathbb Pw=w,\qquad
w(0)=w(t_f)=0.
\]
Set
\[
b=-\mathbb P\mathbf M_j^0
+\mathcal M'(Y)(F_Y\mathbb Q\mathbf b_j^0).
\]
Thus
\begin{equation}\label{eq:6-86}
\mathbb P\left[
F_Y^\top\mathcal L_Y(F_Yw)
\right]=b.
\end{equation}
As in \eqref{eq:3-42}, take
\[
\mathcal V
=H_0^1((0,t_f);\mathbb PL^2(\R^3)),
\]
so that the corresponding bilinear form is
\[
\mathfrak a(w,v)
=\int_0^{t_f}\int_{\R^3}
\big[
\rho_0\partial_t(F_Yw)
\cdot\partial_t(F_Yv) -(H_YF_Yw)\cdot F_Yv
\big]\dd \mathbf a\dd t.
\]
By \eqref{eq:6-2},
\[
\mathfrak a(w,w)
=\int_{\R^3}
\mathcal Q_{\mathbf a,t_f}^Y(F_Yw)
\dd \mathbf a \ge c_*
\int_0^{t_f}\int_{\R^3}
\rho_0|\partial_t(F_Yw)|^2
\dd \mathbf a\dd t.
\]
The boundedness of \(F_Y^{-1}\) and its time derivative, together with \eqref{eq:3-29}, gives
\[
\mathfrak a(w,w)\ge c\|w\|_{H_t^1L^2}^2.
\]
By the Lax--Milgram theorem, \eqref{eq:6-86} has a unique weak solution. The difference quotient argument in \eqref{eq:3-45} gives, for every integer \(s\ge1\),
\[
\|w\|_{H_t^1H^s}
\le C_s\left(
\|b\|_{L_t^2H^s}
+\|w\|_{H_t^1H^{s-1}}
\right).
\]
Induction yields
\[
\|w\|_{H_t^1H^s}
\le C_s\|b\|_{L_t^2H^s}.
\]
Finally, the time derivative estimates in \eqref{eq:3-47} and \eqref{eq:3-48} give
\[
\|w\|_{C_t^2H^s}
\le C_s\|b\|_{C_t^0H^s}.
\]
Substitution into the formula for \(m_j\) proves \eqref{eq:6-84}. The equations and boundary conditions are invariant under rotations about the axis and reflections across planes through it. By uniqueness, \(m_j\) is axisymmetric and has no azimuthal component.
\end{proof}

Having found \(m_j\), substitute the full displacement
\[
\xi_j=m_j+\mathbf n_j+T_Kf_j
\]
into \eqref{eq:6-49}. By \eqref{eq:6-57},
\[
l\cdot
(\mathbf M_j^\circ-\nabla_{\mathbf a}\pi_j)=0.
\]
Since \(\mathbf M_j^\circ-\nabla_{\mathbf a}\pi_j\) is a meridional vector, \eqref{eq:6-4} implies that it is parallel to \(\nabla_{\mathbf a}\phi\). Thus we take
\begin{equation}\label{eq:6-87}
\pi_{j+1}
=\partial_\varphi^{-1}
\left[
\frac{
\nabla_{\mathbf a}\phi\cdot
(\mathbf M_j^\circ-\nabla_{\mathbf a}\pi_j)}
{|\nabla_{\mathbf a}\phi|^2}
\right].
\end{equation}
This gives the second equation in \eqref{eq:6-51}. The term in \eqref{eq:6-49} given by
\[
\nabla_{\mathbf a}\phi\,
\partial_\varphi\xi_1\cdot\mathcal L_Ym_j
\]
vanishes only after averaging and must be retained in \eqref{eq:6-87}. We thus determine the displacement and pressure coefficients in the order
\begin{equation}\label{eq:6-88}
\begin{aligned}
\big((\xi_\ell)_{\ell<j},\pi_j\big)
&\longrightarrow\mathbf n_j
\longrightarrow f_j\\
&\longrightarrow(\mathbf b_j^0,\mathbf M_j^0)
\longrightarrow m_j
\longrightarrow\pi_{j+1}.
\end{aligned}
\end{equation}
The oscillatory displacement and pressure are supported in \(\operatorname{supp}\chi\). The mean displacement solves \eqref{eq:6-82} on the whole space.

\subsection{Estimates at each order and finite truncation}

Fix an integer \(n\ge6\). Constants may depend on \(n\), the corresponding derivative bounds for the background flow and initial density, the cutoff and the lower bound for the action. They are independent of \(\varepsilon\).

\begin{proposition}[Estimates for the displacement and pressure coefficients]\label{prop:6-11}
Assume \eqref{eq:6-2} and the smallness condition of Proposition~\ref{prop:6-2}. For each fixed \(j\ge1\) and each nonnegative integer \(s\),
\begin{equation}\label{eq:6-89}
\|m_j\|_{C_t^2H^s}\le C_{j,s}.
\end{equation}
For \(|\beta|+k\le s\),
\begin{equation}\label{eq:6-90}
\sup_{\mathbf a,\varphi}
\sum_{\ell=0}^2
\left|
\partial_t^\ell
\partial_{\mathbf a}^\beta
\partial_\varphi^k\zeta_j
\right|
\le C_{j,s}w_c(t),
\end{equation}
and
\begin{equation}\label{eq:6-91}
\sup_{\mathbf a,\varphi}
\left|
\partial_{\mathbf a}^\beta
\partial_\varphi^k\pi_{j+1}
\right|
\le C_{j,s}w_c(t).
\end{equation}
\end{proposition}

\begin{proof}
We argue by induction on \(j\). For \(j=1\), we have \(m_1=0\). By \eqref{eq:6-32}, \eqref{eq:6-36} and \eqref{eq:6-59},
\[
\sup_{\mathbf a,\varphi}
\sum_{\ell=0}^2
\left|
\partial_t^\ell
\partial_{\mathbf a}^\beta
\partial_\varphi^kf_1
\right|
\le C_{1,s}w_c(t).
\]
Together with \(\zeta_1=T_Kf_1\), this gives \eqref{eq:6-90}. Then \eqref{eq:6-61} gives \eqref{eq:6-91}. Suppose the estimates hold for all \(\ell<j\).

\proofstep{Step 1. Normal displacement.}By \eqref{eq:6-54} and \eqref{eq:6-56}, the terms in \(G_{j-1}\) involve lower order displacements and their derivatives in the initial position. Each nonzero term in \(G_{j-1}^\circ\) contains a lower order oscillatory displacement or one of its derivatives. Terms involving only mean displacements are independent of \(\varphi\) and vanish upon subtraction of the mean. By induction and the product rule,
\begin{equation}\label{eq:6-92}
\sup_{\mathbf a,\varphi}
\sum_{\ell=0}^2
\left|
\partial_t^\ell
\partial_{\mathbf a}^\beta
\partial_\varphi^kG_{j-1}^\circ
\right|
\le C_{j,s}w_c(t).
\end{equation}
Here we use the Sobolev embedding for the mean displacement,
\[
H^{s+2}(\R^3)
\hookrightarrow W^{s,\infty}(\R^3).
\]
Since \(\mathbf n\ne0\) and \(\overline{G_{j-1}^\circ}=0\), it follows from \eqref{eq:6-55} that
\begin{equation}\label{eq:6-93}
\sup_{\mathbf a,\varphi}
\sum_{\ell=0}^2
\left|
\partial_t^\ell
\partial_{\mathbf a}^\beta
\partial_\varphi^k\mathbf n_j
\right|
\le C_{j,s}w_c(t).
\end{equation}

\proofstep{Step 2. Transverse displacement.}Denote the right-hand side of \eqref{eq:6-57} by \(R_j\), so that
\[
R_j=\frac1{\rho_0}
\left(
T_K\cdot\mathcal L_Y\mathbf n_j
+l\cdot\mathbf R_j^\circ
-\partial_\parallel\pi_j
\right).
\]
Applying \eqref{eq:6-91} at order \(j-1\) to the pressure coefficient \(\pi_j\) and using \eqref{eq:6-50} and \eqref{eq:6-93} gives
\begin{equation}\label{eq:6-94}
\sup_{\mathbf a,\varphi}
\left|
\partial_{\mathbf a}^\beta
\partial_\varphi^kR_j
\right|
\le C_{j,s}w_c(t).
\end{equation}
Differentiate \eqref{eq:6-57} in \(\varphi\). Then \eqref{eq:6-36} and Proposition~\ref{prop:6-2} give successively
\[
\sup_{\mathbf a,\varphi}
\sum_{\ell=0}^2
\left|
\partial_t^\ell
\partial_{\mathbf a}^\beta
\partial_\varphi^kf_j
\right|
\le C_{j,s}w_c(t).
\]
By \eqref{eq:6-52} and \eqref{eq:6-93}, this proves \eqref{eq:6-90}.

\proofstep{Step 3. Mean displacement.}By \eqref{eq:6-50}, \eqref{eq:6-71}, \eqref{eq:6-74} and \eqref{eq:6-77},
\[
\mathbf b_j^0,\qquad\mathbf M_j^0
\]
are finite sums of products of the displacements already determined and their derivatives. For terms with oscillatory factors, the support lies in the bounded set \(U\), so \eqref{eq:6-90} gives the required \(H^s\) bounds. For terms involving only mean displacements, we use
\[
\|fg\|_{H^s}
\le C_s\left(
\|f\|_{H^s}\|g\|_{L^\infty}
+\|f\|_{L^\infty}\|g\|_{H^s}
\right),
\]
which together with the induction hypothesis gives
\[
\|\mathbf b_j^0\|_{C_t^2H^s}
+\|\mathbf M_j^0\|_{C_t^0H^s}
\le C_{j,s}.
\]
Now \eqref{eq:6-84} proves \eqref{eq:6-89}.

\proofstep{Step 4. Oscillatory pressure.}By \eqref{eq:6-49}, every term in \(\mathbf M_j^\circ\) contains an oscillatory factor or one of its derivatives. Thus by \eqref{eq:6-89}, \eqref{eq:6-90} and the induction hypothesis,
\[
\sup_{\mathbf a,\varphi}
\left|
\partial_{\mathbf a}^\beta
\partial_\varphi^k\mathbf M_j^\circ
\right|
\le C_{j,s}w_c(t).
\]
Applying \eqref{eq:6-87} proves \eqref{eq:6-91}.
\end{proof}

We now truncate the expansion. Define
\begin{equation}\label{eq:6-95}
\zeta^{[n]}
=\sum_{j=1}^n\varepsilon^j\xi_j,
\end{equation}
and add the normal displacement of order \(n+1\),
\begin{equation}\label{eq:6-96}
\zeta
=\zeta^{[n]}+\varepsilon^{n+1}\mathbf n_{n+1}.
\end{equation}
The corresponding approximate flow map is
\begin{equation}\label{eq:6-97}
Y_\varepsilon
=Y+\mathcal T_\varepsilon\zeta.
\end{equation}
Set
\begin{equation}\label{eq:6-98}
\Pi_\varepsilon
=\sum_{j=2}^{n+1}
\varepsilon^j\mathcal T_\varepsilon\pi_j.
\end{equation}

\begin{proposition}[Residuals after truncation]\label{prop:6-12}
There are polynomials \(\mathcal R_\varepsilon,\mathcal S_\varepsilon\) in \(\varepsilon\) with periodic coefficients independent of \(\varepsilon\) such that
\begin{equation}\label{eq:6-99}
\det D_{\mathbf a}Y_\varepsilon-1
=\varepsilon^{n+1}
\mathcal T_\varepsilon\mathcal R_\varepsilon,
\end{equation}
and
\begin{equation}\label{eq:6-100}
\mathcal M(Y_\varepsilon)
=\varepsilon^{n+1}
\mathbb P\mathcal T_\varepsilon\mathcal S_\varepsilon.
\end{equation}
\end{proposition}

\begin{proof}
Consider first the volume error. By Proposition~\ref{prop:6-4}, truncating the displacement at order \(n\) cancels the oscillatory part of the volume error at orders \(0,\ldots,n-1\). By \eqref{eq:6-70}, \eqref{eq:6-75} and \eqref{eq:6-82},
\[
[\varepsilon^j]\,
\overline{\det D_\varepsilon(Y+\zeta^{[n]})-1} =\operatorname{div}_{\mathbf a}
\left(F_Y^{-1}m_j+\mathbf b_j^0\right)=0,
\qquad 2\le j\le n.
\]
The first-order mean vanishes by \eqref{eq:6-59} and Lemma~\ref{lem:6-2}. Thus the remaining volume error at order \(n\) is precisely \(G_n^\circ\). On the other hand, by \eqref{eq:6-96},
\[
D_\varepsilon(\zeta-\zeta^{[n]})
={}\varepsilon^n
\partial_\varphi\mathbf n_{n+1}
\otimes\nabla_{\mathbf a}\phi +\varepsilon^{n+1}D_{\mathbf a}\mathbf n_{n+1}.
\]
By \eqref{eq:6-56},
\[
[\varepsilon^n]
\left(\det D_\varepsilon(Y+\zeta)-1\right) =G_n^\circ
+\mathbf n\cdot\partial_\varphi\mathbf n_{n+1} =0.
\]
Since the determinant is a polynomial, there exists \(\mathcal R_\varepsilon\) such that
\[
\det D_\varepsilon(Y+\zeta)-1
=\varepsilon^{n+1}\mathcal R_\varepsilon.
\]
Evaluating at the phase gives \eqref{eq:6-99}.

For the momentum error, we see from \eqref{eq:6-45} that \(D_\varepsilon\zeta\) starts at order zero and \(\mathcal L_Y\zeta\) at order one. Thus the additional term \(\varepsilon^{n+1}\mathbf n_{n+1}\) first contributes to the momentum at order \(n+1\). By \eqref{eq:6-51} and \(\pi_1=0\),
\begin{equation}\label{eq:6-101}
\sum_{j=1}^n\varepsilon^j
\mathcal T_\varepsilon\mathbf M_j^\circ
={}\nabla_{\mathbf a}\Pi_\varepsilon -\varepsilon^{n+1}
\mathcal T_\varepsilon(\nabla_{\mathbf a}\pi_{n+1}).
\end{equation}
Define
\begin{equation}\label{eq:6-102}
\mathcal S_\varepsilon
={}\varepsilon^{-n-1}
\left(
\mathbf M(\zeta)
-\sum_{j=1}^n\varepsilon^j\mathbf M_j
\right) -\nabla_{\mathbf a}\pi_{n+1}.
\end{equation}
By the preceding calculation, \(\mathcal S_\varepsilon\) is again a polynomial in \(\varepsilon\). Combining \eqref{eq:6-46}, \eqref{eq:6-51} and \eqref{eq:6-101} gives
\[
\mathcal M(Y_\varepsilon)
=\mathbb P\mathcal T_\varepsilon\mathbf M(\zeta) =\varepsilon^{n+1}
\mathbb P\mathcal T_\varepsilon\mathcal S_\varepsilon.
\]
\end{proof}

\subsection{Error and initial velocity estimates for the approximate flow}

Assume the hypotheses of Proposition~\ref{prop:6-11}. Extend the local perturbations involving \(l,\widetilde f\) by zero outside \(U\). We first estimate spatial derivatives after evaluation at the phase. For any smooth periodic function \(f\), we have by \eqref{eq:6-40},
\[
\partial_{\mathbf a_k}\mathcal T_\varepsilon f
={}\mathcal T_\varepsilon
(\partial_{\mathbf a_k}f) +\frac1\varepsilon
\partial_{\mathbf a_k}\phi\,
\mathcal T_\varepsilon(\partial_\varphi f).
\]
If \(f\) has compact support in \(U\) with respect to the initial position, repeated application of this formula gives
\begin{equation}\label{eq:6-103}
\|\mathcal T_\varepsilon f\|_{H^s}
\le C_s\varepsilon^{-s}
\sum_{|\beta|+k\le s}
\|\partial_{\mathbf a}^\beta
\partial_\varphi^kf\|_{L^\infty}.
\end{equation}
By \eqref{eq:6-42}, the same estimate holds for time derivatives.

\begin{proposition}[Bounds for the residuals]\label{prop:6-13}
For every fixed nonnegative integer \(s\),
\begin{equation}\label{eq:6-104}
\|\det D_{\mathbf a}Y_\varepsilon-1\|_{C_t^2H^s}
+\|\mathcal M(Y_\varepsilon)\|_{C_t^0H^s} \le C_{n,s}\varepsilon^{n+1-s},
\end{equation}
and
\begin{equation}\label{eq:6-105}
\|\mathcal D(Y_\varepsilon)\|_{C_t^2H^s}
\le C_{n,s}\varepsilon^{n+1-s}.
\end{equation}
In particular,
\begin{equation}\label{eq:6-106}
\|\mathcal M(Y_\varepsilon)\|_{C_t^0H^6}
+\|\mathcal D(Y_\varepsilon)\|_{C_t^2H^6} \le C_n\varepsilon^{n-5}.
\end{equation}
\end{proposition}

\begin{proof}
By Proposition~\ref{prop:6-11} and \eqref{eq:6-103}, the terms in \(\mathcal R_\varepsilon,\mathcal S_\varepsilon\) containing oscillatory factors satisfy
\begin{equation}\label{eq:6-107}
\|\mathcal T_\varepsilon\mathcal R_\varepsilon\|_{C_t^2H^s}
+\|\mathcal T_\varepsilon\mathcal S_\varepsilon\|_{C_t^0H^s} \le C_{n,s}\varepsilon^{-s}.
\end{equation}
The same bound holds for terms involving only mean displacements by \eqref{eq:6-89} and the Sobolev product estimate. Now \eqref{eq:6-99}, \eqref{eq:6-100} and the boundedness of \(\mathbb P\) on \(H^s\) give \eqref{eq:6-104}.

To estimate the low frequencies of the volume error, set
\[
f=\mathcal T_\varepsilon\mathcal R_\varepsilon.
\]
The terms with oscillatory factors are supported in \(U\) and hence bounded in \(C_t^2L^1\). For terms involving only mean displacements, set
\[
A=\sum_{j=2}^n\varepsilon^jD_{\mathbf a}m_j.
\]
Expanding the three-dimensional determinant gives
\begin{equation}\label{eq:6-108}
\det(F_Y+A)-1
=\operatorname{cof}F_Y:A
+F_Y:\operatorname{cof}A+\det A.
\end{equation}
The degree of the first term in \(\varepsilon\) is at most \(n\). Thus the contribution of the mean displacements alone to \(\mathcal R_\varepsilon\) comes from
\[
\sum_{j=n+1}^{3n}\varepsilon^{j-n-1}
[\varepsilon^j]
\left(F_Y:\operatorname{cof}A+\det A\right).
\]
Each term contains at least two spatial derivatives of mean displacements as factors. Differentiate at most twice in time and estimate two such factors in \(L^2\) and the rest in \(L^\infty\). By \eqref{eq:6-89},
\begin{equation}\label{eq:6-109}
\|f\|_{C_t^2L^1}\le C_n.
\end{equation}
For \(g\in L^1\cap H^s(\R^3)\), the Fourier transform gives
\[
\|\nabla_{\mathbf a}\Delta_{\mathbf a}^{-1}g\|_{H^s}^2
=\int_{\R^3}
\frac{(1+|\xi|^2)^s}{|\xi|^2}
|\widehat g(\xi)|^2\dd \xi.
\]
For \(|\xi|\le1\),
\[
\int_{|\xi|\le1}
\frac{(1+|\xi|^2)^s}{|\xi|^2}
|\widehat g(\xi)|^2\dd \xi
\le C_s\|g\|_{L^1}^2
\int_{|\xi|\le1}\frac{\mathrm d\xi}{|\xi|^2} \le C_s\|g\|_{L^1}^2.
\]
For \(|\xi|>1\),
\[
\int_{|\xi|>1}
\frac{(1+|\xi|^2)^s}{|\xi|^2}
|\widehat g(\xi)|^2\dd \xi
\le C_s\|g\|_{H^s}^2.
\]
Thus
\begin{equation}\label{eq:6-110}
\|\nabla_{\mathbf a}\Delta_{\mathbf a}^{-1}g\|_{H^s}
\le C_s\left(\|g\|_{L^1}+\|g\|_{H^s}\right).
\end{equation}
By \eqref{eq:3-30} and \eqref{eq:6-99},
\[
\mathcal D(Y_\varepsilon)
=\varepsilon^{n+1}
\nabla_{\mathbf a}\Delta_{\mathbf a}^{-1}f.
\]
Applying \eqref{eq:6-110} to \(f,\partial_tf,\partial_t^2f\) and using \eqref{eq:6-107} and \eqref{eq:6-109} gives \eqref{eq:6-105}. Taking \(s=6\) yields \eqref{eq:6-106}.
\end{proof}

Split the displacement of the approximate flow into its mean and oscillatory parts,
\begin{equation}\label{eq:6-111}
\begin{cases}
\displaystyle
\zeta_{\mathrm{av}}
=\sum_{j=2}^n\varepsilon^jm_j,\\[8pt]
\displaystyle
\zeta_{\mathrm{osc}}
=Y_\varepsilon-Y-\zeta_{\mathrm{av}}.
\end{cases}
\end{equation}

\begin{proposition}[The approximate flow and its initial velocity]\label{prop:6-14}
For sufficiently small \(\varepsilon\), the map \(Y_\varepsilon(t)\) is an orientation-preserving diffeomorphism of the whole space and
\begin{equation}\label{eq:6-112}
Y_\varepsilon(0,\mathbf a)=\mathbf a.
\end{equation}
For every fixed nonnegative integer \(s\),
\begin{equation}\label{eq:6-113}
\|\zeta_{\mathrm{av}}\|_{C_t^2H^s}
\le C_{n,s}\varepsilon^2,
\end{equation}
\begin{equation}\label{eq:6-114}
\|\zeta_{\mathrm{osc}}\|_{C^2(I_-;H^s)}
\le C_{n,s}\varepsilon^{1-s}e^{-cE},
\end{equation}
and
\begin{equation}\label{eq:6-115}
\|\partial_t\zeta_{\mathrm{osc}}(0)\|_{H^s}
\le C_{n,s}\varepsilon^{1-s}a_c.
\end{equation}
In particular,
\begin{equation}\label{eq:6-116}
\|\partial_tY_\varepsilon(0)-\partial_tY(0)\|_{H^s}
\le C_{n,s}
\left(\varepsilon^2+\varepsilon^{1-s}a_c\right).
\end{equation}
\end{proposition}

\begin{proof}
By \eqref{eq:6-55}, \eqref{eq:6-58} and \eqref{eq:6-82}, induction gives
\[
\xi_j(0)=0,\qquad
\mathbf n_{n+1}(0)=0.
\]
Combining this with \eqref{eq:6-96} and \eqref{eq:6-97} yields \eqref{eq:6-112}. By \eqref{eq:6-89} and \(m_1=0\),
\[
\|\zeta_{\mathrm{av}}\|_{C_t^2H^s}
\le\sum_{j=2}^n
\varepsilon^j\|m_j\|_{C_t^2H^s} \le C_{n,s}\varepsilon^2.
\]
On the other hand,
\[
\zeta_{\mathrm{osc}}
=\sum_{j=1}^n\varepsilon^j
\mathcal T_\varepsilon\zeta_j
+\varepsilon^{n+1}
\mathcal T_\varepsilon\mathbf n_{n+1}.
\]
By \eqref{eq:6-90}, \eqref{eq:6-93} and \eqref{eq:6-103},
\begin{equation}\label{eq:6-117}
\sum_{\ell=0}^2
\|\partial_t^\ell\zeta_{\mathrm{osc}}(t)\|_{H^s}
\le C_{n,s}
\sum_{j=1}^{n+1}\varepsilon^{j-s}w_c(t) \le C_{n,s}\varepsilon^{1-s}w_c(t).
\end{equation}
Applying \eqref{eq:6-17} gives \eqref{eq:6-114}. Setting \(t=0\) and using \(w_c(0)=a_c\) yields \eqref{eq:6-115}. Combining \eqref{eq:6-113} and \eqref{eq:6-115} gives \eqref{eq:6-116}.

Finally, by \eqref{eq:6-89}, \eqref{eq:6-90}, \eqref{eq:6-93} and \(H^3(\R^3)\hookrightarrow W^{1,\infty}(\R^3)\), the displacement coefficients and their first derivatives in the initial position and phase are bounded in \(C_t^2L^\infty\). By \eqref{eq:6-56}, the polynomial \(\mathcal R_\varepsilon\) contains only these factors and background coefficients. Hence by \eqref{eq:6-99},
\begin{equation}\label{eq:6-118}
\|\det D_{\mathbf a}Y_\varepsilon-1\|_{C_t^2L^\infty}
\le C_n\varepsilon^{n+1}.
\end{equation}
For sufficiently small \(\varepsilon\),
\[
\det D_{\mathbf a}Y_\varepsilon\ge\frac12.
\]
Since \(Y_\varepsilon-Y\) is bounded and \(Y(t)\) is a diffeomorphism of the whole space,
\[
|Y_\varepsilon(t,\mathbf a)|\longrightarrow\infty
\qquad (|\mathbf a|\to\infty).
\]
By the global inverse function theorem, \(Y_\varepsilon(t)\) is an orientation-preserving diffeomorphism of the whole space.
\end{proof}

\subsection{Recovery of the leading shear term}

Set
\begin{equation}\label{eq:6-119}
F_\varepsilon=D_{\mathbf a}Y_\varepsilon,
\qquad
\beta(\mathbf a)
=\chi(a)\Psi'\left(\frac{\phi(\mathbf a)}{\varepsilon}\right).
\end{equation}

\begin{proposition}[The leading shear term]\label{prop:6-15}
Under the hypotheses of Proposition~\ref{prop:6-11},
\begin{equation}\label{eq:6-120}
\|Y_\varepsilon-Y\|_{C_t^2L^\infty}
\le C_n\varepsilon,
\end{equation}
and
\begin{equation}\label{eq:6-121}
\left\|
F_\varepsilon-
F_Y\left(
I+\alpha\beta\mu(t_f)\widetilde f\,
l\otimes\nabla_{\mathbf a}\phi
\right)
\right\|_{C_t^2L^\infty} \le C_n\varepsilon.
\end{equation}
Moreover,
\begin{equation}\label{eq:6-122}
\left\|
F_\varepsilon-
F_Y\left(
I+\alpha\beta\mu(t)
l\otimes\nabla_{\mathbf a}\phi
\right)
\right\|_{C_t^2L^\infty} \le C_n\varepsilon+C\delta,
\end{equation}
where the last constant depends on the background flow before this shear and on the ideal shear coefficients.
\end{proposition}

\begin{proof}
By \eqref{eq:6-96}, \eqref{eq:6-97} and Proposition~\ref{prop:6-11},
\[
Y_\varepsilon-Y
=\varepsilon\mathcal T_\varepsilon\xi_1
+O_{C_t^2L^\infty}(\varepsilon^2).
\]
This gives \eqref{eq:6-120}. Differentiating with respect to the initial position and using \eqref{eq:6-41} gives
\begin{equation}\label{eq:6-123}
F_\varepsilon
={}F_Y+
\mathcal T_\varepsilon(\partial_\varphi\xi_1)
\otimes\nabla_{\mathbf a}\phi +O_{C_t^2L^\infty}(\varepsilon).
\end{equation}
By \eqref{eq:6-59},
\[
\partial_\varphi\xi_1
=\alpha\mu(t_f)\chi(a)\widetilde f\,
T_K\Psi'(\varphi).
\]
Thus
\[
\mathcal T_\varepsilon(\partial_\varphi\xi_1)
=\alpha\beta\mu(t_f)\widetilde f\,T_K.
\]
Substitution into \eqref{eq:6-123} and the identity \(T_K=F_Yl\) give
\[
F_\varepsilon
={}F_Y\left(
I+\alpha\beta\mu(t_f)\widetilde f\,
l\otimes\nabla_{\mathbf a}\phi
\right) +O_{C_t^2L^\infty}(\varepsilon).
\]
This proves \eqref{eq:6-121}. On the other hand, by \eqref{eq:6-14},
\[
\mu(t_f)f_c(t)=\mu(t).
\]
Thus by \eqref{eq:6-34},
\[
\|\mu(t_f)\widetilde f-\mu(t)\|_{C_t^2}
=\mu(t_f)\|\widetilde f-f_c\|_{C_t^2} \le C\delta.
\]
Together with \eqref{eq:6-121}, this proves \eqref{eq:6-122}.
\end{proof}

By \eqref{eq:5-84} and the choice of cutoff,
\[
\beta(\mathbf a_*)=1.
\]
Thus at the central initial position,
\begin{equation}\label{eq:6-124}
F_\varepsilon(t,\mathbf a_*)
={}F_Y(t,\mathbf a_*)
\left(I+\alpha\mu(t)
l\otimes\nabla_{\mathbf a}\phi\right) +O_{C_t^2}(\varepsilon+\delta).
\end{equation}
Its meridional part is precisely the leading shear term in \eqref{eq:5-13}.

\begin{corollary}[Lower bound for the action of the approximate flow]\label{cor:6-1}
Define the corresponding trial map
\begin{equation}\label{eq:6-125}
Y^{\mathrm{tr}}
=Y+\varepsilon\alpha\mu(t)\chi(a)T_K
\Psi\left(\frac{\phi}{\varepsilon}\right).
\end{equation}
Suppose that for some \(c_1>0\),
\begin{equation}\label{eq:6-126}
\mathcal Q_{\mathbf a,t_1}^{Y^{\mathrm{tr}}}(\xi)
\ge c_1\int_0^{t_1}
\rho_0|\partial_t\xi|^2\dd t,
\end{equation}
then for sufficiently small \(\varepsilon,\delta\),
\begin{equation}\label{eq:6-127}
\mathcal Q_{\mathbf a,t_1}^{Y_\varepsilon}(\xi)
\ge\left(c_1-C_n\varepsilon-C\delta\right)
\int_0^{t_1}\rho_0|\partial_t\xi|^2\dd t.
\end{equation}
Here \(0<t_1\le t_f\) and \(\xi\in H_0^1((0,t_1);\R^3)\).
\end{corollary}

\begin{proof}
By \eqref{eq:5-92}, \eqref{eq:6-120} and \eqref{eq:6-122},
\[
\|Y_\varepsilon-Y^{\mathrm{tr}}\|_{C_t^2L^\infty} +
\|F_\varepsilon-D_{\mathbf a}Y^{\mathrm{tr}}\|_{C_t^2L^\infty} \le C_n\varepsilon+C\delta.
\]
Since
\[
(l\otimes\nabla_{\mathbf a}\phi)^2=0,
\]
we obtain
\[
\left(I+\alpha\beta\mu
l\otimes\nabla_{\mathbf a}\phi\right)^{-1} =I-\alpha\beta\mu
l\otimes\nabla_{\mathbf a}\phi.
\]
Thus for fixed background flow and shear parameters, the inverses of these deformation gradients are uniformly bounded. Using
\[
A^{-1}-B^{-1}=A^{-1}(B-A)B^{-1},
\]
and \eqref{eq:5-79}, we obtain
\begin{equation}\label{eq:6-128}
\left\|
\frac{H_{Y_\varepsilon}-H_{Y^{\mathrm{tr}}}}{\rho_0}
\right\|_{L^\infty}
\le C_n\varepsilon+C\delta.
\end{equation}
By \eqref{eq:3-21},
\[
\mathcal Q_{\mathbf a,t_1}^{Y_\varepsilon}(\xi)
\ge{}
\mathcal Q_{\mathbf a,t_1}^{Y^{\mathrm{tr}}}(\xi) -(C_n\varepsilon+C\delta)
\int_0^{t_1}\rho_0|\xi|^2\dd t.
\]
By \eqref{eq:3-29},
\[
\int_0^{t_1}|\xi|^2\dd t
\le\frac{T_0^2}{\pi^2}
\int_0^{t_1}|\partial_t\xi|^2\dd t.
\]
Together with \eqref{eq:6-126}, this proves \eqref{eq:6-127}.
\end{proof}

\section{Exact correction of the approximate flow}\label{sec:exact-correction}

\subsection{Linearization about the approximate flow}

Assume the hypotheses of Section~6 on the initial density \(\rho_0\). Let \(Z=Z(t,\mathbf a)\) be a smooth approximate flow on \([0,t_f]\) satisfying
\[
Z(0,\mathbf a)=\mathbf a,
\qquad
Z-\mathrm{id}\in C_t^2H^\infty(\R^3).
\]
Assume that each \(Z(t)\) is an orientation-preserving diffeomorphism. Set
\begin{equation}\label{eq:7-1}
F_Z=D_{\mathbf a}Z,\qquad
j=\det F_Z,
\end{equation}
and
\begin{equation}\label{eq:7-2}
H_Z=-D_{\mathbf a}
(\rho_0\partial_t^2Z)F_Z^{-1}.
\end{equation}
By \eqref{eq:6-118}, the approximate flow constructed in Section~6 satisfies
\begin{equation}\label{eq:7-3}
\|j-1\|_{C_t^2L^\infty}
\le C_n\varepsilon^{n+1}.
\end{equation}
Here \(j\) need not be identically one, and \(H_Z\) need not be symmetric. In the notation of \eqref{eq:3-30},
\[
\mathcal F(Z)
=\big(\mathcal M(Z),\mathcal D(Z)\big).
\]

\begin{proposition}[Linearization of the momentum and volume equations]\label{prop:7-1}
For every smooth displacement \(\zeta\in C_t^2H^6(\R^3)\),
\begin{equation}\label{eq:7-4}
\begin{cases}
\displaystyle
\mathcal M'(Z)\zeta
=\mathbb P\left[
F_Z^\top
\left(\rho_0\partial_t^2\zeta+H_Z^\top\zeta\right)
\right],\\[6pt]
\displaystyle
\mathcal D'(Z)\zeta
=\mathbb Q(jF_Z^{-1}\zeta).
\end{cases}
\end{equation}
\end{proposition}

\begin{proof}
By \eqref{eq:3-30},
\[
\mathcal M'(Z)\zeta
=\mathbb P\big[
(D_{\mathbf a}\zeta)^\top
\rho_0\partial_t^2Z +F_Z^\top\rho_0\partial_t^2\zeta
\big].
\]
By the product rule and \eqref{eq:7-2},
\[
(D_{\mathbf a}\zeta)^\top
\rho_0\partial_t^2Z =\nabla_{\mathbf a}
(\zeta\cdot\rho_0\partial_t^2Z)
-\big[D_{\mathbf a}(\rho_0\partial_t^2Z)\big]^\top\zeta =\nabla_{\mathbf a}
(\zeta\cdot\rho_0\partial_t^2Z)
+F_Z^\top H_Z^\top\zeta.
\]
Since \(\mathbb P\) annihilates gradients, this proves the first identity in \eqref{eq:7-4}. On the other hand,
\[
\operatorname{cof}F_Z=jF_Z^{-\top}.
\]
By the Piola identity,
\[
\left.\frac{\mathrm d}{\mathrm ds}
\det(F_Z+sD_{\mathbf a}\zeta)\right|_{s=0}
=\operatorname{cof}F_Z:D_{\mathbf a}\zeta =\operatorname{div}_{\mathbf a}
(jF_Z^{-1}\zeta).
\]
Combining this with \eqref{eq:3-30} gives
\[
\mathcal D'(Z)\zeta
=\nabla_{\mathbf a}\Delta_{\mathbf a}^{-1}
\operatorname{div}_{\mathbf a}
(jF_Z^{-1}\zeta) =\mathbb Q(jF_Z^{-1}\zeta).
\]
\end{proof}

Define
\begin{equation}\label{eq:7-5}
L_Z=\frac{F_Z}{j},
\qquad
\zeta=L_Zw.
\end{equation}
Then by \eqref{eq:7-4},
\begin{equation}\label{eq:7-6}
\mathcal D'(Z)(L_Zw)=\mathbb Qw.
\end{equation}
Since
\[
\partial_t^2(L_Zw)
=L_Z\partial_t^2w
+2\partial_tL_Z\partial_tw
+\partial_t^2L_Zw,
\]
we set
\begin{equation}\label{eq:7-7}
\begin{cases}
B_2=\rho_0F_Z^\top L_Z,\\[4pt]
B_1=2\rho_0F_Z^\top\partial_tL_Z,\\[4pt]
B_0=F_Z^\top
(\rho_0\partial_t^2L_Z+H_Z^\top L_Z).
\end{cases}
\end{equation}
Thus
\begin{equation}\label{eq:7-8}
\mathcal M'(Z)(L_Zw)
=\mathbb P\left(
B_2\partial_t^2w+B_1\partial_tw+B_0w
\right).
\end{equation}
Thus we can write the linear correction equations as
\begin{equation}\label{eq:7-9}
\begin{cases}
\displaystyle
\mathbb P\left(
\sum_{i=0}^2 B_i\partial_t^iw
\right)=f_1,\\[6pt]
\mathbb Qw=f_2,\\[4pt]
w(0)=0,\qquad\mathbb Pw(t_f)=0,
\end{cases}
\end{equation}
where the data satisfy the compatibility conditions
\begin{equation}\label{eq:7-10}
\mathbb Pf_1=f_1,\qquad
\mathbb Qf_2=f_2,\qquad
f_2(0)=0.
\end{equation}

\subsection{The lower bound for the action and solvability of the linear system}

Suppose there is a constant \(0<c_Z\le1\) such that for every initial position \(\mathbf a\) and every \(\xi\in H_0^1((0,t_f);\R^3)\),
\begin{equation}\label{eq:7-11}
\mathcal Q_{\mathbf a,t_f}^{Z}(\xi)
\ge c_Z\int_0^{t_f}
\rho_0|\partial_t\xi|^2\dd t.
\end{equation}
Assume further that
\begin{equation}\label{eq:7-12}
\frac{t_f^2}{4\pi^2}
\|\partial_t\log j\|_\infty^2
\le\frac{c_Z}{2}.
\end{equation}
Choose \(M\ge2\) such that
\begin{equation}\label{eq:7-13}
t_f+t_f^{-1}+c_Z^{-1}
+\|\rho_0^{-1}\|_\infty\le M,
\end{equation}
and
\begin{equation}\label{eq:7-14}
\|(F_Z,F_Z^{-1},j,j^{-1})\|_{C_t^2W^{6,\infty}} +
\|(H_Z,\rho_0)\|_{C_t^0W^{6,\infty}}
\le M.
\end{equation}
The constants \(C\) below are independent of \(M\).

\begin{proposition}[Solvability of the linear correction equations]\label{prop:7-2}
Assume \eqref{eq:7-11}--\eqref{eq:7-14}. Let the data satisfy \eqref{eq:7-10} and
\[
f_1\in C_t^0H^6,\qquad
f_2\in C_t^2H^6.
\]
Then the system \eqref{eq:7-9} has a unique solution \(w\in C_t^2H^6\), and
\begin{equation}\label{eq:7-15}
\|w\|_{C_t^2H^6}
+\|L_Zw\|_{C_t^2H^6}
\le M^C\left(
\|f_1\|_{C_t^0H^6}
+\|f_2\|_{C_t^2H^6}
\right).
\end{equation}
\end{proposition}

\begin{proof}
\proofstep{Step 1. The divergence-free part.}Set
\[
w=w_1+f_2,
\qquad
w_1=\mathbb Pw.
\]
By \eqref{eq:7-9} and \eqref{eq:7-10},
\[
\mathbb Pw_1=w_1,\qquad
w_1(0)=w_1(t_f)=0.
\]
Set
\begin{equation}\label{eq:7-16}
b=f_1-\mathbb P
\left(\sum_{i=0}^2B_i\partial_t^if_2\right).
\end{equation}
Then
\begin{equation}\label{eq:7-17}
\mathbb P\left[
F_Z^\top
\big(
\rho_0\partial_t^2(L_Zw_1)
+H_Z^\top L_Zw_1
\big)
\right]=b.
\end{equation}
Take
\[
\mathcal V
=H_0^1((0,t_f);\mathbb PL^2(\R^3)).
\]
For \(v\in\mathcal V\), write
\[
\xi=L_Zw_1,\qquad
\eta=L_Zv.
\]
By \eqref{eq:7-5},
\[
F_Zv=j\eta.
\]
Taking the inner product of \eqref{eq:7-17} with \(v\) and integrating by parts in time gives
\begin{equation}\label{eq:7-18}
\begin{aligned}
\mathfrak b(w_1,v)
:=&\int_0^{t_f}\int_{\R^3}
\big[
\rho_0j\partial_t\xi\cdot\partial_t\eta\\
&\quad+\rho_0\partial_tj\,
\partial_t\xi\cdot\eta
-j\eta\cdot H_Z^\top\xi
\big]\dd \mathbf a\dd t\\
=&-\int_0^{t_f}\int_{\R^3}
b\cdot v\dd \mathbf a\dd t.
\end{aligned}
\end{equation}
Take \(v=w_1\) and set
\begin{equation}\label{eq:7-19}
\widetilde\xi=\sqrt j\,\xi.
\end{equation}
Since
\[
\partial_t\widetilde\xi
=\sqrt j\,\partial_t\xi
+\frac{\partial_tj}{2\sqrt j}\xi,
\]
we obtain
\[
|\partial_t\widetilde\xi|^2
={}j|\partial_t\xi|^2
+\partial_tj\,\partial_t\xi\cdot\xi +\frac{|\partial_tj|^2}{4j}|\xi|^2.
\]
Thus
\begin{equation}\label{eq:7-20}
j|\partial_t\xi|^2
+\partial_tj\,\partial_t\xi\cdot\xi =|\partial_t\widetilde\xi|^2
-\frac14|\partial_t\log j|^2|\widetilde\xi|^2.
\end{equation}
On the other hand,
\[
j\xi\cdot H_Z^\top\xi
=\widetilde\xi\cdot H_Z\widetilde\xi.
\]
Substitution into \eqref{eq:7-18} gives
\begin{equation}\label{eq:7-21}
\mathfrak b(w_1,w_1)
={}\int_{\R^3}
\mathcal Q_{\mathbf a,t_f}^Z(\widetilde\xi)
\dd \mathbf a -\frac14\int_0^{t_f}\int_{\R^3}
\rho_0|\partial_t\log j|^2
|\widetilde\xi|^2\dd \mathbf a\dd t.
\end{equation}
By \eqref{eq:3-29} and \eqref{eq:7-11},
\[
\mathfrak b(w_1,w_1)
\ge{}
\left(
c_Z-\frac{t_f^2}{4\pi^2}
\|\partial_t\log j\|_\infty^2
\right) \times\int_0^{t_f}\int_{\R^3}
\rho_0|\partial_t\widetilde\xi|^2
\dd \mathbf a\dd t.
\]
Combining this with \eqref{eq:7-12} gives
\begin{equation}\label{eq:7-22}
\mathfrak b(w_1,w_1)
\ge\frac{c_Z}{2}
\int_0^{t_f}\int_{\R^3}
\rho_0|\partial_t\widetilde\xi|^2
\dd \mathbf a\dd t.
\end{equation}
Also, by \eqref{eq:7-5} and \eqref{eq:7-19},
\[
w_1=\sqrt j\,F_Z^{-1}\widetilde\xi.
\]
Thus
\[
\partial_tw_1
={}\partial_t(\sqrt j\,F_Z^{-1})\widetilde\xi +\sqrt j\,F_Z^{-1}\partial_t\widetilde\xi.
\]
By \eqref{eq:7-13}, \eqref{eq:7-14} and the Poincar\'e inequality,
\[
\|w_1\|_{H_t^1L^2}
\le M^C\|\partial_t\widetilde\xi\|_{L_t^2L^2}.
\]
Hence
\begin{equation}\label{eq:7-23}
\mathfrak b(w_1,w_1)
\ge M^{-C}\|w_1\|_{H_t^1L^2}^2.
\end{equation}
By the Lax--Milgram theorem, \eqref{eq:7-18} has a unique weak solution and
\begin{equation}\label{eq:7-24}
\|w_1\|_{H_t^1L^2}
\le M^C\|b\|_{L_t^2L^2}.
\end{equation}

\proofstep{Step 2. Time derivatives.}On \(\mathbb PL^2\), define
\begin{equation}\label{eq:7-25}
\mathcal A(t)v=\mathbb P(B_2v).
\end{equation}
By \eqref{eq:7-5} and \eqref{eq:7-7},
\[
B_2=\frac{\rho_0}{j}F_Z^\top F_Z.
\]
Thus for every \(v\in\mathbb PL^2\),
\[
\langle\mathcal A(t)v,v\rangle
=\int_{\R^3}
\frac{\rho_0}{j}|F_Zv|^2\dd \mathbf a \ge M^{-C}\|v\|_2^2.
\]
Hence \(\mathcal A(t)\) is self-adjoint and invertible, with
\begin{equation}\label{eq:7-26}
\|\mathcal A(t)^{-1}\|_{\mathcal L(\mathbb PL^2)}
\le M^C.
\end{equation}
By the derivative formula for the inverse,
\[
\partial_t\mathcal A^{-1}
=-\mathcal A^{-1}
(\partial_t\mathcal A)\mathcal A^{-1}.
\]
Using \eqref{eq:7-14} gives
\begin{equation}\label{eq:7-27}
\|\mathcal A^{-1}\|_{C_t^1\mathcal L(\mathbb PL^2)}
\le M^C.
\end{equation}
By \eqref{eq:7-17}, in the sense of distributions,
\begin{equation}\label{eq:7-28}
\partial_t(\mathcal A\partial_tw_1)
=b+\mathbb P\big[
(\partial_tB_2-B_1)\partial_tw_1
-B_0w_1
\big].
\end{equation}
Together with \eqref{eq:7-24}, this gives
\[
\mathcal A\partial_tw_1\in H_t^1L^2.
\]
By \eqref{eq:7-27},
\[
\partial_tw_1\in H_t^1L^2.
\]
Thus we can rewrite \eqref{eq:7-28} as
\begin{equation}\label{eq:7-29}
\partial_t^2w_1
=\mathcal A^{-1}
\left[
b-\mathbb P
(B_1\partial_tw_1+B_0w_1)
\right].
\end{equation}
By \eqref{eq:7-24} and \eqref{eq:7-26},
\[
\|\partial_t^2w_1\|_{L_t^2L^2}
\le M^C\|b\|_{L_t^2L^2}.
\]
Since
\[
w_1(0)=w_1(t_f)=0,
\]
we have
\[
\int_0^{t_f}\partial_tw_1\dd t=0.
\]
Thus
\[
\begin{cases}
\displaystyle
\|w_1\|_{C_t^0L^2}
\le\sqrt{t_f}\|\partial_tw_1\|_{L_t^2L^2},\\[6pt]
\displaystyle
\|\partial_tw_1\|_{C_t^0L^2}
\le\sqrt{t_f}\|\partial_t^2w_1\|_{L_t^2L^2}.
\end{cases}
\]
By \eqref{eq:7-29} and the continuity of its right-hand side in time,
\[
\|w_1\|_{C_t^2L^2}
\le M^C\|b\|_{C_t^0L^2}.
\]
Combining this with \eqref{eq:7-16} and \(w=w_1+f_2\) gives
\begin{equation}\label{eq:7-30}
\|w\|_{C_t^2L^2}
\le M^C\left(
\|f_1\|_{C_t^0L^2}
+\|f_2\|_{C_t^2L^2}
\right).
\end{equation}

\proofstep{Step 3. Spatial derivatives.}In any coordinate direction of the initial position, denote translation and the difference quotient by
\[
\tau_hf(\mathbf a)=f(\mathbf a+he_i),
\qquad
\delta_hf=\frac{\tau_hf-f}{h}.
\]
From
\[
\delta_h(fg)=f\delta_hg+(\delta_hf)\tau_hg,
\]
and the fact that both projections commute with translations, we obtain
\[
\begin{cases}
\displaystyle
\mathbb P\sum_{i=0}^2B_i\partial_t^i\delta_hw\\
\displaystyle\qquad
=\delta_hf_1-
\mathbb P\sum_{i=0}^2
(\delta_hB_i)\tau_h\partial_t^iw,\\[6pt]
\mathbb Q\delta_hw=\delta_hf_2.
\end{cases}
\]
The endpoint conditions are unchanged. The difference quotients of the coefficients converge in \(C_t^0L^\infty\). Since the range of \(\partial_t^iw\) is compact in \(L^2\),
\[
\sup_{0\le t\le t_f}\|(\tau_h-I)\partial_t^iw(t)\|_2\longrightarrow0,
\qquad i=0,1,2.
\]
Applying \eqref{eq:7-30} to the difference of two such equations yields
\[
\|\delta_hw-\delta_{h'}w\|_{C_t^2L^2}\longrightarrow0
\qquad(h,h'\to0).
\]
Passing to the limit gives the first spatial derivative estimate. More generally, for any multi-index \(\alpha\),
\begin{equation}\label{eq:7-31}
\mathbb P\sum_{i=0}^2
B_i\partial_t^i\partial_{\mathbf a}^\alpha w =\partial_{\mathbf a}^\alpha f_1 -
\mathbb P\sum_{i=0}^2
\sum_{0<\beta\le\alpha}
\binom{\alpha}{\beta}
(\partial_{\mathbf a}^\beta B_i)
\partial_{\mathbf a}^{\alpha-\beta}
\partial_t^iw,
\end{equation}
and
\begin{equation}\label{eq:7-32}
\mathbb Q\partial_{\mathbf a}^\alpha w
=\partial_{\mathbf a}^\alpha f_2.
\end{equation}
Since \(|\alpha-\beta|\le|\alpha|-1\) in the sum, \eqref{eq:7-14} and \eqref{eq:7-30} give, for \(1\le m\le6\),
\[
\|w\|_{C_t^2H^m}
\le M^C\big(
\|f_1\|_{C_t^0H^m}
+\|f_2\|_{C_t^2H^m} +\|w\|_{C_t^2H^{m-1}}
\big).
\]
Iterating from \(m=1\) to \(m=6\) gives
\[
\|w\|_{C_t^2H^6}
\le M^C\left(
\|f_1\|_{C_t^0H^6}
+\|f_2\|_{C_t^2H^6}
\right).
\]
Finally, \eqref{eq:7-5}, \eqref{eq:7-14} and the product estimate give \eqref{eq:7-15}.
\end{proof}

\subsection{Uniform estimates for higher spatial derivatives}

To estimate spatial derivatives of arbitrary order, we introduce weighted norms. For \(0<\lambda\le1\), a nonnegative integer \(m\) and \(i=0,1,2\), define
\begin{equation}\label{eq:7-33}
|f|_{\lambda,m;i}
=\sum_{k=0}^{\infty}
\frac{\lambda^k}{(k!)^2}
\max_{|\alpha|=k}
\|\partial_{\mathbf a}^\alpha f\|_{C_t^iH^m},
\end{equation}
and
\begin{equation}\label{eq:7-34}
|f|_{\lambda,m;i,\infty}
=\sum_{k=0}^{\infty}
\frac{\lambda^k}{(k!)^2}
\max_{|\alpha|=k}
\|\partial_{\mathbf a}^\alpha f\|_{C_t^iW^{m,\infty}}.
\end{equation}
This is a Gevrey norm of order two in the initial position. For \(m=6\), write
\begin{equation}\label{eq:7-35}
|(f_1,f_2)|_{\lambda,*}
=|f_1|_{\lambda,6;0}
+|f_2|_{\lambda,6;2}.
\end{equation}
The corresponding spaces are complete. Indeed, for a Cauchy sequence, take the limit at each order. Uniqueness of distributional derivatives identifies these limits. Passing to the limit in finite partial sums then gives convergence in the norm.

The product, linear inverse and nonlinear remainder estimates also hold when all sums are truncated at the same finite order, with constants independent of that order. For estimates involving additional spatial derivatives, we retain the corresponding higher order terms on the right.

\begin{lemma}[Weighted product estimates]\label{lem:7-1}
For \(m=5,6\),
\begin{equation}\label{eq:7-36}
|fg|_{\lambda,m;i}
\le C|f|_{\lambda,m;i}|g|_{\lambda,m;i},
\end{equation}
and
\begin{equation}\label{eq:7-37}
|fg|_{\lambda,m;i}
\le C|f|_{\lambda,m;i,\infty}|g|_{\lambda,m;i}.
\end{equation}
The estimate remains valid when all three norms in \eqref{eq:7-37} are replaced by the norm in \eqref{eq:7-34}.
\end{lemma}

\begin{proof}
Let \(|\alpha|=k\). By the Leibniz rule,
\[
\partial_{\mathbf a}^\alpha(fg)
=\sum_{\beta\le\alpha}
\binom{\alpha}{\beta}
\partial_{\mathbf a}^\beta f
\partial_{\mathbf a}^{\alpha-\beta}g.
\]
Since
\[
\prod_{i=1}^3(1+x)^{\alpha_i}
=(1+x)^k,
\]
comparing coefficients of \(x^\ell\) gives
\begin{equation}\label{eq:7-38}
\sum_{\substack{\beta\le\alpha\\|\beta|=\ell}}
\binom{\alpha}{\beta}
=\binom{k}{\ell}.
\end{equation}
Set
\[
w_k(\lambda)=\frac{\lambda^k}{(k!)^2}.
\]
Then
\begin{equation}\label{eq:7-39}
w_k(\lambda)\binom{k}{\ell}
=\frac{\lambda^k}{k!\ell!(k-\ell)!} =\frac{w_\ell(\lambda)w_{k-\ell}(\lambda)}
{\binom{k}{\ell}} \le w_\ell(\lambda)w_{k-\ell}(\lambda).
\end{equation}
Since \(H^m(\R^3)\) is an algebra,
\[
\max_{|\alpha|=k}
\|\partial_{\mathbf a}^\alpha(fg)\|_{C_t^iH^m} \le C\sum_{\ell=0}^k\binom{k}{\ell}
\max_{|\beta|=\ell}
\|\partial_{\mathbf a}^\beta f\|_{C_t^iH^m} \times
\max_{|\gamma|=k-\ell}
\|\partial_{\mathbf a}^\gamma g\|_{C_t^iH^m}.
\]
Multiplying by \(w_k(\lambda)\) and using \eqref{eq:7-39} to sum over \(k\) proves \eqref{eq:7-36}. Using
\[
\|fg\|_{H^m}
\le C\|f\|_{W^{m,\infty}}\|g\|_{H^m},
\]
we obtain \eqref{eq:7-37} in the same way.
\end{proof}

\begin{lemma}[Estimates for spatial derivatives]\label{lem:7-2}
For each fixed nonnegative integer \(\ell\) and \(|\beta|=\ell\),
\begin{equation}\label{eq:7-40}
|\partial_{\mathbf a}^\beta f|_{\lambda/2,m;i}
\le C_\ell\lambda^{-\ell}|f|_{\lambda,m;i},
\end{equation}
and
\begin{equation}\label{eq:7-41}
|\partial_{\mathbf a}^\beta f|_{\lambda/2,m;i,\infty}
\le C_\ell\lambda^{-\ell-2}|f|_{\lambda,m;i}.
\end{equation}
\end{lemma}

\begin{proof}
By \eqref{eq:7-33},
\[
|\partial_{\mathbf a}^\beta f|_{\lambda/2,m;i}
\le{}\sum_{k=0}^\infty
\frac{(\lambda/2)^k}{(k!)^2} \times\max_{|\alpha|=k+\ell}
\|\partial_{\mathbf a}^\alpha f\|_{C_t^iH^m}.
\]
Since
\[
\frac{(\lambda/2)^k}{(k!)^2}
=\lambda^{-\ell}2^{-k}
\left(\frac{(k+\ell)!}{k!}\right)^2
\frac{\lambda^{k+\ell}}{((k+\ell)!)^2}.
\]
Since
\[
\sup_{k\ge0}
2^{-k}\left(\frac{(k+\ell)!}{k!}\right)^2
\le C_\ell,
\]
this proves \eqref{eq:7-40}. Finally, using
\[
H^{m+2}(\R^3)
\hookrightarrow W^{m,\infty}(\R^3),
\]
and applying the preceding calculation to derivatives of order at most \(\ell+2\) gives \eqref{eq:7-41}.
\end{proof}

We next estimate higher derivatives of the solution to the linear system.

\begin{proposition}[Weighted estimate for the linear correction]\label{prop:7-3}
Assume \eqref{eq:7-11}--\eqref{eq:7-13} and suppose that there exists \(0<\lambda_0\le1\) such that
\begin{equation}\label{eq:7-42}
|(F_Z,F_Z^{-1},j,j^{-1})|_{\lambda_0,6;2,\infty} +
|(H_Z,\rho_0)|_{\lambda_0,6;0,\infty}
\le M.
\end{equation}
Then there is a fixed constant \(C>0\) such that if
\begin{equation}\label{eq:7-43}
0<\lambda\le\lambda_0M^{-C}
\end{equation}
and the data satisfy \eqref{eq:7-10} and \(|(f_1,f_2)|_{\lambda,*}<\infty\), the solution of \eqref{eq:7-9} satisfies
\begin{equation}\label{eq:7-44}
|w|_{\lambda,6;2}
+|L_Zw|_{\lambda,6;2}
\le M^C|(f_1,f_2)|_{\lambda,*}.
\end{equation}
\end{proposition}

\begin{proof}
By \eqref{eq:7-7}, \eqref{eq:7-37} and \eqref{eq:7-42},
\begin{equation}\label{eq:7-45}
1+\sum_{i=0}^2|B_i|_{\lambda_0,6;0,\infty}
\le M^C.
\end{equation}
Set
\[
Z_k=\max_{|\alpha|=k}
\|\partial_{\mathbf a}^\alpha w\|_{C_t^2H^6},
\]
and
\[
G_k={}\max_{|\alpha|=k}
\|\partial_{\mathbf a}^\alpha f_1\|_{C_t^0H^6} +\max_{|\alpha|=k}
\|\partial_{\mathbf a}^\alpha f_2\|_{C_t^2H^6}.
\]
Fix \(k\). By \eqref{eq:7-45} and the finiteness of the weighted data norm, the difference quotient argument preceding \eqref{eq:7-31} gives \(\partial_{\mathbf a}^\alpha w\in C_t^2H^6\) for \(|\alpha|=k\). Applying Proposition~\ref{prop:7-2} to \eqref{eq:7-31} and \eqref{eq:7-32} gives
\begin{equation}\label{eq:7-46}
Z_k\le{}M^CG_k +M^C\sum_{\ell=1}^k
\binom{k}{\ell}
(\ell!)^2\lambda_0^{-\ell}Z_{k-\ell}.
\end{equation}
Here we used the following bound from \eqref{eq:7-45},
\[
\sum_{i=0}^2
\max_{|\beta|=\ell}
\|\partial_{\mathbf a}^\beta B_i\|_{C_t^0W^{6,\infty}}
\le M^C(\ell!)^2\lambda_0^{-\ell}.
\]
Take
\[
q=\frac{\lambda}{\lambda_0},
\qquad
S_m=\sum_{k=0}^m
\frac{\lambda^k}{(k!)^2}Z_k.
\]
By \eqref{eq:7-39} and \eqref{eq:7-46},
\begin{equation}\label{eq:7-47}
S_m
\le{}M^C|(f_1,f_2)|_{\lambda,*} +M^C\sum_{\ell=1}^m q^\ell
\sum_{k=0}^{m-\ell}
\frac{w_k(\lambda)Z_k}
{\binom{k+\ell}{\ell}} \le{}M^C|(f_1,f_2)|_{\lambda,*}
+M^C\frac q{1-q}S_m.
\end{equation}
Choose the exponent in \eqref{eq:7-43} large enough that
\[
M^C\frac q{1-q}\le\frac12.
\]
Absorbing the last term in \eqref{eq:7-47} gives
\[
S_m\le2M^C|(f_1,f_2)|_{\lambda,*}.
\]
Letting \(m\to\infty\) gives
\[
|w|_{\lambda,6;2}
\le M^C|(f_1,f_2)|_{\lambda,*}.
\]
Now \eqref{eq:7-5}, \eqref{eq:7-37} and \eqref{eq:7-42} give \eqref{eq:7-44}.
\end{proof}

\subsection{Estimates for the nonlinear remainder}

Define
\begin{equation}\label{eq:7-48}
\mathcal N_Z(\zeta)
=\mathcal F(Z+\zeta)-\mathcal F(Z)
-\mathcal F'(Z)\zeta.
\end{equation}
Set
\[
\mathcal N_Z
=(\mathcal N_{Z,1},\mathcal N_{Z,2}).
\]

\begin{proposition}[The nonlinear remainder]\label{prop:7-4}
Assume \eqref{eq:7-42} and
\[
|\zeta|_{\lambda,6;2}
+|\widetilde\zeta|_{\lambda,6;2}\le1.
\]
Then for every \(0<\lambda\le\lambda_0\),
\begin{equation}\label{eq:7-49}
|\mathcal N_Z(\zeta)
-\mathcal N_Z(\widetilde\zeta)|_{\lambda,*} \le M^C
\big(
|\zeta|_{\lambda,6;2}
+|\widetilde\zeta|_{\lambda,6;2}
\big)
|\zeta-\widetilde\zeta|_{\lambda,6;2}.
\end{equation}
\end{proposition}

\begin{proof}
We first consider the momentum equation. By \eqref{eq:3-30} and \eqref{eq:7-48},
\begin{equation}\label{eq:7-50}
\mathcal N_{Z,1}(\zeta)
=\mathbb P\left[
(D_{\mathbf a}\zeta)^\top
\rho_0\partial_t^2\zeta
\right].
\end{equation}
Set
\[
R_1=(D_{\mathbf a}\zeta)^\top
\rho_0\partial_t^2\zeta.
\]
By \eqref{eq:3-51}, for any multi-index \(\alpha\),
\begin{equation}\label{eq:7-51}
\|\partial_{\mathbf a}^\alpha\mathbb PR_1\|_{H^6}
\le C\big(
\|\partial_{\mathbf a}^\alpha R_1\|_2 +\|\partial_{\mathbf a}^\alpha
(\nabla_{\mathbf a}\times R_1)\|_{H^5}
\big).
\end{equation}
By \eqref{eq:3-52},
\begin{equation}\label{eq:7-52}
\nabla_{\mathbf a}\times R_1
=\sum_{i=1}^3
\nabla_{\mathbf a}(\rho_0\partial_t^2\zeta_i)
\times\nabla_{\mathbf a}\zeta_i.
\end{equation}
By Lemma~\ref{lem:7-1} and \eqref{eq:7-42},
\[
|R_1|_{\lambda,0;0}
\le M^C|\zeta|_{\lambda,6;2}^2,
\]
and
\[
|\nabla_{\mathbf a}\times R_1|_{\lambda,5;0}
\le M^C|\zeta|_{\lambda,6;2}^2.
\]
Substitution into \eqref{eq:7-51} gives
\begin{equation}\label{eq:7-53}
|\mathcal N_{Z,1}(\zeta)|_{\lambda,6;0}
\le M^C|\zeta|_{\lambda,6;2}^2.
\end{equation}
We next consider the volume error. By \eqref{eq:7-4} and the Piola identity,
\begin{equation}\label{eq:7-54}
\mathcal N_{Z,2}(\zeta)=\mathbb QR_2,
\end{equation}
where
\begin{equation}\label{eq:7-55}
R_2=\int_0^1\big[
\operatorname{cof}(F_Z+sD_{\mathbf a}\zeta) -\operatorname{cof}F_Z
\big]^\top\zeta\dd s.
\end{equation}
Thus
\[
\operatorname{div}_{\mathbf a}R_2
={}\det(F_Z+D_{\mathbf a}\zeta)-\det F_Z -\operatorname{cof}F_Z:D_{\mathbf a}\zeta.
\]
Expanding the three-dimensional determinant gives
\begin{equation}\label{eq:7-56}
\operatorname{div}_{\mathbf a}R_2
=F_Z:\operatorname{cof}(D_{\mathbf a}\zeta)
+\det D_{\mathbf a}\zeta.
\end{equation}
As in \eqref{eq:7-51},
\begin{equation}\label{eq:7-57}
\|\partial_{\mathbf a}^\alpha\mathbb QR_2\|_{H^6}
\le C\big(
\|\partial_{\mathbf a}^\alpha R_2\|_2 +\|\partial_{\mathbf a}^\alpha
\operatorname{div}_{\mathbf a}R_2\|_{H^5}
\big).
\end{equation}
By \eqref{eq:7-55} and \eqref{eq:7-56}, each term contains at least two displacement factors, each with at most one spatial derivative. Differentiating at most twice in time and applying Lemma~\ref{lem:7-1} gives
\[
|R_2|_{\lambda,0;2}
+|\operatorname{div}_{\mathbf a}R_2|_{\lambda,5;2} \le M^C
\left(
|\zeta|_{\lambda,6;2}^2
+|\zeta|_{\lambda,6;2}^3
\right).
\]
Combining \eqref{eq:7-54} and \eqref{eq:7-57} with \(|\zeta|_{\lambda,6;2}\le1\) gives
\begin{equation}\label{eq:7-58}
|\mathcal N_{Z,2}(\zeta)|_{\lambda,6;2}
\le M^C|\zeta|_{\lambda,6;2}^2.
\end{equation}
Finally, for the quadratic terms, use
\[
fg-\widetilde f\widetilde g
=(f-\widetilde f)g
+\widetilde f(g-\widetilde g).
\]
For the cubic terms, use
\[
fgh-\widetilde f\widetilde g\widetilde h
={}(f-\widetilde f)gh +\widetilde f(g-\widetilde g)h +\widetilde f\widetilde g(h-\widetilde h).
\]
Repeating the estimates in \eqref{eq:7-51}--\eqref{eq:7-58} gives \eqref{eq:7-49}.
\end{proof}

\subsection{Construction of the exact solution}

Denote the linear operator in \eqref{eq:7-9} by
\begin{equation}\label{eq:7-59}
\mathcal A_Zw
=\mathcal F'(Z)(L_Zw).
\end{equation}
By Proposition~\ref{prop:7-3}, for data satisfying \eqref{eq:7-10}, the inverse \(\mathcal A_Z^{-1}\) exists and satisfies
\begin{equation}\label{eq:7-60}
|\mathcal A_Z^{-1}(f_1,f_2)|_{\lambda,6;2}
\le M^C|(f_1,f_2)|_{\lambda,*}.
\end{equation}

\begin{proposition}[Exact correction of the approximate flow]\label{prop:7-5}
Assume \eqref{eq:7-11}--\eqref{eq:7-13} and \eqref{eq:7-42}. There is a fixed constant \(C_*>1\) such that if
\begin{equation}\label{eq:7-61}
0<\lambda\le\lambda_0M^{-C_*},
\end{equation}
and
\begin{equation}\label{eq:7-62}
|\mathcal F(Z)|_{\lambda,*}\le M^{-C_*}
\end{equation}
then there exists a smooth exact flow
\begin{equation}\label{eq:7-63}
Z_+=Z+\zeta,
\end{equation}
satisfying
\begin{equation}\label{eq:7-64}
\begin{cases}
\mathcal F(Z_+)=0,\\
Z_+(0,\mathbf a)=\mathbf a,
\end{cases}
\end{equation}
and
\begin{equation}\label{eq:7-65}
|\zeta|_{\lambda,6;2}
\le M^C|\mathcal F(Z)|_{\lambda,*}.
\end{equation}
Moreover,
\begin{equation}\label{eq:7-66}
\|H_{Z_+}-H_Z\|_\infty
\le M^C|\mathcal F(Z)|_{\lambda,*}.
\end{equation}
If \(Z\) is axisymmetric without swirl and \(\rho_0\) is axisymmetric, then \(Z_+\) is also axisymmetric without swirl.
\end{proposition}

\begin{proof}
By \eqref{eq:7-48} and \eqref{eq:7-59}, setting \(\zeta=L_Zw\) gives
\[
\mathcal F(Z+L_Zw)
=\mathcal F(Z)+\mathcal A_Zw+\mathcal N_Z(L_Zw).
\]
Thus it suffices to solve
\begin{equation}\label{eq:7-67}
w=-\mathcal A_Z^{-1}
\left[
\mathcal F(Z)+\mathcal N_Z(L_Zw)
\right].
\end{equation}
Denote the right-hand side of \eqref{eq:7-67} by \(\mathcal T(w)\). We work in the closed subspace defined by the endpoint conditions in \eqref{eq:7-9}. Since
\[
Z(0)=\mathrm{id},\qquad w(0)=0,
\]
we have
\[
\mathcal D(Z)(0)=0,
\qquad
\mathcal N_{Z,2}(L_Zw)(0)=0.
\]
Thus the right-hand side of \eqref{eq:7-67} satisfies the compatibility conditions in \eqref{eq:7-10}. Set
\[
d=|\mathcal F(Z)|_{\lambda,*}.
\]
By \eqref{eq:7-60},
\[
|\mathcal T(0)|_{\lambda,6;2}\le M^Cd.
\]
On the other hand, when \(|L_Zw|_{\lambda,6;2}+|L_Z\widetilde w|_{\lambda,6;2}\le1\), it follows from \eqref{eq:7-37}, \eqref{eq:7-49} and \eqref{eq:7-60} that
\begin{equation}\label{eq:7-68}
|\mathcal T(w)-\mathcal T(\widetilde w)|_{\lambda,6;2} \le M^C
\big(
|w|_{\lambda,6;2}
+|\widetilde w|_{\lambda,6;2}
\big)
|w-\widetilde w|_{\lambda,6;2}.
\end{equation}
Choose \(A=M^C\) so large that all constants in the preceding estimates are bounded by \(A\) and
\[
|L_Zw|_{\lambda,6;2}
\le A|w|_{\lambda,6;2}.
\]
Set
\begin{equation}\label{eq:7-69}
r=2Ad.
\end{equation}
Choose \(C_*\) in \eqref{eq:7-62} so large that
\begin{equation}\label{eq:7-70}
2Ar\le\frac12.
\end{equation}
If \(|w|_{\lambda,6;2}\le r\), then
\[
|\mathcal T(w)|_{\lambda,6;2}
\le|\mathcal T(0)|_{\lambda,6;2}
+Ar^2 \le Ad+\frac r4 \le r.
\]
For any \(w,\widetilde w\) in the same closed ball, \eqref{eq:7-68} and \eqref{eq:7-70} give
\[
|\mathcal T(w)-\mathcal T(\widetilde w)|_{\lambda,6;2}
\le\frac12|w-\widetilde w|_{\lambda,6;2}.
\]
By the contraction mapping theorem, \eqref{eq:7-67} has a unique solution in this ball. Thus
\[
|\zeta|_{\lambda,6;2}
\le A|w|_{\lambda,6;2}
\le2A^2d.
\]
This proves \eqref{eq:7-65}.

We next show that \(Z_+\) is a global diffeomorphism. By Sobolev embedding and \eqref{eq:7-65},
\[
\|D_{\mathbf a}\zeta\|_\infty
\|F_Z^{-1}\|_\infty
\le M^Cd.
\]
Increasing \(C_*\) if necessary, we have
\[
\|D_{\mathbf a}\zeta\|_\infty
\|F_Z^{-1}\|_\infty<\frac12.
\]
Thus
\[
Z_+\circ Z^{-1}
=\mathrm{id}+\zeta\circ Z^{-1}
\]
is a global diffeomorphism, and so is \(Z_+\). By \eqref{eq:7-64} and \eqref{eq:3-30}--\eqref{eq:3-32},
\begin{equation}\label{eq:7-71}
\begin{cases}
\det D_{\mathbf a}Z_+=1,\\[4pt]
\rho_0\partial_t^2Z_+
=-(\nabla p_+)\circ Z_+.
\end{cases}
\end{equation}
Set
\[
u_+\circ Z_+=\partial_tZ_+,
\qquad
\rho_+\circ Z_+=\rho_0.
\]
This gives an exact solution of the original equations.

To estimate the coefficient in the action, set
\[
F_{Z_+}=D_{\mathbf a}Z_+
=F_Z+D_{\mathbf a}\zeta.
\]
By \eqref{eq:7-2},
\[
H_{Z_+}F_{Z_+}
=-D_{\mathbf a}(\rho_0\partial_t^2Z_+) =H_ZF_Z-D_{\mathbf a}(\rho_0\partial_t^2\zeta).
\]
Thus
\begin{equation}\label{eq:7-72}
(H_{Z_+}-H_Z)F_{Z_+}
={}-D_{\mathbf a}(\rho_0\partial_t^2\zeta) -H_ZD_{\mathbf a}\zeta.
\end{equation}
Using
\[
\|F_{Z_+}^{-1}\|_\infty
\le2\|F_Z^{-1}\|_\infty,
\]
together with \eqref{eq:7-14}, \eqref{eq:7-65} and Sobolev embedding, we obtain
\[
\|H_{Z_+}-H_Z\|_\infty
\le M^C\|\zeta\|_{C_t^2H^6} \le M^Cd.
\]
This proves \eqref{eq:7-66}.

Finally, if \(Z\) is axisymmetric without swirl and \(\rho_0\) is axisymmetric, the equations and endpoint conditions are invariant under rotations about the axis and reflections across planes through it. Retaining only the term in \eqref{eq:7-33} with \(k=0\) gives the same contraction estimates in \(C_t^2H^6\). Since the Sobolev norm is rotation invariant, uniqueness of the small solution implies that \(Z_+\) remains axisymmetric without swirl.

By \eqref{eq:7-33} and \eqref{eq:7-65}, the correction \(\zeta\) has spatial derivatives of all orders. Smoothness in time follows from the pressure regularity argument in Section~3.
\end{proof}

\subsection{Effect of the exact correction on the lower bound for the action}

\begin{proposition}[Stability of the lower bound for the action]\label{prop:7-6}
Suppose that \eqref{eq:7-11} holds for every \(0<t_1\le t_f\), that is,
\begin{equation}\label{eq:7-73}
\mathcal Q_{\mathbf a,t_1}^Z(\xi)
\ge c_Z\int_0^{t_1}\rho_0|\partial_t\xi|^2\dd t.
\end{equation}
Under the hypotheses of Proposition~\ref{prop:7-5}, the exact flow \(Z_+\) satisfies
\begin{equation}\label{eq:7-74}
\mathcal Q_{\mathbf a,t_1}^{Z_+}(\xi)
\ge\left(
c_Z-M^C|\mathcal F(Z)|_{\lambda,*}
\right)
\int_0^{t_1}\rho_0|\partial_t\xi|^2\dd t.
\end{equation}
\end{proposition}

\begin{proof}
By \eqref{eq:3-21},
\[
\mathcal Q_{\mathbf a,t_1}^{Z_+}(\xi)
={}\mathcal Q_{\mathbf a,t_1}^{Z}(\xi) -\int_0^{t_1}
\xi\cdot(H_{Z_+}-H_Z)\xi\dd t.
\]
By \eqref{eq:7-13}, \eqref{eq:7-66} and \eqref{eq:3-29},
\[
\begin{aligned}
&\left|
\int_0^{t_1}
\xi\cdot(H_{Z_+}-H_Z)\xi\dd t
\right|\\
&\le
\left\|\frac{H_{Z_+}-H_Z}{\rho_0}\right\|_\infty
\int_0^{t_1}\rho_0|\xi|^2\dd t\\
&\le M^C|\mathcal F(Z)|_{\lambda,*}
\int_0^{t_1}\rho_0|\partial_t\xi|^2\dd t.
\end{aligned}
\]
Together with \eqref{eq:7-73}, this gives \eqref{eq:7-74}.
\end{proof}

\subsection{Exact correction of a single shear}

Take \(Z=Y_\varepsilon\), where \(Y_\varepsilon\) is defined in \eqref{eq:6-97}. Assume \eqref{eq:6-126} and
\begin{equation}\label{eq:7-75}
c_1-C_n\varepsilon-C\delta\ge\frac14.
\end{equation}
By \eqref{eq:6-127},
\begin{equation}\label{eq:7-76}
\mathcal Q_{\mathbf a,t_1}^{Y_\varepsilon}(\xi)
\ge\frac14
\int_0^{t_1}\rho_0|\partial_t\xi|^2\dd t.
\end{equation}
On the other hand, by \eqref{eq:6-118},
\[
\|j-1\|_{C_t^2L^\infty}
\le C_n\varepsilon^{n+1}.
\]
For sufficiently small \(\varepsilon\),
\[
j\ge\frac12,
\]
and
\[
\|\partial_t\log j\|_\infty
\le2\|\partial_tj\|_\infty
\le C_n\varepsilon^{n+1}.
\]
Thus
\begin{equation}\label{eq:7-77}
\frac{t_f^2}{4\pi^2}
\|\partial_t\log j\|_\infty^2
\le\frac18.
\end{equation}
Thus both \eqref{eq:7-11} and \eqref{eq:7-12} hold.

\begin{proposition}[Exact correction at finite order]\label{prop:7-7}
Fix the background flow, shear direction and cutoff of Section~\ref{sec:single-phase}. There are positive integers \(b,n_0\) independent of the truncation order \(n\) such that if \(n\ge n_0\), \eqref{eq:7-75} holds and \(\varepsilon\) is sufficiently small, then there exists a smooth exact flow
\begin{equation}\label{eq:7-78}
Y_+=Y_\varepsilon+\zeta,
\end{equation}
satisfying
\begin{equation}\label{eq:7-79}
\|\zeta\|_{C_t^2H^6}
\le C_n\varepsilon^{n+1-b}.
\end{equation}
Moreover, for \(0\le m\le n\),
\begin{equation}\label{eq:7-80}
\|\zeta\|_{C_t^2H^m}
\le C_{n,m}\varepsilon^{n+1-b(m+1)}.
\end{equation}
\end{proposition}

\begin{proof}
We first estimate the coefficients of the approximate flow. By \eqref{eq:6-90}, \eqref{eq:6-93} and the pointwise chain rule in the proof of \eqref{eq:6-103}, for every fixed nonnegative integer \(k\),
\begin{equation}\label{eq:7-81}
\|D_{\mathbf a}^{k+1}(Y_\varepsilon-Y)\|_{C_t^2L^\infty}
\le C_{n,k}\varepsilon^{-k}.
\end{equation}
Thus
\[
\|D_{\mathbf a}^kF_{Y_\varepsilon}\|_{C_t^2L^\infty}
\le C_{n,k}\varepsilon^{-k}.
\]
Using
\[
F_{Y_\varepsilon}^{-1}
=\frac1j(\operatorname{cof}F_{Y_\varepsilon})^\top,
\]
and \(j\ge1/2\), successive differentiation gives
\begin{equation}\label{eq:7-82}
\|D_{\mathbf a}^k
(F_{Y_\varepsilon},F_{Y_\varepsilon}^{-1},j,j^{-1})
\|_{C_t^2L^\infty}
\le C_{n,k}\varepsilon^{-k}.
\end{equation}
Also, by \eqref{eq:7-2},
\[
H_{Y_\varepsilon}
=-\big(
\rho_0\partial_t^2F_{Y_\varepsilon} +\partial_t^2Y_\varepsilon
\otimes\nabla_{\mathbf a}\rho_0
\big)F_{Y_\varepsilon}^{-1}.
\]
Hence
\begin{equation}\label{eq:7-83}
\|D_{\mathbf a}^kH_{Y_\varepsilon}\|_{C_t^0L^\infty}
\le C_{n,k}\varepsilon^{-k}.
\end{equation}
Temporarily truncate the sums in \eqref{eq:7-33} and \eqref{eq:7-34} at order \(n\) and take radius \(\lambda_0=\varepsilon\). By \eqref{eq:7-82} and \eqref{eq:7-83},
\[
\sum_{k=0}^n
\frac{\varepsilon^k}{(k!)^2}
\max_{|\alpha|=k}
\|\partial_{\mathbf a}^\alpha
(F_{Y_\varepsilon},F_{Y_\varepsilon}^{-1},j,j^{-1})
\|_{C_t^2W^{6,\infty}} \le
C_n\sum_{k=0}^n
\varepsilon^k\varepsilon^{-k-6} \le C_n\varepsilon^{-6}.
\]
Similarly, the coefficient norms of \(H_{Y_\varepsilon},\rho_0\) satisfy
\[
\sum_{k=0}^n
\frac{\varepsilon^k}{(k!)^2}
\max_{|\alpha|=k}
\|\partial_{\mathbf a}^\alpha
(H_{Y_\varepsilon},\rho_0)\|_{C_t^0W^{6,\infty}}
\le C_n\varepsilon^{-6}.
\]
Thus in \eqref{eq:7-42} we can take
\begin{equation}\label{eq:7-84}
M=C_n\varepsilon^{-6}.
\end{equation}
By \eqref{eq:6-104} and \eqref{eq:6-105},
\begin{equation}\label{eq:7-85}
\sum_{k=0}^n\frac{\varepsilon^k}{(k!)^2}
\max_{|\alpha|=k}
\big(
\|\partial_{\mathbf a}^\alpha
\mathcal M(Y_\varepsilon)\|_{C_t^0H^6} +
\|\partial_{\mathbf a}^\alpha
\mathcal D(Y_\varepsilon)\|_{C_t^2H^6}
\big) \le C_n\sum_{k=0}^n
\varepsilon^k\varepsilon^{n+1-k-6} \le C_n\varepsilon^{n-5}.
\end{equation}
Taking the maxima of the two terms in \eqref{eq:7-85} separately increases the bound by at most a factor of two. Set
\begin{equation}\label{eq:7-86}
\lambda=\varepsilon M^{-C_*}.
\end{equation}
By \eqref{eq:7-84} and \eqref{eq:7-85}, if
\[
n-5-6C_*>0
\]
and \(\varepsilon\) is sufficiently small, then
\[
|\mathcal F(Y_\varepsilon)|_{\lambda,*}
\le M^{-C_*}.
\]
Together with \eqref{eq:7-76} and \eqref{eq:7-77}, this allows us to apply the finite-order version of Proposition~\ref{prop:7-5}. With the sums truncated at order \(n\), the contraction gives a solution in \(C_t^2H^{6+n}\). By \eqref{eq:7-65}, the exact correction \(\zeta\) satisfies
\begin{equation}\label{eq:7-87}
|\zeta|_{\lambda,6;2}
\le M^CC_n\varepsilon^{n-5} \le C_n\varepsilon^{n-5-6C}.
\end{equation}
All sums in these norms are truncated at order \(n\). Independently of \(n\), choose a positive integer \(b\) such that
\begin{equation}\label{eq:7-88}
b\ge\max\{6+6C,\ 1+6C_*\}.
\end{equation}
By \eqref{eq:7-84}, \eqref{eq:7-86} and \eqref{eq:7-87},
\[
\lambda\ge C_n^{-1}\varepsilon^b,
\]
and
\begin{equation}\label{eq:7-89}
|\zeta|_{\lambda,6;2}
\le C_n\varepsilon^{n+1-b}.
\end{equation}
Taking the term in \eqref{eq:7-89} with \(k=0\) gives \eqref{eq:7-79}. For \(0\le m\le n\), we have by \eqref{eq:7-33},
\[
\|\zeta\|_{C_t^2H^m}
\le C_m\lambda^{-m}
|\zeta|_{\lambda,6;2} \le C_{n,m}
\varepsilon^{-bm}\varepsilon^{n+1-b} =C_{n,m}
\varepsilon^{n+1-b(m+1)}.
\]
This proves \eqref{eq:7-80}.

Since \(Y_\varepsilon-\mathrm{id}\) and \(\rho_0-1\) are smooth in space, we use the translation argument of \eqref{eq:3-63} with \(L_{Y_\varepsilon}\) in place of \(F_Y\). By \eqref{eq:7-68} and \eqref{eq:7-70}, in the truncated norm,
\[
\|D_w\mathcal T(w)\|\le2Ar\le\tfrac12,\qquad
(I-D_w\mathcal T(w))^{-1}=\sum_{k=0}^\infty(D_w\mathcal T(w))^k.
\]
The implicit function theorem and uniqueness under translation give spatial regularity of all orders. Smoothness in time follows from \eqref{eq:7-71}.
\end{proof}

\subsection{Change in the initial velocity under an exact shear}

Fix \(b\) as in Proposition~\ref{prop:7-7} and increase \(n_0\) so that
\[
n_0\ge4b+10.
\]
For \(n\ge n_0\), define
\begin{equation}\label{eq:7-90}
m(n)=\left\lfloor\frac{n}{2b}\right\rfloor-1.
\end{equation}
Thus
\[
m(n)\longrightarrow\infty
\qquad(n\to\infty).
\]
For \(0\le m\le m(n)\),
\[
b(m+1)\le b\left\lfloor\frac{n}{2b}\right\rfloor\le\frac n2,
\]
so that
\begin{equation}\label{eq:7-91}
n+1-b(m+1)\ge\frac n2+1.
\end{equation}

\begin{proposition}[The exact shear and its initial velocity]\label{prop:7-8}
Under the hypotheses of Proposition~\ref{prop:7-7}, the exact flow \(Y_+\) satisfies
\begin{equation}\label{eq:7-92}
\|Y_+-Y\|_{C_t^2L^\infty}
\le C_n\varepsilon,
\end{equation}
and
\begin{equation}\label{eq:7-93}
\left\|
D_{\mathbf a}Y_+
-F_Y\left(
I+\alpha\beta\mu(t)
l\otimes\nabla_{\mathbf a}\phi
\right)
\right\|_{C_t^2L^\infty} \le C_n\varepsilon+C\delta.
\end{equation}
For every \(0\le m\le m(n)\),
\begin{equation}\label{eq:7-94}
\|Y_+-Y\|_{C^2(I_-;H^m)}
\le C_{n,m}
\left(
\varepsilon^2+\varepsilon^{1-m}e^{-cE}
\right),
\end{equation}
and
\begin{equation}\label{eq:7-95}
\|\partial_tY_+(0)-\partial_tY(0)\|_{H^m}
\le C_{n,m}
\left(
\varepsilon^2+\varepsilon^{1-m}a_c
\right).
\end{equation}
\end{proposition}

\begin{proof}
By \eqref{eq:7-79} and Sobolev embedding,
\begin{equation}\label{eq:7-96}
\|\zeta\|_{C_t^2W^{1,\infty}}
\le C\|\zeta\|_{C_t^2H^6} \le C_n\varepsilon^{n+1-b} \le C_n\varepsilon^2.
\end{equation}
By \eqref{eq:7-78},
\[
Y_+-Y=Y_\varepsilon-Y+\zeta.
\]
Combining \eqref{eq:6-120}, \eqref{eq:6-122} and \eqref{eq:7-96} gives \eqref{eq:7-92} and \eqref{eq:7-93}. On the other hand, by \eqref{eq:7-80} and \eqref{eq:7-91},
\begin{equation}\label{eq:7-97}
\|\zeta\|_{C_t^2H^m}
\le C_{n,m}\varepsilon^{n+1-b(m+1)} \le C_{n,m}\varepsilon^{n/2+1} \le C_{n,m}\varepsilon^2.
\end{equation}
By \eqref{eq:6-111},
\begin{equation}\label{eq:7-98}
Y_+-Y
=\zeta_{\mathrm{av}}+\zeta_{\mathrm{osc}}+\zeta.
\end{equation}
Thus by \eqref{eq:6-113}, \eqref{eq:6-114} and \eqref{eq:7-97},
\[
\begin{aligned}
\|Y_+-Y\|_{C^2(I_-;H^m)}
\le{}&
\|\zeta_{\mathrm{av}}\|_{C_t^2H^m}\\
&+\|\zeta_{\mathrm{osc}}\|_{C^2(I_-;H^m)}
+\|\zeta\|_{C_t^2H^m}\\
\le{}&C_{n,m}
\left(
\varepsilon^2+\varepsilon^{1-m}e^{-cE}
\right).
\end{aligned}
\]
This proves \eqref{eq:7-94}. By \eqref{eq:6-115} and \eqref{eq:7-97},
\[
\begin{aligned}
&\|\partial_tY_+(0)-\partial_tY(0)\|_{H^m}\\
&\le\|\partial_t\zeta_{\mathrm{av}}(0)\|_{H^m}
+\|\partial_t\zeta_{\mathrm{osc}}(0)\|_{H^m}
+\|\partial_t\zeta(0)\|_{H^m}\\
&\le C_{n,m}
\left(
\varepsilon^2+\varepsilon^{1-m}a_c
\right).
\end{aligned}
\]
This proves \eqref{eq:7-95}.
\end{proof}

\begin{corollary}[Lower bound for the action after correction]\label{cor:7-1}
Under the preceding hypotheses, the action after the exact shear satisfies
\begin{equation}\label{eq:7-99}
\mathcal Q_{\mathbf a,t_1}^{Y_+}(\xi)
\ge\left(c_1-C_n\varepsilon-C\delta\right)
\int_0^{t_1}\rho_0|\partial_t\xi|^2\dd t.
\end{equation}
\end{corollary}

\begin{proof}
By \eqref{eq:7-72}, \eqref{eq:7-96} and the uniform bounds on the deformation gradient and its inverse from \eqref{eq:6-121},
\[
\|H_{Y_+}-H_{Y_\varepsilon}\|_\infty
\le C_n\varepsilon^2.
\]
Thus by \eqref{eq:3-21} and \eqref{eq:3-29},
\[
\mathcal Q_{\mathbf a,t_1}^{Y_+}(\xi)
\ge{}
\mathcal Q_{\mathbf a,t_1}^{Y_\varepsilon}(\xi) -C_n\varepsilon^2
\int_0^{t_1}\rho_0|\partial_t\xi|^2\dd t.
\]
Combining this with \eqref{eq:6-127} proves \eqref{eq:7-99}.
\end{proof}

\section{Exact shears and closure of the iteration}\label{sec:iteration-closure}

\subsection{Higher derivative estimates for the initial background flow}

We first choose the cutoffs in Sections~\ref{sec:ring} and~\ref{sec:shear-action} to satisfy the derivative estimates of Section~7.

\begin{lemma}[Choice of the cutoffs]\label{lem:8-1}
The functions \(f,\Omega\) in Section~3 and the fixed functions used to construct the periodic function and spatial cutoffs in Section~5 can be chosen smooth with
\begin{equation}\label{eq:8-1}
\max_{|\alpha|=k}
\|\partial^\alpha f\|_\infty
\le C^{k+1}(k!)^2,
\qquad k\ge0.
\end{equation}

\end{lemma}

\begin{proof}
Set
\[
b(t)=
\begin{cases}
e^{-1/t},&t>0,\\
0,&t\le0.
\end{cases}
\]
For \(t>0\) and \(|z-t|\le t/2\),
\[
\operatorname{Re}\frac1z\ge\frac2{9t}.
\]
By the Cauchy estimates,
\[
|b^{(k)}(t)|
\le k!\left(\frac2t\right)^k
e^{-2/(9t)}.
\]
Using \(x^ke^{-x}\le k!\) gives
\begin{equation}\label{eq:8-2}
|b^{(k)}(t)|\le9^k(k!)^2.
\end{equation}
Since every derivative tends to zero from the right at the origin, \(b\) is smooth. Define
\[
\chi(t)=
\frac{\displaystyle\int_{-\infty}^t
b(s)b(1-s)\dd s}
{\displaystyle\int_{\R}
b(s)b(1-s)\dd s}.
\]
Then
\[
\chi(t)=
\begin{cases}
0,&t\le0,\\
1,&t\ge1.
\end{cases}
\]
By \eqref{eq:8-2} and the product rule, \(\chi\) satisfies \eqref{eq:8-1}. Use these functions to construct an even cutoff \(b_0\) such that
\[
0\le b_0\le1,\qquad
\operatorname{supp}b_0\subset(-1,1),
\]
and equal to one on \([-1/2,1/2]\). Set
\[
d_0=\int_{\R}b_0(s)\dd s\ge1.
\]
Set
\begin{equation}\label{eq:8-3}
f(t)=\frac1{d_0}
\int_{d_0t}^{\infty}b_0(s)\dd s.
\end{equation}
By evenness,
\[
f(0)=\frac12,\qquad f'(0)=-b_0(0)=-1.
\]
Since \(d_0\ge1\), the function \(f\) satisfies \eqref{eq:3-6}. The same construction applies to \(\Omega\) in \eqref{eq:3-7}, the fixed even cutoff in \eqref{eq:5-83} and the spatial cutoffs.
\end{proof}

We next estimate derivatives of compositions.

\begin{lemma}[Derivatives of a composition]\label{lem:8-2}
Suppose the smooth functions \(f,g\) satisfy on their respective domains
\[
\begin{cases}
\displaystyle
\|D^kf\|_\infty\le AB^k(k!)^2,\\[4pt]
\displaystyle
\|D^kg\|_\infty\le CD^k(k!)^2.
\end{cases}
\]
Then there is a constant \(C_0\) depending only on the dimension such that
\begin{equation}\label{eq:8-4}
\|D^k(g\circ f)\|_\infty
\le C\big[C_0B(1+AD)\big]^k(k!)^2.
\end{equation}
\end{lemma}

\begin{proof}
The case \(k=0\) is immediate. For \(k\ge1\), first take the derivative of order \(k\) in any unit direction. By the chain rule for higher derivatives,
\[
\begin{aligned}
\frac{\left|\partial_e^k(g\circ f)\right|}{k!}
\le{}&
\sum_{\nu=1}^k
\frac{\|D^\nu g\|_\infty}{\nu!}\\
&\times
\sum_{\substack{l_1+\cdots+l_\nu=k\\l_i\ge1}}
\prod_{i=1}^\nu
\frac{\|D^{l_i}f\|_\infty}{l_i!}.
\end{aligned}
\]
Substituting the assumed bounds gives
\[
\begin{aligned}
\frac{|\partial_e^k(g\circ f)|}{(k!)^2}
\le{}&CB^k
\sum_{\nu=1}^k(AD)^\nu\\
&\times
\sum_{\substack{l_1+\cdots+l_\nu=k\\l_i\ge1}}
\frac{\nu!l_1!\cdots l_\nu!}{k!}.
\end{aligned}
\]
Since
\[
\frac{k!}{l_1!\cdots l_\nu!}\ge\nu!,
\]
and the number of ordered decompositions of \(k\) into \(\nu\) positive integers is
\[
\binom{k-1}{\nu-1},
\]
we obtain
\[
\frac{|\partial_e^k(g\circ f)|}{(k!)^2}
\le CB^k
\sum_{\nu=1}^k
(AD)^\nu\binom{k-1}{\nu-1} =CB^kAD(1+AD)^{k-1}.
\]
By polarization of symmetric multilinear forms, passing to mixed derivatives costs at most a factor of
\[
\frac{k^k}{k!}\le e^k.
\]
Summation over the vector components can be absorbed into \(C_0^k\). This proves \eqref{eq:8-4}.
\end{proof}

\begin{proposition}[Estimates for the annular background flow]\label{prop:8-1}
Let \(Y\) be the annular background flow defined in \eqref{eq:3-13}. Independently of \(G,L\), there exists a constant \(C>0\) such that for some
\[
\lambda_0\ge(1+G)^{-C},
\]
we have
\begin{equation}\label{eq:8-5}
|Y-\mathrm{id}|_{\lambda_0,6;2}
+|\rho_0-1|_{\lambda_0,6;0} \le(1+G)^C\sqrt L,
\end{equation}
and
\begin{equation}\label{eq:8-6}
|\mathcal F(Y)|_{\lambda_0,*}
\le\frac{(1+G)^C}{\sqrt L}.
\end{equation}
Moreover, the coefficient bound in \eqref{eq:7-42} can be taken to be
\begin{equation}\label{eq:8-7}
M=(1+G)^C.
\end{equation}
\end{proposition}

\begin{proof}
By \eqref{eq:3-5},
\[
s=r-L,\qquad d=\sqrt{s^2+z^2}.
\]
On \(1/2\le d\le2\), the positive-order derivatives of \(r^{-1},e_r,d\) satisfy analytic bounds independent of \(L\). By \eqref{eq:3-7}, \eqref{eq:3-11} and Lemmas~\ref{lem:8-1} and~\ref{lem:8-2},
\begin{equation}\label{eq:8-8}
\|D^k(\rho_0-1,U)\|_\infty
+L\|D^kR\|_\infty \le C^{k+1}(1+G)^k(k!)^2.
\end{equation}
To estimate \(R\), we used
\[
1-\frac{L^2}{r^2}
=\frac{s(r+L)}{r^2}.
\]
Thus each term in \eqref{eq:3-11} contains a factor \(L^{-1}\).

To estimate the spatial derivatives of \(Y\), set
\[
s_0=r_0-L,\qquad
d_0=\sqrt{s_0^2+z_0^2}.
\]
For \(d_0>2\), we have \(Y(t,\mathbf a)=\mathbf a\). Suppose now that \(d_0\le2\). Along the trajectories of \eqref{eq:3-13},
\[
\frac{\mathrm d}{\mathrm dt}d^2
=2s\dot s+2z\dot z=0.
\]
Thus we can write
\[
\begin{pmatrix}s(t)\\z(t)\end{pmatrix}
=\mathcal R(q)
\begin{pmatrix}s_0\\z_0\end{pmatrix},
\]
where \(\mathcal R\) is defined in \eqref{eq:3-76} and
\[
\dot q=\frac{L\Omega(d_0)}{L+s(t)}.
\]
From
\[
s(t)=s_0\cos q-z_0\sin q,
\]
integration gives
\begin{equation}\label{eq:8-9}
q+\frac{s_0\sin q+z_0(\cos q-1)}L
=t\Omega(d_0).
\end{equation}
The derivative of the left-hand side with respect to \(q\) satisfies
\[
1+\frac{s_0\cos q-z_0\sin q}L
\ge1-\frac2L\ge\frac12.
\]
Treat \(t\Omega(d_0)\) as an independent variable. By the analytic implicit function theorem and compactness, the solution of \eqref{eq:8-9} and its first two derivatives in this variable satisfy uniform analytic bounds. Substituting \(t\Omega(d_0)\) and using Lemma~\ref{lem:8-2} gives
\begin{equation}\label{eq:8-10}
\max_{0\le i\le2}
\|\partial_t^iD_{\mathbf a}^k
(Y-\mathrm{id})\|_\infty
\le C^{k+1}(k!)^2.
\end{equation}
By \eqref{eq:3-15},
\[
\mathcal D(Y)=0,
\qquad
F_Y^{-1}=(\operatorname{cof}F_Y)^\top.
\]
On the other hand, by \eqref{eq:3-10}, \eqref{eq:3-15} and \eqref{eq:3-30},
\begin{equation}\label{eq:8-11}
\mathcal M(Y)
=\mathbb P\left[F_Y^\top(R\circ Y)\right].
\end{equation}
The proof of \eqref{eq:8-4} uses only positive-order derivatives of the inner function. By \eqref{eq:8-10} and \(D_{\mathbf a}\mathrm{id}=I\), the estimate thus applies to \(R\circ Y\). Using \eqref{eq:8-8} and the product estimate gives
\[
\|D_{\mathbf a}^k
[F_Y^\top(R\circ Y)]\|_\infty \le
\frac{C^{k+1}(1+G)^k(k!)^2}{L}.
\]
Since the tube \(d\le2\) has volume
\[
|\{d\le2\}|
=2\pi\int_{s^2+z^2\le4}
(L+s)\dd s\dd z =8\pi^2L,
\]
we obtain
\[
\|D_{\mathbf a}^k
[F_Y^\top(R\circ Y)]\|_2
\le\frac{C^{k+1}(1+G)^k(k!)^2}{\sqrt L}.
\]
Choose \(\lambda_0=(1+G)^{-C}\) sufficiently small. Using \eqref{eq:7-40} for the six additional derivatives in \(H^6\) gives \eqref{eq:8-5} and \eqref{eq:8-6}. Finally, by \eqref{eq:7-2},
\[
H_Y=-D_{\mathbf a}(\rho_0Y_{tt})F_Y^{-1}.
\]
Combining this with \eqref{eq:8-8}, \eqref{eq:8-10} and \eqref{eq:7-37} gives \eqref{eq:8-7}.
\end{proof}

\begin{corollary}[The initial exact background flow]\label{cor:8-1}
Choose \(k_0\) in \eqref{eq:3-57} sufficiently large. Then the exact background flow \(Y_0\) of Section~\ref{sec:ring} satisfies
\begin{equation}\label{eq:8-12}
|Y_0-Y|_{\lambda,6;2}
\le\frac{(1+G)^C}{\sqrt L},
\qquad
\lambda\ge(1+G)^{-C},
\end{equation}
and its action satisfies
\begin{equation}\label{eq:8-13}
\mathcal Q_{\mathbf a,t_1}^{Y_0}(\xi)
\ge\frac34
\int_0^{t_1}\rho_0|\partial_t\xi|^2\dd t.
\end{equation}
\end{corollary}

\begin{proof}
By \eqref{eq:3-23} and \(\det F_Y=1\), conditions \eqref{eq:7-11} and \eqref{eq:7-12} hold. Take
\[
\lambda=\lambda_0M^{-C_*}.
\]
By \eqref{eq:8-6}, \eqref{eq:8-7} and \(L=(1+G)^{k_0}\), for sufficiently large \(k_0\),
\[
|\mathcal F(Y)|_{\lambda,*}
\le M^{-C_*}.
\]
Proposition~\ref{prop:7-5} gives \eqref{eq:8-12}. Since \(L_Y=F_Y\), the correction equation and endpoint conditions agree with \eqref{eq:3-36} and \eqref{eq:3-60}. By the zeroth-order term of \eqref{eq:8-12}, we may enlarge \(M\) before \eqref{eq:3-61} so that
\[
\|Y_0-Y\|_{C_t^2H^6}\le\frac{(1+G)^C}{\sqrt L}\le r_0,\qquad
r_0=\frac{2M^2}{\sqrt L}.
\]
Both corrections lie in this ball. Increasing \(k_0\) to ensure \eqref{eq:3-61}, we obtain the same flow as in Section~\ref{sec:ring} by uniqueness of the fixed point. Now \eqref{eq:3-66} gives \eqref{eq:8-13}.
\end{proof}

\subsection{Parameters and background flow for one iteration}

Index the iterations by \(j=0,1,\ldots\) and denote the exact flow at the start of step \(j\) by \(Y_j\). Fix one step with central time \(t_{c,j}\) in physical coordinates and write
\[
E=E_j,\qquad
\Lambda=\Lambda_j,\qquad
T=\sigma(t_{c,j}),
\]
and
\begin{equation}\label{eq:8-14}
N=E^{20},\qquad S=N^{2/5}=E^8.
\end{equation}
The central trajectory, normalized matrices and time variable are determined by \(Y_j\). At the first step, Proposition~\ref{prop:4-6} gives \(t_{c,0}=T_0/2\) and \(E_0=\sigma(t_{c,0})\). We use \eqref{eq:4-30} and \eqref{eq:4-31} at the first step and \eqref{eq:4-35}--\eqref{eq:4-38} thereafter. Take
\begin{equation}\label{eq:8-15}
\begin{cases}
\displaystyle
\sigma(t_f)=T+\frac{2S}{N},\\[6pt]
\displaystyle
\sigma(t_j^-)=T-c_0E,
\end{cases}
\end{equation}
where \(c_0\) is the constant in \eqref{eq:4-64}. Set
\[
Z_0=Y_j|_{[0,t_f]},
\]
and denote the successive exact flows after correction by \(Z_1,Z_2,Z_3\). Before shear \(i\), write
\begin{equation}\label{eq:8-16}
Y=Z_{i-1},\qquad
K=K_i,\qquad
\alpha=\alpha_i,\qquad
\varepsilon=\varepsilon_i.
\end{equation}
The three directions and ideal amplitudes are determined from the flow \(Z_0\) at the start of the step by \eqref{eq:4-40}--\eqref{eq:4-45}. Let \(M_0\) be the bound on the central trajectory in \eqref{eq:5-54}. Choose
\[
P_i\ge P_1\ge2,\qquad i=1,2,3,
\]
such that
\begin{equation}\label{eq:8-17}
L+G+N+\Lambda+\Lambda^{-1} +t_f+t_f^{-1}+M_0\le P_1,
\end{equation}
and
\begin{equation}\label{eq:8-18}
|Z_{i-1}-\mathrm{id}|_{P_i^{-1},6;2}
+|\rho_0-1|_{P_i^{-1},6;0} +\|\rho_0^{-1}\|_\infty
\le P_i.
\end{equation}
We require
\begin{equation}\label{eq:8-19}
\log P_1\le E^{1/3}.
\end{equation}
By \eqref{eq:8-17} and \eqref{eq:8-19}, condition \eqref{eq:5-55} holds. Denote the lower bound for the action at the start of the step by \(c_j^*\) and assume
\begin{equation}\label{eq:8-20}
c_j^*\ge\frac58.
\end{equation}
Denote the lower bound before shear \(i\) by \(c_{j,i-1}\), where
\[
c_{j,0}=c_j^*.
\]
On the central trajectory at each step we require
\begin{equation}\label{eq:8-21}
\begin{cases}
\displaystyle\frac12\le\frac rL\le2,\\[5pt]
\displaystyle c\le |B|\le C,\\[3pt]
\displaystyle \|B\|_{C_t^{4/5}}\le C,\\[3pt]
\displaystyle \|u\|_{L^\infty}\le C.
\end{cases}
\end{equation}
The Hölder norms are taken in physical time. By \eqref{eq:3-74}, \eqref{eq:3-79}, \eqref{eq:4-30}, \eqref{eq:8-5} and \eqref{eq:8-12}, at the first step we can take
\begin{equation}\label{eq:8-22}
P_1\le E_0^C,\qquad c_0^*=\frac34.
\end{equation}
Thus for sufficiently large \(G\), all these conditions hold at the first step, with a fixed margin in \eqref{eq:8-21}. Fix a positive integer \(b_*\ge20\) and set
\begin{equation}\label{eq:8-23}
r_i=P_i^{-b_*}.
\end{equation}
In the notation for initial positions preceding \eqref{eq:5-85}, define
\begin{equation}\label{eq:8-24}
\begin{cases}
\displaystyle
U_i=\{\mathbf a:|a-a_*|<2r_i\},\\[4pt]
\displaystyle
\chi_i(a)=\chi_0\left(\frac{a-a_*}{r_i}\right),
\end{cases}
\end{equation}
where \(0\le\chi_0\le1\) satisfies \eqref{eq:8-1}, is supported in the two-dimensional unit ball and equals one on the ball of radius \(1/2\). By \eqref{eq:2-8},
\begin{equation}\label{eq:8-25}
|U_i|
=2\pi L\int_{|a-a_*|<2r_i}\mathrm da
=8\pi^2Lr_i^2.
\end{equation}
Below, \(C\) is independent of the step, shear frequencies and truncation order. Constants \(A_n\) may depend on the truncation order \(n\). Both may increase from line to line.
We fix the exponents in the estimates first. For \(a>0\),
\[
\varepsilon_i\le P_i^{-A_n},\qquad A_n>A/a
\quad\Longrightarrow\quad P_i^A\varepsilon_i^a\le P_i^{A-aA_n}.
\]
We can make this as small as needed by increasing \(A_n\). When combining estimates we only decrease radii and upper bounds on the frequency parameters and increase norm bounds.

\subsection{A common radius for the approximate coefficients}

For functions of an independent phase variable \(\varphi\), define
\begin{equation}\label{eq:8-26}
[f]_{\lambda;s}
=\sum_{k=0}^\infty
\frac{\lambda^k}{(k!)^2}
\max_{|\beta|=k}
\|\partial^\beta f\|_{C_t^sL^\infty}.
\end{equation}
Here \(\partial^\beta\) denotes differentiation in \((\mathbf a,\varphi)\), with \(0<\lambda\le1\) and \(s\in\{0,1,2\}\). For local coefficients we take the supremum over \(U_i\) only. We use the time weight from \eqref{eq:6-14},
\[
w_c=f_c+a_c.
\]
Define
\begin{equation}\label{eq:8-27}
[f]_{\lambda;s,w_c}
=\sum_{\ell=0}^s
\left[\frac{\partial_t^\ell f}{w_c}\right]_{\lambda;0}.
\end{equation}

\begin{lemma}[Products, derivatives and phase averages]\label{lem:8-3}
For every \(|\beta|=k\),
\begin{equation}\label{eq:8-28}
\begin{cases}
\displaystyle
[fg]_{\lambda;s}
\le C[f]_{\lambda;s}[g]_{\lambda;s},\\[5pt]
\displaystyle
[\partial^\beta f]_{\lambda/2;s}
\le C_k\lambda^{-k}[f]_{\lambda;s}.
\end{cases}
\end{equation}
If \(f\) is supported in \(U_i\) in the initial position variable, then
\begin{equation}\label{eq:8-29}
|\overline f|_{\lambda/2,6;s}
\le C|U_i|^{1/2}\lambda^{-6}[f]_{\lambda;s}.
\end{equation}
\end{lemma}

\begin{proof}
By \eqref{eq:7-38}, \eqref{eq:7-39} and the product rule, we obtain the first estimate in \eqref{eq:8-28}. On the other hand,
\[
\frac{(\lambda/2)^m}{(m!)^2}
=\lambda^{-k}2^{-m}
\left(\frac{(m+k)!}{m!}\right)^2
\frac{\lambda^{m+k}}{((m+k)!)^2}.
\]
Using
\[
\sup_{m\ge0}
2^{-m}\left(\frac{(m+k)!}{m!}\right)^2
\le C_k,
\]
gives the second estimate. Since
\[
\|\partial_{\mathbf a}^\beta\overline f\|_2
\le |U_i|^{1/2}
\|\partial_{\mathbf a}^\beta f\|_\infty,
\]
applying \eqref{eq:8-28} with up to six additional spatial derivatives gives \eqref{eq:8-29}.
\end{proof}

Averaging, subtracting the mean and taking the periodic primitive of mean zero on functions of mean zero commute with these derivatives and are bounded in \(L^\infty\) in the phase variable.

\begin{lemma}[Bounds for the background coefficients]\label{lem:8-4}
Suppose \(Y=Z_{i-1}\) satisfies \eqref{eq:8-18}. Then there exists
\[
\lambda_1\ge P_i^{-C},
\]
such that
\begin{equation}\label{eq:8-30}
[(F_Y,F_Y^{-1})]_{\lambda_1;2}
+[(H_Y,D_{\mathbf a}H_Y)]_{\lambda_1;0} +
[(\rho_0,\rho_0^{-1})]_{\lambda_1;0}
\le P_i^C.
\end{equation}
On \(U_i\) we also have
\begin{equation}\label{eq:8-31}
[(l,T_K,\nabla_{\mathbf a}\phi)]_{\lambda_1;2} +
\left[\left(
\frac1{|\nabla_{\mathbf a}\phi|^2},
\frac{\mathbf n}{|\mathbf n|^2}
\right)\right]_{\lambda_1;2} +[p_K]_{\lambda_1;1}
+[c_K]_{\lambda_1;0}
\le P_i^C.
\end{equation}
Moreover,
\begin{equation}\label{eq:8-32}
[\chi_i]_{\lambda_1;0}
+[\Psi]_{\lambda_1;0}\le P_i^C.
\end{equation}
\end{lemma}

\begin{proof}
By \eqref{eq:8-18}, \eqref{eq:7-40}, \eqref{eq:7-41} and
\[
F_Y^{-1}=(\operatorname{cof}F_Y)^\top,
\]
we obtain the bounds for \(F_Y,F_Y^{-1}\). By \eqref{eq:7-2},
\[
H_Y=-\left(
\rho_0\partial_t^2F_Y
+Y_{tt}\otimes\nabla_{\mathbf a}\rho_0
\right)F_Y^{-1}.
\]
Applying the product estimate and \eqref{eq:7-40} again gives the bounds for \(H_Y,D_{\mathbf a}H_Y\).

To estimate reciprocals, suppose that
\[
[g]_{\lambda_0;0}\le P_i^C,
\qquad
\inf|g|\ge P_i^{-C}.
\]
Since \(gg^{-1}=1\), for \(|\beta|\ge1\) we have
\[
g\partial^\beta g^{-1}
=-\sum_{0<\gamma\le\beta}
\binom{\beta}{\gamma}
(\partial^\gamma g)
\partial^{\beta-\gamma}g^{-1}.
\]
Let \(S_m(\lambda)\) be the partial sum of \([g^{-1}]_{\lambda;0}\) through order \(m\). Each term contains at least one derivative of \(g\). By \eqref{eq:7-39},
\[
S_m(\lambda)
\le P_i^C+
P_i^C\frac{\lambda}{\lambda_0}S_m(\lambda).
\]
Choose \(\lambda/\lambda_0=P_i^{-C}\) sufficiently small, absorb the last term on the right and let \(m\to\infty\). This gives
\begin{equation}\label{eq:8-33}
[g^{-1}]_{\lambda;0}\le P_i^C.
\end{equation}
Using
\[
\partial_tg^{-1}=-g^{-2}\partial_tg,
\]
\[
\partial_t^2g^{-1}
=2g^{-3}(\partial_tg)^2-g^{-2}\partial_t^2g,
\]
gives the corresponding time derivative estimates. Applying \eqref{eq:8-33} to \(\rho_0\) proves \eqref{eq:8-30}. By \eqref{eq:4-26}, \eqref{eq:4-44}, \eqref{eq:4-45} and \eqref{eq:8-17},
\[
|K|+|K|^{-1}\le P_1^C.
\]
Indeed, \(\det(K_0,K_1)=1\) and
\[
\det(K_2,K_3)=\det(K_2,K_1)=1.
\]
Thus the upper bounds for the other directions give a lower bound for each direction. By \eqref{eq:6-4} and \eqref{eq:6-5},
\[
T_K=F_Yl,\qquad
\mathbf n=F_Y^{-\top}\nabla_{\mathbf a}\phi.
\]
On \(U_i\),
\[
|\mathbf n|
\ge\frac{|\nabla_{\mathbf a}\phi|}{\|F_Y\|_\infty}
\ge P_i^{-C}.
\]
By \eqref{eq:4-9}, \eqref{eq:4-14} and the momentum equation,
\begin{equation}\label{eq:8-34}
\begin{cases}
\displaystyle p_K=|T_K|^2,\\[4pt]
\displaystyle
c_K=(l\cdot\nabla_{\mathbf a}\log\rho_0)
T_K\cdot Y_{tt}.
\end{cases}
\end{equation}
Combining \eqref{eq:8-28}, \eqref{eq:8-30} and \eqref{eq:8-33} gives \eqref{eq:8-31}. Finally, by \eqref{eq:8-1}, \eqref{eq:8-4}, \eqref{eq:8-23} and \eqref{eq:8-24}, the spatial cutoff satisfies the following estimate at order \(k\),
\[
\|D_{\mathbf a}^k\chi_i\|_\infty
\le P_i^{C(k+1)}(k!)^2.
\]
The scaling parameter for the periodic function in \eqref{eq:5-83} is \(cN^{-3}\). Similarly,
\[
\|\Psi^{(k)}\|_\infty
\le P_i^{C(k+1)}(k!)^2.
\]
Decreasing \(\lambda_1\) if necessary gives \eqref{eq:8-32}.
\end{proof}

\begin{lemma}[Weighted estimates for the transverse displacement]\label{lem:8-5}
Suppose the coefficient error in \eqref{eq:6-31} satisfies
\begin{equation}\label{eq:8-35}
P_1^C\delta\le\frac14.
\end{equation}
Then there exists \(\lambda_2\ge P_i^{-C}\) such that for every \(0<\lambda\le\lambda_2\), the solution of
\begin{equation}\label{eq:8-36}
\begin{cases}
\displaystyle
-\frac{\mathrm d}{\mathrm dt}(p_K\dot f)+c_Kf=R,\\[5pt]
f(0)=0,\qquad f(t_f)=b_f
\end{cases}
\end{equation}
satisfies
\begin{equation}\label{eq:8-37}
[f]_{\lambda;2,w_c}
\le P_i^C
\left([b_f]_{\lambda;0}
+[R]_{\lambda;0,w_c}\right).
\end{equation}
\end{lemma}

\begin{proof}
By \eqref{eq:6-19}, \eqref{eq:6-20} and \eqref{eq:8-17}, the ideal coefficients on the central trajectory admit the bound
\[
M\le P_1^C.
\]
By \eqref{eq:6-24},
\[
a_c\le M^2
\left(\dot f_c(t)+\int_0^tf_c(s)\dd s\right).
\]
Integrating over \([0,t_f]\) and using \(0\le f_c\le1\) gives
\[
a_c\le M^2(t_f^{-1}+t_f).
\]
Thus
\begin{equation}\label{eq:8-38}
\sup_{0\le t\le t_f}w_c(t)\le P_1^C.
\end{equation}
By \eqref{eq:6-32},
\[
\sup_{0<t\le t_f}
\frac{|f|+|\dot f|+|\ddot f|}{w_c}
\le P_1^C
\left(|b_f|+\left\|\frac R{w_c}\right\|_\infty\right).
\]
Applying to \eqref{eq:8-36} the derivative \(\partial^\beta\) and using \eqref{eq:6-36} gives
\[
-\partial_t(p_K\partial_t\partial^\beta f)
+c_K\partial^\beta f =\partial^\beta R +
\sum_{0<\gamma\le\beta}
\binom{\beta}{\gamma}
\left[
\partial_t\left(
\partial^\gamma p_K
\partial_t\partial^{\beta-\gamma}f
\right)
-\partial^\gamma c_K
\partial^{\beta-\gamma}f
\right].
\]
Let \(S_m(\lambda)\) denote the partial sum of \([f]_{\lambda;2,w_c}\) through order \(m\). Each commutator term contains at least one derivative of a coefficient. Thus by \eqref{eq:7-39} and \eqref{eq:8-31},
\[
S_m(\lambda)
\le{}P_1^C
\left([b_f]_{\lambda;0}
+[R]_{\lambda;0,w_c}\right) +P_i^C\frac{\lambda}{\lambda_1}
S_m(\lambda).
\]
Choose \(\lambda_2=\lambda_1P_i^{-C}\) sufficiently small, absorb the last term and let \(m\to\infty\). This proves \eqref{eq:8-37}.
\end{proof}

\begin{proposition}[A common radius for the approximate coefficients]\label{prop:8-2}
Assume \eqref{eq:8-17}--\eqref{eq:8-21} and \eqref{eq:8-35}, and suppose the lower bound for the action before the shear satisfies
\[
c_{j,i-1}\ge\frac12.
\]
For each fixed integer \(n\ge6\), the first \(n\) orders of approximate coefficients constructed in Section~6 and the final normal correction admit a common radius
\[
\lambda_n\ge P_i^{-A_n},
\]
such that
\begin{equation}\label{eq:8-39}
[\mathbf n_{n+1}]_{\lambda_n;2,w_c} +
\sum_{\ell=1}^n\Big(
|m_\ell|_{\lambda_n,6;2}
+[\zeta_\ell]_{\lambda_n;2,w_c}
+[\pi_{\ell+1}]_{\lambda_n;0,w_c}
\Big)
\le P_i^{A_n}.
\end{equation}
All oscillatory displacements and pressures are supported in \(\operatorname{supp}\chi_i\).
\end{proposition}

\begin{proof}
We argue by induction in the order given by \eqref{eq:6-88}. By \eqref{eq:6-59},
\[
m_1=\mathbf n_1=0,
\]
\[
f_1=\alpha\mu(t_f)\chi_i\widetilde f\Psi,
\qquad
\zeta_1=T_Kf_1.
\]
By \eqref{eq:6-12}, \eqref{eq:8-31}, \eqref{eq:8-32} and \eqref{eq:8-37}, for some \(\lambda\ge P_i^{-C}\),
\[
[f_1]_{\lambda;2,w_c}
+[\zeta_1]_{\lambda;2,w_c}\le P_i^C.
\]
By \eqref{eq:6-61},
\[
[\pi_2]_{\lambda;0,w_c}\le P_i^C.
\]
Suppose that before order \(\ell\) there is a radius \(\lambda\) such that
\begin{equation}\label{eq:8-40}
\lambda^{-1}+[\pi_\ell]_{\lambda;0,w_c} +
\sum_{k<\ell}
\left(
|m_k|_{\lambda,6;2}
+[\zeta_k]_{\lambda;2,w_c}
\right)
\le P_i^A.
\end{equation}

\proofstep{Step 1. Normal displacement.}Write each displacement as
\[
\xi_k=m_k+\zeta_k.
\]
For any finite family of factors \(u_k\),
\begin{equation}\label{eq:8-41}
\left(\prod_{k=1}^d u_k\right)^\circ
={}
\sum_{\emptyset\ne I\subset\{1,\ldots,d\}}
\left(\prod_{k\in I}u_k^\circ\right)^\circ
\prod_{k\notin I}\overline u_k.
\end{equation}
The sum includes \(I=\{1,\ldots,d\}\). Thus each term after subtraction of the mean contains an oscillatory factor. After differentiating the product in time, place \(w_c^{-1}\) on one such factor and use \eqref{eq:8-38} for the others. By \eqref{eq:6-54}--\eqref{eq:6-56}, \eqref{eq:8-28} and \eqref{eq:8-40},
\[
[G_{\ell-1}^\circ]_{\lambda/2;2,w_c}
\le P_i^{C_\ell(1+A)}.
\]
From
\[
\mathbf n_\ell
=-\frac{\mathbf n}{|\mathbf n|^2}
\partial_\varphi^{-1}G_{\ell-1}^\circ,
\]
and \eqref{eq:8-31} we obtain
\begin{equation}\label{eq:8-42}
[\mathbf n_\ell]_{\lambda/2;2,w_c}
\le P_i^{C_\ell(1+A)}.
\end{equation}

\proofstep{Step 2. Transverse displacement.}By \eqref{eq:6-50}, when \(k+q=\ell\),
\[
\big((D_{\mathbf a}\xi_k)^\top
\mathcal L_Y\xi_q\big)^\circ =(D_{\mathbf a}m_k)^\top\mathcal L_Y\zeta_q +(D_{\mathbf a}\zeta_k)^\top\mathcal L_Ym_q +\big((D_{\mathbf a}\zeta_k)^\top
\mathcal L_Y\zeta_q\big)^\circ.
\]
Since
\[
\frac{\mathcal L_Y\zeta_q}{w_c}
=\rho_0\frac{\partial_t^2\zeta_q}{w_c}
+H_Y\frac{\zeta_q}{w_c},
\]
we have
\[
[\mathbf R_\ell^\circ]_{\lambda/2;0,w_c}
\le P_i^{C_\ell(1+A)}.
\]
Denote the right-hand side of \eqref{eq:6-57} by \(R_\ell\), so that
\[
R_\ell=\frac1{\rho_0}
\left(
T_K\cdot\mathcal L_Y\mathbf n_\ell
+l\cdot\mathbf R_\ell^\circ
-\partial_\parallel\pi_\ell
\right),
\]
where the direction \(l\) is as in \eqref{eq:6-4}. By \eqref{eq:8-28}, \eqref{eq:8-31} and \eqref{eq:8-42},
\[
[R_\ell]_{\lambda/2;0,w_c}
\le P_i^{C_\ell(1+A)}.
\]
Applying Lemma~\ref{lem:8-5} and using \eqref{eq:6-52} and \eqref{eq:6-58} gives
\begin{equation}\label{eq:8-43}
[f_\ell]_{\lambda/2;2,w_c}
+[\zeta_\ell]_{\lambda/2;2,w_c}
\le P_i^{C_\ell(1+A)}.
\end{equation}

\proofstep{Step 3. Mean displacement.}By \eqref{eq:6-71}, \eqref{eq:6-74} and \eqref{eq:6-77}, consider the two terms \(\mathbf b_\ell^0,\mathbf M_\ell^0\) separately. In products involving only mean displacements, estimate one displacement factor in \(H^6\) and the remaining background coefficients in \(W^{6,\infty}\). For products with oscillatory factors, first multiply in the independent variables and then apply \eqref{eq:8-29}. For example, when \(k+q=\ell+1\),
\[
\overline{
\partial_\varphi\xi_k\cdot\mathcal L_Y\xi_q}
=
\overline{
\partial_\varphi\zeta_k\cdot\mathcal L_Y\zeta_q}.
\]
By \eqref{eq:7-36}, \eqref{eq:7-37}, \eqref{eq:8-28} and \eqref{eq:8-29},
\begin{equation}\label{eq:8-44}
|\mathbf b_\ell^0|_{\lambda/8,6;2}
+|\mathbf M_\ell^0|_{\lambda/8,6;0} \le P_i^{C_\ell(1+A)}.
\end{equation}
Since \(Y\) is an exact flow,
\[
\det F_Y=1,\qquad L_Y=F_Y.
\]
Thus \eqref{eq:6-82} is the linear system \eqref{eq:7-9}, with compatibility given by \eqref{eq:6-85}. By \eqref{eq:8-18}, \eqref{eq:7-40} and \eqref{eq:7-41}, in \eqref{eq:7-42} we may take
\[
\lambda_0\ge P_i^{-C},\qquad M=P_i^C.
\]
The left-hand side of \eqref{eq:7-12} vanishes. Choose the common radius at the start of the induction small enough for \eqref{eq:7-43}. Applying \eqref{eq:7-44} gives
\begin{equation}\label{eq:8-45}
|m_\ell|_{\lambda/8,6;2}
\le P_i^C
|(-\mathbb P\mathbf M_\ell^0,
-\mathbb Q\mathbf b_\ell^0)|_{\lambda/8,*} \le P_i^{C_\ell(1+A)}.
\end{equation}

\proofstep{Step 4. Oscillatory pressure.}Substitute the displacement
\[
\xi_\ell=m_\ell+\mathbf n_\ell+T_Kf_\ell
\]
into \eqref{eq:6-49}. For the fast derivative terms we have
\[
\frac{
(\partial_\varphi\xi_k\cdot\mathcal L_Y\xi_q)^\circ
}{w_c} =
\frac{\partial_\varphi\zeta_k}{w_c}
\cdot\mathcal L_Ym_q +
\left(
\frac{\partial_\varphi\zeta_k}{w_c}
\cdot\mathcal L_Y\zeta_q
\right)^\circ.
\]
In particular, for \(k=1,\ q=\ell\) the first term must be retained. Thus by \eqref{eq:6-87}, \eqref{eq:8-28} and \eqref{eq:8-43}--\eqref{eq:8-45},
\begin{equation}\label{eq:8-46}
[\mathbf M_\ell^\circ]_{\lambda/16;0,w_c}
+[\pi_{\ell+1}]_{\lambda/16;0,w_c}
\le P_i^{C_\ell(1+A)}.
\end{equation}
At each order it therefore suffices to make the replacements
\[
\lambda\longmapsto\frac{\lambda}{16},
\qquad
A\longmapsto C_\ell(1+A).
\]
Repeat this through order \(n\) and use \eqref{eq:6-55} to determine \(\mathbf n_{n+1}\). This gives \eqref{eq:8-39}. By \eqref{eq:8-41} and uniqueness for the transverse equation, all oscillatory terms are supported in \(\operatorname{supp}\chi_i\).
\end{proof}

\subsection{Uniform estimates for one exact shear}

As before, let
\[
Y=Z_{i-1},\qquad \varepsilon=\varepsilon_i.
\]
By \eqref{eq:6-39},
\[
\mathcal T_\varepsilon f(t,\mathbf a)
=f\left(t,\mathbf a,
\frac{\phi(\mathbf a)}{\varepsilon}\right).
\]

\begin{lemma}[Evaluation at the phase]\label{lem:8-6}
Let \(0<\varepsilon\le1\). Suppose \(f\) is supported in \(U_i\) in the initial position variable and \([f]_{\lambda_n;s}<\infty\). Then there exists
\[
\lambda_\varepsilon
=\varepsilon P_i^{-A_n},
\]
such that
\begin{equation}\label{eq:8-47}
|\mathcal T_\varepsilon f|_{\lambda_\varepsilon,6;s}
+|\mathcal T_\varepsilon f|_{\lambda_\varepsilon,6;s,\infty} \le
P_i^{A_n}\varepsilon^{-6}[f]_{\lambda_n;s}.
\end{equation}
\end{lemma}

\begin{proof}
By \eqref{eq:5-85}, in three-dimensional Cartesian coordinates,
\[
\phi(\mathbf a)
={}(K)_1\left(
\frac{\mathbf a_1^2+\mathbf a_2^2-L^2}{2L}
-(a_*)_1
\right) +(K)_2(\mathbf a_3-(a_*)_2),
\]
where \((K)_1,(K)_2\) are the components of the fixed vector \(K\). For any \(\mathbf a\in U_i\) and unit vector \(e\), set
\[
g(\tau)=\left(
\mathbf a+\tau e,
\frac{\phi(\mathbf a+\tau e)}{\varepsilon}
\right).
\]
Since \(\phi\) is quadratic, there exists \(1\le A\le P_i^C\) such that
\[
|g^{(k)}(0)|\le\varepsilon^{-1}A^kk!,
\qquad k\ge1.
\]
As in the proof of \eqref{eq:8-4}, using
\[
\|D^kf\|_{C_t^sL^\infty}
\le\lambda_n^{-k}(k!)^2[f]_{\lambda_n;s},
\]
we obtain
\begin{equation}\label{eq:8-48}
\max_{|\beta|=k}
\|\partial_{\mathbf a}^\beta
\mathcal T_\varepsilon f\|_{C_t^sL^\infty} \le
\left(\frac{CA}{\varepsilon\lambda_n}\right)^k
(k!)^2[f]_{\lambda_n;s}.
\end{equation}
By \eqref{eq:8-25}, the corresponding \(L^2\) estimate costs at most an additional factor \(P_i^C\). Take
\[
\lambda_\varepsilon
\le\frac{\varepsilon\lambda_n}{2CA}.
\]
Apply \eqref{eq:8-48} to derivatives of order \(k+\ell\) with \(0\le \ell\le6\), multiply by
\[
\frac{\lambda_\varepsilon^k}{(k!)^2}
\]
and sum. Since
\[
\sum_{k=0}^\infty
2^{-k}\left(\frac{(k+\ell)!}{k!}\right)^2
\le C_\ell,
\]
this gives \eqref{eq:8-47}.
\end{proof}

\begin{proposition}[Uniform estimates for the approximate flow]\label{prop:8-3}
Under the hypotheses of Proposition~\ref{prop:8-2}, let \(Y_\varepsilon\) be the approximate flow in \eqref{eq:6-97}. If
\[
0<\varepsilon\le P_i^{-A_n}
\]
then we can choose \(\lambda_\varepsilon=\varepsilon P_i^{-A_n}\) such that
\begin{equation}\label{eq:8-49}
|Y_\varepsilon-\mathrm{id}|_{\lambda_\varepsilon,6;2}
\le P_i^{A_n}\varepsilon^{-6},
\end{equation}
and
\begin{equation}\label{eq:8-50}
|\mathcal F(Y_\varepsilon)|_{\lambda_\varepsilon,*}
\le P_i^{A_n}\varepsilon^{n-5}.
\end{equation}
Moreover, the coefficient bound in \eqref{eq:7-42} can be taken to be
\begin{equation}\label{eq:8-51}
M=P_i^{A_n}\varepsilon^{-6}.
\end{equation}
\end{proposition}

\begin{proof}
By \eqref{eq:6-96} and \eqref{eq:6-97},
\begin{equation}\label{eq:8-52}
Y_\varepsilon-Y
={}\sum_{\ell=2}^n\varepsilon^\ell m_\ell +\sum_{\ell=1}^n
\varepsilon^\ell\mathcal T_\varepsilon\zeta_\ell +\varepsilon^{n+1}
\mathcal T_\varepsilon\mathbf n_{n+1}.
\end{equation}
By \eqref{eq:8-18}, \eqref{eq:8-39} and \eqref{eq:8-47}, we obtain \eqref{eq:8-49}. To estimate the residual of the approximate flow, use \eqref{eq:6-99} and \eqref{eq:6-100} to write
\begin{equation}\label{eq:8-53}
\begin{cases}
\displaystyle
\det D_{\mathbf a}Y_\varepsilon-1
=\varepsilon^{n+1}
\mathcal T_\varepsilon\mathcal R_\varepsilon,\\[5pt]
\displaystyle
\mathcal M(Y_\varepsilon)
=\varepsilon^{n+1}
\mathbb P\mathcal T_\varepsilon\mathcal S_\varepsilon.
\end{cases}
\end{equation}
Split the two polynomials as
\[
\mathcal R_\varepsilon=R_0+R_1,
\qquad
\mathcal S_\varepsilon=S_0+S_1,
\]
where \(R_0,S_0\) involve only mean displacements and background coefficients, and each term in \(R_1,S_1\) contains an oscillatory factor. By \eqref{eq:6-45}, \eqref{eq:6-56}, \eqref{eq:6-102} and \eqref{eq:8-39}, decreasing \(\lambda_n\) if necessary, we obtain
\[
|R_0|_{\lambda_n,6;2}
+|S_0|_{\lambda_n,6;0} +[R_1]_{\lambda_n;2}
+[S_1]_{\lambda_n;0}
\le P_i^{A_n}.
\]
Applying Lemma~\ref{lem:8-6} gives
\begin{equation}\label{eq:8-54}
|\mathcal T_\varepsilon\mathcal R_\varepsilon|
_{\lambda_\varepsilon,6;2} +
|\mathcal T_\varepsilon\mathcal S_\varepsilon|
_{\lambda_\varepsilon,6;0}
\le P_i^{A_n}\varepsilon^{-6}.
\end{equation}
Since \(\mathbb P\) is bounded on each Sobolev space,
\[
|\mathcal M(Y_\varepsilon)|_{\lambda_\varepsilon,6;0}
\le P_i^{A_n}\varepsilon^{n-5}.
\]
For the volume error, set
\[
f=\mathcal T_\varepsilon\mathcal R_\varepsilon.
\]
By \eqref{eq:6-108}, the remainder from the mean displacements alone contains at least two differentiated mean displacement factors. Estimate two in \(L^2\) and the others in \(L^\infty\). For terms with oscillatory factors use \eqref{eq:8-25} and \eqref{eq:8-48}. Thus
\begin{equation}\label{eq:8-55}
\|f\|_{C_t^2L^1}\le P_i^{A_n}.
\end{equation}
For any \(|\alpha|=k,\ |\beta|\le6\), the Fourier transform gives at low frequencies
\[
\left\|
\mathbf1_{|\xi|\le1}
(\mathrm i\xi)^{\alpha+\beta}
\frac{\xi}{|\xi|^2}\widehat f
\right\|_2^2 \le C\|f\|_1^2
\int_0^1r^{2k}\dd r =\frac{C}{2k+1}\|f\|_1^2.
\]
At high frequencies,
\[
\left\|
\mathbf1_{|\xi|>1}
(\mathrm i\xi)^{\alpha+\beta}
\frac{\xi}{|\xi|^2}\widehat f
\right\|_2 \le
C\|\partial_{\mathbf a}^{\alpha+\beta}f\|_2.
\]
The same bounds hold for \(\partial_tf,\partial_t^2f\). Summing gives
\[
|\nabla_{\mathbf a}\Delta_{\mathbf a}^{-1}f|
_{\lambda_\varepsilon,6;2} \le C\|f\|_{C_t^2L^1}
\sum_{k=0}^\infty
\frac{\lambda_\varepsilon^k}{(k!)^2\sqrt{2k+1}} +C|f|_{\lambda_\varepsilon,6;2} \le P_i^{A_n}\varepsilon^{-6}.
\]
Together with \eqref{eq:3-30} and \eqref{eq:8-53}, this proves \eqref{eq:8-50}.

Finally, to estimate the coefficients, set
\[
F_\varepsilon=D_{\mathbf a}Y_\varepsilon,
\qquad j_\varepsilon=\det F_\varepsilon.
\]
Taking one spatial derivative in \eqref{eq:8-52}, the factor \(\varepsilon^{-1}\) from the fast derivative cancels the factor \(\varepsilon\) in the leading oscillatory displacement. By \eqref{eq:8-48} and \eqref{eq:8-53}, decreasing \(\lambda_\varepsilon\) if necessary, we obtain
\begin{equation}\label{eq:8-56}
\begin{cases}
\displaystyle
|F_\varepsilon|_{\lambda_\varepsilon,0;2,\infty}
\le P_i^{A_n},\\[5pt]
\displaystyle
|j_\varepsilon-1|_{\lambda_\varepsilon,0;2,\infty}
\le P_i^{A_n}\varepsilon^{n+1}.
\end{cases}
\end{equation}
For sufficiently small \(\varepsilon\), the geometric series
\[
j_\varepsilon^{-1}
=\sum_{k=0}^\infty(1-j_\varepsilon)^k
\]
and the product estimate give the corresponding bound for \(j_\varepsilon^{-1}\). Then
\[
F_\varepsilon^{-1}
=j_\varepsilon^{-1}
(\operatorname{cof}F_\varepsilon)^\top
\]
and \eqref{eq:7-2} give
\[
|(F_\varepsilon,F_\varepsilon^{-1},
j_\varepsilon,j_\varepsilon^{-1})|
_{\lambda_\varepsilon,0;2,\infty} +
|(H_{Y_\varepsilon},\rho_0)|
_{\lambda_\varepsilon,0;0,\infty}
\le P_i^{A_n}.
\]
Write \(B_n\) for the current exponent \(A_n\), so that \(\lambda_\varepsilon=\varepsilon P_i^{-B_n}\). By \eqref{eq:8-28}, the bound in \eqref{eq:7-42} at half this radius is at most
\[
C\lambda_\varepsilon^{-6}P_i^{B_n}
=C\varepsilon^{-6}P_i^{7B_n}.
\]
Choose \(A_n\) so that \(P_i^{A_n}\ge\max\{2P_i^{B_n},CP_i^{7B_n}\}\).
Then \(\varepsilon P_i^{-A_n}\le\lambda_\varepsilon/2\), and \eqref{eq:8-49}--\eqref{eq:8-51} hold at this smaller radius.
\end{proof}

\begin{proposition}[Uniform bounds for the exact correction]\label{prop:8-4}
Assume the hypotheses of Proposition~\ref{prop:8-3} and suppose the approximate flow satisfies
\begin{equation}\label{eq:8-57}
\mathcal Q_{\mathbf a,t_f}^{Y_\varepsilon}(\xi)
\ge\frac14
\int_0^{t_f}\rho_0|\partial_t\xi|^2\dd t.
\end{equation}
Fix \(b\) as in \eqref{eq:7-88} and take \(n\ge n_0\). For \(\varepsilon\le P_i^{-A_n}\), there exists a smooth axisymmetric exact flow without swirl
\[
Z_i=Y_\varepsilon+\zeta,
\]
satisfying
\begin{equation}\label{eq:8-58}
|\zeta|_{\lambda_+,6;2}
\le P_i^{A_n}\varepsilon^{n+1-b},
\qquad
\lambda_+=\varepsilon^bP_i^{-A_n}.
\end{equation}
Moreover,
\begin{equation}\label{eq:8-59}
|Z_i-\mathrm{id}|_{\lambda_+,6;2}
\le P_i^{A_n}\varepsilon^{-6},
\end{equation}
\begin{equation}\label{eq:8-60}
\|Z_i-Y\|_{C_t^2(L^2\cap L^\infty)}
\le P_i^{A_n}\varepsilon,
\end{equation}
and
\begin{equation}\label{eq:8-61}
\|Z_i-Y\|_{C_t^2W^{1,\infty}
((\operatorname{supp}\chi_i)^c)} \le P_i^{A_n}\varepsilon^2.
\end{equation}
For every \(0\le m\le m(n)\), we also have
\begin{equation}\label{eq:8-62}
\|Z_i-Y\|_{C^2([0,t_j^-];H^m)} \le P_i^{A_n}
\left(\varepsilon^2+\varepsilon^{1-m}e^{-cE}\right).
\end{equation}
\end{proposition}

\begin{proof}
By \eqref{eq:8-56},
\[
\|\partial_t\log j_\varepsilon\|_\infty
\le P_i^{A_n}\varepsilon^{n+1}.
\]
By \eqref{eq:6-112}, we have \(Y_\varepsilon(0)=\mathrm{id}\). By \eqref{eq:8-49} and \eqref{eq:8-56}, the displacement \(Y_\varepsilon-\mathrm{id}\) is bounded and \(j_\varepsilon\ge1/2\). Thus the global inverse function theorem shows that \(Y_\varepsilon(t)\) is an orientation-preserving diffeomorphism of the whole space.

For sufficiently small \(\varepsilon\), this and \eqref{eq:8-57} give \eqref{eq:7-11} and \eqref{eq:7-12}. By \eqref{eq:8-17} and \eqref{eq:8-18}, the choice in \eqref{eq:8-51} of \(M\) satisfies \eqref{eq:7-13}. By \eqref{eq:8-50} and \eqref{eq:8-51},
\[
M^{C_*}
|\mathcal F(Y_\varepsilon)|_{\lambda_\varepsilon,*}
\le P_i^{A_n}
\varepsilon^{n-5-6C_*}.
\]
By \eqref{eq:7-88} and \(n_0\ge4b+10\), the exponent of \(\varepsilon\) on the right is positive. We can therefore apply Proposition~\ref{prop:7-5} to obtain
\[
|\zeta|_{\lambda,6;2}
\le M^C
|\mathcal F(Y_\varepsilon)|_{\lambda,*} \le P_i^{A_n}\varepsilon^{n-5-6C},
\]
where
\[
\lambda=\lambda_\varepsilon M^{-C_*}.
\]
By \eqref{eq:7-88}, increasing \(A_n\) if necessary, we have
\[
\lambda\ge\varepsilon^bP_i^{-A_n},
\qquad
n-5-6C\ge n+1-b.
\]
This proves \eqref{eq:8-58}. Combining it with \eqref{eq:8-49} gives \eqref{eq:8-59}. On the other hand, by \eqref{eq:8-52}, \eqref{eq:8-48} and \eqref{eq:8-58},
\[
\|Y_\varepsilon-Y\|_{C_t^2(L^2\cap L^\infty)}
\le P_i^{A_n}\varepsilon,
\]
\begin{equation}\label{eq:8-63}
\|\zeta\|_{C_t^2H^6}
\le P_i^{A_n}\varepsilon^2.
\end{equation}
This proves \eqref{eq:8-60}. Outside \(\operatorname{supp}\chi_i\) all oscillatory displacements vanish. Hence
\[
Z_i-Y=\sum_{\ell=2}^n\varepsilon^\ell m_\ell+\zeta.
\]
By \eqref{eq:8-39}, \eqref{eq:8-63} and Sobolev embedding, we obtain \eqref{eq:8-61}. Finally, by \eqref{eq:7-90} and \eqref{eq:7-91}, for \(m\le m(n)\),
\[
\|\zeta\|_{C_t^2H^m}
\le C_m\lambda_+^{-m}
|\zeta|_{\lambda_+,6;2} \le P_i^{A_n}
\varepsilon^{n+1-b(m+1)} \le P_i^{A_n}\varepsilon^2.
\]
For the oscillatory terms in \eqref{eq:6-117}, the chain rule estimates in \eqref{eq:8-25}, \eqref{eq:8-39} and \eqref{eq:8-48} give term by term
\[
\sum_{\ell=0}^2
\|\partial_t^\ell\mathcal T_\varepsilon\zeta_k(t)\|_{H^m}
\le P_i^{A_n}\varepsilon^{-m}w_c(t),
\qquad 1\le k\le n.
\]
The final term \(\mathbf n_{n+1}\) satisfies the same estimate. Here \(\lambda_n^{-1}\le P_i^{A_n}\), and for fixed \(n\) there are only finitely many orders \(m\le m(n)\), so a single increase of \(A_n\) suffices. Combining \eqref{eq:6-111}, \eqref{eq:6-117}, \eqref{eq:8-39} and \eqref{eq:6-17} gives \eqref{eq:8-62}.
\end{proof}

\subsection{Errors along the central trajectory and the lower bound for the action}

For a three-dimensional axisymmetric flow map \(Z\) without swirl, write
\[
Z_*(t)=Z(t,\mathbf a_*),
\qquad
F_{Z,*}(t)=D_{\mathbf a}Z(t,\mathbf a_*).
\]
Let \((r_Z,z_Z)\) be the meridional coordinates of \(Z_*\). In view of \eqref{eq:2-8}, \eqref{eq:2-23} and the momentum equation, define
\begin{equation}\label{eq:8-64}
B[Z]=-\frac1{\rho_c}
\begin{pmatrix}
L/r_Z&0\\
0&1
\end{pmatrix}
\begin{pmatrix}
\partial_t^2r_Z\\
\partial_t^2z_Z
\end{pmatrix}.
\end{equation}
For an exact flow, \(B[Z]\) is the reduced pressure vector along the central trajectory. Set
\[
\mathsf F_0=F_{Z_0,*}.
\]
Following \eqref{eq:5-96}, define the three-dimensional deformation gradients at the center after the ideal shears successively by
\begin{equation}\label{eq:8-65}
\mathsf F_i
=\mathsf F_{i-1}\big(
I+\alpha_i\mu_i
l_i(\mathbf a_*)\otimes
\nabla_{\mathbf a}\phi_i(\mathbf a_*)
\big),
\end{equation}
where \(\mu_i=\mu_i(\sigma(t))\). Define the error at the center after shear \(i\) by
\begin{equation}\label{eq:8-66}
\delta_i={}
\|Z_{i,*}-Z_{0,*}\|_{C_t^2} +\|F_{Z_i,*}-\mathsf F_i\|_{C_t^2} +\|B[Z_i]-B[Z_0]\|_{C_t^{4/5}},
\qquad \delta_0=0.
\end{equation}

\begin{lemma}[Bounds at the center]\label{lem:8-7}
For \(i=0,1,2,3\),
\begin{equation}\label{eq:8-67}
\|\mathsf F_i\|_{C_t^2}
+\|\mathsf F_i^{-1}\|_{C_t^2}
\le P_1^C.
\end{equation}
\end{lemma}

\begin{proof}
By \eqref{eq:8-18} and Sobolev embedding,
\[
\|\mathsf F_0\|_{C_t^2}
+\|\mathsf F_0^{-1}\|_{C_t^2}
\le P_1^C.
\]
By \eqref{eq:6-11} and \eqref{eq:6-13},
\[
\dot\mu_i=\frac{\Lambda V_i}{p_{K,*}},
\]
\[
\ddot\mu_i
=\frac{c_{K,*}\mu_i-\dot p_{K,*}\dot\mu_i}
{p_{K,*}}.
\]
By \eqref{eq:4-51}--\eqref{eq:4-53}, \eqref{eq:4-63}, \eqref{eq:4-80}, \eqref{eq:4-84} and \eqref{eq:6-20},
\begin{equation}\label{eq:8-68}
\|\mu_i\|_{C_t^2}\le P_1^C.
\end{equation}
Also, by \eqref{eq:5-87},
\[
(l_i\otimes\nabla_{\mathbf a}\phi_i)^2=0.
\]
Hence
\[
\left(I+\alpha_i\mu_i
l_i\otimes\nabla_{\mathbf a}\phi_i\right)^{-1} =
I-\alpha_i\mu_i
l_i\otimes\nabla_{\mathbf a}\phi_i.
\]
Substitution into \eqref{eq:8-65} gives \eqref{eq:8-67} successively.
\end{proof}

\begin{lemma}[Comparison of the transverse coefficients]\label{lem:8-8}
Fix shear \(i\) and take \(Y=Z_{i-1}\). Suppose \(P_1^C\delta_{i-1}+P_i^Cr_i\) is sufficiently small. For every \(\mathbf a\in U_i\),
\begin{equation}\label{eq:8-69}
\|p_K-p_{K,*}\|_{C_t^1}
+\|c_K-c_{K,*}\|_{C_t^0} \le
P_1^C\delta_{i-1}
+P_i^C|\mathbf a-\mathbf a_*|.
\end{equation}
If \(\widetilde f\) solves \eqref{eq:6-33}, then
\begin{equation}\label{eq:8-70}
\|\mu_i(\sigma_f)\widetilde f-\mu_i(\sigma(t))\|_{C_t^2} \le P_1^C\delta_{i-1}
+P_i^C|\mathbf a-\mathbf a_*|.
\end{equation}
\end{lemma}

\begin{proof}
For each \(\mathbf a\in U_i\), following the convention preceding \eqref{eq:5-85}, choose the point on the central circle with the same azimuthal angle as \(\mathbf a\) and denote it by \(\mathbf a_*\). By \eqref{eq:8-18}, \eqref{eq:8-66} and the mean value theorem in space,
\begin{equation}\label{eq:8-71}
\|Y(\cdot,\mathbf a)-Z_{0,*}\|_{C_t^2} +
\|F_Y(\cdot,\mathbf a)-\mathsf F_{i-1}\|_{C_t^2} \le\delta_{i-1}+P_i^C|\mathbf a-\mathbf a_*|.
\end{equation}
By \eqref{eq:8-67}, when the right-hand side is sufficiently small,
\[
\|F_Y(\cdot,\mathbf a)\|_{C_t^2}\le P_1^C.
\]
Set
\[
T_{K,*}=\mathsf F_{i-1}l_i(\mathbf a_*).
\]
By \eqref{eq:8-34}, the actual coefficients are
\[
\begin{cases}
\displaystyle p_K=|T_K|^2,\\[3pt]
\displaystyle
c_K=(l_i\cdot\nabla_{\mathbf a}\log\rho_0)
T_K\cdot Y_{tt}.
\end{cases}
\]
The ideal coefficients are
\[
\begin{cases}
\displaystyle p_{K,*}=|T_{K,*}|^2,\\[3pt]
\displaystyle
c_{K,*}
=(l_i\cdot\nabla_{\mathbf a}\log\rho_0)(\mathbf a_*)
T_{K,*}\cdot\partial_t^2Z_{0,*}.
\end{cases}
\]
By \eqref{eq:8-8} and \eqref{eq:8-17},
\[
\|l_i\|_{W^{1,\infty}(U_i)}
+\|\nabla_{\mathbf a}\log\rho_0\|_{W^{1,\infty}(U_i)}
\le P_1^C.
\]
Taking differences one factor at a time and using \eqref{eq:8-71} gives \eqref{eq:8-69}. For fixed \(\mathbf a\), the proof of \eqref{eq:6-34} uses only the coefficient differences at that point. We can therefore replace \(\delta\) by the left-hand side of \eqref{eq:8-69} without taking the supremum over \(U_i\). Using
\[
\mu_i(\sigma(t))=\mu_i(\sigma_f)f_c(t),
\]
together with \eqref{eq:8-38} and \eqref{eq:8-68} gives \eqref{eq:8-70}. In particular, at \(\mathbf a=\mathbf a_*\) only \(P_1^C\delta_{i-1}\) remains on the right.
\end{proof}

We now fix \(b_*\) so that all spatial errors in Lemma~\ref{lem:8-8} and in the comparison of the slow variables below satisfy
\begin{equation}\label{eq:8-72}
P_i^Cr_i\le P_i^{-4}.
\end{equation}
The exponent \(C\) involves only the background flow and the transverse equation before localization. Once \(b_*\) is fixed, the derivative bounds for the cutoffs are included in \(A_n\).

\begin{proposition}[Lower bound for the action near the approximate flow]\label{prop:8-5}
Assume the hypotheses of Proposition~\ref{prop:8-3} on the background flow, coefficients and truncation order. Denote the lower bounds for the action at the start of the step and before shear \(i\) by \(c_j^*,c_{j,i-1}\), respectively. Consider any smooth map satisfying
\begin{equation}\label{eq:8-73}
Z(0)=\mathrm{id},
\qquad
\|Z-Y_\varepsilon\|_{C_t^2H^6}
\le P_i^{A_n}\varepsilon_i^2
\end{equation}
with the exponent in \eqref{eq:8-73} fixed as in \eqref{eq:8-63}. In the estimates below we may increase \(A_n\). If
\[
P_1^C\delta_{i-1}
+P_i^Cr_i
+P_i^{A_n}\varepsilon_i
\]
is sufficiently small, a lower bound for the action of \(Z\) is
\begin{equation}\label{eq:8-74}
c_Z=\min\Big\{
c_{j,i-1},\qquad  c_j^*-CE^{-4/5}
-P_1^C\delta_{i-1}-P_i^Cr_i
\Big\} -P_i^{A_n}\varepsilon_i.
\end{equation}
\end{proposition}

\begin{proof}
\proofstep{Step 1. The leading term in the deformation gradient.}Set
\[
\beta_i(\mathbf a)
=\chi_i(a)\Psi'\left(\frac{\phi_i}{\varepsilon_i}\right).
\]
By \eqref{eq:5-91},
\[
-N^{-3}\le\beta_i\le1,
\qquad
\beta_i(\mathbf a_*)=1.
\]
Set
\begin{equation}\label{eq:8-75}
S_{\mathbf a}
=I+\alpha_i\beta_i\mu_i(\sigma_f)
\widetilde f\,l_i\otimes\nabla_{\mathbf a}\phi_i.
\end{equation}
Outside \(\operatorname{supp}\chi_i\) extend \(S_{\mathbf a}-I\) by zero. By \eqref{eq:6-59} and \eqref{eq:8-52},
\[
D_{\mathbf a}
(\varepsilon_i\mathcal T_{\varepsilon_i}\xi_1) =\varepsilon_i
\mathcal T_{\varepsilon_i}(D_{\mathbf a}\xi_1)
+\mathcal T_{\varepsilon_i}(\partial_\varphi\xi_1)
\otimes\nabla_{\mathbf a}\phi_i =\varepsilon_i
\mathcal T_{\varepsilon_i}(D_{\mathbf a}\xi_1)
+F_Y(S_{\mathbf a}-I).
\]
After one spatial derivative, every other oscillatory term retains at least one factor \(\varepsilon_i\). By \eqref{eq:8-39}, \eqref{eq:8-48} and \eqref{eq:8-73},
\begin{equation}\label{eq:8-76}
\|Z-Y\|_{C_t^2(L^2\cap L^\infty)} +
\|F_Z-F_YS_{\mathbf a}\|_{C_t^2(L^2\cap L^\infty)}
\le P_i^{A_n}\varepsilon_i.
\end{equation}
Since
\[
(S_{\mathbf a}-I)^2=0,
\]
we have
\[
\det S_{\mathbf a}=1,\qquad
S_{\mathbf a}^{-1}=2I-S_{\mathbf a}.
\]
Combining \eqref{eq:8-76} with \(\det F_Y=1\) gives
\begin{equation}\label{eq:8-77}
\begin{cases}
\displaystyle
\|F_Z^{-1}\|_{C_t^2L^\infty}\le P_i^{A_n},\\[4pt]
\displaystyle
\|\det F_Z-1\|_{C_t^2L^\infty}
\le P_i^{A_n}\varepsilon_i.
\end{cases}
\end{equation}
Thus \(Z(t)\) is an orientation-preserving local diffeomorphism. Since \(Z(t)-\mathrm{id}\) is bounded, the global inverse function theorem implies that \(Z(t)\) is a global diffeomorphism.

\proofstep{Step 2. Comparison of the deformation gradients on the support.}Fix \(\mathbf a\in\operatorname{supp}\chi_i\). Keeping the value of \(\beta_i(\mathbf a)\), set
\[
S_*={}I+\alpha_i\beta_i(\mathbf a)\mu_i(\sigma(t)) \times
l_i(\mathbf a_*)\otimes
\nabla_{\mathbf a}\phi_i(\mathbf a_*),
\]
and set
\[
\widetilde F_i=\mathsf F_{i-1}S_*.
\]
By \eqref{eq:8-70},
\[
\|S_{\mathbf a}-S_*\|_{C_t^2}
\le P_1^C\delta_{i-1}
+P_i^C|\mathbf a-\mathbf a_*|.
\]
Since
\[
F_YS_{\mathbf a}-\widetilde F_i
={}(F_Y-\mathsf F_{i-1})S_* +F_Y(S_{\mathbf a}-S_*),
\]
it follows from \eqref{eq:8-67}, \eqref{eq:8-71} and \eqref{eq:8-76} that
\begin{equation}\label{eq:8-78}
\begin{aligned}
&\|Z(\cdot,\mathbf a)-Z_{0,*}\|_{C_t^2}\\
&\quad+\|F_Z-\widetilde F_i\|_{C_t^2}
+\|F_Z^{-1}-\widetilde F_i^{-1}\|_{C_t^2}\\
&\le P_1^C\delta_{i-1}
+P_i^C|\mathbf a-\mathbf a_*|
+P_i^{A_n}\varepsilon_i,
\end{aligned}
\end{equation}
where for the inverses we use
\[
F_Z^{-1}-\widetilde F_i^{-1}
=F_Z^{-1}(\widetilde F_i-F_Z)\widetilde F_i^{-1}.
\]
Indeed, by \(\|\widetilde F_i^{-1}\|_{C_t^2}\le P_1^C\) and the smallness assumption, on the support we have
\[
\|\widetilde F_i^{-1}\|_\infty
\|F_Z-\widetilde F_i\|_\infty\le\frac12.
\]
Hence \(\|F_Z^{-1}\|_\infty\le2\|\widetilde F_i^{-1}\|_\infty\). Differentiating \(F_Z^{-1}F_Z=I\) once and twice in time gives, with \(G_Z=F_Z^{-1}\),
\[
\partial_tG_Z=-G_Z(\partial_t F_Z)G_Z,\qquad
\partial_t^2G_Z=2G_Z(\partial_t F_Z)G_Z(\partial_t F_Z)G_Z-G_Z(\partial_t^2F_Z)G_Z.
\]
Thus \(\|F_Z^{-1}\|_{C_t^2}\le P_1^C\). Differentiating the difference formula for the inverses now gives the desired bound.

\proofstep{Step 3. Estimate of the action.}By \eqref{eq:5-79},
\[
\frac{H_Z}{\rho_0}
=-\left(
\partial_t^2F_Z+
Z_{tt}\otimes\nabla_{\mathbf a}\log\rho_0
\right)F_Z^{-1}.
\]
Set
\[
\widetilde H_i
=-\big(\partial_t^2\widetilde F_i +\partial_t^2Z_{0,*}
\otimes\nabla_{\mathbf a}\log\rho_0(\mathbf a_*)
\big)\widetilde F_i^{-1}.
\]
By \eqref{eq:8-78},
\begin{equation}\label{eq:8-79}
\left\|\frac{H_Z}{\rho_0}-\widetilde H_i\right\|_{C_t^0} \le P_1^C\delta_{i-1}
+P_i^Cr_i+P_i^{A_n}\varepsilon_i.
\end{equation}
By \eqref{eq:5-101},
\[
\widetilde H_i
-\frac{H_{Z_0}(t,\mathbf a_*)}{\rho_0(\mathbf a_*)}
=\mathcal B_i,
\]
where the coefficient in \eqref{eq:5-31} is given by
\[
\beta=
\begin{cases}
\beta_1(\mathbf a),&i=1,\\
\beta_2(\mathbf a),&i=2,\\
\theta_N\beta_3(\mathbf a),&i=3.
\end{cases}
\]
By \eqref{eq:8-18} and the mean value theorem in space,
\[
\left\|
\frac{H_{Z_0}(\cdot,\mathbf a)}{\rho_0(\mathbf a)}
-\frac{H_{Z_0}(\cdot,\mathbf a_*)}{\rho_0(\mathbf a_*)}
\right\|_{C_t^0} \le P_1^Cr_i.
\]
Combining this with \eqref{eq:8-79} gives
\begin{equation}\label{eq:8-80}
\left\|
\frac{H_Z-H_{Z_0}}{\rho_0(\mathbf a)}
-\mathcal B_i
\right\|_{C_t^0} \le P_1^C\delta_{i-1}
+P_i^Cr_i+P_i^{A_n}\varepsilon_i.
\end{equation}
Applying \eqref{eq:5-76} and \eqref{eq:5-82} at initial positions on the support gives
\[
\mathcal Q_{\mathbf a,t_1}^{Z}(\xi)
\ge\big(c_j^*-CE^{-4/5}
-P_1^C\delta_{i-1} -P_i^Cr_i-P_i^{A_n}\varepsilon_i\big)
\int_0^{t_1}\rho_0|\partial_t\xi|^2\dd t.
\]
Outside the support, the oscillatory displacements vanish. By \eqref{eq:8-52} and \eqref{eq:8-73},
\[
\|Z-Y\|_{C_t^2W^{1,\infty}
((\operatorname{supp}\chi_i)^c)}
\le P_i^{A_n}\varepsilon_i^2.
\]
By \eqref{eq:7-2},
\[
\|H_Z-H_Y\|_{C_t^0}
\le P_i^{A_n}\varepsilon_i^2.
\]
Thus outside the support a lower bound for the action is
\[
c_{j,i-1}-P_i^{A_n}\varepsilon_i^2.
\]
Combining the two estimates proves \eqref{eq:8-74}.
\end{proof}

\subsection{Stability of the pressure direction}

We next estimate the effect of the exact correction on the pressure vector at the center.

\begin{lemma}[Uniform bounds after a shear]\label{lem:8-9}
Let \(Z_i\) be the exact flow after shear \(i\) and let \(u,\rho,p\) be the corresponding solution in physical variables. Then
\begin{equation}\label{eq:8-81}
\|(u,\nabla u,\nabla p)\|_{L^2\cap L^\infty}
+\|\nabla(\rho^{-1})\|_\infty \le P_i^{A_n}.
\end{equation}
This bound is independent of \(\varepsilon_i\).
\end{lemma}

\begin{proof}
Set
\[
F_i=D_{\mathbf a}Z_i.
\]
By \eqref{eq:8-75}--\eqref{eq:8-77},
\[
\|F_i\|_{C_t^2L^\infty}
+\|F_i^{-1}\|_{C_t^2L^\infty}
\le P_i^{A_n}.
\]
Since \(S_{\mathbf a}-I\) is supported in \(U_i\), we have by \eqref{eq:8-25} and \eqref{eq:8-76},
\[
\|\partial_tF_i\|_{C_t^0L^2}
\le P_i^{A_n}.
\]
By \eqref{eq:8-18} and \eqref{eq:8-60},
\[
\|\partial_t Z_i\|_{L^2\cap L^\infty}
+\|\partial_t^2Z_i\|_{L^2\cap L^\infty}
\le P_i^{A_n}.
\]
On the other hand,
\begin{equation}\label{eq:8-82}
\begin{cases}
\displaystyle u\circ Z_i=\partial_tZ_i,\\[3pt]
\displaystyle
(\nabla u)\circ Z_i=\partial_tF_iF_i^{-1},\\[3pt]
\displaystyle
(\nabla p)\circ Z_i=-\rho_0\partial_t^2Z_i,\\[3pt]
\displaystyle
(\nabla\rho^{-1})\circ Z_i
=F_i^{-\top}\nabla_{\mathbf a}\rho_0^{-1}.
\end{cases}
\end{equation}
Changing variables using \(\det F_i=1\) gives \eqref{eq:8-81}.
\end{proof}

\begin{lemma}[Regularity of the pressure gradient]\label{lem:8-10}
Under the hypotheses of Lemma~\ref{lem:8-9},
\begin{equation}\label{eq:8-83}
\|\nabla^2p\|_{24}
+\|\partial_t\nabla p\|_{24}
\le P_i^{A_n}.
\end{equation}
Moreover, for any \(t,s\in[0,t_f]\) and \(x,y\in\R^3\),
\begin{equation}\label{eq:8-84}
|\nabla p(t,x)-\nabla p(s,y)| \le P_i^{A_n}
\left(|t-s|^{7/8}+|x-y|^{7/8}\right).
\end{equation}
\end{lemma}

\begin{proof}
Write
\[
b=\rho^{-1}.
\]
By \eqref{eq:2-15},
\[
\operatorname{div}(b\nabla p)
=-\operatorname{div}((u\cdot\nabla)u).
\]
Using \(\operatorname{div}u=0\) gives
\[
\Delta p
=-b^{-1}\sum_{k,l=1}^3
\partial_ku_l\partial_lu_k
-b^{-1}\nabla b\cdot\nabla p.
\]
By the Calderón--Zygmund inequality and \eqref{eq:8-81},
\begin{equation}\label{eq:8-85}
\|\nabla^2p\|_{24}
\le C\left(
\|\nabla u\|_\infty\|\nabla u\|_{24}
+\|\nabla b\|_\infty\|\nabla p\|_{24}
\right) \le P_i^{A_n}.
\end{equation}
We next estimate the time derivative of the pressure. Differentiating the pressure equation in time and setting \(q=\partial_tp\) gives
\[
\operatorname{div}(b\nabla q)
=-\operatorname{div}\big(
\partial_tb\nabla p +(\partial_tu\cdot\nabla)u
+(u\cdot\nabla)\partial_tu
\big).
\]
Since
\[
\operatorname{div}\partial_tu
=\operatorname{div}u=0,
\]
we have
\[
\operatorname{div}((u\cdot\nabla)\partial_tu)
=\sum_{k,l}\partial_ku_l\partial_l\partial_tu_k =\operatorname{div}((\partial_tu\cdot\nabla)u).
\]
Thus
\begin{equation}\label{eq:8-86}
\begin{cases}
\displaystyle
\operatorname{div}(b\nabla q)=-\operatorname{div}f,\\[4pt]
\displaystyle
f=\partial_tb\nabla p+2(\partial_tu\cdot\nabla)u.
\end{cases}
\end{equation}
By \eqref{eq:euler},
\[
\partial_tb=-u\cdot\nabla b,
\qquad
\partial_tu=-(u\cdot\nabla)u-b\nabla p.
\]
Combining this with \eqref{eq:8-81} gives
\[
\|\partial_tb\|_\infty
+\|\partial_tu\|_{L^2\cap L^\infty}
+\|f\|_{L^2\cap L^\infty}
\le P_i^{A_n}.
\]
For each fixed \(\varepsilon_i\), smoothness of the exact solution gives \(\nabla q\in L^2\). In \(\dot H^1(\R^3)\), approximate \(q\) by smooth compactly supported functions. Testing with \(q\) in the first equation of \eqref{eq:8-86} gives
\[
\int_{\R^3}b|\nabla q|^2
=-\int_{\R^3}f\cdot\nabla q.
\]
Since \(1/2\le b\le1\),
\begin{equation}\label{eq:8-87}
\|\nabla q\|_2\le2\|f\|_2\le P_i^{A_n}.
\end{equation}
Rewrite \eqref{eq:8-86} as
\[
\Delta q
=-\operatorname{div}(b^{-1}f)
+\nabla b^{-1}\cdot f
-b^{-1}\nabla b\cdot\nabla q.
\]
Thus
\begin{equation}\label{eq:8-88}
\nabla q={}-\nabla\Delta^{-1}
\operatorname{div}(b^{-1}f) +\nabla\Delta^{-1}
\left(\nabla b^{-1}\cdot f
-b^{-1}\nabla b\cdot\nabla q\right).
\end{equation}
Using
\[
\|\nabla\Delta^{-1}g\|_6\le C\|g\|_2,
\]
for the second term in \eqref{eq:8-88}, the Calderón--Zygmund inequality for the first and the bound \eqref{eq:8-87}, we obtain
\[
\|\nabla q\|_6\le P_i^{A_n}.
\]
Interpolating between \(L^2\) and \(L^6\) gives
\[
\|\nabla q\|_{8/3}\le P_i^{A_n}.
\]
Since
\[
\frac1{24}=\frac1{8/3}-\frac13,
\]
the Hardy--Littlewood--Sobolev inequality gives
\[
\|\nabla\Delta^{-1}g\|_{24}
\le C\|g\|_{8/3}.
\]
Applying \eqref{eq:8-88} again yields
\[
\|\nabla q\|_{24}
\le C\big(\|f\|_{24}
+\|\nabla b^{-1}\|_\infty\|f\|_{8/3} +\|b^{-1}\nabla b\|_\infty
\|\nabla q\|_{8/3}\big) \le P_i^{A_n}.
\]
Combining this with \eqref{eq:8-85} proves \eqref{eq:8-83}. Finally, let
\[
w=\nabla p(t)-\nabla p(s).
\]
By \eqref{eq:8-83},
\[
\|w\|_{24}\le P_i^{A_n}|t-s|,
\qquad
\|\nabla w\|_{24}\le P_i^{A_n}.
\]
By the Gagliardo--Nirenberg inequality,
\[
\|w\|_\infty
\le C\|w\|_{24}^{7/8}\|\nabla w\|_{24}^{1/8} \le P_i^{A_n}|t-s|^{7/8}.
\]
On the other hand, by Morrey's inequality,
\[
|\nabla p(t,x)-\nabla p(t,y)|
\le P_i^{A_n}|x-y|^{7/8}.
\]
Combining these estimates gives \eqref{eq:8-84}.
\end{proof}

\begin{proposition}[The error at the center after an exact shear]\label{prop:8-6}
Under the hypotheses of Proposition~\ref{prop:8-5}, take \(n\ge n_0\). Suppose the lower bound in \eqref{eq:8-74} for the action of the approximate flow is at least \(1/4\). Then for \(\varepsilon_i\le P_i^{-A_n}\) we can perform the exact shear of index \(i\), and
\begin{equation}\label{eq:8-89}
\delta_i
\le P_1^C\delta_{i-1}
+P_i^{A_n}\varepsilon_i^{3/35}.
\end{equation}
\end{proposition}

\begin{proof}
Apply Proposition~\ref{prop:8-5} with \(Z=Y_\varepsilon\). The left-hand side of \eqref{eq:8-73} is zero. By \eqref{eq:8-74} and the hypothesis, \eqref{eq:8-57} holds. Proposition~\ref{prop:8-4} gives the exact flow \(Z_i\). By \eqref{eq:8-63},
\[
\|Z_i-Y_\varepsilon\|_{C_t^2H^6}\le P_i^{A_n}\varepsilon_i^2.
\]
Thus \eqref{eq:8-73} holds for \(Z_i\). A second application of Proposition~\ref{prop:8-5} gives the lower bound for its action. Taking \(\mathbf a=\mathbf a_*\) in \eqref{eq:8-78} and using \(\beta_i(\mathbf a_*)=1\), we obtain
\[
\widetilde F_i(t,\mathbf a_*)=\mathsf F_i.
\]
Thus
\begin{equation}\label{eq:8-90}
\|Z_{i,*}-Z_{0,*}\|_{C_t^2}
+\|F_{Z_i,*}-\mathsf F_i\|_{C_t^2} \le P_1^C\delta_{i-1}
+P_i^{A_n}\varepsilon_i.
\end{equation}
By \eqref{eq:8-60} and \eqref{eq:8-64},
\begin{equation}\label{eq:8-91}
\|B[Z_i]-B[Y]\|_\infty
\le P_i^{A_n}\varepsilon_i.
\end{equation}
For the flow \(Y\) before the shear, \eqref{eq:8-18} and \eqref{eq:8-82} give \eqref{eq:8-81} in the same way. The velocities along the two central trajectories are bounded by \eqref{eq:8-60} and the velocity bound at the start of the step. By Lemma~\ref{lem:8-10} and \eqref{eq:8-64},
\begin{equation}\label{eq:8-92}
\|B[Z_i]\|_{C_t^{7/8}}
+\|B[Y]\|_{C_t^{7/8}}
\le P_i^{A_n}.
\end{equation}
For any \(0<\alpha<\beta<1\), we have the interpolation inequality
\[
\|f\|_{C^\alpha}
\le C\|f\|_\infty^{1-\alpha/\beta}
\|f\|_{C^\beta}^{\alpha/\beta}.
\]
Take
\[
\alpha=\frac45,\qquad \beta=\frac78,
\]
so that
\[
\frac\alpha\beta=\frac{32}{35},
\qquad
1-\frac\alpha\beta=\frac3{35}.
\]
By \eqref{eq:8-91} and \eqref{eq:8-92},
\begin{equation}\label{eq:8-93}
\|B[Z_i]-B[Y]\|_{C_t^{4/5}} \le C(P_i^{A_n}\varepsilon_i)^{3/35}
(P_i^{A_n})^{32/35} \le P_i^{A_n}\varepsilon_i^{3/35}.
\end{equation}
Combining this with
\[
B[Z_i]-B[Z_0]
={}B[Z_i]-B[Z_{i-1}] +B[Z_{i-1}]-B[Z_0],
\]
and using \eqref{eq:8-66}, \eqref{eq:8-90} and \eqref{eq:8-93} proves \eqref{eq:8-89}.
\end{proof}

\subsection{Choice of the three shear frequencies}

Fix \(b\) as in \eqref{eq:7-88} and increase \(n_0\) so that
\[
n_0\ge4b+10.
\]
For \(n\ge n_0\), choose a strictly increasing sequence of positive integers \(M_n\) such that
\begin{equation}\label{eq:8-94}
M_n\ge10(1+n+b+A_n).
\end{equation}
Here \(A_n\) includes all exponents required by the preceding estimates and smallness conditions in this section. With this sequence fixed, choose \(G\) so large that
\[
M_{n_0}\le E_0^{1/48}.
\]
At the current step, choose
\begin{equation}\label{eq:8-95}
n=\max\{l\ge n_0:M_l\le E^{1/48}\}.
\end{equation}
For the three shears take, respectively,
\begin{equation}\label{eq:8-96}
\begin{cases}
\displaystyle\log\varepsilon_1^{-1}=E^{5/12},\\[3pt]
\displaystyle\log\varepsilon_2^{-1}=E^{1/2},\\[3pt]
\displaystyle\log\varepsilon_3^{-1}=E^{7/12}.
\end{cases}
\end{equation}
Define successively
\begin{equation}\label{eq:8-97}
P_{i+1}=(P_i\varepsilon_i^{-1})^{M_n},
\qquad i=1,2,3.
\end{equation}

\begin{lemma}[Separation of the shear scales]\label{lem:8-11}
For sufficiently large \(E\),
\begin{equation}\label{eq:8-98}
\begin{cases}
\displaystyle\log P_2\le2E^{21/48},\\[3pt]
\displaystyle\log P_3\le2E^{25/48},\\[3pt]
\displaystyle\log P_4\le2E^{29/48}.
\end{cases}
\end{equation}
Moreover, for \(i=1,2,3\),
\begin{equation}\label{eq:8-99}
\frac{M_n\log P_i}{\log\varepsilon_i^{-1}}
\le2E^{-2/48}.
\end{equation}
\end{lemma}

\begin{proof}
By \eqref{eq:8-19}, \eqref{eq:8-95}--\eqref{eq:8-97},
\[
\log P_2
=M_n(\log P_1+E^{5/12}) \le E^{1/48}(E^{16/48}+E^{20/48}) \le2E^{21/48}.
\]
Similarly,
\[
\log P_3
\le E^{1/48}(2E^{21/48}+E^{24/48}) \le2E^{25/48},
\]
\[
\log P_4
\le E^{1/48}(2E^{25/48}+E^{28/48}) \le2E^{29/48}.
\]
Moreover,
\[
\frac{M_n\log P_1}{\log\varepsilon_1^{-1}}
\le E^{-3/48},
\]
\[
\frac{M_n\log P_2}{\log\varepsilon_2^{-1}}
\le2E^{-2/48},
\]
\[
\frac{M_n\log P_3}{\log\varepsilon_3^{-1}}
\le2E^{-2/48},
\]
which proves \eqref{eq:8-99}.
\end{proof}

By \eqref{eq:8-99}, for any fixed \(a>0\) and sufficiently large \(E\),
\begin{equation}\label{eq:8-100}
P_i^{M_n}\varepsilon_i^a
\le\varepsilon_i^{a/2},
\qquad i=1,2,3.
\end{equation}

\begin{proposition}[Estimates after the three exact shears]\label{prop:8-7}
Assume \eqref{eq:8-17}--\eqref{eq:8-21} and the corresponding iteration hypotheses of Section~4 at the start of the step, with \eqref{eq:8-18} required only for \(i=1\). With the parameters in \eqref{eq:8-95}--\eqref{eq:8-97}, all three exact shears can be performed and
\begin{equation}\label{eq:8-101}
c_{j,i}\ge c_j^*-CE^{-4/5},
\qquad i=1,2,3,
\end{equation}
\begin{equation}\label{eq:8-102}
\sum_{i=1}^3
\|Z_i-Z_{i-1}\|_{C_t^2(L^2\cap L^\infty)}
+\sum_{i=1}^3\delta_i \le e^{-cE^{5/12}}.
\end{equation}
For \(0\le m\le m(n)\),
\begin{equation}\label{eq:8-103}
\sum_{i=1}^3
\|Z_i-Z_{i-1}\|_{C^2([0,t_j^-];H^m)}
\le e^{-cE^{5/12}}.
\end{equation}
Moreover,
\begin{equation}\label{eq:8-104}
|Z_3-\mathrm{id}|_{P_4^{-1},6;2}
+|\rho_0-1|_{P_4^{-1},6;0} +\|\rho_0^{-1}\|_\infty
\le P_4.
\end{equation}
\end{proposition}

\begin{proof}
\proofstep{Step 1. Higher derivative bounds after each shear.}Suppose that before shear \(i\) the bound \eqref{eq:8-18} holds and the approximate flow satisfies \eqref{eq:8-57}. By \eqref{eq:8-94} and \eqref{eq:8-97},
\[
P_{i+1}^{-1}
=P_i^{-M_n}\varepsilon_i^{M_n}
\le P_i^{-A_n}\varepsilon_i^b.
\]
Thus the radius in \eqref{eq:8-59} is at least \(P_{i+1}^{-1}\). Also, by \eqref{eq:8-59},
\[
|Z_i-\mathrm{id}|_{P_{i+1}^{-1},6;2}
\le P_i^{A_n}\varepsilon_i^{-6}.
\]
Using \eqref{eq:8-94}, \eqref{eq:8-97} and the density estimates for the original background gives
\begin{equation}\label{eq:8-105}
|Z_i-\mathrm{id}|_{P_{i+1}^{-1},6;2}
+|\rho_0-1|_{P_{i+1}^{-1},6;0} +\|\rho_0^{-1}\|_\infty
\le P_{i+1}.
\end{equation}
Thus after each exact shear the bound \eqref{eq:8-18} holds for the next one.

\proofstep{Step 2. Successive lower bounds for the action.}By \eqref{eq:8-24}, on \(U_i\) we have \(|\mathbf a-\mathbf a_*|\le Cr_i\). Using \eqref{eq:8-69} and \eqref{eq:8-72} and including the fixed power in \eqref{eq:8-35} gives
\[
P_1^C\delta\le P_1^C\delta_{i-1}+P_i^{-4}.
\]
Before the first shear, \(\delta_0=0\), so \eqref{eq:8-35} holds. By \eqref{eq:8-72}, \eqref{eq:8-74} and \eqref{eq:8-100}, the action of the first approximate flow has lower bound
\[
c_j^*-CE^{-4/5}-P_1^{-4}-\varepsilon_1^{1/2}.
\]
For sufficiently large \(E\), this exceeds \(1/2\). Proposition~\ref{prop:8-6} thus gives the exact flow \(Z_1\). By \eqref{eq:8-89} and \eqref{eq:8-100},
\[
\delta_1\le\varepsilon_1^{3/70}.
\]
By \eqref{eq:8-19} and \eqref{eq:8-96},
\begin{equation}\label{eq:8-106}
P_1^C\delta_1
\le\exp\left(CE^{1/3}
-\frac3{70}E^{5/12}\right) \le e^{-cE^{5/12}}.
\end{equation}
Thus \eqref{eq:8-35} holds for the second shear. By \eqref{eq:8-74}, the action of its approximate flow has lower bound
\[
c_j^*-CE^{-4/5}
-2P_1^{-4}-Ce^{-cE^{5/12}}.
\]
Applying Proposition~\ref{prop:8-6} again gives \(Z_2\) and
\[
\delta_2
\le P_1^C\delta_1+\varepsilon_2^{3/70}.
\]
Similarly,
\[
P_1^C\delta_2\le e^{-cE^{5/12}}.
\]
The third shear can also be performed, with
\[
\delta_3\le P_1^C\delta_2+\varepsilon_3^{3/70}
\le e^{-cE^{5/12}}.
\]
A common lower bound for the action after each shear is
\[
c_j^*-CE^{-4/5}
-3P_1^{-4}-Ce^{-cE^{5/12}}.
\]
Since \(P_1\ge N=E^{20}\), increasing the fixed constant \(C\) gives \eqref{eq:8-101}. Combining \eqref{eq:8-60} and \eqref{eq:8-100} with the preceding error estimates at the center gives \eqref{eq:8-102}.

\proofstep{Step 3. Increments on the early time interval.}By \eqref{eq:7-90}, \eqref{eq:8-94} and \eqref{eq:8-95},
\[
m\le m(n)\le n\le E^{1/48}.
\]
Thus
\[
(m-1)\log\varepsilon_i^{-1}
\le E^{29/48}.
\]
On the other hand, by \eqref{eq:8-98},
\[
A_n\log P_i
\le2E^{26/48},
\qquad i=1,2,3.
\]
Hence
\[
P_i^{A_n}\varepsilon_i^{1-m}e^{-cE}
\le
\exp\left(
2E^{26/48}+E^{29/48}-cE
\right) \le e^{-cE/2}.
\]
Also, by \eqref{eq:8-100},
\[
P_i^{A_n}\varepsilon_i^2\le\varepsilon_i.
\]
Substituting into \eqref{eq:8-62} and summing over the three shears gives \eqref{eq:8-103}. Finally, taking in \eqref{eq:8-105} the index \(i=3\) yields \eqref{eq:8-104}.
\end{proof}

\subsection{Amplification after the exact shears and the new central time}

We first consider amplification after the second exact shear.

\begin{proposition}[Amplification after the second shear]\label{prop:8-8}
Under the hypotheses of Proposition~\ref{prop:8-7}, let \(u_2,\rho_2\) be the velocity and density corresponding to the exact flow \(Z_2\). Write \(\omega_2=\nabla\times u_2\). When
\begin{equation}\label{eq:8-107}
T-1\le\sigma(t)\le T+\frac{2S}{N}
\end{equation}
the following bounds hold along the central trajectory,
\begin{equation}\label{eq:8-108}
\begin{cases}
\displaystyle
-\omega_2^\theta(t,Z_{2,*}(t))
\ge c\Lambda N,\\[5pt]
\displaystyle
|\nabla\rho_2(t,Z_{2,*}(t))|
\ge c\Lambda^2N.
\end{cases}
\end{equation}
\end{proposition}

\begin{proof}
We first compute the vorticity and density gradient after the second ideal shear. Here \(X\) is the reduced central trajectory at the start of the step and \(v_2\) is the reduced velocity after the second ideal shear. By \eqref{eq:4-8} and \eqref{eq:4-40},
\begin{equation}\label{eq:8-109}
\omega_{v_2}\circ X
=\omega_v\circ X+\Lambda(V_1-V_2).
\end{equation}
On the other hand, by \eqref{eq:4-23}, \eqref{eq:4-29} and \eqref{eq:4-46},
\[
\widehat g_1
=-\ell+\eta H+\mu_1H =-q+(1+\eta)H =-q+d_2H.
\]
Applying the second shear gives
\begin{equation}\label{eq:8-110}
\widehat g_2
=\widehat g_1-d_2\mu_2q =-(1+d_2\mu_2)q+d_2H.
\end{equation}
By \eqref{eq:4-66}, \eqref{eq:4-70}, \eqref{eq:4-72}, \eqref{eq:4-79}, \eqref{eq:4-80} and their proofs, on the interval \eqref{eq:8-107} we have
\begin{equation}\label{eq:8-111}
\begin{gathered}
V_1\le C,\qquad
\mu_2\asymp V_2\asymp N,\\
|q|\asymp1,\qquad |H|\le C,\qquad
\frac12\le d_2\le\frac32.
\end{gathered}
\end{equation}
By \eqref{eq:2-21}, \eqref{eq:4-20} and the background gradient estimates,
\[
|\omega_v\circ X|\le C\Lambda.
\]
Thus by \eqref{eq:8-109},
\[
-\omega_{v_2}\circ X
=\Lambda(V_2-V_1)-\omega_v\circ X \ge c\Lambda N.
\]
By \eqref{eq:8-110} and \eqref{eq:8-111},
\[
|\widehat g_2|
\ge(1+d_2\mu_2)|q|-d_2|H| \ge cN.
\]
Returning to physical coordinates and using \eqref{eq:2-14}, \eqref{eq:4-20} and \eqref{eq:5-8} gives the following bounds, where \(\omega_2^\theta,\nabla\rho_2\) refer only in this display to the ideal shear,
\[
-\omega_2^\theta\ge c\Lambda N,
\qquad
|\nabla\rho_2|\ge c\Lambda^2N.
\]
We now compare the actual and ideal deformation gradients. For any exact flow \(Z\),
\begin{equation}\label{eq:8-112}
\begin{cases}
\displaystyle
(\nabla u)\circ Z
=\partial_tF_ZF_Z^{-1},\\[4pt]
\displaystyle
(\nabla\rho)\circ Z
=F_Z^{-\top}\nabla_{\mathbf a}\rho_0.
\end{cases}
\end{equation}
By \eqref{eq:8-66}, \eqref{eq:8-67} and \eqref{eq:8-102}, the errors in the velocity and density gradients at the center relative to the ideal values are bounded by
\[
P_1^C\delta_2
\le e^{-cE^{5/12}}.
\]
Thus both lower bounds hold for the exact flow \(Z_2\).
\end{proof}

We next consider the third exact shear. For \(Z_3\) denote the physical variables by \(u_3,\rho_3,\omega_3=\nabla\times u_3\) and the reduced velocity and central trajectory by \(v_3,X_3\). Denote the reduced deformation gradient, velocity gradient, density gradient and normalization matrix at the center by
\[
F^+,\qquad A^+,\qquad g^+,\qquad D^+,
\]
where \(D^+\) is defined by \eqref{eq:4-17} using the actual central trajectory and \(B[Z_3]\). Set
\begin{equation}\label{eq:8-113}
\widetilde F=D^+F^+,
\qquad
Q=\widetilde F^{-\top}K_2,
\qquad
\widetilde k=\widetilde F^{-\top}K_3.
\end{equation}

\begin{lemma}[Positivity and comparison of the covectors]\label{lem:8-12}
Throughout \(0\le t\le t_f\),
\begin{equation}\label{eq:8-114}
\widetilde k_2>0,
\end{equation}
and
\begin{equation}\label{eq:8-115}
\left|
\frac{Q_2}{\widetilde k_2}
-\left(\frac{q_2}{k_2}-\theta_N\mu_3\right)
\right|
\le P_1^C\delta_3.
\end{equation}
\end{lemma}

\begin{proof}
We first establish a uniform lower bound for the second component of the ideal covector. By \eqref{eq:4-46},
\[
k_2=H_2+(\mu_2(T)-\mu_2)q_2.
\]
At the first step, by \eqref{eq:4-31} and \eqref{eq:4-62}, before the central time we have
\[
k_2\ge H_2\ge\frac12.
\]
At subsequent steps, for \(0\le T-\sigma\le1\), we obtain from \eqref{eq:4-66} that
\[
k_2\ge H_2\ge c.
\]
For \(T-\sigma\ge1\), by \eqref{eq:4-37}, \eqref{eq:4-69} and \eqref{eq:4-74},
\[
\mu_2(T)-\mu_2\ge cN\ge1,
\qquad
q_2\ge\ell_2\ge0.
\]
Thus
\[
k_2\ge H_2+\ell_2.
\]
Since \(\det(\ell,H)=1\),
\[
1
=\ell_1H_2-\ell_2H_1 \le(|\ell|+|H|)(H_2+\ell_2).
\]
By \eqref{eq:8-17},
\[
k_2\ge\frac1{|\ell|+|H|}
\ge P_1^{-C}.
\]
After the central time, by \eqref{eq:4-81},
\[
\frac12\le k_2\le2.
\]
Thus throughout the time interval,
\begin{equation}\label{eq:8-116}
k_2\ge P_1^{-C}.
\end{equation}
By \eqref{eq:4-11}, \eqref{eq:4-17}, \eqref{eq:8-21} and \eqref{eq:8-66}, the actual reduced deformation gradient and normalization matrix differ from the ideal ones by
\[
\|\widetilde F-\widehat F_3\|_{C_t^0}
\le P_1^C\delta_3.
\]
Using \eqref{eq:4-57} and the difference formula for inverses gives
\begin{equation}\label{eq:8-117}
|Q-(q-\theta_N\mu_3k)|
+|\widetilde k-k|
\le P_1^C\delta_3.
\end{equation}
By \eqref{eq:8-19} and \eqref{eq:8-102}, for sufficiently large \(E\),
\[
P_1^C\delta_3\le\frac12P_1^{-C}.
\]
Thus by \eqref{eq:8-116} and \eqref{eq:8-117},
\[
\widetilde k_2\ge\frac12P_1^{-C}>0.
\]
Subtracting the two ratios gives
\[
\frac{Q_2}{\widetilde k_2}
-\frac{q_2-\theta_N\mu_3k_2}{k_2} =
\frac{Q_2-(q_2-\theta_N\mu_3k_2)}
{\widetilde k_2} +
(q_2-\theta_N\mu_3k_2)
\frac{k_2-\widetilde k_2}
{k_2\widetilde k_2}.
\]
Now \eqref{eq:8-116} and \eqref{eq:8-117} give \eqref{eq:8-115}.
\end{proof}

\begin{proposition}[The new central time]\label{prop:8-9}
There exists a new central time \(t_+\) in physical coordinates satisfying
\begin{equation}\label{eq:8-118}
T+\frac{5S}{4N}
<\sigma(t_+)
\le T+\frac{7S}{4N},
\end{equation}
such that, for
\begin{equation}\label{eq:8-119}
(\ell_+,H_+)
=\widetilde F(t)^{-\top}\widetilde F(t_+)^\top,
\end{equation}
we have on \(0\le t\le t_+\),
\begin{equation}\label{eq:8-120}
(\ell_+)_2\ge0,\qquad (H_+)_2>0.
\end{equation}
\end{proposition}

\begin{proof}
Define
\[
f_+(t)=\frac{Q_2(t)}{\widetilde k_2(t)}.
\]
By \eqref{eq:8-114}, the function \(f_+\) is continuous on the whole interval. Choose \(t_1,t_2\) such that
\[
\sigma(t_1)=T+\frac{5S}{4N},
\qquad
\sigma(t_2)=T+\frac{7S}{4N}.
\]
By \eqref{eq:4-93}, \eqref{eq:4-94} and \eqref{eq:8-115}, for every \(0\le t\le t_1\),
\[
f_+(t)-f_+(t_2)
\ge\frac cS-2P_1^C\delta_3 \ge\frac c{2S}>0.
\]
Let \(t_+\) be a minimum point of \(f_+\) on \([0,t_2]\). Then
\[
t_1<t_+\le t_2.
\]
Since \(\det(K_2,K_3)=1\) and \(\det\widetilde F=1\),
\[
\det(Q,\widetilde k)=1.
\]
Denote quantities at \(t_+\) by the subscript \(*\). The calculation in \eqref{eq:4-101} gives
\[
(\ell_+)_2
=\widetilde k_{2,*}Q_2-Q_{2,*}\widetilde k_2 =\widetilde k_{2,*}\widetilde k_2
\big(f_+(t)-f_+(t_+)\big) \ge0.
\]
On the other hand,
\[
\widetilde k
=\widetilde k_{1,*}\ell_+
+\widetilde k_{2,*}H_+.
\]
Thus
\[
(H_+)_2
=\frac{\widetilde k_2-
\widetilde k_{1,*}(\ell_+)_2}
{\widetilde k_{2,*}}.
\]
By \eqref{eq:4-80}, \eqref{eq:8-117} and \eqref{eq:8-118},
\[
\widetilde k_{1,*}<0,\qquad
\widetilde k_{2,*}>0.
\]
Together with \eqref{eq:8-114}, this gives \((H_+)_2>0\).
\end{proof}

We now choose a new time scale. Let \(h^+\) denote the value along the central trajectory of the exact flow \(Z_3\) of the function \(h\). Define
\begin{equation}\label{eq:8-121}
\begin{cases}
\displaystyle
\Lambda_+^2
=-\big((D^+)^{-\top}g^+\big)_1(t_+),\\[6pt]
\displaystyle
\sigma_+(t)=\Lambda_+
\int_0^t\sqrt{h^+(\tau)}\dd \tau,\\[7pt]
\displaystyle
T_+=\sigma_+(t_+),\\[4pt]
\displaystyle
E_+=a_0\frac{\Lambda_+}{\Lambda}\frac SN,
\end{cases}
\end{equation}
where \(a_0\in(0,1)\) is a sufficiently small fixed constant.

\begin{proposition}[The new scale and the iteration hypotheses]\label{prop:8-10}
For sufficiently large \(E\),
\begin{equation}\label{eq:8-122}
\frac{\Lambda_+}{\Lambda}\asymp E^{14},
\qquad
E_+\asymp E^2,
\end{equation}
and
\begin{equation}\label{eq:8-123}
\frac{E_+/\Lambda_+}{E/\Lambda}
=a_0E^{-13}.
\end{equation}
On the new time interval
\begin{equation}\label{eq:8-124}
|\sigma_+(t)-T_+|\le\frac{E_+}{2}
\end{equation}
the central trajectory after the third exact shear satisfies
\begin{equation}\label{eq:8-125}
\begin{cases}
\displaystyle
\omega_3^\theta(t,Z_{3,*}(t))
\ge c\Lambda S,\\[4pt]
\displaystyle
|\nabla\rho_3(t,Z_{3,*}(t))|
\ge c\Lambda^2NS.
\end{cases}
\end{equation}
Moreover, the new background flow satisfies all the iteration hypotheses in \eqref{eq:4-35}--\eqref{eq:4-38}.
\end{proposition}

\begin{proof}
\proofstep{Step 1. The new amplification scale.}First use the original \(\Lambda\) and set
\[
\widetilde g=\Lambda^{-2}(D^+)^{-\top}g^+,
\]
\[
\widetilde A
=\frac1{\Lambda\sqrt{h^+}}
D^+A^+(D^+)^{-1}.
\]
By \eqref{eq:4-11}, \eqref{eq:8-66}, \eqref{eq:8-67} and \eqref{eq:8-112},
\[
|\widetilde g-\widehat g_3|
+|\widetilde A-\widehat A_3|
\le P_1^C\delta_3.
\]
Combining \eqref{eq:4-89}, \eqref{eq:4-90} and \eqref{eq:8-102}, on the interval
\begin{equation}\label{eq:8-126}
T+\frac SN\le\sigma(t)\le T+\frac{2S}N
\end{equation}
we have
\begin{equation}\label{eq:8-127}
\begin{cases}
\displaystyle -\widetilde g_1\asymp NS,\\
\displaystyle \widetilde g_2\asymp N,\\
\displaystyle |\widetilde A|\le C\frac NS.
\end{cases}
\end{equation}
By \eqref{eq:2-21}, \eqref{eq:8-112} and \eqref{eq:8-66}, the actual reduced vorticity differs from the ideal vorticity in \eqref{eq:4-56} by at most \(P_1^C\delta_3\). Combining this with \eqref{eq:4-90} and \(|\omega_v\circ X|\le C\Lambda\) gives
\[
\omega_{v_3}\circ X_3\ge c\Lambda S.
\]
Since \(t_+\) satisfies \eqref{eq:8-118},
\[
\frac{\Lambda_+^2}{\Lambda^2}
=-\widetilde g_1(t_+)\asymp NS.
\]
By \eqref{eq:8-14},
\[
\frac{\Lambda_+}{\Lambda}
\asymp\sqrt{NS}
=E^{14}.
\]
Hence
\[
E_+
=a_0\frac{\Lambda_+}{\Lambda}\frac SN
\asymp E^{14}E^{-12}=E^2.
\]
Moreover,
\[
\frac{E_+/\Lambda_+}{E/\Lambda}
=a_0\frac{S}{NE}
=a_0E^{-13}.
\]
This proves \eqref{eq:8-122} and \eqref{eq:8-123}.

\proofstep{Step 2. The new time interval.}By \eqref{eq:8-21}, \eqref{eq:8-60} and \eqref{eq:8-102},
\[
c\le\sqrt h,\sqrt{h^+}\le C.
\]
Thus
\[
|\sigma(t)-\sigma(t_+)|
\le C\Lambda|t-t_+| \le C\frac{\Lambda}{\Lambda_+}
|\sigma_+(t)-T_+|.
\]
Let \(t_a,t_b\) correspond to the left and right endpoints of \eqref{eq:8-126}, respectively, with \(t_b=t_f\). By \eqref{eq:8-118} and the preceding comparison,
\[
\min\{T_+-\sigma_+(t_a),\,\sigma_+(t_b)-T_+\} \ge c\frac{\Lambda_+}{\Lambda}\frac S{4N}
=\frac c{4a_0}E_+.
\]
Choose \(a_0\) so small that the right-hand side exceeds \(E_+/2\). Since \(\sigma_+\) is strictly increasing, both endpoints in \eqref{eq:8-124} exist. Whenever \eqref{eq:8-124} holds,
\[
|\sigma(t)-\sigma(t_+)|
\le Ca_0\frac SN.
\]
Choose \(a_0\) so small that \(Ca_0<1/4\). Together with \eqref{eq:8-118}, this gives
\begin{equation}\label{eq:8-128}
T+\frac SN<\sigma(t)<T+\frac{2S}N.
\end{equation}
Thus the new interval lies entirely in the amplification interval \eqref{eq:8-126}. By \eqref{eq:2-14}, \eqref{eq:5-8} and \eqref{eq:8-127}, we obtain \eqref{eq:8-125}.

\proofstep{Step 3. The new iteration hypotheses.}By \(t_+\ge T_0/2\) and \eqref{eq:8-21},
\[
T_+
=\Lambda_+\int_0^{t_+}\sqrt{h^+}\dd t
\ge c\Lambda_+.
\]
Also, by \eqref{eq:8-121},
\[
\frac{E_+}{\Lambda_+}
=a_0\frac{S}{\Lambda N}\longrightarrow0.
\]
Thus
\[
T_+\ge\frac{E_+}2,
\qquad
\Lambda_+\ge cE_+.
\]
By \eqref{eq:8-127}, after renormalization,
\begin{equation}\label{eq:8-129}
|\eta_+|
=\frac{|\widetilde g_2(t_+)|}
{|\widetilde g_1(t_+)|} \le\frac{CN}{NS}
=\frac CS\le\frac12.
\end{equation}
Thus \eqref{eq:4-35} holds. By \eqref{eq:8-21}, \eqref{eq:8-93} and \eqref{eq:8-102}, the new quantities \(h^+\) and \(B[Z_3]\) retain the uniform upper and lower bounds. Equations \eqref{eq:4-17} and \eqref{eq:4-18} give \eqref{eq:4-36}. Proposition~\ref{prop:8-9} gives \eqref{eq:4-37}. Finally, on \eqref{eq:8-124},
\[
|\widehat A_+|
=\frac{\Lambda}{\Lambda_+}|\widetilde A| \le C\frac{\Lambda}{\Lambda_+}\frac NS =\frac{Ca_0}{E_+}.
\]
Taking \(a_0\) sufficiently small gives
\begin{equation}\label{eq:8-130}
|\widehat A_+|\le E_+^{-1}.
\end{equation}
By \eqref{eq:4-17}, the matrix \(D^+\) depends smoothly on \(h^+\) and \(B[Z_3]\). Hence
\begin{equation}\label{eq:8-131}
\begin{aligned}
|D^+(t)-D^+(s)|
&\le C\big(
|h^+(t)-h^+(s)|\\
&\qquad+|B[Z_3](t)-B[Z_3](s)|
\big)\\
&\le C|t-s|^{4/5}\\
&\le C\left(
\frac{|\sigma_+(t)-\sigma_+(s)|}{\Lambda_+}
\right)^{4/5}\\
&\le C_D\left(
\frac{|\sigma_+(t)-\sigma_+(s)|}{E_+}
\right)^{4/5}.
\end{aligned}
\end{equation}
Together with \eqref{eq:8-130}, this gives \eqref{eq:4-38}.
\end{proof}

\subsection{Closure of the iteration}

Let \(t_{j+1}^{\,f}\) be the physical time satisfying
\[
\sigma_+(t_{j+1}^{\,f})
=T_++\frac{E_+}{2}.
\]
Define the background flow for the next step by
\begin{equation}\label{eq:8-132}
Y_{j+1}=Z_3|_{[0,t_{j+1}^{\,f}]},
\end{equation}
and take
\[
E_{j+1}=E_+,\qquad
\Lambda_{j+1}=\Lambda_+,\qquad
t_{c,j+1}=t_+.
\]
Restoring the step index, denote the bounds before the three shears and the final bound at step \(j\) by
\[
P_{j,1},\quad P_{j,2},\quad P_{j,3},\quad P_{j,4}.
\]
Take
\begin{equation}\label{eq:8-133}
P_{j+1,1}=P_{j,4}.
\end{equation}

\begin{proposition}[Closure of the iteration]\label{prop:8-11}
For sufficiently large initial parameter \(G\), there is a sequence of smooth axisymmetric exact flows \(Y_j\) without swirl satisfying \eqref{eq:8-17}--\eqref{eq:8-21} and the corresponding iteration hypotheses on the central trajectory at each step. Moreover,
\begin{equation}\label{eq:8-134}
E_{j+1}\asymp E_j^2,
\qquad
\frac{\Lambda_{j+1}}{\Lambda_j}
\asymp E_j^{14},
\end{equation}
and for every \(j\ge0\),
\begin{equation}\label{eq:8-135}
c_j^*\ge\frac58.
\end{equation}
\end{proposition}

\begin{proof}
Corollary~\ref{cor:8-1}, estimate \eqref{eq:8-22} and the first-step estimates in Section~4 give the result for \(j=0\). Choose slightly wider fixed bounds in \eqref{eq:8-21} to determine \(C_D,c_0,a_0\) and the constants in the estimates. Suppose the construction is complete up to the start of step \(j\). All sums below are over finitely many completed steps.

Proposition~\ref{prop:8-7} gives the three exact shears. Propositions~\ref{prop:8-9} and~\ref{prop:8-10} give the new central time and \eqref{eq:8-134}. By \eqref{eq:8-104}, \eqref{eq:8-132} and \eqref{eq:8-133}, condition \eqref{eq:8-18} holds at the next step. By \eqref{eq:8-67}, \eqref{eq:8-90} and \eqref{eq:4-11}, for the new background flow,
\[
\sup_t\big(
|F^+|+|(F^+)^{-1}|+|A^+|
\big)\le P_{j,1}^C.
\]
By \eqref{eq:8-134},
\[
N_{j+1}+\Lambda_{j+1}
+\Lambda_{j+1}^{-1}
\le P_{j,1}^C.
\]
Since \(T_0/2\le t_f\le T_0\) and since \eqref{eq:8-19}, \eqref{eq:8-96} and \eqref{eq:8-97} give
\[
\log P_{j,1}\le E_j^{1/3},\qquad
\log P_{j,4}\ge E_j^{7/12},
\]
the preceding fixed power is bounded by \(P_{j,4}\). Thus \eqref{eq:8-17} holds at the next step. On the other hand, by \eqref{eq:8-98} and \eqref{eq:8-134},
\begin{equation}\label{eq:8-136}
\log P_{j+1,1}
=\log P_{j,4} \le2E_j^{29/48} \le E_{j+1}^{1/3},
\end{equation}
where the last step uses
\[
\frac{29}{48}<\frac23.
\]
This gives \eqref{eq:8-19} at the next step.

We now verify the lower bound for the action. Extending an \(H_0^1\) test function on the shorter interval by zero to the right leaves both the action and the integral in its lower bound unchanged. By \eqref{eq:8-101} and \eqref{eq:8-132},
\begin{equation}\label{eq:8-137}
c_{j+1}^*\ge c_j^*-CE_j^{-4/5}.
\end{equation}
Since \(E_{j+1}\ge cE_j^2\), for sufficiently large \(E_0\),
\[
E_{j+1}\ge2E_j,
\qquad E_j\ge2^jE_0.
\]
Thus for \(1\le m\le j+1\),
\[
c_m^*
\ge\frac34-C\sum_{j=0}^{m-1}E_j^{-4/5} \ge\frac34-
CE_0^{-4/5}
\sum_{j=0}^\infty2^{-4j/5} =\frac34-
\frac{CE_0^{-4/5}}{1-2^{-4/5}}.
\]
Choose \(E_0\) so large that
\[
\frac{CE_0^{-4/5}}{1-2^{-4/5}}
\le\frac18.
\]
This proves \eqref{eq:8-135}. Finally, we verify \eqref{eq:8-21}. We suppress the step index \(j\) in \(Z_i\). By \eqref{eq:8-102},
\begin{equation}\label{eq:8-138}
\sum_{j=0}^{m-1}
\sum_{i=1}^3
\|Z_i-Z_{i-1}\|_{C_t^2(L^2\cap L^\infty)} \le
\sum_{j=0}^{m-1}e^{-cE_j^{5/12}} \le
\sum_{j=0}^{\infty}
e^{-c2^{5j/12}E_0^{5/12}},
\end{equation}
where each norm is taken on the interval of the corresponding step. Similarly, by \eqref{eq:8-93} and \eqref{eq:8-100},
\begin{equation}\label{eq:8-139}
\sum_{j=0}^{m-1}
\sum_{i=1}^3
\|B[Z_i]-B[Z_{i-1}]\|_{C_t^{4/5}} \le
\sum_{j=0}^{\infty}e^{-c2^{5j/12}E_0^{5/12}}.
\end{equation}
Both series tend to zero as \(E_0\to\infty\). By the initial bounds \eqref{eq:3-74} and \eqref{eq:3-79}, we can take \(E_0\) so large that the total increments in \eqref{eq:8-138} and \eqref{eq:8-139} are smaller than the margin in \eqref{eq:8-21}. Since each exact flow is a global diffeomorphism,
\[
\|u(t)\|_\infty
=\|\partial_tY(t)\|_\infty,
\]
the central radius, the velocity bound and the upper and lower bounds and \(C_t^{4/5}\) norm of the pressure vector satisfy \eqref{eq:8-21} with constants independent of the step. This completes the induction.
\end{proof}

\begin{proposition}[The limiting time and summability of the increments]\label{prop:8-12}
There exists a finite time \(T_*<T_0\) such that
\begin{equation}\label{eq:8-140}
t_{c,j}\uparrow T_*,
\qquad t_j^-\uparrow T_*.
\end{equation}
For each fixed nonnegative integer \(m\) and \(0<T'<T_*\),
\begin{equation}\label{eq:8-141}
\sum_{j=0}^\infty
\|Y_{j+1}-Y_j\|_{C^2([0,T'];H^m)}
<\infty.
\end{equation}
\end{proposition}

\begin{proof}
By \eqref{eq:8-118} and \eqref{eq:8-128}, the new central time interval lies in the amplification interval after the preceding central time. Since \(0<c_0<1/8\),
\begin{equation}\label{eq:8-142}
t_{c,j}<t_{j+1}^-<t_{c,j+1}.
\end{equation}
The time intervals are nested, and the first shear step ends at \(t_f<T_0\). Thus
\[
\frac{T_0}2=t_{c,0}
<t_{c,1}<\cdots<t_f<T_0.
\]
Hence the limit exists and satisfies
\[
T_*=\lim_{j\to\infty}t_{c,j}<T_0.
\]
For now, \(T_*\) denotes the limit of the central times. Fix any step. By \eqref{eq:8-128} and \eqref{eq:8-132}, all subsequent central times precede the terminal time \(t_f\) of this step. Thus \(T_*\le t_f\). All three exact flows at each step are defined on \([0,T_*]\). By \eqref{eq:8-142} and the squeeze theorem,
\[
\lim_{j\to\infty}t_j^-=T_*.
\]
We now prove \eqref{eq:8-141}. For \(j\ge1\), denote the truncation order at step \(j\) by \(n_j\). By \eqref{eq:8-95},
\[
n_j=\max\{l\ge n_0:M_l\le E_j^{1/48}\}.
\]
Since \(E_j\to\infty\), for any fixed \(l\ge n_0\) and all sufficiently large \(j\),
\[
M_l\le E_j^{1/48}.
\]
Thus
\begin{equation}\label{eq:8-143}
n_j\longrightarrow\infty,
\qquad
m(n_j)=\left\lfloor\frac{n_j}{2b}\right\rfloor-1
\longrightarrow\infty.
\end{equation}
Fix \(m\ge0\) and \(T'<T_*\). By \eqref{eq:8-140} and \eqref{eq:8-143}, there exists \(j_0\) such that for every \(j\ge j_0\),
\[
m\le m(n_j),
\qquad
T'\le t_j^-.
\]
Thus by \eqref{eq:8-103} and \eqref{eq:8-132},
\begin{equation}\label{eq:8-144}
\|Y_{j+1}-Y_j\|_{C^2([0,T'];H^m)} \le\sum_{i=1}^3
\|Z_i-Z_{i-1}\|_{C^2([0,t_j^-];H^m)} \le e^{-cE_j^{5/12}}.
\end{equation}
Thus
\[
\sum_{j=j_0}^\infty
\|Y_{j+1}-Y_j\|_{C^2([0,T'];H^m)} \le\sum_{j=j_0}^\infty e^{-cE_j^{5/12}} \le\sum_{j=j_0}^\infty
e^{-c2^{5j/12}E_0^{5/12}}<\infty.
\]
The finitely many initial terms are differences of smooth flows. This proves \eqref{eq:8-141}.
\end{proof}

\section{The limiting solution and blow-up}\label{sec:limit-blowup}

\subsection{The limiting flow and initial velocity}

Let \(Y_j\) be the exact flows constructed in Proposition~\ref{prop:8-11} and let \(T_*\) be the limiting time in \eqref{eq:8-140}.

\begin{proposition}[Convergence of the flow maps]\label{prop:9-1}
There exists a unique flow map \(Y\) such that for every nonnegative integer \(m\) and every \(0<T'<T_*\),
\begin{equation}\label{eq:9-1}
Y-\mathrm{id}
\in C^2([0,T'];H^m(\R^3)),
\end{equation}
and
\begin{equation}\label{eq:9-2}
\lim_{j\to\infty}
\|Y_j-Y\|_{C^2([0,T'];H^m)}=0.
\end{equation}
Moreover, \(Y\) satisfies
\begin{equation}\label{eq:9-3}
\begin{cases}
Y(0,\mathbf a)=\mathbf a,\\[3pt]
\det D_{\mathbf a}Y=1,\\[3pt]
\mathbb P\left[
(D_{\mathbf a}Y)^\top
\rho_0\partial_t^2Y
\right]=0.
\end{cases}
\end{equation}
\end{proposition}

\begin{proof}
By \eqref{eq:8-141}, for fixed \(m\ge0\) and \(T'<T_*\), the series
\[
Y_0-\mathrm{id}
+\sum_{j=0}^\infty(Y_{j+1}-Y_j)
\]
converges absolutely in \(C^2([0,T'];H^m)\). Define
\begin{equation}\label{eq:9-4}
Y=Y_0+\sum_{j=0}^\infty(Y_{j+1}-Y_j).
\end{equation}
For different choices of \(m\) and \(T'\), uniqueness of the limit gives the same flow on the common interval. This proves \eqref{eq:9-1} and \eqref{eq:9-2}. Set
\[
F_{Y_j}=D_{\mathbf a}Y_j,
\qquad
F_Y=D_{\mathbf a}Y.
\]
By \eqref{eq:9-2} and Sobolev embedding, for each fixed nonnegative integer \(k\),
\begin{equation}\label{eq:9-5}
\lim_{j\to\infty}
\|Y_j-Y\|_{C^2([0,T'];W^{k,\infty})}
=0.
\end{equation}
Since each \(Y_j\) is an exact flow,
\[
Y_j(0,\mathbf a)=\mathbf a,
\qquad
\det F_{Y_j}=1,
\]
letting \(j\to\infty\) gives
\[
Y(0,\mathbf a)=\mathbf a,
\qquad
\det F_Y=1.
\]
On the other hand, by \eqref{eq:3-30} and \eqref{eq:3-31},
\[
\mathbb P\left[
F_{Y_j}^\top\rho_0\partial_t^2Y_j
\right]=0.
\]
By \eqref{eq:9-2} and \eqref{eq:9-5},
\[
\begin{aligned}
&\|F_{Y_j}^\top\rho_0\partial_t^2Y_j
-F_Y^\top\rho_0\partial_t^2Y\|_{C_t^0L^2}\\
&\le
\|\rho_0\|_\infty
\|F_{Y_j}-F_Y\|_{C_t^0L^\infty}
\|\partial_t^2Y_j\|_{C_t^0L^2}\\
&\quad+
\|\rho_0\|_\infty
\|F_Y\|_{C_t^0L^\infty}
\|\partial_t^2Y_j-\partial_t^2Y\|_{C_t^0L^2}\\
&\longrightarrow0.
\end{aligned}
\]
The boundedness of \(\mathbb P\) on \(L^2\) gives the third identity in \eqref{eq:9-3}.
\end{proof}

We now identify the initial velocity.

\begin{proposition}[The initial data]\label{prop:9-2}
Define
\begin{equation}\label{eq:9-6}
u_0=\partial_tY(0).
\end{equation}
Then \((\rho_0,u_0)\) are axisymmetric initial data without swirl satisfying \eqref{eq:main-data}.
\end{proposition}

\begin{proof}
By \eqref{eq:9-4},
\begin{equation}\label{eq:9-7}
u_0={}\partial_tY_0(0) +\sum_{j=0}^\infty
\partial_t(Y_{j+1}-Y_j)(0).
\end{equation}
Fix a nonnegative integer \(m\) and \(0<T'<T_*\). By \eqref{eq:8-141},
\[
\sum_{j=0}^\infty
\|\partial_t(Y_{j+1}-Y_j)(0)\|_{H^m} \le
\sum_{j=0}^\infty
\|Y_{j+1}-Y_j\|_{C^2([0,T'];H^m)}
<\infty.
\]
Also, by \eqref{eq:3-64},
\[
\partial_tY_0(0)\in H^\infty.
\]
Thus
\begin{equation}\label{eq:9-8}
u_0\in H^\infty(\R^3).
\end{equation}
Differentiating the second identity in \eqref{eq:9-3} in time gives
\[
\operatorname{cof}F_Y:
\partial_tF_Y=0.
\]
Since \(F_Y(0)=I\), at \(t=0\) we have
\[
\operatorname{div}u_0
=I:D_{\mathbf a}\partial_tY(0)=0.
\]
By \eqref{eq:3-8}, the initial density satisfies
\[
\rho_0-1\in C_c^\infty(\R^3),
\qquad 1\le\rho_0\le2.
\]
Each \(\partial_tY_j(0)\) is axisymmetric without swirl. By \eqref{eq:9-5}, so is \(u_0\).
\end{proof}

\subsection{Construction of the smooth solution}

\begin{proposition}[Invertibility of the limiting flow]\label{prop:9-3}
For every \(0\le t<T_*\), the map
\[
Y(t):\R^3\longrightarrow\R^3
\]
is a smooth volume-preserving diffeomorphism.
\end{proposition}

\begin{proof}
Fix \(T'<T_*\). By \eqref{eq:9-1} and Sobolev embedding,
\[
\sup_{0\le t\le T'}
\|Y(t)-\mathrm{id}\|_\infty<\infty.
\]
Thus
\[
|Y(t,\mathbf a)|
\ge|\mathbf a|-\|Y(t)-\mathrm{id}\|_\infty
\longrightarrow\infty
\]
as \(|\mathbf a|\to\infty\). Also, by \eqref{eq:9-3},
\[
\det F_Y=1.
\]
The global inverse function theorem implies that \(Y(t)\) is a smooth global diffeomorphism. Since
\begin{equation}\label{eq:9-9}
F_Y^{-1}=(\operatorname{cof}F_Y)^\top,
\end{equation}
it follows from \eqref{eq:9-1} that
\[
\sup_{0\le t\le T'}\|F_Y^{-1}(t)\|_\infty<\infty.
\]
Differentiating the identity
\[
Y(t,Y^{-1}(t,x))=x
\]
in space gives
\[
D_xY^{-1}
=F_Y^{-1}\circ Y^{-1}.
\]
By repeated differentiation, \eqref{eq:9-9} and \eqref{eq:9-1} give, for every positive integer \(k\),
\begin{equation}\label{eq:9-10}
\sup_{0\le t\le T'}
\|D_x^kY^{-1}(t)\|_\infty<\infty.
\end{equation}
Finally, since \(\det F_Y=1\), the map \(Y(t)\) preserves volume.
\end{proof}

\begin{proposition}[The limiting solution]\label{prop:9-4}
There exists a pressure \(p\) such that the relations
\begin{equation}\label{eq:9-11}
\begin{cases}
u\circ Y=\partial_tY,\\[3pt]
\rho\circ Y=\rho_0,\\[3pt]
(\nabla p)\circ Y=-\rho_0\partial_t^2Y
\end{cases}
\end{equation}
define a smooth axisymmetric solution \((\rho,u,p)\) without swirl to \eqref{eq:euler} on \([0,T_*)\), with \(u_0\) as in \eqref{eq:9-6} and \(\rho_0\) as in \eqref{eq:3-7}.
\end{proposition}

\begin{proof}
\proofstep{Step 1. Recovery of the pressure.}By the third identity in \eqref{eq:9-3} and the orthogonal decomposition of \(L^2\), there exists \(\pi(t)\in\dot H^1(\R^3)\) such that
\begin{equation}\label{eq:9-12}
\nabla_{\mathbf a}\pi
=-F_Y^\top\rho_0\partial_t^2Y.
\end{equation}
Set
\[
p=\pi\circ Y^{-1}.
\]
By the chain rule,
\[
\nabla_{\mathbf a}\pi
=F_Y^\top(\nabla p)\circ Y.
\]
Combining this with \eqref{eq:9-12} gives
\[
(\nabla p)\circ Y
=-\rho_0\partial_t^2Y.
\]

\proofstep{Step 2. The Euler equations.}By \eqref{eq:9-11},
\[
0
=\partial_t(\rho\circ Y) =(\partial_t\rho)\circ Y
+(\nabla\rho)\circ Y\cdot\partial_tY =(\partial_t\rho+u\cdot\nabla\rho)\circ Y.
\]
Thus
\[
\partial_t\rho+u\cdot\nabla\rho=0.
\]
Similarly,
\[
\partial_t^2Y
=\partial_t(u\circ Y) =(\partial_tu+u\cdot\nabla u)\circ Y.
\]
Hence
\[
\big(\rho(\partial_tu+u\cdot\nabla u)
+\nabla p\big)\circ Y =\rho_0\partial_t^2Y+(\nabla p)\circ Y=0.
\]
On the other hand,
\[
(\nabla u)\circ Y=\partial_tF_YF_Y^{-1}.
\]
By Jacobi's formula,
\[
0
=\partial_t\det F_Y =\det F_Y\operatorname{tr}
(F_Y^{-1}\partial_tF_Y) =(\operatorname{div}u)\circ Y.
\]
Thus
\[
\operatorname{div}u=0.
\]
By \eqref{eq:9-3}, \eqref{eq:9-6} and \eqref{eq:9-11},
\[
(\rho,u)|_{t=0}=(\rho_0,u_0).
\]
This proves \eqref{eq:euler}.

\proofstep{Step 3. Spatial regularity.}Fix \(0<T'<T_*\). By \eqref{eq:9-1},
\begin{equation}\label{eq:9-13}
\partial_tY,\ \rho_0-1,\ \rho_0\partial_t^2Y
\in C([0,T'];H^\infty).
\end{equation}
For every \(f\in L^2(\R^3)\), the volume-preserving change of variables gives
\begin{equation}\label{eq:9-14}
\|f\circ Y^{-1}\|_2=\|f\|_2.
\end{equation}
If \(f\in C_c^\infty(\R^3)\), continuity of \(Y^{-1}\) in time and the uniform displacement bound give
\[
\lim_{s\to t}
\|f\circ Y^{-1}(s)-f\circ Y^{-1}(t)\|_2=0.
\]
By \eqref{eq:9-14} and the density of \(C_c^\infty\) in \(L^2\), this holds for every \(f\in L^2\). By the chain rule and \eqref{eq:9-10}, for every nonnegative integer \(m\),
\begin{equation}\label{eq:9-15}
\|f\circ Y^{-1}\|_{H^m}
\le C_{m,T'}\|f\|_{H^m}.
\end{equation}
By \eqref{eq:9-9} and \eqref{eq:9-1}, all positive-order spatial derivatives of \(Y^{-1}\) are continuous in time. Applying the same approximation argument to each derivative and using \eqref{eq:9-11} and \eqref{eq:9-13} gives
\begin{equation}\label{eq:9-16}
\rho-1,\ u,\ \nabla p
\in C([0,T'];H^\infty).
\end{equation}
Also, by \eqref{eq:9-11} and \eqref{eq:3-8},
\begin{equation}\label{eq:9-17}
1\le\rho(t,x)\le2.
\end{equation}

\proofstep{Step 4. Time regularity.}Let \(b=\rho^{-1}\). By \eqref{eq:2-15},
\begin{equation}\label{eq:9-18}
\operatorname{div}(b\nabla p)
=-\operatorname{div}((u\cdot\nabla)u).
\end{equation}
Consider first the elliptic equation
\begin{equation}\label{eq:9-19}
\operatorname{div}(b\nabla q)
=-\operatorname{div}f.
\end{equation}
By \eqref{eq:9-17}, we have \(1/2\le b\le1\). In \(\dot H^1\), testing with \(q\) in \eqref{eq:9-19} gives
\[
\|\nabla q\|_2\le2\|f\|_2.
\]
Applying to \eqref{eq:9-19} the derivative \(\partial^\alpha\) gives
\[
\operatorname{div}(b\nabla\partial^\alpha q) =-\operatorname{div}\bigg(
\partial^\alpha f+
\sum_{0<\beta\le\alpha}
\binom{\alpha}{\beta}
\partial^\beta b
\nabla\partial^{\alpha-\beta}q
\bigg).
\]
As in the estimates following \eqref{eq:3-73}, difference quotients and induction give
\begin{equation}\label{eq:9-20}
\|\nabla q\|_{H^m}
\le C_{m,T'}\|f\|_{H^m}.
\end{equation}
By \eqref{eq:euler} and \eqref{eq:9-16},
\[
\begin{cases}
\partial_t\rho=-u\cdot\nabla\rho,\\[3pt]
\partial_tu=-(u\cdot\nabla)u-b\nabla p,
\end{cases}
\]
so that
\[
\rho-1,\ u\in C^1([0,T'];H^\infty).
\]
Take time difference quotients in \eqref{eq:9-18}. Write
\[
D_hf(t)=\frac{f(t+h)-f(t)}h.
\]
Then
\[
\operatorname{div}(b(t)\nabla D_hp(t)) =-\operatorname{div}\big(
D_h((u\cdot\nabla)u)(t)
+D_hb(t)\nabla p(t+h)
\big).
\]
The vector field in parentheses on the right converges in every \(H^m\) uniformly in \(t\). Subtract the equations for two different increments. By \eqref{eq:9-20}, the family \(\nabla D_hp\) is uniformly Cauchy on the common interval. At the endpoints use one-sided differences. Letting \(h\to0\) gives
\[
\nabla p\in C^1([0,T'];H^\infty).
\]
More generally, suppose time regularity holds through order \(k-1\). The equations \eqref{eq:euler} give \(\partial_t^k\rho,\partial_t^ku\). Formally differentiating \eqref{eq:9-18} in time \(k\) times yields
\begin{equation}\label{eq:9-21}
\operatorname{div}(b\nabla\partial_t^kp) =-\operatorname{div}\bigg(
\partial_t^k((u\cdot\nabla)u) +
\sum_{\ell=1}^k
\binom{k}{\ell}
(\partial_t^\ell b)
\nabla\partial_t^{k-\ell}p
\bigg).
\end{equation}
Each term in parentheses on the right belongs to \(C([0,T'];H^\infty)\). Taking time difference quotients in the equation of the preceding order and applying \eqref{eq:9-20} gives
\[
\nabla\partial_t^kp\in C([0,T'];H^\infty).
\]
Induction yields
\begin{equation}\label{eq:9-22}
\rho-1,\ u,\ \nabla p
\in C^\infty([0,T'];H^\infty).
\end{equation}
Finally, each \(Y_j\) respects rotations about the \(z\)-axis and reflections across planes through the axis. By \eqref{eq:9-5}, these symmetries pass to \(Y\). Thus by \eqref{eq:9-11}, the velocity \(u\) is axisymmetric without swirl, and \(\rho\) and \(p\) are axisymmetric.
\end{proof}

\subsection{Uniqueness and uniform bounds for the velocity and pressure gradient}

\begin{proposition}[Uniqueness]\label{prop:9-5}
In the class of smooth solutions of Definition~\ref{def:smooth}, the initial data determine the density, velocity and pressure gradient uniquely.
\end{proposition}

\begin{proof}
Let \((\rho_i,u_i,p_i)\), \(i=1,2\), be two smooth solutions with the same initial data. Set
\[
D_i=\partial_t+u_i\cdot\nabla,
\]
and
\[
w=u_1-u_2,\qquad
f=\rho_1-\rho_2,\qquad
q=p_1-p_2.
\]
Subtracting the equations in \eqref{eq:euler} gives
\begin{equation}\label{eq:9-23}
\begin{cases}
D_1f=-w\cdot\nabla\rho_2,\\[3pt]
\rho_1D_1w+\nabla q
=-\rho_1(w\cdot\nabla)u_2-fD_2u_2,\\[3pt]
\operatorname{div}w=0.
\end{cases}
\end{equation}
Since \(w,\nabla q\in L^2\) and \(\operatorname{div}w=0\),
\[
\int_{\R^3}w\cdot\nabla q\dd x=0.
\]
Taking the inner product of the second equation in \eqref{eq:9-23} with \(w\) and using
\[
D_1\rho_1=0,\qquad \operatorname{div}u_1=0,
\]
we obtain
\[
\frac12\frac{\mathrm d}{\mathrm dt}
\int_{\R^3}\rho_1|w|^2\dd x
={}-\int_{\R^3}
\rho_1(w\cdot\nabla)u_2\cdot w\dd x -\int_{\R^3}
fD_2u_2\cdot w\dd x.
\]
Similarly,
\[
\frac12\frac{\mathrm d}{\mathrm dt}
\int_{\R^3}|f|^2\dd x
=-\int_{\R^3}
f(w\cdot\nabla\rho_2)\dd x.
\]
To justify integration by parts, first insert a spatial cutoff of radius \(R\) and then let \(R\to\infty\). The boundary error from transport is bounded by
\[
\frac CR\|u_1\|_\infty
\left(\|w\|_2^2+\|f\|_2^2\right).
\]
Fix \(T'>0\) in the common interval of existence. Since
\[
D_2u_2=-\rho_2^{-1}\nabla p_2,
\]
the positive lower bound for the density and smoothness give
\begin{equation}\label{eq:9-24}
\frac{\mathrm d}{\mathrm dt}
\int_{\R^3}
(\rho_1|w|^2+|f|^2)\dd x \le C_{T'}
\int_{\R^3}
(\rho_1|w|^2+|f|^2)\dd x.
\end{equation}
Since \(w(0)=f(0)=0\), Gronwall's inequality gives
\[
w=0,\qquad f=0.
\]
Substitution into \eqref{eq:9-23} gives \(\nabla q=0\).
\end{proof}

\begin{proposition}[Uniform bounds for the velocity and pressure gradient]\label{prop:9-6}
The smooth solution constructed in Proposition~\ref{prop:9-4} satisfies
\begin{equation}\label{eq:9-25}
\sup_{0\le t<T_*}
\left(
\|u(t)\|_{L^2\cap L^\infty}
+\|\nabla p(t)\|_{L^2\cap L^\infty}
\right)<\infty.
\end{equation}
\end{proposition}

\begin{proof}
By \eqref{eq:8-102} and \eqref{eq:8-132}, on the common interval at each step,
\[
\|Y_{j+1}-Y_j\|_{C_t^2(L^2\cap L^\infty)} \le
\sum_{i=1}^3
\|Z_i-Z_{i-1}\|_{C_t^2(L^2\cap L^\infty)} \le e^{-cE_j^{5/12}}.
\]
By \eqref{eq:8-138},
\[
\sum_{j=0}^\infty e^{-cE_j^{5/12}}<\infty.
\]
Thus by \eqref{eq:9-4},
\begin{equation}\label{eq:9-26}
\sup_{0\le t<T_*}
\|(\partial_tY,\partial_t^2Y)(t)\|_{L^2\cap L^\infty} \le
\sup_{0\le t\le T_0}
\|(\partial_tY_0,\partial_t^2Y_0)(t)\|_{L^2\cap L^\infty} +\sum_{j=0}^\infty e^{-cE_j^{5/12}}
<\infty.
\end{equation}
By \eqref{eq:9-11} and the volume-preserving change of variables,
\[
\|u(t)\|_{L^2\cap L^\infty}
=\|\partial_tY(t)\|_{L^2\cap L^\infty},
\]
and
\[
\|\nabla p(t)\|_{L^2\cap L^\infty}
=\|\rho_0\partial_t^2Y(t)\|_{L^2\cap L^\infty} \le2\|\partial_t^2Y(t)\|_{L^2\cap L^\infty}.
\]
Together with \eqref{eq:9-26}, this proves \eqref{eq:9-25}.
\end{proof}

\subsection{Effect of subsequent shears on amplification}

By Proposition~\ref{prop:8-8}, the second exact shear amplifies the vorticity and density gradient along the central trajectory. We choose nearby initial positions where this amplification persists under all subsequent shears.

Restoring the step index, denote the three exact flows at step \(j\) by
\[
Z_{j,1},\qquad Z_{j,2},\qquad Z_{j,3},
\]
and set \(Z_{j,0}=Y_j\), restricting each flow to the corresponding common interval. Write the neighborhoods in \eqref{eq:8-24}, previously denoted by \(U_i\), as \(U_{j,i}\). Denote the support radii and oscillation parameters by
\[
r_{j,i}=P_{j,i}^{-b_*},
\qquad \varepsilon_{j,i},
\qquad i=1,2,3.
\]
Fix the azimuthal angle \(\theta\). As in Section~5, write the initial position as
\[
\mathbf a_*
=\big((L+1)\cos\theta,(L+1)\sin\theta,0\big).
\]
Define
\begin{equation}\label{eq:9-27}
\mathbf a'_j=\mathbf a_*+3r_{j,3}e_z.
\end{equation}

\begin{lemma}[Initial positions outside the later supports]\label{lem:9-1}
The initial position \(\mathbf a'_j\) lies outside the supports of the oscillatory terms of the third shear at step \(j\) and of all subsequent shears.
\end{lemma}

\begin{proof}
For \(\mathbf a'_j\) denote the corresponding two-dimensional initial position by \(a'_j\). By \eqref{eq:2-6}, \eqref{eq:3-75} and \eqref{eq:9-27},
\[
a'_j-a_*
=\begin{pmatrix}0\\3r_{j,3}\end{pmatrix}.
\]
Thus
\[
|a'_j-a_*|=3r_{j,3}.
\]
By \eqref{eq:8-97} and \eqref{eq:8-133},
\[
P_{j,3}<P_{j,4}=P_{j+1,1}
<P_{j+1,2}<P_{j+1,3}.
\]
Thus for any \(k>j\) and \(i=1,2,3\),
\[
r_{k,i}<r_{j,3}.
\]
By \eqref{eq:8-24},
\[
\mathbf a'_j\notin U_{j,3},
\qquad
\mathbf a'_j\notin U_{k,i}.
\]
The result follows from the support property in Proposition~\ref{prop:8-2}.
\end{proof}

\begin{lemma}[The effect of subsequent shears on the deformation gradient]\label{lem:9-2}
For sufficiently large \(j\),
\begin{equation}\label{eq:9-28}
\sup_{0\le t<T_*}
\big(
|F_Y-F_{Z_{j,2}}| +
|\partial_tF_Y-\partial_tF_{Z_{j,2}}|
\big)(t,\mathbf a'_j)
\le C\varepsilon_{j,3}.
\end{equation}
\end{lemma}

\begin{proof}
By Lemma~\ref{lem:9-1}, \eqref{eq:8-61} and \eqref{eq:8-100}, at the initial position \(\mathbf a'_j\) we have
\[
\|F_{Z_{j,3}}-F_{Z_{j,2}}\|_{C_t^1} \le P_{j,3}^{A_{n_j}}\varepsilon_{j,3}^2
\le\varepsilon_{j,3}.
\]
Similarly, for every \(k>j\) and \(i=1,2,3\),
\begin{equation}\label{eq:9-29}
\|F_{Z_{k,i}}-F_{Z_{k,i-1}}\|_{C_t^1} \le P_{k,i}^{A_{n_k}}\varepsilon_{k,i}^2
\le\varepsilon_{k,i}.
\end{equation}
We next sum these increments. By \eqref{eq:8-96} and \eqref{eq:8-134},
\[
\log\varepsilon_{k+1,1}^{-1}
=E_{k+1}^{5/12} \ge cE_k^{5/6}.
\]
On the other hand,
\[
\log\varepsilon_{k,3}^{-1}=E_k^{7/12}.
\]
Since \(5/6>7/12\), for sufficiently large \(k\),
\begin{equation}\label{eq:9-30}
\varepsilon_{k+1,1}
\le\varepsilon_{k,3}^2.
\end{equation}
Also, by \eqref{eq:8-96},
\[
\varepsilon_{k,3}
\le\varepsilon_{k,2}
\le\varepsilon_{k,1}.
\]
Thus
\begin{equation}\label{eq:9-31}
\varepsilon_{j,3}
+\sum_{k=j+1}^\infty\sum_{i=1}^3
\varepsilon_{k,i} \le\varepsilon_{j,3}
+3\sum_{\ell=1}^\infty
\varepsilon_{j,3}^{2^\ell} \le C\varepsilon_{j,3}.
\end{equation}
For any \(m>j\), we have by \eqref{eq:8-132} on the common interval,
\[
F_{Y_m}-F_{Z_{j,2}}
={}F_{Z_{j,3}}-F_{Z_{j,2}} +\sum_{k=j+1}^{m-1}
\sum_{i=1}^3
(F_{Z_{k,i}}-F_{Z_{k,i-1}}).
\]
At \(\mathbf a'_j\), combining \eqref{eq:9-29} and \eqref{eq:9-31} gives
\[
\|F_{Y_m}-F_{Z_{j,2}}\|_{C_t^1}
\le C\varepsilon_{j,3}.
\]
Fix \(T'<T_*\). By \eqref{eq:9-5}, we can let \(m\to\infty\) and then \(T'\uparrow T_*\) to obtain \eqref{eq:9-28}.
\end{proof}

We next compare the velocity and density gradients of the limiting solution with those after the second exact shear. Let \(u_{j,2},\rho_{j,2}\) be the velocity and density corresponding to the exact flow \(Z_{j,2}\) and set
\[
\omega_{j,2}=\nabla\times u_{j,2}.
\]

\begin{proposition}[Comparison with the flow after the second shear]\label{prop:9-7}
As \(j\to\infty\),
\begin{equation}\label{eq:9-32}
\begin{aligned}
\sup_{0\le t<T_*}\big(&
|\omega^\theta(t,Y(t,\mathbf a'_j))\\
&\quad-\omega_{j,2}^\theta
(t,Z_{j,2}(t,\mathbf a_*))|\\
&+
|\nabla\rho(t,Y(t,\mathbf a'_j))\\
&\quad-\nabla\rho_{j,2}
(t,Z_{j,2}(t,\mathbf a_*))|
\big)\longrightarrow0.
\end{aligned}
\end{equation}
\end{proposition}

\begin{proof}
Fix step \(j\) and write
\[
Z=Z_{j,2},\qquad
P=P_{j,3},\qquad
r=r_{j,3},\qquad
\varepsilon=\varepsilon_{j,3}.
\]
By the zeroth-order term of \eqref{eq:8-18} for \(i=3\) and Sobolev embedding,
\begin{equation}\label{eq:9-33}
\|Z-\mathrm{id}\|_{C_t^2W^{2,\infty}}
+\|\rho_0-1\|_{W^{2,\infty}}
\le CP.
\end{equation}
For any volume-preserving exact flow \(Z\), equation \eqref{eq:8-112} gives the velocity and density gradients along the flow,
\begin{equation}\label{eq:9-34}
\begin{cases}
\displaystyle
(\nabla u_Z)\circ Z
=\partial_tF_Z(\operatorname{cof}F_Z)^\top,\\[5pt]
\displaystyle
(\nabla\rho_Z)\circ Z
=(\operatorname{cof}F_Z)
\nabla_{\mathbf a}\rho_0.
\end{cases}
\end{equation}
Denote the pair on the right of \eqref{eq:9-34} by
\begin{equation}\label{eq:9-35}
\mathcal G(Z)
=\left(
\partial_tF_Z(\operatorname{cof}F_Z)^\top,
(\operatorname{cof}F_Z)\nabla_{\mathbf a}\rho_0
\right).
\end{equation}

\proofstep{Step 1. Error due to the change in initial position.}By \eqref{eq:9-33},
\[
\|F_Z\|_{C_t^1W^{1,\infty}}
+\|\nabla_{\mathbf a}\rho_0\|_{W^{1,\infty}}
\le CP.
\]
Since the cofactors of a three-dimensional matrix are quadratic polynomials,
\[
\|\operatorname{cof}F_Z\|_{W^{1,\infty}}
\le CP^2.
\]
Thus by \eqref{eq:9-35},
\[
\|D_{\mathbf a}\mathcal G(Z)\|_\infty
\le CP^3.
\]
Combining this with \eqref{eq:9-27} and the mean value theorem in space gives
\begin{equation}\label{eq:9-36}
\sup_{0\le t<T_*}
|\mathcal G(Z)(t,\mathbf a'_j)
-\mathcal G(Z)(t,\mathbf a_*)| \le CP^3|\mathbf a'_j-\mathbf a_*|
\le CP^3r.
\end{equation}

\proofstep{Step 2. Error due to subsequent shears.}By \eqref{eq:9-28}, at \(\mathbf a'_j\) we have
\[
|F_Y-F_Z|
+|\partial_tF_Y-\partial_tF_Z|
\le C\varepsilon.
\]
Thus
\[
|F_Y|+|\partial_tF_Y|\le CP.
\]
For any three-dimensional matrices \(A,B\),
\[
|\operatorname{cof}A-\operatorname{cof}B|
\le C(|A|+|B|)|A-B|.
\]
Hence
\[
|\operatorname{cof}F_Y-\operatorname{cof}F_Z|
\le CP\varepsilon.
\]
By \eqref{eq:9-35},
\[
\begin{aligned}
&|\partial_tF_Y(\operatorname{cof}F_Y)^\top
-\partial_tF_Z(\operatorname{cof}F_Z)^\top|\\
&\le
|\partial_tF_Y-\partial_tF_Z|
|\operatorname{cof}F_Y|\\
&\quad+
|\partial_tF_Z|
|\operatorname{cof}F_Y-\operatorname{cof}F_Z|\\
&\le CP^2\varepsilon.
\end{aligned}
\]
Similarly,
\[
|(\operatorname{cof}F_Y-\operatorname{cof}F_Z)
\nabla_{\mathbf a}\rho_0| \le CP^2\varepsilon.
\]
Thus
\begin{equation}\label{eq:9-37}
\sup_{0\le t<T_*}
|\mathcal G(Y)(t,\mathbf a'_j)
-\mathcal G(Z)(t,\mathbf a'_j)| \le CP^2\varepsilon.
\end{equation}
Combining \eqref{eq:9-36} and \eqref{eq:9-37} gives
\begin{equation}\label{eq:9-38}
\sup_{0\le t<T_*}
|\mathcal G(Y)(t,\mathbf a'_j)
-\mathcal G(Z)(t,\mathbf a_*)| \le C(P^3r+P^2\varepsilon).
\end{equation}
By \eqref{eq:8-23} and \(b_*\ge20\),
\[
P^3r=P^{3-b_*}\le P^{-17}.
\]
Also, by \eqref{eq:8-99} and \eqref{eq:8-100},
\[
P^2\varepsilon\le\varepsilon^{1/2}.
\]
Thus
\[
P^3r+P^2\varepsilon\longrightarrow0.
\]
By axisymmetry and injectivity, a trajectory starting off the axis cannot reach it. Otherwise, rotating the initial position would give distinct preimages of the same point. The trajectories start at the same azimuthal angle and have no azimuthal velocity. Hence
\[
e_\theta(Y(t,\mathbf a'_j))=e_\theta(Z_{j,2}(t,\mathbf a_*)).
\]
Now \eqref{eq:9-34}, \eqref{eq:9-38} and the definition of vorticity give \eqref{eq:9-32}.
\end{proof}

\subsection{Blow-up rates near the limiting time}

At step \(j\), denote the normalized time by
\[
\sigma_j(t)=\Lambda_j
\int_0^t\sqrt{h_j(s)}\dd s,
\]
where \(h_j\) is the value at step \(j\) of \(h\) along the central trajectory of the background flow. Set \(N_j=E_j^{20}\) and \(S_j=E_j^8\). For \(j\ge1\), write
\[
T_j=\sigma_j(t_{c,j}).
\]
By \eqref{eq:4-35} and \eqref{eq:8-21}, for sufficiently large \(j\) we have \(T_j>1\) and \(\sigma_j\) is strictly increasing. Define the unique physical time \(\tau_j\) by
\begin{equation}\label{eq:9-39}
\sigma_j(\tau_j)=T_j-1.
\end{equation}

\begin{proposition}[Lower bounds up to the limiting time]\label{prop:9-8}
For sufficiently large \(j\) and every \(\tau_j\le t<T_*\),
\begin{equation}\label{eq:9-40}
\begin{cases}
\displaystyle
-\omega^\theta(t,Y(t,\mathbf a'_j))
\ge c\Lambda_jN_j,\\[5pt]
\displaystyle
|\nabla\rho(t,Y(t,\mathbf a'_j))|
\ge c\Lambda_j^2N_j.
\end{cases}
\end{equation}
\end{proposition}

\begin{proof}
Denote the terminal time of step \(j\) by \(t_{f,j}\), so that \(\sigma_j(t_{f,j})=T_j+2S_j/N_j\). By \eqref{eq:8-15}, \eqref{eq:8-128}, \eqref{eq:8-132} and \eqref{eq:8-140},
\[
T_*\le t_{f,j}.
\]
Thus whenever \(\tau_j\le t<T_*\),
\[
T_j-1
\le\sigma_j(t)
\le T_j+\frac{2S_j}{N_j}.
\]
By Proposition~\ref{prop:8-8},
\[
\begin{cases}
\displaystyle
-\omega_{j,2}^\theta
(t,Z_{j,2}(t,\mathbf a_*))
\ge c\Lambda_jN_j,\\[5pt]
\displaystyle
|\nabla\rho_{j,2}
(t,Z_{j,2}(t,\mathbf a_*))|
\ge c\Lambda_j^2N_j.
\end{cases}
\]
Proposition~\ref{prop:9-7} then gives
\[
-\omega^\theta(t,Y(t,\mathbf a'_j))
\ge c\Lambda_jN_j-o(1),\qquad  |\nabla\rho(t,Y(t,\mathbf a'_j))|
\ge c\Lambda_j^2N_j-o(1),
\]
where \(o(1)\) is uniform for \(0\le t<T_*\). By \eqref{eq:8-14} and \eqref{eq:8-134},
\[
\Lambda_jN_j\longrightarrow\infty,
\qquad
\Lambda_j^2N_j\longrightarrow\infty.
\]
Thus for sufficiently large \(j\) we obtain \eqref{eq:9-40}.
\end{proof}

\begin{proposition}[Blow-up of the vorticity and density gradient]\label{prop:9-9}
The smooth solution constructed in Proposition~\ref{prop:9-4} satisfies
\begin{equation}\label{eq:9-41}
\lim_{t\uparrow T_*}
(T_*-t)\|\omega^\theta(t)\|_\infty
=+\infty,
\end{equation}
and
\begin{equation}\label{eq:9-42}
\lim_{t\uparrow T_*}
(T_*-t)\|\nabla\rho(t)\|_\infty
=+\infty.
\end{equation}
\end{proposition}

\begin{proof}
By \eqref{eq:9-39},
\[
1
=\sigma_j(t_{c,j})-\sigma_j(\tau_j) =\Lambda_j\int_{\tau_j}^{t_{c,j}}
\sqrt{h_j(s)}\dd s.
\]
By \eqref{eq:8-21},
\[
c\le\sqrt{h_j}\le C.
\]
Hence
\begin{equation}\label{eq:9-43}
t_{c,j}-\tau_j\asymp\Lambda_j^{-1}.
\end{equation}
By \eqref{eq:8-15}, when \(c_0E_j>1\),
\[
\sigma_j(t_j^-)
=T_j-c_0E_j<T_j-1.
\]
Thus
\[
t_j^-<\tau_j<t_{c,j}.
\]
Combining this with \eqref{eq:8-142} gives
\begin{equation}\label{eq:9-44}
t_j^-<\tau_j<t_{c,j}
<t_{j+1}^-<\tau_{j+1}.
\end{equation}
By \eqref{eq:8-140} and the squeeze theorem,
\begin{equation}\label{eq:9-45}
\tau_j\uparrow T_*.
\end{equation}
For each \(t\) sufficiently close to \(T_*\), there is a unique \(j\) such that
\[
\tau_j\le t<\tau_{j+1}.
\]
By \eqref{eq:9-43},
\begin{equation}\label{eq:9-46}
T_*-t
\ge t_{c,j+1}-\tau_{j+1} \ge\frac c{\Lambda_{j+1}}.
\end{equation}
On the other hand, by \eqref{eq:9-40},
\begin{equation}\label{eq:9-47}
\begin{cases}
\displaystyle
\|\omega^\theta(t)\|_\infty
\ge c\Lambda_jN_j,\\[4pt]
\displaystyle
\|\nabla\rho(t)\|_\infty
\ge c\Lambda_j^2N_j.
\end{cases}
\end{equation}
Combining \eqref{eq:9-46}, \eqref{eq:9-47} and \eqref{eq:8-134} gives
\begin{equation}\label{eq:9-48}
(T_*-t)\|\omega^\theta(t)\|_\infty
\ge c\frac{\Lambda_jN_j}{\Lambda_{j+1}} \ge c\frac{E_j^{20}}{E_j^{14}} =cE_j^6.
\end{equation}
Similarly,
\begin{equation}\label{eq:9-49}
(T_*-t)\|\nabla\rho(t)\|_\infty
\ge c\frac{\Lambda_j^2N_j}{\Lambda_{j+1}} \ge c\Lambda_j E_j^6.
\end{equation}
Since \(E_j,\Lambda_j\to\infty\), estimates \eqref{eq:9-45}, \eqref{eq:9-48} and \eqref{eq:9-49} imply \eqref{eq:9-41} and \eqref{eq:9-42}.
\end{proof}

Proposition~\ref{prop:9-9} immediately gives
\begin{equation}\label{eq:9-50}
\lim_{t\uparrow T_*}\|\omega^\theta(t)\|_\infty
=\lim_{t\uparrow T_*}\|\nabla\rho(t)\|_\infty
=+\infty.
\end{equation}
By \eqref{eq:9-41}, for some \(t_0<T_*\) and every \(t_0<t<T_*\), we have \(\|\omega^\theta(t)\|_\infty\ge (T_*-t)^{-1}\). Thus
\[
\int_{t_0}^t\|\omega^\theta(s)\|_\infty\dd s
\ge\int_{t_0}^t\frac{\dd s}{T_*-s}
=\log\frac{T_*-t_0}{T_*-t}.
\]
Letting \(t\uparrow T_*\) gives
\begin{equation}\label{eq:9-51}
\int_0^{T_*}\|\omega^\theta(t)\|_\infty
\dd t=\infty.
\end{equation}

\begin{proof}[Proof of Theorem~\ref{thm:main}]
By Proposition~\ref{prop:9-2}, the initial data \((\rho_0,u_0)\) satisfy \eqref{eq:main-data}. By Propositions~\ref{prop:9-4} and~\ref{prop:9-5}, the corresponding smooth axisymmetric solution without swirl to \eqref{eq:euler} exists on \([0,T_*)\), and the density, velocity and pressure gradient are unique. By \eqref{eq:8-140},
\[
0<T_*<T_0<\infty.
\]
If the solution extended smoothly to some \(T>T_*\), Definition~\ref{def:smooth} and Sobolev embedding would give
\[
\sup_{0\le t\le T_*}
\left(
\|\omega^\theta(t)\|_\infty
+\|\nabla\rho(t)\|_\infty
\right) \le C\sup_{0\le t\le T_*}
\left(
\|u(t)\|_{H^3}
+\|\rho(t)-1\|_{H^3}
\right)<\infty.
\]
This contradicts \eqref{eq:9-50}. Thus \(T_*\) is the maximal existence time of the smooth solution and \eqref{eq:main-blowup} holds. Finally, Proposition~\ref{prop:9-6} gives \eqref{eq:main-bounded}.
\end{proof}

\medskip
\noindent\textbf{Acknowledgments.}
Zhaoyang Yin was partially supported by the National Natural Science
Foundation of China (Grant No.~12571261).

\medskip
\noindent\textbf{Conflict of interest.}
The authors declare that they have no conflict of interest.

\medskip
\noindent\textbf{Data availability statement.}
No datasets were generated or analyzed during this study.

\end{document}